\documentclass[10pt]{article}
\newcommand{\paperdir}{}
\IfFileExists{NSE/figures/nse_periodic_vorticity.pdf}{\renewcommand{\paperdir}{NSE/}}{}
\usepackage[english]{babel}
\usepackage[T1]{fontenc}
\usepackage{lmodern,amsmath,amssymb,amsfonts,amsthm,mathtools,microtype}
\usepackage[margin=1in]{geometry}
\usepackage{parskip,enumitem,needspace,graphicx}

\usepackage[numbers,sort&compress]{natbib}
\usepackage[colorlinks=true,linkcolor=blue,citecolor=blue,urlcolor=blue]{hyperref}
\hypersetup{pdftitle={The Navier-Stokes equations are chaotic},pdfauthor={Matthieu Cadiot},bookmarksdepth=3}
\mathtoolsset{showonlyrefs=true}
\numberwithin{equation}{section}

\newtheorem{theorem}{Theorem}[section]
\newtheorem{lemma}[theorem]{Lemma}
\newtheorem{proposition}[theorem]{Proposition}
\newtheorem{corollary}[theorem]{Corollary}
\theoremstyle{definition}
\newtheorem{definition}[theorem]{Definition}
\theoremstyle{plain}
\newtheorem{remark}[theorem]{Remark}
\newcommand{\R}{\mathbb R}
\newcommand{\C}{\mathbb C}
\newcommand{\Z}{\mathbb Z}

\newcommand{\T}{\mathbb T}
\newcommand{\J}{\mathcal J}
\newcommand{\bydef}{\stackrel{\text{\tiny def}}{=}}
\newcommand{\dd}{\,\mathrm d}
\title{The Navier--Stokes equations are chaotic}
\author{Matthieu Cadiot\thanks{\raggedright CMAP, CNRS, \'Ecole polytechnique,
Institut Polytechnique de Paris, 91120 Palaiseau, France.
\texttt{matthieu.cadiot@polytechnique.edu}}}
\date{}
\begin{document}
\maketitle

\begin{abstract}
In this paper, we present a  general computer-assisted method for
constructing invariant objects in parabolic PDEs, with particular
emphasis on transverse connecting orbits. Following Poincar\'e's
homoclinic scenario of chaos, the method allows us to validate an hyperbolic periodic orbit
and its unstable Floquet eigenpair, construct a local parameterization
of the unstable manifold, and validate a transverse homoclinic connection. The main
technical contribution is a stabilized coercivity method using approximate
adjoint Floquet functions and rigorously bounded residuals to obtain
inverse estimates for a Newton--Kantorovich argument. In particular, the inverse estimates derived for the existence of the periodic orbit are re-used for the unstable bundle, the local manifold parameterization and the connecting orbit. Moreover, no rigorous integration is required, making the approach highly efficient. 

We apply the method to the
two-dimensional Navier--Stokes equations with Kolmogorov forcing of wave
number four and viscosity $\nu=0.038$. We prove the existence of a hyperbolic periodic orbit and a
transverse homoclinic connection in an invariant symmetry class. The
resulting homoclinic tangle supports chaotic dynamics in the classical sense: sensitive dependence on initial conditions, infinitely many periodic and aperiodic orbits, infinitely many connecting orbits and positive entropy.

For every $d\ge3$, we prove chaos for an explicit family of smooth steady
forcings, constructed through the two-dimensional one, producing a transverse tangle
and complete classical solutions depending on every spatial coordinate,
with positive entropy on a compact invariant family. On sufficiently
thin three-dimensional tori, this family lies in a global attractor for
zero-mean Leray solutions.
\end{abstract}

\begin{center}
{\small Navier--Stokes equations; Kolmogorov flow; homoclinic connections;
chaos; computer-assisted proofs.}
\end{center}
\begin{center}
{\bfseries\small Mathematics Subject Classification (2020)}\\[.05cm]
{\small $35Q30\cdot37C29\cdot37D45\cdot35B45\cdot37M21$}
\end{center}

\setcounter{tocdepth}{2}
\tableofcontents

\section{Introduction}
\label{sec:introduction}

\subsection{The Poincar\'e scenario}
\label{ssec:intro_scenario}

In his study of the three-body problem, Poincar\'e proposed to understand
complicated motions through periodic solutions and the trajectories
approaching them~\cite{poincare1890,poincare1899}. His study revealed
infinitely many intersections between the stable and unstable manifolds
of a periodic orbit, forming what is now called a homoclinic tangle.
This geometry provides a mechanism for chaotic motion.

More precisely, the stable manifold consists of trajectories approaching
the periodic orbit in forward time, while the unstable manifold describes
those approaching it in backward time. A nonperiodic trajectory belonging
to both is called homoclinic. It follows the periodic motion in the
distant past, makes an excursion, and returns to that motion in the
distant future. The condition we want to verify is that the two
manifolds cross transversely, without a tangency.

The consequences of this crossing are made precise by the
Smale--Birkhoff theorem~\cite{smale1967}. For a finite-dimensional flow,
consider the return map on a section transverse to a hyperbolic periodic
orbit. A transverse homoclinic intersection implies that an iterate of
this map, restricted to a compact invariant Cantor set, is topologically
conjugate to the two-sided shift
\[
 \{0,1\}^{\Z}\ni(s_j)_{j\in\Z}
       \longmapsto(s_{j+1})_{j\in\Z}\in\{0,1\}^{\Z}.
\]
The symbols describe the successive return itineraries. Periodic
sequences give periodic motions, while nonperiodic sequences give
aperiodic motions. In particular, there are infinitely many periodic
orbits, periodic points are dense in this invariant set, and the
exponential number of possible itineraries gives positive entropy.
The conjugacy to the shift map also describes homoclinic and heteroclinic trajectories
between recurrent motions~\cite{katokhasselblatt1995}.

For the Navier--Stokes equations, the evolution is a semiflow: the
forward evolution is well-posed, but its solution maps need not have
inverses on an open set. Hale and Lin~\cite{halelin1986} established a
homoclinic theorem for maps on Banach spaces which need not be
invertible. Steinlein and Walther~\cite{steinlein1990} developed the
associated hyperbolic and shadowing arguments. These results provide
the framework needed here in order to establish chaotic dynamics. Backward uniqueness for the Navier--Stokes
equations then identifies a complete trajectory, staying close to the periodic orbit, and making an excrusions along the homoclinic orbit, as explained in Section~\ref{sec:symbolic}.

In this paper, we want to establish this scenario for the
two-dimensional Navier--Stokes equations. We construct a periodic
solution and a particular orbit returning to it, and prove that the
intersection of the stable and unstable manifolds along it is transverse. The chaotic dynamics then follow from this
geometric configuration. We first introduce the fluid flow we consider, as well as the bifurcations leading to an homoclinic tangle.

\subsection{Kolmogorov flow}
\label{ssec:intro_kolmogorov}

Kolmogorov's 1941 pioneered theory describes small-scale turbulent motion through
statistical laws for velocity frequencies~\cite{kolmogorov1941}. In order to study the transition to turbulence, he proposed to analyze the dynamics of a $2D$ shear flow in a periodic domain, under the influence of a 
spatially periodic force~\cite{arnold1960,obukhov1983}. This model, now
called Kolmogorov flow, is particularly convenient since it has an explicit stationary solution. It therefore
provides a setting in which to study how successive instabilities
lead from a steady flow to more complicated motions.

More precisely, we consider the incompressible Navier--Stokes equations
on the square torus $\T^2=(\R/2\pi\Z)^2$,
\begin{equation}\label{eq:velocity_nse}
 \partial_tu+(u\cdot\nabla)u+\nabla p
    =\nu\Delta u+f,\qquad \nabla\cdot u=0,\qquad
    f(x,y)=\sin(n_{\mathrm f}y)\,\widehat e_x.
\end{equation}
Here $u=(u_1,u_2)$ is the velocity, $p$ is the pressure,
$\nu>0$ is the viscosity, $\widehat e_x=(1,0)$, and
$n_{\mathrm f}\ge1$ is an integer. The force has amplitude one, and
we consider velocities with zero spatial mean. This equation admits the
stationary shear
\[
 u_{\mathrm{lam}}(x,y)=\frac{\sin(n_{\mathrm f}y)}{\nu n_{\mathrm f}^2}
                         \widehat e_x.
\]
Indeed, the nonlinear transport vanishes on this solution, so the force
is balanced by viscosity. Meshalkin and Sinai~\cite{meshalkin1961}
analyzed the linear stability of this shear, while
Green~\cite{green1974} studied its instability and the secondary steady
motion near onset. Numerical bifurcation diagrams of Okamoto and
Sh\=oji~\cite{okamoto1993} also reveal stationary branches and Hopf
bifurcations, with their arrangement depending on the aspect ratio.

A classical route toward chaos is then the following. As the viscosity
decreases, an initially stable steady state can lose stability in a
supercritical Hopf bifurcation, producing a stable periodic orbit. This
orbit can in turn become unstable. Trajectories can then leave it along
its unstable manifold, and a return along its stable manifold produces
a homoclinic orbit. A transverse return gives the chaotic dynamics
of the Poincar\'e scenario. Earlier steady bifurcations can precede the
Hopf bifurcation, so the steady state involved may belong to a secondary
branch.

\begin{remark}
Our numerical experiments with different steady forcings suggest that
this bifurcation scenario is generic. In practice, candidate profiles
can be found by standard parameter continuation and numerical
bifurcation analysis, without an AI-based search. The connecting orbit is found using usual shooting methods. In particular, the forcing $f=\sin(4y)\widehat e_x$ used here is not special, and is justified by the strong literature surrounding this specific case. The method can readily be applied to other steady forcings.  
\end{remark}

\begin{figure}[tbp]
 \centering
 \includegraphics[width=\textwidth]{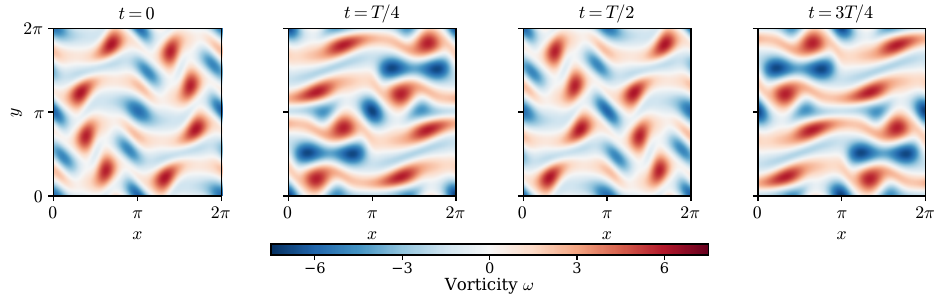}
 \caption{Vorticity of the numerical periodic solution for
 $n_{\mathrm f}=4$ and $\nu=0.038$, at four times over a working period
 $T\simeq18.1992$.}
 \label{fig:nse_periodic_vorticity}
\end{figure}

Several parts of this picture have been studied numerically for
Kolmogorov flow. On elongated domains, Lucas and
Kerswell~\cite{lucas2014} identified a Hopf bifurcation of a secondary
steady branch and the resulting attracting periodic motions. On the
square torus, Chandler and Kerswell~\cite{chandler2013} followed a
stationary branch which gives a stable periodic orbit within a symmetry
subspace; the orbit subsequently loses stability through a torus
bifurcation. Platt, Sirovich, and Fitzmaurice~\cite{platt1991} also
observed periodic, chaotic and relaminarizing regimes.
Here we focus on the global step: constructing a periodic orbit (Figure~\ref{fig:nse_periodic_vorticity}) and a
transverse homoclinic return at the viscosity of Theorem~\ref{thm:main}.

For the proof, it is convenient to use the vorticity
$\omega=\partial_xu_2-\partial_yu_1$. Equation~\eqref{eq:velocity_nse}
then becomes
\begin{equation}\label{eq:kolmogorov_vorticity}
 \partial_t\omega+u[\omega]\cdot\nabla\omega
    =\nu\Delta\omega-n_{\mathrm f}\cos(n_{\mathrm f}y),\qquad
    u[\omega]=(\partial_y,-\partial_x)(-\Delta)^{-1}\omega.
\end{equation}
The inverse Laplacian acts on mean-zero periodic functions.
Our application uses $n_{\mathrm f}=4$, while the analytical estimates
retain $n_{\mathrm f}$ and $\nu$ as parameters. Our main objective is then the construction of a homoclinic connection in \eqref{eq:kolmogorov_vorticity}.  For convenience, we recall the definition of a connection to periodic solutions in the following.

\begin{definition}[Connecting solutions]
\label{def:nse_connections}
Let $\gamma_-$ and $\gamma_+$ be nonstationary periodic solutions of
\eqref{eq:kolmogorov_vorticity}. A nonperiodic solution $\omega$ of the
same equation, defined for all $t\in\R$, is a connection from $\gamma_-$ to $\gamma_+$ if
\[
 \inf_{s\in\R}\|\omega(t)-\gamma_\pm(s)\|_{L^2(\T^2)}
       \longrightarrow0\qquad(t\to\pm\infty).
\]
It is homoclinic when the two limiting trajectories trace the same periodic orbit,
and heteroclinic when they are different. The infimum allows for a
change of phase along the periodic motion~\cite{halelin1986,katokhasselblatt1995}.
\end{definition}

\Needspace{8\baselineskip}
For the homoclinic connection constructed here (Figure~\ref{fig:nse_homoclinic_excursion}), we impose convergence
with fixed asymptotic phases. Let $\gamma$ be a
nonstationary $T$-periodic solution of
\eqref{eq:kolmogorov_vorticity}. We look for a nonperiodic solution
$\omega$, defined for all $t\in\R$, such that
\begin{equation}\label{eq:homoclinic_condition}
 \lim_{t\to-\infty}
   \|\omega(t)-\gamma(t)\|_{L^2(\T^2)}=0,
 \qquad
 \lim_{t\to+\infty}
   \|\omega(t)-\gamma(t+\theta_2)\|_{L^2(\T^2)}=0
\end{equation}
for some return time shift $\theta_2\in\R$. We choose the time origin
so that the backward limit takes this form. The shift $\theta_2$ allows
the connection to return to a time translation of the same periodic orbit.

\subsection{Homoclinic tangles and turbulence}
\label{ssec:intro_homoclinic}

\begin{figure}[tbp]
 \centering
 \includegraphics[width=\textwidth]{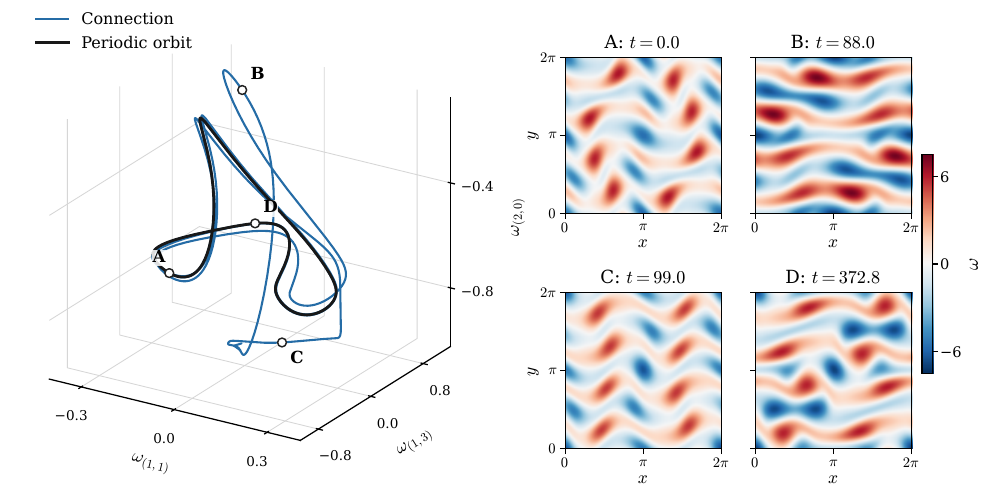}
 \caption{Numerical candidates for $n_{\mathrm f}=4$, $\nu=0.038$.
 Left: the periodic orbit (black) and the homoclinic excursion (blue),
 projected onto three fixed real spatial Fourier coefficients.
 Here $\omega_{(n_1,n_2)}(t)$ is the coefficient of
 $e^{\mathrm i(n_1x+n_2y)}$ in the vorticity $\omega(t,x,y)$.
 Right: vorticity fields at the four marked times, from departure to
 excursion and return. The colour scale is the same as in
 Figure~\ref{fig:nse_periodic_vorticity}.}
 \label{fig:nse_homoclinic_excursion}
\end{figure}

Ruelle and Takens~\cite{ruelletakens1971} proposed to understand the irregular motion of a fluid at the onset of turbulence through the dynamics on a strange attractor. In this description, the forcing can remain steady while the velocity field returns to nearly the same configuration at irregular times. The tangle in Figure~\ref{fig:nse_homoclinic_excursion} gives a mechanism for such returns in the Kolmogorov flow. Within the symmetry class of Theorem~\ref{thm:main}, transversality gives solutions which follow the periodic motion for many periods, make an excursion, and repeat these motions in an aperiodic sequence (Corollary~\ref{cor:chaos}). In experiments on a weakly turbulent fluid, one can indeed recognize intervals during which the measured velocity field follows an unstable periodic solution~\cite{suri2020}.

To see why the recurrence of an excursion matters, consider the energy dissipated by the fluid. During a homoclinic connection this dissipation can rise sharply, as observed numerically in plane Couette flow~\cite{vanveen2011}. For the homoclinic solution $\omega$, the limits in \eqref{eq:homoclinic_condition} imply that its long-time mean dissipation is the same as that of the periodic solution $\gamma$. Indeed, on $\T^2$ the viscous dissipation rate is $\nu\|\omega(t)\|_{L^2(\T^2)}^2$, and convergence to the $T$-periodic motion gives
\[
 \lim_{L\to\infty}\frac1L\int_0^L\|\omega(t)\|_{L^2(\T^2)}^2\,\dd t
 =\frac1T\int_0^T\|\gamma(t)\|_{L^2(\T^2)}^2\,\dd t .
\]
The contribution of repeated excursions depends on the fraction of time they occupy. Even several returns can be part of a transition phase, as in the simulations of Suri et al.~\cite{suri2019}, where the flow eventually relaminarizes.

Ruelle~\cite{ruelle1980measures} asked which invariant measures describe the fraction of time a turbulent Navier--Stokes flow spends near a given velocity field. In two-dimensional Kolmogorov flow, Page et al.~\cite{page2024recurrent} approximated the distribution of energy dissipation by weighting periodic solutions according to transitions observed along a turbulent trajectory. For the flow considered here, Corollary~\ref{cor:chaos} gives a family of periodic solutions together with connections between any two of them, opening the door to further investigations of the turbulent properties of the flow. 

\subsection{Main results}
\label{ssec:intro_results}

We consider the forcing $f=\sin(4y)\widehat e_x$ at the viscosity
$\nu_\star$ specified below. We work in the closed subspace $\mathcal H$
of the mean-zero vorticities of $L^2(\T^2)$ satisfying
\[
 v(-x,-y)=v(x,y),\qquad v(x+\pi,y+\pi)=v(x,y).
\]
These symmetries are preserved by \eqref{eq:kolmogorov_vorticity}
(cf. Section~\ref{ssec:weak_spaces}). They also remove the neutral
direction due to translations in $x$: a nonzero derivative in $x$ of a
solution in $\mathcal H$ is odd, and therefore lies outside $\mathcal H$.
The hyperbolicity and transversality in the following theorem are
understood in this invariant space.

\Needspace{16\baselineskip}
\begin{theorem}[Main theorem: existence of a transverse homoclinic connection]
\label{thm:main}
Let $\nu_\star\bydef0.038$. For the forcing $f=\sin(4y)\widehat e_x$ and the
viscosity $\nu=\nu_\star$, the two-dimensional Navier--Stokes equations on $\T^2$ admit a nonstationary
periodic classical solution $\gamma$ and a bounded complete nonperiodic
classical solution $\omega$ homoclinic to $\gamma$, both with values in
$\mathcal H$. There are a return time shift $\theta_2\in\R$ and rates
$\lambda_{-1},\alpha>0$ such that
\[
 \|\omega(t)-\gamma(t)\|_{L^2(\T^2)}=O(e^{\lambda_{-1} t})
       \quad(t\to-\infty),\qquad
 e^{\alpha t}\|\omega(t)-\gamma(t+\theta_2)\|_{L^2(\T^2)}\to0
       \quad(t\to+\infty).
\]
Within $\mathcal H$, the periodic orbit $\gamma$ is hyperbolic with one
unstable Floquet direction, and its stable and unstable manifolds intersect
transversely along $\omega$.
\end{theorem}

A homoclinic tangle has several strong consequences on the underlying dynamics. For convenience, we recall the relevant definitions and notions, in the case of \eqref{eq:kolmogorov_vorticity}, before stating the consequences of Theorem~\ref{thm:main}.  Additional  details and generalities can be found in \cite{halelin1986,katokhasselblatt1995,steinlein1990}.

For the smooth steady forcing considered here, the two-dimensional
Navier--Stokes equations are globally well posed for mean-zero initial
vorticity in $L^2(\T^2)$ and define a continuous
semiflow $S(t)$~\cite{temam1977,constantinfoias1988}. In particular, for
every mean-zero initial vorticity $\omega_0\in L^2(\T^2)$ and every
$t\ge0$, $S(t)\omega_0$ is the unique vorticity solution at time $t$
with initial field $\omega_0$. This well-posedness result allows us to
use the following definitions, which are standard in the theory of
infinite-dimensional dynamical systems.

\begin{definition}[Global attractor \cite{constantinfoias1988}]
\label{def:nse_global_attractor}
A global attractor is a nonempty compact set $\mathcal A$ of mean-zero
vorticity fields such that $S(t)\mathcal A=\mathcal A$ for every $t\ge0$
and, for every bounded set $B$ of mean-zero initial vorticities,
\[
 \sup_{\omega_0\in B}\inf_{a\in\mathcal A}
 \|S(t)\omega_0-a\|_{L^2(\T^2)}\longrightarrow0
 \qquad(t\to\infty).
\]
\end{definition}

For the forced two-dimensional equations considered here, the global
attractor exists by standard dissipative estimates and
smoothing~\cite{constantinfoias1988}. It contains every trajectory
defined and bounded for all $t\in\R$. A homoclinic tangle alone does not
imply the existence of a global attractor, but rather identifies chaotic dynamics inside it.
In the following definitions, $\mathcal K\subset\mathcal A$ denotes a
nonempty compact invariant family of vorticity fields.
\begin{definition}[Recurrent motions \cite{katokhasselblatt1995}]
\label{def:nse_motions}
 A recurrent state is defined as a solution which returns arbitrarily
close to its initial condition at arbitrarily large times. Specifically, a solution is said to have a  dense forward trajectory if it visits arbitrarily close every vorticity in
$\mathcal K$. 
\end{definition}
\begin{definition}[Sensitivity to initial vorticity \cite{katokhasselblatt1995}]
\label{def:nse_sensitivity}
The evolution on $\mathcal K$ is sensitive to initial vorticity if there
is a fixed $\delta>0$ such that, for every $\omega_0\in\mathcal K$ and
every $\varepsilon>0$, one can find $\widetilde\omega_0\in\mathcal K$
and a time $t>0$ satisfying
\[
 \|\omega_0-\widetilde\omega_0\|_{L^2(\T^2)}<\varepsilon,
 \qquad
 \|S(t)\omega_0-S(t)\widetilde\omega_0\|_{L^2(\T^2)}>\delta.
\]
\end{definition}
\begin{definition}[Positive entropy \cite{katokhasselblatt1995}]
\label{def:nse_entropy}
Given $\varepsilon>0$ and $t>0$, let
$N_\varepsilon(t)$ be the
largest number of initial vorticities in $\mathcal K$ such that every
two distinct choices $\omega_0$ and $\widetilde\omega_0$ satisfy
\[
 \max_{0\le s\le t}
 \|S(s)\omega_0-S(s)\widetilde\omega_0\|_{L^2(\T^2)}>
 \varepsilon.
\]
The evolution on $\mathcal K$ is said to have positive topological entropy if, for some $\varepsilon>0$,
\[
 \limsup_{t\to\infty}\frac{\log N_\varepsilon(t)}{t}>0.
\]
\end{definition}
We can now state the main consequences on the dynamics of \eqref{eq:kolmogorov_vorticity} arising from the transverse connection in
Theorem~\ref{thm:main}. The existence of the nonempty compact invariant family $\mathcal K$ with these
properties is established in Section~\ref{sec:symbolic}.
\begin{corollary}[Chaotic Navier--Stokes solutions]
\label{cor:chaos}
For $f=\sin(4y)\widehat e_x$ and $\nu=\nu_\star$, the two-dimensional
Navier--Stokes equations admit a compact invariant family
$\mathcal K\subset\mathcal A\cap\mathcal H$ of vorticity fields such that the following statements hold, with the terminology of
Definition~\ref{def:nse_motions}.
\begin{enumerate}[label=\textup{(\roman*)},leftmargin=*,itemsep=.3em]
\item There are infinitely many geometrically distinct nonstationary
periodic solutions and uncountably many geometrically distinct aperiodic
solutions. Periodic and recurrent aperiodic states are dense in
$\mathcal K$, and some solution has a dense forward
trajectory~\cite{katokhasselblatt1995}.
\item Each periodic trajectory in $\mathcal K$ has infinitely many geometrically
 distinct nonperiodic homoclinic connections. Every two distinct
 periodic trajectories in $\mathcal K$ are joined by heteroclinic solutions in both
 directions, in the sense of Definition~\ref{def:nse_connections}
 (cf.\ \cite{halelin1986,katokhasselblatt1995}).
\item The evolution is sensitive to initial vorticity in $L^2$,
 in the sense of Definition~\ref{def:nse_sensitivity}~\cite{dai2015chaotic}.
\item The evolution has positive topological entropy per unit physical
 time in the sense of Definition~\ref{def:nse_entropy}, on
 $\mathcal K$ and on the global
 attractor $\mathcal{A}$~\cite{abramov1959,ledrappierwalters1977,katokhasselblatt1995}.
\item These conclusions persist under small symmetry-preserving
 changes of the forcing and viscosity~\cite{henry1981,laniwayda1995}.
\end{enumerate}
\end{corollary}

\begin{remark}[Symbolic dynamics]\label{rem:chaos}
The proof applies Theorem~5.1 and Corollary~5.1 in~\cite{steinlein1990}
(see also Theorem~5.2 and Corollary~6.1 in~\cite{halelin1986}). An iterate of a Poincar\'e return map, restricted
to a compact Cantor set, is conjugate to the full two-sided shift on two
symbols. Following the NSE solutions between returns gives the family
$\mathcal K$, which lies in the global attractor. This return-map iterate is topologically mixing and sensitive to
initial conditions, is expansive, has the shadowing property, and
possesses an uncountable Li--Yorke scrambled set~\cite{katokhasselblatt1995,liyorke1975}; these concern
corresponding returns. 
The coding also supplies ergodic flow-invariant probability measures on
$\mathcal K$, with full support and positive entropy. We refer to
Section~\ref{sec:symbolic} for these deductions and the role of backward
uniqueness. In the persistence assertion, viscosity is varied in $\R$
and the divergence-free forcing in $H^4(\T^2;\R^2)$, preserving
$f(-x,-y)=-f(x,y)$ and $f(x+\pi,y+\pi)=f(x,y)$.
\end{remark}

One of the strength of an homoclinic tangle is its robustness, in the sense of Corollary \ref{cor:chaos}. In  Section~\ref{ssec:higher_dimensions}, we demonstrate that the homoclinic tangle can be lifted to higher dimensions, producing chaotic motions in the Navier--Stokes equations on $\T^d$ for every $d\ge3$. 
 Using viscous damping
at high frequencies to control the new directions, a small perturbation
of the forcing then preserves the transverse connection and makes the
motions depend on every spatial variable. For $d\ge3$ and
$(x,y,z)\in\T^d$, with $z=(z_1,\ldots,z_{d-2})$, we use the forcing
\begin{equation}\label{eq:hd_forcing}
 f_\varepsilon\bydef\sin(4y)\,\widehat e_x+\varepsilon g_N,\qquad  g_N\bydef\Bigl(\nabla_{\rm h}\phi\sum_{j=1}^{d-2}\cos(Nz_j),\
 \frac{4\phi}{N}\sin(Nz_1),\ \ldots,\
 \frac{4\phi}{N}\sin(Nz_{d-2})\Bigr),
\end{equation}
where $N\ge1$ is an integer, $\varepsilon\in\R$,
$\widehat e_x=(1,0,\ldots,0)$,
$\phi(x,y)\bydef\cos(2x)+\cos(2y)$ and
$\nabla_{\rm h}\bydef(\partial_x,\partial_y)$.

\begin{theorem}[Chaotic Navier--Stokes solutions in higher dimensions]
\label{thm:higher_dimensions_intro}
For every integer $d\ge3$ and all sufficiently large integers $N$, there
exists $\varepsilon_N>0$ such that, for $0<|\varepsilon|<\varepsilon_N$,
the Navier--Stokes equations on $\T^d$ with viscosity $\nu_\star$ and
forcing \eqref{eq:hd_forcing} have a hyperbolic periodic orbit and a
transverse homoclinic connection in an invariant symmetry class. They admit a compact invariant family of
complete classical solutions with properties \textup{(i)}--\textup{(iv)}
of Corollary~\ref{cor:chaos}, in $L^2(\T^d)$ for the velocity and without
the assertion on the global attractor. In particular, its evolution has positive topological entropy per unit
physical time for every $d\ge3$.
Neither the periodic orbit, its homoclinic connection, nor any solution
in this family is independent of a spatial coordinate on a nonempty
time interval. For $d=3$, on the thin torus
$\T^2\times(\R/\tfrac{2\pi}{N}\Z)$, this family lies in a global attractor
for Leray solutions with zero mean, which therefore also has positive
topological entropy.
\end{theorem}

\subsection{Computer-assisted proofs for PDEs and fluid dynamics}
\label{ssec:intro_cap}

Along with the development of computational techniques, computer-assisted proofs (CAPs) have become more and more prevalent in the study of nonlinear equations. Their applications in dynamical systems include pioneering works such as
the proofs of the Feigenbaum conjectures~\cite{lanford1982feigenbaum},
the verification of a strange attractor~\cite{tucker2002},
and the proofs of Jones'~\cite{jaquette2019jones} and
Wright's~\cite{vandenberg2018wright} conjectures.
For PDEs, recent major contributions include finite-time blowup for the inviscid
Boussinesq and axisymmetric Euler equations with a
boundary~\cite{chenhou2022,chenhou2025}, imploding solutions for
three-dimensional compressible fluids~\cite{buckmaster2025}, non-uniqueness of Leray--Hopf solutions~\cite{cadiot2026nonuniqueness,houwangyang2025nonuniqueness}, blowup
for certain energy-supercritical defocusing nonlinear Schr\"odinger
and wave equations~\cite{buck2026nls,cadiot2026nlw}, and
overhanging gravity waves with constant
vorticity~\cite{cadiothaziot2026overhanging}.
We refer to~\cite{nakao2019,gomez2019,vandenberg2015rigorous} for
further results and methods.

In what follows, we review the methods used to validate periodic orbits,
their invariant manifolds, and connecting trajectories, together with
the resulting chaotic dynamics.

\subsubsection{Fixed point arguments and inverse estimates}\label{ssec : intro_inverse_estimate}

Quantitative inverse estimates are a central ingredient in validated
fixed point arguments. Using the notation of the Newton--Kantorovich
theorem~\ref{thm:newton}, we seek a zero of a nonlinear map
$G:E_1\to E_2$ between Banach spaces near an approximate solution
$\bar x\in E_1$. For a sufficiently accurate approximation and a
sufficiently smooth map, a Newton--Kantorovich argument relies on
computing an explicit bound $K$ such that
\begin{equation*}
      \|DG(\bar x)^{-1}\|_{E_2 \to E_1} \le K.
\end{equation*}
This is the \textit{inverse estimate} we need to obtain. Such an estimate is usually out of reach with traditional analytical methods, and computer-assisted proofs may provide a way to obtain it.

In the past decades, several approaches have been developed to obtain
such inverse estimates. Two common strategies are to control the
spectrum of an associated elliptic operator or to construct an
approximate inverse with a quantified error using a spectral basis.
For inverse estimates for elliptic operators, we refer to the work of
Plum~\cite{plum1991bounds,plum2009elliptic},
Nakao~\cite{nakao1988elliptic,nakao2005invertibility},
Yamamoto~\cite{yamamoto1998verification}, and
Watanabe~\cite{watanabe2016inverse,watanabe2019dual,watanabe2023inverse}.
Concerning the construction of approximate inverses, a central focus has been put on Fourier analysis and problems on the torus. We refer to examples
in~\cite{hungria2016radii,lessard2017fourier,gameiro2017periodic,van2021spontaneous,breden2022diffusion,jaquette2022global,reinhardt2019manifolds,vandenberg2023stable},
continuation techniques~\cite{day2007continuation,vandenberg2010branch}, frameworks for invariant
objects~\cite{figueras2017framework}, and the validation of equilibria
by Sander and Wanner~\cite{sander2021equilibrium}. For a detailed
discussion of both approaches, we refer to the introduction
of~\cite{cadiot2024spectral}.

Recently, Hou, Wang, and Yang~\cite{houwangyang2025nonuniqueness}
presented an approach to inverse estimates for elliptic operators based
on the decomposition $DG(\bar x)=\mathcal L+\mathcal B$, where
$\mathcal L$ is coercive and $\mathcal B$ is compact. The compact part
is approximated by a finite-rank operator with a quantitative error
bound. If $(\psi_n)_{n=0}^N$ span the range of this approximation, the
main numerical task is to compute functions $\phi_n$ satisfying
$DG(\bar x)\phi_n\approx\psi_n$. The auxiliary functions are only
approximate solutions, and their residuals are retained explicitly:
\begin{equation}\label{eq: equation residual intro}
 DG(\bar x)\phi_n=\psi_n+r_n.
\end{equation}
Bounds on these residuals enter the inverse estimate.
This idea was generalized in~\cite{cadiot2026nonuniqueness} by adding finitely
many squared pairings to stabilize the coercivity estimate. In a Banach
space $Z$, with dual $Z'$ and dual pairing $\langle\cdot,\cdot\rangle$, one
seeks a bound of the form
\begin{equation*}
 \langle DG(\bar x)u,u\rangle
 +\sum_{n=0}^N|\langle\psi_n,u\rangle|^2
 \ge\gamma\|u\|_Z^2,
 \qquad u\in Z,
\end{equation*}
where $\gamma>0$ and $\psi_n\in Z'$. Here the functions $\psi_n$ need
not be chosen from an approximation of the compact part. They can
instead be chosen and optimized numerically to obtain the coercivity
estimate. The inverse bounds again use auxiliary linear problems with
certified residual bounds. This flexibility can reduce the number of
auxiliary problems that need to be computed.

In this paper, we extend this approach to parabolic problems and use a
central coercivity estimate for periodic orbits, Floquet eigenpairs,
local invariant manifolds, and connecting orbits. We describe our
contribution in Section~\ref{ssec:intro_contribution}. First, we review
existing computer-assisted methods for constructing invariant objects and the related literature.

\subsubsection{Periodic orbits and local invariant manifolds}

A common approach to proving the existence of periodic orbits is to
expand the solution in a Fourier series in time. This transforms the
original equation into equations for the Fourier coefficients, with
the period as an additional unknown. This setup was used, for instance,
by Figueras and
de la Llave~\cite{figueras2017periodic} and Gameiro and
Lessard~\cite{gameiro2017periodic} to
validate periodic solutions of the Kuramoto--Sivashinsky equation.
The latter work also gives rigorous Floquet exponents and continuation
of periodic branches. Van den Berg and
Queirolo~\cite{vandenberg2022kshopf} validated a branch of periodic
solutions emerging from a Hopf bifurcation of a nontrivial equilibrium.
These constructions give rigorous counterparts of some of the
bifurcations described in Section~\ref{ssec:intro_kolmogorov}.

Periodic solutions have also been validated using rigorous
Poincar\'e maps and self-consistent bounds.
Zgliczy\'nski~\cite{zgliczynski2004periodic,zgliczynski2010integration}
proved the existence of periodic orbits of the Kuramoto--Sivashinsky
equation, including stable and unstable ones, by combining rigorous
integration of the resolved modes with bounds on the infinite Fourier
tail. For ODEs, Kapela, Wilczak, and
Zgliczy\'nski~\cite{kapela2022poincare} describe further developments
in the rigorous computation of Poincar\'e maps.

For Navier--Stokes, verified stationary solutions include Kolmogorov
flows~\cite{watanabe2009,watanabe2016kolmogorov} and solutions on
three-dimensional domains validated by finite-element
methods~\cite{liu2022stationary}. In his thesis, Wunderlich~\cite{wunderlich2022}
proved the existence of a stationary solution on an unbounded strip
in $\R^2$ with a compact obstacle. Arioli and Koch~\cite{arioli2021hopf}
proved a Hopf bifurcation for the planar Navier--Stokes equations with
Navier boundary conditions. Van den Berg, Breden, Lessard, and van
Veen~\cite{van2021spontaneous} validated periodic solutions with
Taylor--Green forcing on the three-torus.

Studying the stability of periodic orbits, or their linear dynamics,
often requires the computation of Floquet eigenpairs. Such eigenproblems
can be solved using techniques similar to those used to prove the
existence of periodic solutions (see, for
instance,~\cite{castelli2013floquet,gameiro2017periodic}).
Other techniques for controlling the spectrum include homotopy-based
eigenvalue enclosures~\cite{plum1991bounds}, validation of normalized
eigenpair equations~\cite{bredencastelli2018}, and Gershgorin-type
estimates combined with approximate
diagonalization~\cite{gomezorriols2021,cadiot2025stability,payan2026turing,bredencadiotzurek2026}.
For Kolmogorov flows, rigorous eigenvalue enclosures have also been
used to prove stability of steady solutions~\cite{nagatou2004kolmogorov}.

To construct a connection, a useful starting point is a parameterization
of the unstable manifold. Indeed, in parabolic PDEs, the unstable
manifold is finite-dimensional and can be parameterized. This is the parameterization method
developed
in~\cite{cabre2003parameterization1,cabre2003parameterization2}, and  we
refer to~\cite{haro2016parameterization} for a broader presentation.
For ODEs, rigorous Floquet computations provide the linear bundles along
a periodic orbit~\cite{castelli2013floquet}. Castelli, Lessard, and
Mireles James~\cite{castelli2018parameterization} combine these bundles
with Fourier--Taylor expansions to validate the nonlinear chart.
For PDEs, the Taylor coefficients are themselves functions, and estimates have to be derived on an infinite-dimensional space. In the case of steady-states, this has been achieved for the local parameterization of
unstable manifolds  
in~\cite{reinhardt2019manifolds}, and for a local graph enclosure of (infinite) stable manifolds 
in~\cite{vandenberg2023stable}.

Geometric methods can also provide control on the contracting directions and local
invariant manifolds. Indeed, rigorous integration of the variational
equations provides derivative
bounds~\cite{zgliczynski2002lohner,wilczak2011lohner}, allowing to control the linearized flow.
Moreover, the method derived in \cite{zgliczynski2009cones} combines covering relations
and cone conditions to enclose  stable and unstable manifolds. Finally,
Capi\'nski and Zgliczy\'nski provide in \cite{capinski2015nhim}  computable
conditions for controlling  normally hyperbolic invariant manifolds and their
stable and unstable fibers.

\subsubsection{Validated trajectories and connections}

Starting from a local unstable manifold, one can follow trajectories
by validated integration. Bounds on these trajectories and their
dependence on the departure point are used to validate the connecting
segment. For ODEs, computer-assisted techniques provide a strong set-up to do so. For instance, the CAPD library provides rigorous
integration of trajectories, Poincar\'e maps, and variational
equations~\cite{kapela2021capd,kapela2022poincare}. We now present a brief overview of the literature on validated integration for PDEs.

For dissipative PDEs, Zgliczy\'nski~\cite{zgliczynski2010integration}
developed a Lohner-type integrator combining integration of the
resolved modes with self-consistent bounds for the infinite Fourier
tail. More recently, Wilczak and
Zgliczy\'nski~\cite{wilczak2026selfconsistent} established convergence
of Galerkin approximations for both solutions and their variational
equations. This provides a framework for rigorous bounds on
trajectories and their dependence on initial conditions, including
for the Navier--Stokes equations on the torus.

Spectral integration methods for PDEs have been developed by several groups.
Arioli and Koch~\cite{arioli2010integration} obtained bounds for time
maps and their derivatives using Fourier series and a semigroup
formulation. Several approaches use Fourier--Chebyshev expansions in
space and time to solve initial value problems for parabolic equations
on the torus~\cite{cyranka2022integration,vandenberg2024integration,cadiot2025integration,takayasu2022heat}.
Combined with validated estimates near a stable equilibrium, these
methods can prove global existence and convergence. Applications include
the three-dimensional Swift--Hohenberg
equation~\cite{duchesne2025integration} and the forced two-dimensional
Navier--Stokes equations~\cite{cadiot2025integration}. In a similar direction,
Cyranka and Wanner~\cite{cyranka2018} proved heteroclinic connections
from the homogeneous equilibrium to distinct energy-minimizing states
of the one-dimensional Ohta--Kawasaki equation.

Rigorous time integration can be used to validate connecting orbits. Indeed,
validated local stable and unstable manifolds provide boundary
conditions for a connecting orbit. For ODEs, these manifolds can be
described through
parameterizations~\cite{castelli2018parameterization,vandenberg2020connections}. Van den Berg and
Sheombarsing~\cite{vandenberg2020connections} validate the manifolds and
connecting segment simultaneously for polynomial vector fields.
For connections between periodic orbits, Mireles James and
Murray~\cite{mirelesjames2025cycles} combine Fourier--Taylor charts at
the ends with Chebyshev expansions on the segment.
For parabolic PDEs, controlling the stable manifold is more involved.
For equilibria, it can be enclosed as a
graph~\cite{vandenberg2023stable}. With these descriptions, the
connecting segment can be validated as a boundary value problem on a
finite time interval, with its initial point on the unstable manifold
and its final point on the stable manifold.

\begin{remark}
An alternative approach for establishing connecting orbits might be realized by constructing a local parameterization
of the unstable manifold, a graph enclosure of the stable manifold, and a validated boundary value problem between
them, see \cite{vandenbergsaddletosaddle} for an application to the Swift-Hohenberg PDE. Note that this approach is compatible with parabolic PDEs, such as Navier-Stokes, and  matrix-free techniques \cite{bredenchumatrixfree}. The stable manifold enclosure would also give stronger information on nearby trajectories
converging to the periodic orbit, beyond the existence of a single
connection. In the present paper, we focus on the connecting orbit itself. The asymptotic condition, corresponding to the stable manifold, is imposed
through the function space, and stabilized coercivity provides the inverse
estimates, as well as hyperbolicity and transversality. Our validation therefore does not require an explicit
enclosure of the stable manifold nor rigorous time integration for a boundary value problem.
\end{remark}

\subsubsection{Chaotic dynamics}

Using the above techniques on invariant objects, computer-assisted proofs provide a natural framework for the study of chaotic dynamics. This was demonstrated by pioneering works on
ordinary differential equations, where topological methods gave symbolic
dynamics~\cite{mischaikow1995lorenz}, while Tucker~\cite{tucker2002}
verified a geometric strange attractor. Mireles
James~\cite{mireles2010horseshoes} also developed a general method for verifying
topological horseshoe factors in area- and volume-preserving maps.

In celestial mechanics, Arioli~\cite{arioli2002entropy} proved symbolic
dynamics and a lower bound on topological entropy for the restricted
three-body problem. In the planar circular restricted three-body
problem, Wilczak and
Zgliczy\'nski~\cite{wilczak2003threebody} validated homoclinic and
heteroclinic cycles between Lyapunov periodic orbits and proved
associated symbolic dynamics. Kepley and Mireles
James~\cite{kepley2019chaos}, and Murray and Mireles
James~\cite{murray2024chaos}, proved homoclinic chaos in planar and
spatial restricted four-body problems, respectively, by validating
transverse homoclinic orbits.

Van den Berg and Lessard~\cite{vandenberg2008braids} combined rigorous
continuation with braid forcing to prove symbolic dynamics for the
stationary Swift--Hohenberg equation. Here the dynamics concerns the
spatial variable of steady profiles; the construction yields
infinitely many braided periodic profiles.

For dissipative PDEs, the infinite-dimensional state space makes the
study of chaotic dynamics more involved. Self-consistent bounds address
this difficulty by combining finite-dimensional topological arguments
with estimates that justify a Galerkin truncation. This framework was
introduced for the Kuramoto--Sivashinsky equation
in~\cite{zgliczynski2001ks}. Wilczak and Zgliczy\'nski subsequently
established symbolic dynamics for its time evolution~\cite{wilczak2020}
and constructed infinitely many homoclinic and heteroclinic trajectories
to periodic orbits~\cite{wilczak2024}. 

In this paper, we establish Poincaré's scenario for the two-dimensional
Navier--Stokes equations by validating a homoclinic tangle. The next
section describes the main steps of the proof.

\subsection{Strategy of the proof }
\label{ssec:intro_zero_finding}\label{ssec:intro_contribution}

Following Poincaré's scenario, we prove constructively the existence of a hyperbolic periodic orbit, its unstable Floquet eigenpair, a local parameterization of the unstable manifold, and a transverse homoclinic orbit. For each problem, we develop an associated zero finding problem, which is solved by a Newton--Kantorovich argument (cf. Theorem \ref{thm:newton}) in appropriate Banach spaces, combined with rigorous numerics. Each problem relies on quantitative inverse estimates for the linearized operator at the approximate data.

Our contribution is a stabilized coercivity approach for these inverse
estimates. The same periodic coercivity inequality also gives a criterion
for hyperbolicity of the periodic orbit. In Section~\ref{ssec:nse_floquet_count},
we use a quadratic form that decreases over one period along the shifted
variational equation to count, with algebraic multiplicity, the Floquet
multipliers outside a disk of radius less than one. We first
explain the estimate and its reuse, then formulate the connection problem
on a time half-line.

\subsubsection{Stabilized coercivity for parabolic problems}
\label{ssec:intro_weak_coercivity}

A central step in our Newton--Kantorovich argument is to prove that
the linearization at the numerical approximation is invertible
(cf.~Section~\ref{ssec : intro_inverse_estimate}) and
to obtain an explicit upper bound for the norm of its inverse. The
inverse defines the Newton fixed point map. Its norm controls the
correction to the approximation and the contraction estimate needed
to apply the Banach fixed point theorem.

For the Navier--Stokes equations, diffusion controls high spatial
frequencies, but the spatial energy need not be positive in all
directions near an unstable periodic orbit. At a periodic approximate
vorticity profile $\bar\Gamma$, we choose finitely many suitably
scaled approximate adjoint Floquet functions $\bar\psi_j$ and seek
\begin{equation}\label{eq:intro_weak_coercivity}
 \nu\|\nabla\omega\|_{L^2}^2
 +\langle u[\omega]\cdot\nabla\bar\Gamma(t),\omega\rangle_{L^2}
 +\sum_j|\langle\bar\psi_j(t),\omega\rangle_{L^2}|^2
 \ge c\|\nabla\omega\|_{L^2}^2
\end{equation}
for every real vorticity perturbation
$\omega\in\mathcal H\cap H^1(\T^2)$ and every time $t$, with $c>0$.
Here $u[\omega]$ is the associated velocity, defined in
\eqref{eq:kolmogorov_vorticity}. All norms and pairings in this inequality are spatial
$L^2(\T^2)$ norms and pairings. The added terms control the directions
where the energy fails to be coercive. Besides the neutral and
unstable modes, some stable modes may be needed. The verification
also includes the infinite spatial Fourier tail.

These added terms must themselves be controlled. As explained above
in~\eqref{eq: equation residual intro}, the auxiliary linear problems
are solved approximately, and their residuals must be bounded
rigorously. Here, we compute approximate adjoint Floquet profiles and
rigorously bound their defects in the adjoint equations
\eqref{eq:periodic_observations}, including all coefficients generated
outside the supports of the approximate profiles. These bounds are
an essential input to the inverse estimate. More precisely, if
$\omega$ solves the linearized parabolic equation with right-hand
side $f$, the product rule gives, in physical time,
\begin{equation}\label{eq:intro_adjoint_pairing}
 \frac{\mathrm d}{\mathrm dt}\langle\bar\psi_j,\omega\rangle_{L^2}
 =\bar\lambda_j\langle\bar\psi_j,\omega\rangle_{L^2}
  +\langle r_j,\omega\rangle_{L^2}
  +\langle\bar\psi_j,f\rangle.
\end{equation}
Here $\bar\lambda_j$ is the approximate Floquet exponent and $r_j$
is the corresponding adjoint residual in physical time; the last
pairing is understood by duality. Thus the
pairings added in~\eqref{eq:intro_weak_coercivity} satisfy scalar
linear equations whose forcing is controlled by the data and the
rigorous residual bounds. The inverse estimate therefore uses the
approximate profiles directly; no exact adjoint profile needs to be
computed. Periodicity and the phase condition, or exponential decay
and the initial condition, control these components. Under the
closing conditions of Propositions~\ref{prop:periodic_inverse}
and~\ref{prop:nse_connection_inverse}, the scalar bounds and the
energy inequality yield an a priori estimate. A Fredholm argument
gives surjectivity, completing the inverse estimate required by
Theorem~\ref{thm:newton}.

The main computational gain is that \emph{the same periodic coercivity
inequality~\eqref{eq:intro_weak_coercivity} is reused for all four
existence problems}: the periodic orbit, its unstable Floquet
eigenpair, the local unstable parameterization, the homoclinic
orbit, but also for proving hyperbolicity. Once this  inequality has been verified for the periodic
problem, the eigenproblem and the parameterization use an explicit shifted version of it. For the
connection, we consider two time-regimes: we fix $t_*>0$ and treat
$(0,t_*)$ and $(t_*,\infty)$ separately. In particular, since the connection
is close to the periodic orbit on $(t_*,\infty)$, the estimates on this
interval follow again from the same periodic analysis
(Section~\ref{sss:nse_connection_observation_projection}). A new
spatial coercivity check is needed only on $[0,t_*]$. 

A second substantial gain concerns the dimension of the computation.
For the two-dimensional Navier--Stokes equations, we verify spatial
coercivity uniformly for all times: the matrices involved in the computations are two-dimensional, corresponding to
the two spatial Fourier variables. We therefore treat two-dimensional
spatial objects for all $t$, instead of constructing and inverting
a large three-dimensional space--time matrix. This greatly reduces
the memory required for the inverse estimates.

The adjoint Floquet data also help keep the truncation needed for
the inverse estimate small. They identify the few directions where
diffusion does not give sufficient control; the remaining spatial
tail is estimated analytically. Moreover, the spatial truncation
used in the coercivity check can be smaller than the one used to
represent the approximate profiles
(Section~\ref{ssec:periodic_certificates}). Thus the profiles and their
residuals can retain high accuracy without requiring an inverse
computation at the same resolution.

\subsubsection{Function spaces and the periodic problem}
\label{ssec:intro_function_spaces}

Our goal is now to present our zero finding problem for the connecting orbit. Its definition relies on a successful construction of the periodic orbit itself and its unstable manifold. We start by presenting the necessary set-up for those.

All spatial fields below satisfy the symmetries defining $\mathcal H$
in Section~\ref{ssec:intro_results}.
For $s\in\R$, let $H^s$ denote the corresponding real, mean-zero
homogeneous Sobolev space, with norm
\begin{equation}\label{eq:intro_sobolev}
 \|v\|_s^2=\sum_{n'\in\Z^2\setminus\{0\}}|n'|^{2s}|v_{n'}|^2,
 \qquad
 v_{n'}=\frac1{(2\pi)^2}\int_{\T^2}v(x,y)e^{-\mathrm i(n_1x+n_2y)}\dd x\dd y,
\end{equation}
where $n'=(n_1,n_2)$ and $|n'|=(n_1^2+n_2^2)^{1/2}$.  In particular,
$H^0=\mathcal H$, and $H^{-1}$ is the dual of $H^1$ with
respect to the pairing
$\langle\psi,v\rangle\bydef(2\pi)^{-2}\int_{\T^2}\psi(x,y)v(x,y)^*\dd x\dd y$. We
write
\begin{equation}\label{eq:intro_bilinear}
 B\colon H^0\times H^1\to H^{-1},\qquad B\colon H^1\times H^0\to H^{-1},
 \qquad (v,w)\mapsto u[v]\cdot\nabla w.
\end{equation}
where the transport term is understood weakly as
$\langle B(v,w),z\rangle=-(2\pi)^{-2}\int_{\T^2}w\,u[v]\cdot\nabla z\dd x\dd y$.
The two maps are continuous since $u[v]\in L^4(\T^2)$ for $v\in H^0$ and
$u[v]\in L^\infty(\T^2)$ for $v\in H^1$
(see Lemma~\ref{lem:weak_low_regular_transport}).

To include periodic dependence on time, we normalize the period to
$2\pi$ and write $L^2H^s\bydef L^2(\T;H^s)$, using the normalized
temporal measure $\mathrm dt/(2\pi)$. The laplacian then takes values in
$L^2H^{-1}$ when the profile belongs to $L^2H^1$. We control the
time derivative in the same weak space: for a fixed $\xi>0$, define
\begin{equation}\label{eq:weak_graph_spaces}
 \mathcal Y\bydef L^2H^{-1},\qquad
    X\bydef\{\Gamma\in L^2H^1:\partial_t \Gamma\in\mathcal Y\},\qquad
    \|\Gamma\|_X^2\bydef\|\Gamma\|_{L^2H^1}^2+
    \xi^2\|\partial_t \Gamma\|_{\mathcal Y}^2.
\end{equation}
In particular, the above spaces are also convenient to study the bilinear term $B(\Gamma,\Gamma)$. Indeed,
Lemma~\ref{lem:weak_trace_bilinear} below gives a continuous embedding
$X\hookrightarrow C(\T;H^0)$ and a bounded bilinear map
$B:X\times X\to\mathcal Y$.
For the existence proof of the periodic orbit, we seek a frequency $\Omega>0$ and a profile $\Gamma\in X$ satisfying
\begin{equation}\label{eq:periodic_profile}
 \Omega\partial_t\Gamma-\nu\Delta\Gamma
    +B(\Gamma,\Gamma)=-4\cos(4y),\qquad
    \Gamma(t+2\pi,x,y)=\Gamma(t,x,y).
\end{equation}
We then add a phase condition to fix the natural time translation, which leads to an equivalent smooth
zero finding problem $G:\R\times X\to\R\times\mathcal Y$
(see~\eqref{eq:periodic_G}). We apply Theorem~\ref{thm:newton} to
validate a zero, obtaining a periodic profile $\Gamma\in X$ and the
solution $\gamma(t)=\Gamma(\Omega t)$. The same space $X$ is then
used for the Floquet eigenfunction and the time-periodic Taylor
coefficients of the unstable parameterization, with residuals in
$\mathcal Y$.

\subsubsection{The local unstable parameterization}

Write $\gamma\in C^2(\R;H^0)$ for the nonstationary periodic solution
obtained above, and $V\in X$ for its validated real unstable Floquet
eigenfunction with exponent $\lambda_{-1}>0$. We reserve the index $0$ for
the center exponent $\lambda_0=0$, and positive indices for stable exponents,
$\operatorname{Re}\lambda_j<0$ for $j\ge1$. Let $T = \frac{2\pi}{\Omega}$ be the period, and write $V$ as a function of rescaled time, so
that $t\mapsto e^{\lambda_{-1} t}V(\Omega t)$ solves the variational equation
along $\gamma$. For a fixed scale $\mu>0$, the local unstable parameterization
$P:(-1,1)\times\R\to H^0$, analytic in $\theta_1$, is required to satisfy
\begin{equation}\label{eq:intro_chart}
 P(0,t)=\gamma(t),\qquad\partial_{\theta_1}P(0,t)=\mu V(\Omega t),\qquad
    \partial_tP+\lambda_{-1} \theta_1\,\partial_{\theta_1}P
    =\nu\Delta P-B(P,P)-n_{\mathrm f}\cos(n_{\mathrm f}y).
\end{equation}
Thus the chart contains the periodic orbit and is tangent to the chosen
unstable bundle there. It uses physical time and has period $T$, which
may be a multiple of the least period of the orbit
(cf. Remark~\ref{rem:nse_count}). We take the departure point on the
curve $\theta_1\mapsto P(\theta_1,0)$. Its backward trajectory is
$P(\theta_1 e^{\lambda_{-1} t},t)$ for $t\le0$, and converges to
$\gamma(t)$ as required in \eqref{eq:homoclinic_condition}.

\subsubsection{The connecting orbit and the initial condition}

The unstable chart describes the backward part of a connecting trajectory.
To find its return to the periodic orbit, we solve on a forward
time half-line and require the two parts to agree at $t=0$.
The two scalar parameters of the connection are
$\theta=(\theta_1,\theta_2)\in\R^2$: $\theta_1$ specifies the departure
on the unstable chart, and $\theta_2$ is the time shift in the forward
limit.

In order to impose the forward asymptotic condition, we fix $\alpha>0$ below the decay
rate of the stable Floquet directions of $\gamma$, and define
\begin{equation}\label{eq:intro_weighted_spaces}
 \begin{aligned}
 L^2_\alpha H^s
   &=\left\{w:\int_0^\infty e^{2\alpha t}\|w(t)\|_s^2\dd t<\infty\right\},
 &\|w\|_{L^2_\alpha H^s}^2
   &=\int_0^\infty e^{2\alpha t}\|w(t)\|_s^2\dd t,\\
 X_\alpha
   &=\{w\in L^2_\alpha H^1:w_t\in L^2_\alpha H^{-1}\},
 &\|w\|_{X_\alpha}^2
   &=\|w\|_{L^2_\alpha H^1}^2+
     \|w_t\|_{L^2_\alpha H^{-1}}^2.
 \end{aligned}
\end{equation}
The time derivative is understood in the distributional sense.
These spaces allow the diffusion and transport terms to take values in
$H^{-1}$. The exponential weight imposes decay as $t\to\infty$: the
Hilbert-triple continuity result gives a continuous $H^0$ representative
and $e^{\alpha t}\|w(t)\|_0\to0$ as $t\to\infty$.

For
$0<|\theta_1|<1$, $\theta_2\in\R$, and a decaying deviation
$w\in X_\alpha$, define $F:\bigl((-1,1)\setminus\{0\}\bigr)\times\R\times X_\alpha
\longrightarrow H^0\times L^2_\alpha H^{-1}$ by
\begin{equation}\label{eq:intro_connection_map}
 F(\theta,w)=\begin{pmatrix}
       w(0)+\gamma(\theta_2)-P(\theta_1,0)\\[1mm]
       w_t-\nu\Delta w+B(\gamma(t+\theta_2),w)
        +B(w,\gamma(t+\theta_2))+B(w,w)
     \end{pmatrix}.
\end{equation}
We equip the domain and range with the product norms
\[
 \|(\theta,w)\|=|\theta|+\|w\|_{X_\alpha},\qquad
 |\theta|\bydef|\theta_1|+|\theta_2|,\qquad
 \|(v_0,f)\|=\|v_0\|_0+\|f\|_{L^2_\alpha H^{-1}}.
\]
The first component of $F$ requires the connection to starts on the unstable manifold. The second requires
$\gamma(t+\theta_2)+w(t)$ to solve the vorticity equation; the terms
containing only $\gamma$ cancel because it is already a solution.
The parameter $\theta_2$ allows the flexibility  to approach a
time translation of the same periodic orbit. With the spaces above,
$F$ is twice constinuously differentiable (Section~\ref{ssec:nse_connection}).

\subsubsection{Reconstruction and transversality}

A zero of $F$ determines the complete trajectory
\begin{equation}\label{eq:intro_reconstruction}
 \omega(t)=
 \begin{cases}
   P(\theta_1e^{\lambda_{-1} t},t),&t\le0,\\
   \gamma(t+\theta_2)+w(t),&t\ge0.
 \end{cases}
\end{equation}
The two pieces agree at $t=0$ and solve the same evolution equation.
The chart gives the backward limit, and $w\in X_\alpha$ gives the
forward limit. Since $\theta_1\ne0$, this is a nontrivial homoclinic
trajectory, as sought in \eqref{eq:homoclinic_condition}.

It remains to validate a zero of $F$ near a numerical candidate.
We apply Theorem~\ref{thm:newton}, with an inverse bound obtained from
the stabilized coercivity argument of Section~\ref{ssec:intro_weak_coercivity}.
The invertibility of the derivative at the zero also gives transversality. In the proof of Corollary~\ref{cor:nse_transversality}, we vary the initial matching condition in \eqref{eq:intro_connection_map} to show that the stable and unstable tangent spaces span $\mathcal H$ at $\omega(0)$.
We collect these results in Section~\ref{sss:nse_connection_transversality}
to conclude the proof of Theorem~\ref{thm:main}.

\begin{remark}
      Our methodology can naturally be extended to treat transverse heteroclinic and homoclinic connections between steady states and/or periodic orbits in parabolic PDEs. Indeed, the negative times can always be captured by a local parameterization of the unstable manifold, and the connection problem can be settled on the half line, and treated similarly as in this paper. Moreover, higher dimensional unstable manifolds are also tractable. In general, the  parameter $\theta_1$ in \eqref{eq:intro_connection_map} will live in $\R^m$, with $m$ being the dimension of the unstable manifold. In the current work, we present the  case $m=1$.
\end{remark}

\subsection{Plan of the paper}
\label{ssec:intro_plan}

The paper is organized as follows. In
Section~\ref{sec:nse_method},
we introduce the stabilized coercivity argument for the periodic orbit. In particular, we obtain a constructive existence proof for the periodic orbit and its unstable Floquet eigenpair, and prove hyperbolicity of the orbit in $\mathcal H$. Similar estimates are then used to construct the local unstable parameterization in 
Section~\ref{ssec:nse_parameterization}. These constructions allow us to set up the connecting orbit problem in Section~\ref{sec:nse_homoclinic_connection}. Specifically, we present the related inverse estimates for the linearized operator, leading to a constructive existence proof for the connecting orbit and a proof of transversality. Section~\ref{sec:implementation_results} presents the numerical results and the certified bounds for the existence proofs. 
Section~\ref{sec:symbolic} derives the chaotic dynamics of Corollary~\ref{cor:chaos} from the transverse connection.
Section~\ref{ssec:higher_dimensions} then transfers the chaotic dynamics
to the Navier--Stokes equations on $\T^d$, $d\ge3$, using viscous damping
at high frequencies in the additional variables.
\section{The periodic orbit}
\label{sec:periodic_manifold}\label{sec:nse_method}\label{ssec:nse_periodic}
In this section, we present our methodology for the constructive existence proof of a periodic orbit of \eqref{eq:kolmogorov_vorticity}. We first formulate a zero finding
problem for the profile and its frequency, in well chosen Hilbert spaces. Then our existence argument relies on a Banach fixed point theorem around an approximate profile $\bar \Gamma$. The main difficulty is to
bound the inverse of the linearization at $\bar \Gamma$, since the transport term can
dominate diffusion in some directions. We use approximate adjoint
Floquet functions to estimate those directions separately, and use coercivity on the complement. This is the stabilized coercivity method. The same estimates will be re-used later in the subsequent existence problems.

\subsection{The periodic zero finding problem}
\label{ssec:weak_spaces}

We seek a solution of \eqref{eq:kolmogorov_vorticity} of the form
$\gamma(t,x,y)=\Gamma(\Omega t,x,y)$, with $\Gamma$ $2\pi$-periodic in
its first variable. Both $\Gamma$ and its frequency $\Omega>0$ are
unknown. The corresponding physical period is $T=2\pi/\Omega$.
The profile therefore satisfies \eqref{eq:periodic_profile}. We start by presenting the spaces for our existence proof and their related symmetries.
\subsubsection{Spatial symmetries and Fourier representation}
We first use the symmetries of the vorticity forcing $-4\cos(4y)$ to restrict
the spatial fields to the space $\mathcal H$ of Section~\ref{ssec:intro_results}, namely
\begin{equation}\label{eq:weak_spatial_sector}
 \mathcal H=\left\{v\in L^2(\T^2;\R):\int_{\T^2}v=0,\quad
 v(-x,-y)=v(x,y),\quad v(x+\pi,y+\pi)=v(x,y)\right\},
\end{equation}
which is invariant under the vorticity equation \eqref{eq:kolmogorov_vorticity}. 
Translation in $x$ leaves \eqref{eq:kolmogorov_vorticity} invariant, so
$\partial_x\gamma$ solves the variational equation along a periodic solution
$\gamma$. However, restricting to $\mathcal{H}$ allows us to remove this invariance by fixing an even symmetry.

Now, given $s \in \R$, we define $H^s$ as the real, mean-zero subspace of the
Sobolev space introduced in \eqref{eq:intro_sobolev} with the two symmetries defining $\mathcal H$ in \eqref{eq:weak_spatial_sector}.
Translation by $(\pi,\pi)$ multiplies the Fourier coefficient at
$n'=(n_1,n_2)$ by $(-1)^{n_1+n_2}$. Thus only indices with even
$n_1+n_2$ can occur, and the mean-zero condition excludes $n'=0$.
This leads to a reduced set of Fourier indices
\[
 \J'\bydef\{n'=(n_1,n_2)\in\Z^2\setminus\{0\}:
                     n_1+n_2\text{ is even}\},\qquad
 |n'|\bydef(n_1^2+n_2^2)^{1/2},
\]
and we have, for $v\in H^s$,
\begin{equation}\label{eq:weak_fourier_series_spatial}
 v(x,y)=\sum_{n'\in\J'}
 v_{n'} e^{\mathrm i(n_1x+n_2y)},\qquad
 v_{-n'}=v_{n'}^*,\quad v_{n'}=v_{-n'},
\end{equation}
where the Fourier coefficients $(v_{n'})_{n' \in \J'}$ satisfy $\|v\|_s^2=\sum_{n'\in\J'}|n'|^{2s}|v_{n'}|^2 < \infty$.
In particular, the coefficients of a real field in $H^s$ are real,
and $|n'|^2\ge2$ for every $n'\in\J'$. The latter property gives the inequality
$\|v\|_{s}\le 2^{-1/2}\|v\|_{s+1}$, which will be used repeatedly in the estimates below.

\subsubsection{Periodic profiles and weak function spaces}

Since we look for time-periodic solutions,
we use the periodic spaces $L^2H^s=L^2(\T;H^s)$ introduced in
Section~\ref{ssec:intro_function_spaces}. For a periodic function $a\in L^1(\T)$,
we denote its time average by $\langle a\rangle_t\bydef\frac1{2\pi}\int_{-\pi}^{\pi}a(t)\dd t$.
An element $\Gamma\in L^2H^s$ has the Fourier representation
\begin{equation}\label{eq:weak_fourier_series}
 \Gamma(t,x,y)=\sum_{n\in\J'\times\Z}
 \Gamma_n e^{\mathrm i(n_1x+n_2y+n_3t)},\qquad
 \Gamma_{-n}=\Gamma_n^*,\quad \Gamma_{(-n',n_3)}=\Gamma_{(n',n_3)},
\end{equation}
whose norm is given by $\|\Gamma\|_{L^2H^s}^2=\sum_{n\in\J'\times\Z}|n'|^{2s}|\Gamma_n|^2$.
Here $n_3$ denotes the temporal index, and we identify a
function with its sequence of Fourier coefficients. Given $\Gamma\in L^2H^s$ and $n'\in\J'$,
we also define $\Gamma_{n'}$ by
\begin{align*}
     \Gamma_{n'}(t)\bydef
\sum_{n_3\in\Z}\Gamma_{(n',n_3)}e^{\mathrm i n_3t},
\end{align*}
which is the spatial Fourier coefficient $n'$ as an element of
$L^2(\T)$.
Recall from \eqref{eq:weak_graph_spaces} that $\mathcal Y=L^2H^{-1}$ and
$X=\{\Gamma\in L^2H^1:\partial_t\Gamma\in\mathcal Y\}$, with
$\|\Gamma\|_X^2=\|\Gamma\|_{L^2H^1}^2+\xi^2\|\partial_t\Gamma\|_{\mathcal Y}^2$
for a fixed $\xi>0$.
The choice of the weak residual space is useful because
\[
 \|\Delta\Gamma\|_{\mathcal Y}=\|\Gamma\|_{L^2H^1},\qquad
 \|\partial_t\Gamma\|_{\mathcal Y}\le\xi^{-1}\|\Gamma\|_X.
\]
Thus both the diffusion and time-derivative terms are controlled by
$\|\Gamma\|_X$, without requiring two spatial derivatives in $H^0$.
The norms can equivalently be written as
\begin{equation}\label{eq:weak_fourier_graph_norm}
 \|\Gamma\|_X^2=\sum_n
 \left(|n'|^2+\frac{\xi^2n_3^2}{|n'|^2}\right)|\Gamma_n|^2,
 \qquad \|f\|_{\mathcal Y}^2=\sum_n\frac{|f_n|^2}{|n'|^2}.
\end{equation}
We use the sum norm on $\R\times X$ and $\R\times\mathcal Y$. For smooth fields the spatial pairing is $\langle\cdot,\cdot\rangle$, that is
\[
 \langle \psi,v\rangle\bydef\sum_{n'\in\J'}\psi_{n'}v_{n'}^*
 =\frac1{(2\pi)^2}\int_{\T^2}\psi(x,y)v(x,y)^*\dd x\dd y,
\]
which is linear in its first argument. The Fourier sum extends
this pairing to $H^{-s}\times H^s$, with
$|\langle\psi,v\rangle|\le\|\psi\|_{-s}\|v\|_s$ for all $s\in\R$. The
time average of this pairing is denoted by $\langle\langle\psi,v\rangle\rangle_t$.
\subsubsection{Bilinear estimates}
We now demonstrate that our choice of spaces allows us to smoothly define the bilinear operator $B$. Indeed,
for periodic fields $u,v$,  $B(u,v)$ has Fourier coefficients
\begin{equation}\label{eq:weak_fourier_convection}
 (B(u,v))_n=\sum_{p+k=n}
    \frac{p_1k_2-p_2k_1}{|p'|^2}\,u_pv_k,
 \qquad p',k'\ne0.
\end{equation}
The divergence form $B(v,w)=\nabla\cdot(u[v]w)$ allows us to estimate
the transport term in $H^{-1}$ by the $H^1$ norm of $v$ and the $H^0$
norm of $w$ (cf.~\cite[Chapter~6]{constantinfoias1988}). To integrate this estimate in time, we
first provide the pointwise estimates. The Fourier representation gives
the explicit constants in the following lemma.
\begin{lemma}\label{lem:weak_trace_bilinear}
Let
\begin{equation}\label{eq:weak_trace_constants}
 C_*^2\bydef\frac12\sum_{n'\in\J'}|n'|^{-4},\qquad
 C_t^2\bydef\frac\pi\xi\coth\!\left(\frac{2\pi}{\xi}\right),
 \qquad C_B\bydef C_*C_t.
\end{equation}
Every $u\in X$ has a continuous representative into $H^0$.
For $u,v\in X$, one has
\begin{equation}\label{eq:weak_trace_bilinear}
 \sup_{t\in\T}\|u(t)\|_0\le C_t\|u\|_X,
 \qquad \|B(u,v)\|_{\mathcal Y}\le C_B\|u\|_X\|v\|_X.
\end{equation}
Moreover, $\|u\|_{\mathcal Y}\le\frac12\|u\|_X$ and
$\|\partial_tu\|_{\mathcal Y}\le\xi^{-1}\|u\|_X$. Finally, for
spatial fields $v\in H^1$ and $w\in H^0$, with $\|\cdot\|_{L^\infty(\T^2)}$
the supremum of the Euclidean norm of a vector field,
\begin{equation}\label{eq:weak_spatial_bilinear}
 \|u[v]\|_{L^\infty(\T^2)}\le C_*\|v\|_1,\qquad
 \|B(v,w)\|_{-1}\le C_*\|v\|_1\|w\|_0.
\end{equation}
\end{lemma}
\begin{proof}
First, for each spatial index, we apply Cauchy--Schwarz to the temporal
Fourier series and use
\[
 \sum_{n_3\in\Z}
 \left(|n'|^2+\frac{\xi^2n_3^2}{|n'|^2}\right)^{-1}
 =\frac\pi\xi\coth\!\left(\frac{\pi|n'|^2}{\xi}\right)
 \le C_t^2,
\]
where the last step follows from the monotonicity of $\coth$ and from $|n'|^2\ge2$.
Summing over $n'$ gives the pointwise bound for finite Fourier sums.
Since the Fourier truncations converge in $X$, this bound makes them
Cauchy in $C(\T;H^0)$ and gives the continuous representative.

Now, let $v\in H^1$ be a spatial field and let $e\in\R^2$ be a unit vector.
The coefficient of $e\cdot u[v]$ at $n'$ is $\mathrm i\,e\cdot(n_2,-n_1)|n'|^{-2}v_{n'}$. Consequently,
Cauchy--Schwarz gives
\[
 |e\cdot u[v](x,y)|
 \le\sum_{n'\in\J'}\frac{|e\cdot(n_2,-n_1)|}{|n'|^2}|v_{n'}|
 \le\left(\sum_{n'\in\J'}\frac{(e\cdot(n_2,-n_1))^2}{|n'|^6}\right)^{1/2}\|v\|_1.
\]
The set $\J'$ is invariant under the rotation $(n_1,n_2)\mapsto(-n_2,n_1)$,
under which $(e\cdot(n_2,-n_1))^2$ becomes $(e^\perp\cdot(n_2,-n_1))^2$, where
$e^\perp$ is orthogonal to $e$. Consequently, the above sum does not depend on
$e$ and equals half of $\sum_{n'}|n'|^{-4}$, that is $C_*^2$. Taking the
supremum over $e$ proves the first estimate in \eqref{eq:weak_spatial_bilinear}.
Then, since $u[v]$ is divergence free, $B(v,w)=\nabla\cdot(u[v]w)$ and
\[
 \|B(v,w)\|_{-1}\le\|u[v]w\|_0
            \le C_*\|v\|_1\|w\|_0,
\]
which proves the second estimate in \eqref{eq:weak_spatial_bilinear}.
Applying it to $u(t)$ and $v(t)$, using the pointwise bound for the
second factor and integrating in $t$, we obtain the bilinear estimate in
\eqref{eq:weak_trace_bilinear}.
The remaining inequalities follow from the Fourier weights in
\eqref{eq:weak_fourier_graph_norm}, since $|n'|^4\ge4$.
\end{proof}
A further estimate is needed when the first argument of $B$ is
controlled only in $H^0$. This is the case for an element of  $X$, which gives
only a pointwise $H^0$ bound. The next lemma provides the bilinear
estimates needed in this situation.
\begin{lemma}\label{lem:weak_low_regular_transport}
For spatial fields $v\in H^0$ and $w\in H^1$,
\[
 \|B(v,w)\|_{-1}\le\sqrt2C_*\|v\|_0\|w\|_1,\qquad
 \|B(w,v)\|_{-1}\le C_*\|v\|_0\|w\|_1,
 \qquad
 |\langle B(w,v),w\rangle|
 \le C_*\|v\|_0\|w\|_1^2.
\]
In particular,
$\|B(v,w)+B(w,v)\|_{-1}\le(1+\sqrt2)C_*\|v\|_0\|w\|_1$.
\end{lemma}
\begin{proof}
First, notice that for spatial fields $v_1,v_2$ with Fourier support in $\J'$,
Cauchy--Schwarz in the convolution gives
$\|v_1v_2\|_{L^2(\T^2)}\le\sqrt2C_*\|v_1\|_1\|v_2\|_1$ in the normalized spatial norm.
Indeed, for each $m'\in\Z^2$, both sums below run over $k',h'\in\J'$ with $k'+h'=m'$:
\[
 |(v_1v_2)_{m'}|^2\le
 \left(\sum_{k'+h'=m'}\frac1{|k'|^2|h'|^2}\right)
 \left(\sum_{k'+h'=m'}|k'|^2|(v_1)_{k'}|^2|h'|^2|(v_2)_{h'}|^2\right).
\]
By Cauchy--Schwarz the first factor is at most
$\sum_{k'\in\J'}|k'|^{-4}=2C_*^2$. Summing the second factor over $m'\in\Z^2$
gives $\|v_1\|_1^2\|v_2\|_1^2$. Now, the two components of $u[v]$ satisfy
$\|u[v]_1\|_1^2+\|u[v]_2\|_1^2=\|v\|_0^2$. Therefore, using the
divergence form $B(v,w)=\nabla\cdot(u[v]w)$ and the above estimate on each
component,
\[
 \|B(v,w)\|_{-1}^2\le\|u[v]w\|_0^2
 \le2C_*^2\|w\|_1^2\bigl(\|u[v]_1\|_1^2+\|u[v]_2\|_1^2\bigr)
 =2C_*^2\|v\|_0^2\|w\|_1^2.
\]
The second estimate is \eqref{eq:weak_spatial_bilinear} with the roles of
the two fields exchanged. Finally, since $u[w]$ is divergence free, an
integration by parts gives
$\langle B(w,v),w\rangle=-\langle v,u[w]\cdot\nabla w\rangle$, which is
bounded by $\|v\|_0\|u[w]\|_{L^\infty}\|\nabla w\|_0\le C_*\|v\|_0\|w\|_1^2$.
\end{proof}
\subsubsection{The zero finding problem}
We have identified relevant Hilbert spaces for our analysis. Now, letting $(\bar\Omega,\bar\Gamma)\in\R\times X$ be a candidate solution with
$\bar\Gamma$ a real trigonometric polynomial, our goal is to prove the existence of a true solution in a close vicinity of $(\bar\Omega,\bar\Gamma)$. This is achieved by introducing a well-chosen zero finding problem $G$ on $\R\times X$, and developing a Newton--Kantorovich approach for $G$, presented below. We first focus on the construction of the map $G$.

Recall that, since \eqref{eq:periodic_profile} is autonomous, every time translate of a
periodic solution is again a solution. We set a polynomial $\bar \psi_0 \in L^2H^1$ and  we fix the phase by requiring
$\ell(\Gamma-\bar\Gamma)=0$, where 
\begin{equation}\label{eq:weak_phase}
 \ell\colon\mathcal Y\to\R,\qquad
 \Gamma\mapsto\big\langle\langle\bar\psi_0,\Gamma\rangle\big\rangle_t,
 \qquad\text{with $\bar\psi_0 \in L^2H^1$ chosen such that }
 \ell(\partial_t\bar\Gamma)\ne0.
\end{equation}
The norm of $\ell$ is $\|\bar\psi_0\|_{L^2H^1}$. The specific choice for  $\bar \psi_0$ is detailed in Section~\ref{ssec:weak_inverse}.  Incorporating this phase condition, we define our zero finding problem
$G\colon\R\times X\to\R\times\mathcal Y$ as follows
\begin{equation}\label{eq:periodic_G}
 G(\Omega,\Gamma)=
 \begin{pmatrix}
 \ell(\Gamma-\bar\Gamma)\\
 \Omega\partial_t\Gamma-\nu\Delta\Gamma
                  +B(\Gamma,\Gamma)+4\cos(4y)
 \end{pmatrix}.
\end{equation}
Lemma~\ref{lem:weak_trace_bilinear} shows that this map is smooth. We now derive some properties of $G$ which will be useful for later analysis. Denoting its PDE residual
by $\bar f$, we obtain
\begin{equation}\label{eq:periodic_residual}
 G(\bar\Omega,\bar\Gamma)=(0,\bar f),\qquad (\bar f)_n=(\mathrm i\bar\Omega n_3+\nu|n'|^2)\bar\Gamma_n +(B(\bar\Gamma,\bar\Gamma))_n+2\delta_{n_3,0}\boldsymbol 1_{\{n'=(0,\pm4)\}}.
\end{equation}
In particular, $\bar f$ is a trigonometric polynomial whose coefficients can be
computed exactly from those of $\bar\Gamma$. Differentiating the
phase condition and the field equation gives
\begin{equation}\label{eq:periodic_derivative}
 \begin{aligned}
 DG(\bar\Omega,\bar\Gamma)\colon\R\times X\to\R\times\mathcal Y,\quad (\theta,w)
 &\mapsto\left(\ell(w),\ \bar\Omega\partial_t w
                            +\bar J w+\theta\partial_t\bar\Gamma\right),\\
 \bar J(t)\colon H^1\to H^{-1},\quad v
 &\mapsto-\nu\Delta v+B(\bar\Gamma(t),v)+B(v,\bar\Gamma(t)).
 \end{aligned}
\end{equation}
Here $\bar J(t)$ is the Jacobian at the candidate profile and
$\bar J w$ denotes the periodic field $t\mapsto\bar J(t)w(t)$.
Since $B$ is bilinear, for
$x=(\theta,w)$,
\begin{equation}\label{eq:periodic_quadratic}
 G(\bar\Omega+\theta,\bar\Gamma+w)
 =G(\bar\Omega,\bar\Gamma)+DG(\bar\Omega,\bar\Gamma)x
                              +(0,\theta\partial_tw+B(w,w)).
\end{equation}

\subsection{The fixed point criterion}

We present the abstract existence result which will be used throughout this paper. Indeed, the following Newton--Kantorovich approach provides a quantified version of the Banach fixed point theorem, making it well suited to rigorous numerics. 
We state the theorem on general Banach spaces so that it applies to the  periodic orbit equation, but also later for the 
bundle, the unstable parameterization and the homoclinic connection equations. We refer to 
\cite{plum2009elliptic,yamamoto1998verification,day2007continuation,hungria2016radii} for illustrations and proofs.

\begin{theorem}\label{thm:newton}
Let $E_1$ and $E_2$ be real Banach spaces, let $\mathcal O\subset E_1$ be
open, let $G:\mathcal O\to E_2$ be continuously differentiable, and let
$\bar x\in\mathcal O$. Suppose $DG(\bar x):E_1\to E_2$ is an isomorphism and that there exists $K>0$ such that
\begin{equation}\label{def : upper bound K}
      \|DG(\bar x)^{-1}\|_{E_2\to E_1} \leq K.
\end{equation}

Choose $r_*>0$ such that $\overline B_{r_*}(\bar x)\subset\mathcal O$.
Let $Y\ge0$ and let $Z_2:(0,r_*]\to[0,\infty)$ be
nondecreasing such that for every $0<r\le r_*$,
\begin{equation}\label{eq:newton_bounds}
  \|DG(\bar x)^{-1}G(\bar x)\|_{E_1}\le Y,\qquad
 \|DG(\bar x+x)-DG(\bar x)\|_{E_1\to E_2}
   \le\frac{Z_2(r)}{K} r\qquad(x\in\overline B_r(0)).
 \end{equation}
If $0<r\le r_*$ satisfies
\begin{equation}\label{eq:radii_conditions}
 Y+\tfrac12Z_2(r)r^2<r,
 \qquad Z_2(r)r<1,
\end{equation}
then $G$ has a unique zero $\tilde x$ in
$\overline B_r(\bar x)$, and $\|\tilde x-\bar x\|_{E_1}\le Y+\tfrac12Z_2(r)r^2<r$.
Moreover, $DG(\tilde x) : E_1\to E_2$ is an
isomorphism and, for every $f\in E_2$,
\begin{equation}\label{eq:newton_inverse_transfer}
 \|DG(\tilde x)^{-1}f\|_{E_1}
 \le\frac{\|DG(\bar x)^{-1}f\|_{E_1}}
              {1-Z_2(r)r}.
\end{equation}
\end{theorem}
The above theorem is in principle very general with a large range of applications. However, the difficulty usually lies in the explicit computation of the bound $K$ satisfying \eqref{def : upper bound K}, especially when $E_1, E_2$ are infinite-dimensional. This is the goal of the next sections, in which we introduce the stabilized coercivity method for periodic functions. This allows us to produce an explicit value for $K$ for the map $G$ in \eqref{eq:periodic_G}.
\subsection{The inverse estimate from approximate adjoint Floquet data}
\label{ssec:weak_inverse}

Looking for an upper bound $K$ in \eqref{def : upper bound K}, we seek an explicit bound
$|\theta|+\|w\|_X\le K\|f\|_{\mathcal Y}$ for the bordered equation
$DG(\bar\Omega,\bar\Gamma)(\theta,w)=(0,f)$. A typical approach for computing $K$ is the use of coercivity (cf.~\cite[Corollary~5.8]{brezis2011}). Combined with the Fredholm alternative (cf.~\cite[Theorem~6.6]{brezis2011}), it provides the invertibility of the differential operator as well as a value for $K$. However, for linearized operators, simple coercivity is usually not sufficient. We illustrate this point on \eqref{eq:periodic_derivative}. 

Using the spatial pairing $\langle \cdot, \cdot \rangle$ and the anti-symmetry of $B(\bar\Gamma(t),\cdot)$, the usual pointwise (in time) energetic estimate gives
\begin{equation}\label{eq:nse_energy_form}
 \langle\bar J(t)v,v\rangle=\nu\|v\|_1^2+\langle B(v,\bar\Gamma(t)),v\rangle
 \qquad(v\in H^1).
\end{equation}
Assume for a moment that $\bar\Omega>0$ and that there exists $c>0$ such that
\begin{equation}\label{eq:fake_coercivity}
\nu\|v\|_1^2+\langle B(v,\bar\Gamma(t)),v\rangle \geq c \|v\|_1^2
 \qquad(t\in\T,\ v\in H^1).
\end{equation}
To illustrate the estimate for $w$, suppose also that
$\ell(\bar\Omega\partial_t w+\bar Jw)=0$ whenever $\ell(w)=0$.
Applying $\ell$ to the second component of
$DG(\bar\Omega,\bar\Gamma)(\theta,w)=(0,f)$ then gives
$\theta=\frac{\ell(f)}{\ell(\partial_t\bar\Gamma)}$, where the denominator does not vanish by \eqref{eq:weak_phase}. Consequently, it remains to solve for $w$.
Now, given $v \in X$, periodicity in time implies that 
\begin{equation}\label{eq : zero average derivative}
 \big\langle\langle\partial_t v,v\rangle\big\rangle_t
 =\tfrac12\big\langle\partial_t\|v\|_0^2\big\rangle_t=0.
\end{equation}
In particular, for the field equation in \eqref{eq:periodic_derivative}, \eqref{eq : zero average derivative} gives
\begin{equation}\label{eq:periodic_energy_pairing}
 \big\langle\langle\bar Jw,w\rangle\big\rangle_t
 =\big\langle\langle f-\theta\partial_t\bar\Gamma,w\rangle\big\rangle_t
 \le\|f-\theta\partial_t\bar\Gamma\|_{\mathcal Y}\|w\|_{L^2H^1}.
\end{equation}
Under \eqref{eq:fake_coercivity}, the left-hand side is bounded below by
$c\|w\|_{L^2H^1}^2$. Using that $\theta=\frac{\ell(f)}{\ell(\partial_t\bar\Gamma)}$, we obtain
\begin{equation*}
      \|w\|_{L^2H^1} \leq \frac{1}{c}\left(1 + \frac{\|\bar \psi_0\|_{L^2H^1}}{|\ell(\partial_t \bar \Gamma)|} \|\partial_t \bar \Gamma\|_{\mathcal{Y}}\right) \|f\|_{\mathcal{Y}}.
\end{equation*}
Now, recall that the $X$ norm also requires a bound on $\partial_t w$ in $\mathcal Y=L^2(\T;H^{-1})$. This is achieved by 
isolating $\partial_t w$ in \eqref{eq:periodic_derivative} and developing a 
bound for $\bar Jw$ in $\mathcal Y$. Specifically, we choose $C_{\bar J}$ such that
\begin{equation}\label{eq:weak_spatial_operator_bound}
 \|\bar J(t)v\|_{-1}\le C_{\bar J}\|v\|_1
 \qquad(t\in\T,\ v\in H^1).
\end{equation}
Taking the $L^2$ norm in time gives
$\|\bar Jw\|_{\mathcal Y}\le C_{\bar J}\|w\|_{L^2H^1}$, and hence
\begin{equation}\label{eq:periodic_time_derivative_bound}
 \bar\Omega\|\partial_t w\|_{\mathcal Y}
 \le\|f-\theta\partial_t\bar\Gamma\|_{\mathcal Y}+C_{\bar J}\|w\|_{L^2H^1}.
\end{equation}
Under \eqref{eq:fake_coercivity}, \eqref{eq:periodic_energy_pairing} gives
$\|w\|_{L^2H^1}\le c^{-1}\|f-\theta\partial_t\bar\Gamma\|_{\mathcal Y}$,
so the right-hand side of \eqref{eq:periodic_time_derivative_bound} is
bounded by $(1+C_{\bar J}/c)\|f-\theta\partial_t\bar\Gamma\|_{\mathcal Y}$.

We can use a sharper estimate for the forcing. The map
$f\mapsto f-\frac{\ell(f)}{\ell(\partial_t\bar\Gamma)}\partial_t\bar\Gamma$
is the projection in $\mathcal Y$ onto $\ker\ell$ parallel to
$\partial_t\bar\Gamma$. Its norm equals that of the complementary
rank-one projection~\cite{szyld2006projections}, so that
\begin{equation}\label{eq:periodic_projected_forcing_bound}
 \left\|f-\frac{\ell(f)}{\ell(\partial_t\bar\Gamma)}\partial_t\bar\Gamma\right\|_{\mathcal Y}
 \le\frac{\|\bar\psi_0\|_{L^2H^1}\|\partial_t\bar\Gamma\|_{\mathcal Y}}
          {|\ell(\partial_t\bar\Gamma)|}\|f\|_{\mathcal Y}.
\end{equation}
Thus, using the formula for $\theta$ in this case and the graph norm
\eqref{eq:weak_fourier_graph_norm}, we obtain
\[
 \|w\|_X+|\theta|
 \le\frac{\|\bar\psi_0\|_{L^2H^1}}{|\ell(\partial_t\bar\Gamma)|}
 \left[1+\|\partial_t\bar\Gamma\|_{\mathcal Y}
       \sqrt{c^{-2}+\frac{\xi^2}{\bar\Omega^2}(1+C_{\bar J}/c)^2}\right]
 \|f\|_{\mathcal Y},
\]
as desired.

However, \eqref{eq:fake_coercivity} is in general not true.
In particular, the second term can have either sign and may dominate diffusion on
several low spatial modes. To recover a positive lower bound, we identify the directions in $X$ which are detrimental to coercivity. For parabolic periodic problems, these are naturally given by a finite number of adjoint Floquet eigenpairs. Using such eigenfunctions, we solve the linearized problem in their direction (see \eqref{eq:periodic_observation_bounds}), with controlled residual, and obtain a stabilized coercivity in their complement (see \eqref{eq:weak_spatial_certificate}). Combining both estimates leads to a computable bound $K$.

We first introduce the finite Floquet eigenfunctions. In particular, we emphasize that the true eigenfunctions are not needed, but only approximate ones, with associated residual.
Choose $N_\psi\ge2$ approximate adjoint Floquet eigenfunctions
$\bar\psi_0,\bar\psi_{-1},\bar\psi_1,\ldots,\bar\psi_{N_\psi-2}$, represented by
complex trigonometric polynomials in the complexification of the spatial
class \eqref{eq:weak_spatial_sector}, and let
\[
 \bar\Lambda\bydef\operatorname{diag}(\bar\lambda_0,\bar\lambda_{-1},
                     \bar\lambda_1,\ldots,\bar\lambda_{N_\psi-2}),
 \qquad \bar\lambda_0=0<\bar\lambda_{-1},
\]
where $\operatorname{Re}\bar\lambda_j<0$ for $j\ge1$. We take real profiles
for real exponents and include $(\operatorname{conj}(\bar\lambda_j),\operatorname{conj}(\bar\psi_j))$
with each nonreal pair $(\bar\lambda_j,\bar\psi_j)$.
In particular, the pair $(\bar \lambda_j, \bar \psi_j)$ is an approximate eigenpair of the adjoint Floquet problem
\[\bar\Omega\partial_t\psi-\bar J(t)^*\psi
                                      -\lambda\psi= 0.\]
To account for the approximation, we introduce $r_j$ to be its defect in the
adjoint equation. The pairings with
$\bar\psi_j$ and $r_j$ define two maps,
\begin{equation}\label{eq:periodic_observations}
 \begin{gathered}
 r_j\bydef\bar\Omega\partial_t\bar\psi_j-\bar J(t)^*\bar\psi_j-\bar\lambda_j\bar\psi_j,\\
 \Psi(t)\colon H^{-1}\to\C^{N_\psi},\quad v\mapsto(\langle\bar\psi_j(t),v\rangle)_j,
 \qquad R(t)\colon H^1\to\C^{N_\psi},\quad v\mapsto(\langle r_j(t),v\rangle)_j.
 \end{gathered}
\end{equation}
The star denotes either the Hermitian adjoint or complex conjugation,
according to the expression. For periodic fields we write
$(\Psi w)(t)=\Psi(t)w(t)$ and $(Rw)(t)=R(t)w(t)$.
\begin{remark}\label{rem:adjoint_periodicity}
In practice, some eigenfunctions might naturally be $4\pi$ periodic (see \cite{castelli2013floquet} for instance). When such a function
appears, we normalize the period to $2\pi$ again by replacing every
profile $p(t)$ by $p(2t)$ and halving the frequency. For convenience, the rest of the analysis is derived for $2\pi$-periodic functions, without loss of generality.
\end{remark}
Once the unfavorable directions $\Psi$ are fixed, we incorporate them into our coercivity estimate and we look for $c>0$ such that
\begin{equation}\label{eq:weak_spatial_certificate}
      \nu\|v\|_1^2 + \langle B(v,\bar\Gamma(t)),v\rangle
                   +|\Psi(t)v|^2
       \ge c\|v\|_1^2, \qquad t\in\T,\quad v\in H^1.
\end{equation}
In other terms, $|\Psi(t)v|^2$ compensates  the transport term 
$\langle B(v,\bar\Gamma(t)),v\rangle$. In practice, the goal is of course to minimize the number of approximate profiles $N_{\psi}$, as well as their amplitude.
In Section~\ref{ssec:periodic_certificates}, we present a strategy for verifying
\eqref{eq:weak_spatial_certificate} and we compute $C_{\bar J}$ (cf.
\eqref{eq:weak_spatial_operator_bound}) in Section~\ref{ssec:periodic_finite_bounds}.
\begin{remark}\label{rem:periodic_half_period}
The profiles used here satisfy $\bar\Gamma(t+\pi,x,y)=\bar\Gamma(t,x+\pi,y)$ and
$\bar\psi_j(t+\pi,x,y)=\pm\bar\psi_j(t,x+\pi,y)$, with a fixed sign for each $j$.
By translation in $x$, it therefore suffices to verify \eqref{eq:weak_spatial_certificate} for $t\in[0,\pi]$.
\end{remark}

To recover $\Psi w$ in \eqref{eq:weak_spatial_certificate}, recall that
$DG(\bar\Omega,\bar\Gamma)(\theta,w)=(0,f)$. Differentiating the
pairing with $\bar\psi_j$ and using \eqref{eq:periodic_observations}
cancels $\langle\bar J^*\bar\psi_j,w\rangle$ against
$\langle\bar\psi_j,\bar Jw\rangle$. This gives
\begin{equation}\label{eq:nse_periodic_observation_equation}
 (\bar\Omega\partial_t-\bar\lambda_j)\langle\bar\psi_j,w\rangle
 =\langle r_j,w\rangle+\langle\bar\psi_j,f-\theta\partial_t\bar\Gamma\rangle.
\end{equation}
In particular, $\langle\bar\psi_j,w\rangle$ can be isolated by inverting
$\bar\Omega\partial_t-\bar\lambda_j$ in Fourier space.
Indeed, for $\bar\Omega>0$,  \eqref{eq:nse_periodic_observation_equation} is solved in Fourier space thanks to
$\mathcal M_{\bar\Lambda}\colon L^2(\T;\C^{N_\psi})\to H^1(\T;\C^{N_\psi})$, given as
\begin{equation}\label{eq:periodic_green}
 [\mathcal M_{\bar\Lambda}z]_{n_3,j}\bydef
 \begin{cases}
 0,&(n_3,j)=(0,0),\\
 z_{n_3,j}/(\mathrm i\bar\Omega n_3-\bar\lambda_j),&\text{otherwise}.
 \end{cases}
\end{equation}
We denote its diagonal matrix symbol by $\mathcal M_{\bar\Lambda}(n_3)$.
Since $\bar\lambda_0=0$, averaging
\eqref{eq:nse_periodic_observation_equation} with $j=0$ over one period gives $\theta  =\frac{\ell(f)+\big\langle\langle r_0, w \rangle\big\rangle_t} {\ell(\partial_t\bar\Gamma)}$.
Substituting this value of $\theta$ for $j \neq 0$ separates the
terms involving $w$ from those depending only on the forcing $f$.
We define $\mathcal R\colon L^2H^1\to H^1(\T;\C^{N_\psi})$ and
$\mathcal S\colon\mathcal Y\to H^1(\T;\C^{N_\psi})$ by
\begin{equation}\label{eq:periodic_observation_operators}
 \mathcal Rw\bydef\mathcal M_{\bar\Lambda}
    \left(Rw-\frac{\langle\langle r_0,w\rangle\rangle_t}
    {\ell(\partial_t\bar\Gamma)}\Psi(\partial_t\bar\Gamma)\right),\qquad
    \mathcal Sf\bydef\mathcal M_{\bar\Lambda}
    \left(\Psi f-\frac{\ell(f)}{\ell(\partial_t\bar\Gamma)}
    \Psi(\partial_t\bar\Gamma)\right).
\end{equation}
Here $R$ takes $L^2H^1$ into $L^2(\T;\C^{N_\psi})$, while $\Psi$ pairs
$f\in\mathcal Y$ with the $H^1$ profiles $\bar\psi_j(t)$ and takes
values in the same space. The symbol in \eqref{eq:periodic_green}
decays as $|n_3|^{-1}$, so $\mathcal R$ and $\mathcal S$ both take
values in $H^1(\T;\C^{N_\psi})$. We abbreviate
$L^2(\T;\C^{N_\psi})$ as $L^2$ when taking norms of these components,
using the Euclidean norm in $\C^{N_\psi}$. In particular, we obtain that
\begin{equation}\label{eq:periodic_observation_identity}
 \theta =\frac{\ell(f)+\big\langle\langle r_0, w \rangle\big\rangle_t} {\ell(\partial_t\bar\Gamma)},\qquad \Psi w =\mathcal R w +\mathcal Sf.
\end{equation}
Taking norms in \eqref{eq:periodic_observation_identity} and using spatial duality, we get
\begin{equation}\label{eq:periodic_observation_bounds}
 | \theta |\le \frac{\|\bar\psi_0\|_{L^2H^1}\|f\|_{\mathcal Y} +\|r_0\|_{\mathcal Y}\| w \|_{L^2H^1}} {|\ell(\partial_t\bar\Gamma)|},\qquad \|\Psi w \|_{L^2} \le\|\mathcal R\|_{L^2H^1\to L^2}\| w \|_{L^2H^1} +\|\mathcal Sf\|_{L^2}.
\end{equation}
Consequently, $\mathcal Rw$ and $\langle\langle r_0,w\rangle\rangle_t$
are the error terms still depending on $w$ in \eqref{eq:periodic_observation_identity}. If these terms are small enough,the next proposition combines \eqref{eq:periodic_observation_bounds}
and \eqref{eq:weak_spatial_certificate} to obtain a value for $K$.
\begin{proposition}\label{lem:periodic_inverse}\label{prop:periodic_inverse}
Suppose $\bar\Omega>0$ and that \eqref{eq:weak_phase},
\eqref{eq:weak_spatial_certificate} and
\eqref{eq:weak_spatial_operator_bound} hold. With $\mathcal R,\mathcal S$
as above, set
\begin{equation}\label{eq:periodic_closing}
 \begin{aligned}
 q_0&\bydef\|\mathcal S\|_{\mathcal Y\to L^2}^2,\qquad 
 q_1\bydef\frac{\|\bar\psi_0\|_{L^2H^1}\|\partial_t\bar\Gamma\|_{\mathcal Y}}
               {|\ell(\partial_t\bar\Gamma)|}
       +2\|\mathcal R\|_{L^2H^1\to L^2}\|\mathcal S\|_{\mathcal Y\to L^2},\\
 q_2&\bydef\|\mathcal R\|_{L^2H^1\to L^2}^2
       +\frac{\|r_0\|_{\mathcal Y}\|\partial_t\bar\Gamma\|_{\mathcal Y}}
               {|\ell(\partial_t\bar\Gamma)|}.
 \end{aligned}
\end{equation}
If $q_2<c$, then
$DG(\bar\Omega,\bar\Gamma):\R\times X\to\R\times\mathcal Y$
is an isomorphism. Define
\begin{equation}\label{eq:periodic_inverse_constants}
 \begin{aligned}
 K_{L^2H^1}
 &\bydef\frac{q_1+\sqrt{q_1^2+4(c-q_2)q_0}}{2(c-q_2)},\qquad 
 K_\Omega
 \bydef\frac{\|\bar\psi_0\|_{L^2H^1}+\|r_0\|_{\mathcal Y}K_{L^2H^1}}
                    {|\ell(\partial_t\bar\Gamma)|},\\
 K&\bydef K_\Omega+\left[K_{L^2H^1}^2+\frac{\xi^2}{\bar\Omega^2}
       \bigl(1+C_{\bar J}K_{L^2H^1}
              +\|\partial_t\bar\Gamma\|_{\mathcal Y}K_\Omega\bigr)^2\right]^{1/2}.
 \end{aligned}
\end{equation}
For $DG(\bar\Omega,\bar\Gamma)( \theta , w )=(0,f)$, one has
\begin{equation}\label{eq:periodic_inverse_bound}
 \| w \|_{L^2H^1}\le K_{L^2H^1}\|f\|_{\mathcal Y},\qquad
 | \theta |\le K_\Omega\|f\|_{\mathcal Y},\qquad
 | \theta |+\| w \|_X\le K\|f\|_{\mathcal Y}.
\end{equation}
In particular, $K$ satisfies \eqref{def : upper bound K} for data with zero first component.
\end{proposition}
\begin{proof}
Set $x=\|w\|_{L^2H^1}$. Using \eqref{eq:periodic_energy_pairing} in
\eqref{eq:weak_spatial_certificate} and substituting
$\theta$ and $\Psi w$ from \eqref{eq:periodic_observation_identity}, we obtain
\begin{equation}\label{eq:nse_periodic_energy_forcing}
 cx^2\le{}\bigl(\|\mathcal R\|_{L^2H^1\to L^2}x+
    \|\mathcal Sf\|_{L^2}\bigr)^2
    +\left\|f-\frac{\ell(f)}{\ell(\partial_t\bar\Gamma)}
    \partial_t\bar\Gamma\right\|_{\mathcal Y}x
    +\frac{\|r_0\|_{\mathcal Y}\|\partial_t\bar\Gamma\|_{\mathcal Y}}
    {|\ell(\partial_t\bar\Gamma)|}x^2 .
\end{equation}
Bounding the projected forcing by \eqref{eq:periodic_projected_forcing_bound}
and expanding the square gives
\[
 (c-q_2)x^2\le q_1\|f\|_{\mathcal Y}x+q_0\|f\|_{\mathcal Y}^2 .
\]
Since $q_2<c$, the larger root bounds $x$ by
$K_{L^2H^1}\|f\|_{\mathcal Y}$. The first inequality in
\eqref{eq:periodic_observation_bounds} gives
$|\theta|\le K_\Omega\|f\|_{\mathcal Y}$. Substituting these bounds for
$x$ and $|\theta|$ in \eqref{eq:periodic_time_derivative_bound} and
using the graph norm \eqref{eq:weak_fourier_graph_norm} gives the last
bound in \eqref{eq:periodic_inverse_bound}.

The map $(\theta,w)\mapsto(\theta,\bar\Omega\partial_tw-\nu\Delta w)$
is an isomorphism from $\R\times X$ to $\R\times\mathcal Y$, by its
Fourier symbol $\mathrm i\bar\Omega n_3+\nu|n'|^2$ and
\eqref{eq:weak_fourier_graph_norm}.
The inclusion $X\hookrightarrow L^2H^0$ is compact, since the weight
$|n'|^2+\xi^2n_3^2/|n'|^2$ is bounded below by both $|n'|^2$ and
$2\xi|n_3|$ and thus tends to infinity with $|n'|+|n_3|$.
The polynomial $\bar\Gamma$ is bounded in $L^\infty(\T;H^1)$, so
Lemma~\ref{lem:weak_low_regular_transport} bounds
$w\mapsto B(\bar\Gamma,w)+B(w,\bar\Gamma)$ from $L^2H^0$ to $\mathcal Y$.
Its restriction to $X$ is therefore compact, and the scalar row and
column have finite rank.
Thus $DG(\bar\Omega,\bar\Gamma)$ is Fredholm of index zero, and the bounds give
injectivity, hence surjectivity.
\end{proof}
If the adjoint profiles solved their equations exactly at $(\bar\Omega,\bar\Gamma)$,
then $r_j=0$ for every $j$, so \eqref{eq:periodic_observation_operators}
would give $\mathcal R=0$ and hence $q_2=0$. For the chosen polynomials,
Proposition~\ref{prop:periodic_inverse} requires $q_2<c$. We first obtain $c$
in \eqref{eq:weak_spatial_certificate} from a finite matrix inequality.
We then bound $\mathcal R$ from the residuals $r_j$ to compare $q_2$ with this $c$. In particular, the bounds $q_0,q_1,q_2$ in \eqref{eq:periodic_closing}
depend on the amplitudes of the profiles $\bar\psi_j$. In practice, we
choose these amplitudes to certify a value for $c$ in \eqref{eq:weak_spatial_certificate}
while also controlling $q_0,q_1,q_2$. Optimizing the amplitudes can
decrease the value of $K$.
\subsection{The spatial energy estimate}
\label{ssec:periodic_certificates}

In the spatial Fourier basis, the quadratic form in
\eqref{eq:weak_spatial_certificate} is represented by an infinite time-dependent
symmetric matrix, which we describe below. In practice, the diffusion controls the spatial modes of high frequency.
To reduce the verification to a finite matrix, we must also bound the
interaction between low and high modes. Moreover, we establish the estimate \eqref{eq:weak_spatial_certificate}  for all $t\in\T$,  by considering a partition of $\mathbb{T}$. Consequently, we work on a closed time interval
$\mathcal I \subset \R$ and seek $0<c$ such that
\eqref{eq:weak_spatial_certificate} holds throughout this interval. 

We first introduce an estimate for the bilinear operator $B$ in terms of the $H^{-1}$ norm, which will allow us to control high frequencies thanks to the compact embedding $H^1 \hookrightarrow H^{-1}$.
\begin{lemma}\label{lem:periodic_hessian}
Let $\bar \Gamma$ be a real spatial trigonometric polynomial on $\mathcal I\times\T^2$, and define
its frequency support and the constant $C_H$ by
\begin{equation}\label{eq:periodic_spatial_support}
 \operatorname{supp}\bar \Gamma\bydef
 \{p'\in\Z^2:\bar \Gamma_{p'}(t)\ne0\text{ for some }t\in\mathcal I\},\qquad
 C_H\bydef\frac12\sum_{p'\in\operatorname{supp}\bar \Gamma}
             |p'|^2\sup_{t\in\mathcal I}|\bar \Gamma_{p'}(t)|.
\end{equation}
Then, for every $t\in\mathcal I$ and $v,w\in H^1$, we obtain
\begin{equation}\label{eq:periodic_hessian_bound}
 |\langle B(v,\bar \Gamma(t)),w\rangle+\langle B(w,\bar \Gamma(t)),v\rangle|
             \le2C_H\|v\|_{-1}\|w\|_{-1}.
\end{equation}
\end{lemma}
\begin{proof}
Put $\varphi\bydef(-\Delta)^{-1}v$ and $\zeta\bydef(-\Delta)^{-1}w$, so that
$u[v]=\nabla^\perp\varphi\bydef(\partial_y\varphi,-\partial_x\varphi)$.
Define the matrix of spatial derivatives
\[
 H_{\bar\Gamma}(t,x,y)\bydef
 \begin{pmatrix}-\bar\Gamma_{xy}&(\bar\Gamma_{xx}-\bar\Gamma_{yy})/2\\
 (\bar\Gamma_{xx}-\bar\Gamma_{yy})/2&\bar\Gamma_{xy}\end{pmatrix}(t,x,y).
\]
An integration by parts gives
\[
 \langle B(v,\bar\Gamma(t)),w\rangle+\langle B(w,\bar\Gamma(t)),v\rangle
 =\frac{2}{(2\pi)^2}\int_{\T^2}\nabla\varphi^T H_{\bar\Gamma}(t,x,y)
 \nabla\zeta\dd x\dd y.
\]
The spatial Fourier coefficient of $H_{\bar\Gamma}$ at $p'$ is
\[
 (H_{\bar\Gamma})_{p'}(t)=\frac{\bar\Gamma_{p'}(t)}{2}
 \begin{pmatrix}2p_1p_2&p_2^2-p_1^2\\ p_2^2-p_1^2&-2p_1p_2\end{pmatrix},
 \qquad \|(H_{\bar\Gamma})_{p'}(t)\|_{\C^2\to\C^2}
      =\frac{|p'|^2}{2}|\bar\Gamma_{p'}(t)|.
\]
Indeed, the displayed $2\times2$ matrix has eigenvalues $\pm|p'|^2$.
Summing the coefficient norms gives
\[
 \|H_{\bar\Gamma}(t,x,y)\|_{\R^2\to\R^2}
 \le\frac12\sum_{p'\in\operatorname{supp}\bar\Gamma}|p'|^2|\bar\Gamma_{p'}(t)|
 \le C_H,\qquad (t,x,y)\in\mathcal I\times\T^2.
\]
Cauchy--Schwarz in the integral then yields
\eqref{eq:periodic_hessian_bound}, since
$\|\nabla\varphi\|_0=\|v\|_{-1}$ and $\|\nabla\zeta\|_0=\|w\|_{-1}$.
\end{proof}
Using the above, we demonstrate that the coercivity estimate
\eqref{eq:weak_spatial_certificate} can be obtained thanks to the positivity
of a finite matrix. For this, we consider a cosine-series basis for $\mathcal H$.
Specifically, define the reduced set of indices
\[
 \J'_+\bydef\{k'=(k_1,k_2)\in\J':
 k_1>0\text{ or }(k_1=0\text{ and }k_2>0)\}.
\]
For $v\in H^1$, denoting its Fourier coefficients by $(v_{k'})_{k'\in\J'_+}$, we have
\[
 v(x,y)=2\sum_{k'\in\J'_+}v_{k'}\cos(k_1x+k_2y),\qquad
 \|v\|_{\pm1}^2=2\sum_{k'\in\J'_+}|k'|^{\pm2}|v_{k'}|^2.
\]
We now express \eqref{eq:weak_spatial_certificate} as the positivity of an infinite matrix $M(t)$ for $t\in\mathcal I$, indexed by $\J'_+$.
Let $\mathsf B(t)$ be the symmetric matrix satisfying
$\langle B(v,\bar\Gamma(t)),v\rangle=2\langle\mathsf B(t)v,v\rangle$, where matrix pairings are coefficient sums over $\J'_+$ in the basis $(\cos(k_1x+k_2y))_{k'\in\J'_+}$. We refer to \eqref{eq:periodic_energy_coordinates} for details.
Then, define the matrix $M(t)$ by
\begin{equation}\label{eq:periodic_spatial_matrix}
 M_{h'k'}(t)\bydef\nu|k'|^2\delta_{h'k'}+\mathsf B_{h'k'}(t)
 +2\operatorname{Re}\sum_j\bar\psi_{j,h'}(t)\bar\psi_{j,k'}(t)^*.
\end{equation}
Its quadratic form on $H^1$ satisfies
\[
 2\langle M(t)v,v\rangle
 =\nu\|v\|_1^2+\langle B(v,\bar\Gamma(t)),v\rangle+|\Psi(t)v|^2.
\]
In other terms,
\eqref{eq:weak_spatial_certificate} is equivalent to
$M(t)\ge c\operatorname{diag}(|k'|^2)$. Our objective is now to derive a sufficient condition, involving the positivity of a finite matrix, which will imply $M(t)\ge c\operatorname{diag}(|k'|^2)$.

For a fixed $N=(N_1,N_2)\in\Z_{\ge0}^2$ and $s\in\R$, define the Fourier projections
$\pi^{\le N},\pi^{>N}\colon H^s\to H^s$ by
\begin{equation}\label{eq:periodic_projections}
 (\pi^{\le N}v)_{n'}\bydef
 \begin{cases}v_{n'},& |n_i|\le N_i\quad(i=1,2),\\0,&\text{otherwise},\end{cases}
 \qquad \pi^{>N}\bydef I-\pi^{\le N}.
\end{equation}
We write $k'\le N$ when $|k_i|\le N_i$ for $i=1,2$, and $k'>N$ otherwise.
Choose $N$ large enough that
\begin{equation}\label{eq:choice of N}
 \operatorname{supp}\bar\psi_j\subset\{k'\in\J':k'\le N\}
 \qquad j\in\{-1,0,\ldots,N_\psi-2\},
\end{equation}
where the supports are defined as in Lemma~\ref{lem:periodic_hessian}. Using the projection operators, we obtain the following finite-infinite decomposition of $M$
\begin{equation}\label{eq:periodic_spatial_blocks}
 M(t)=\begin{pmatrix}A(t)&C(t)^*\\C(t)&D(t)\end{pmatrix} \quad  \text{ on } \pi^{\leq N} H^2 \oplus \pi^{>N} H^2
\end{equation}
where $D(t)=\nu\operatorname{diag}(|k'|^2)+\pi^{>N}\mathsf B(t)\pi^{>N}$, $C(t)=\pi^{>N}\mathsf B(t)\pi^{\le N}$ and $A(t)=\pi^{\le N}M(t)\pi^{\le N}$. We readily note that by \eqref{eq:choice of N}, $2\operatorname{Re}\sum_j\bar\psi_{j,h'}(t)\bar\psi_{j,k'}(t)^*$ only contributes to $A$, and no other block of $M$.
Simplifying notation, for a given $v\in H^1$, we separate low and high frequencies as follows:
\[
 v=v_{\le N}+v_{>N},\qquad
 v_{\le N}\bydef\pi^{\le N}v,\qquad v_{>N}\bydef\pi^{>N}v.
\]
Using the above, we get
\[
 \langle M(t)v,v\rangle
 =\langle A(t)v_{\le N},v_{\le N}\rangle
 +2\langle C(t)v_{\le N},v_{>N}\rangle
 +\langle D(t)v_{>N},v_{>N}\rangle.
\]
Thus positivity of $A(t)-c\operatorname{diag}(|i'|^2)$ alone does not
suffice, and we need a positive lower bound for
$D(t)-c\operatorname{diag}(|k'|^2)$, which will allow us to absorb the
mixed term into a finite correction to $A(t)$. First, we use Lemma~\ref{lem:periodic_hessian} and directly obtain
\begin{equation}\label{eq:periodic_spatial_tail_diagonal}
 \langle D(t)v_{>N},v_{>N}\rangle
 \ge\sum_{k'>N}d_{k'}|k'|^2|(v_{>N})_{k'}|^2, \quad \text{ where } d_{k'} \bydef \nu-C_H/|k'|^4
\end{equation}
For this choice, $d_{k'}\le\nu$, so the requirement $d_{k'}>c>0$ imposes $0<c<\nu$.  Note that  the argument below also accepts any
other diagonal lower bound $d_{k'}$ satisfying
\eqref{eq:periodic_spatial_tail_diagonal} with $d_{k'}>c$ for $k' > N$.

Now, using \eqref{eq:periodic_spatial_tail_diagonal} and assuming that $d_{k'}>c$ for $k' > N$, completing squares gives
\begin{equation}\label{eq:periodic_spatial_square_completion}
 \begin{aligned}
 \langle(M(t)-c\operatorname{diag}(|k'|^2))v,v\rangle
 &\ge\langle(A(t)-c\operatorname{diag}(|i'|^2))v_{\le N},v_{\le N}\rangle
       -\sum_{k'>N}\frac{|(C(t)v_{\le N})_{k'}|^2}{(d_{k'}-c)|k'|^2}\\
 &\quad+\sum_{k'>N}(d_{k'}-c)|k'|^2
       \left|(v_{>N})_{k'}+\frac{(C(t)v_{\le N})_{k'}}{(d_{k'}-c)|k'|^2}\right|^2.
 \end{aligned}
\end{equation}
The remaining negative term depends only on
$v_{\le N}$. We therefore seek nonnegative numbers $s_{i'}$, $i'\le N$,
satisfying
\begin{equation}\label{eq:periodic_spatial_coupling_loss}
 \sum_{k'>N}\frac{|(C(t)v_{\le N})_{k'}|^2}{(d_{k'}-c)|k'|^2}
       \le\sum_{i'\le N}s_{i'}|i'|^2|(v_{\le N})_{i'}|^2.
\end{equation}
If \eqref{eq:periodic_spatial_coupling_loss} holds, then $M(t)\ge c\operatorname{diag}(|k'|^2)$ follows from the positivity of the finite matrix
$A(t)-\operatorname{diag}_{i'\le N}((c+s_{i'})|i'|^2)$. Consequently, it remains to identify the bounds $s_{i'}$ for all $i' \leq N$.

To obtain \eqref{eq:periodic_spatial_coupling_loss}, we use the explicit
entries of $\mathsf B(t)$ derived in  \eqref{eq:periodic_energy_coordinates}. Symmetrizing
\eqref{eq:weak_fourier_convection} and summing opposite indices gives
\begin{equation}\label{eq:periodic_energy_entries}
 \mathsf B_{h'k'}(t)=
 \frac{(h_1k_2-h_2k_1)(|h'|^{-2}-|k'|^{-2})}{2}
 \bigl(\bar\Gamma_{k'-h'}(t)-\bar\Gamma_{k'+h'}(t)\bigr),
 \qquad \bar\Gamma_0=0.
\end{equation}
 Since $\bar\Gamma$ has finite
spatial support, only finitely many indices $k'>N$ satisfy
$C_{k'i'}(t)\ne0$ for some $i'\le N$ and $t\in\mathcal I$. More precisely, choose $N^+\ge N$ so that
\begin{equation}\label{eq:periodic_spatial_support_cutoff}
 N_i^+\ge N_i+|p_i|
 \quad\text{for }p'\in\operatorname{supp}\bar\Gamma,\quad i=1,2.
\end{equation}
For $k'>N^+$ and $i'\le N$, both coefficients
$\bar\Gamma_{k'-i'}$ and $\bar\Gamma_{k'+i'}$ vanish. Thus
$C_{k'i'}(t)=0$. On the remaining finite set, choose
\begin{equation}\label{eq:periodic_spatial_coupling_entries}
 b_{k'i'}\ge\sup_{t\in\mathcal I}
       \frac{|\mathsf B_{k'i'}(t)|}{|k'||i'|},
 \qquad N<k'\le N^+,\quad i'\le N.
\end{equation}
 Then, using the Cauchy--Schwarz inequality, we obtain
\[
 |(C(t)v_{\le N})_{k'}|^2
 \le |k'|^2\Bigl(\sum_{i'\le N}b_{k'i'}\Bigr)
          \sum_{i'\le N}b_{k'i'}|i'|^2|(v_{\le N})_{i'}|^2.
\]
In particular, summing with weights $((d_{k'}-c)|k'|^2)^{-1}$ proves
\eqref{eq:periodic_spatial_coupling_loss} whenever
\begin{equation}\label{eq:periodic_spatial_schur_loss}
 s_{i'}\ge\sum_{N<k'\le N^+}
       \frac{b_{k'i'}\sum_{j'\le N}b_{k'j'}}{d_{k'}-c}
 \qquad(i'\le N).
\end{equation}
The condition \eqref{eq:periodic_spatial_schur_loss} involves a finite sum, and $s_{i'}$ can be chosen thanks to rigorous numerics. Only the positivity of a finite matrix remains to be verified, and we summarize the result in the following lemma.
\begin{lemma}\label{lem:periodic_spatial_certificate}
Let $0<c<\nu$, suppose that $N$ satisfies \eqref{eq:choice of N}, and let $d_{k'}>c$ for $k' >N$ satisfy
\eqref{eq:periodic_spatial_tail_diagonal} on $\mathcal I$.
Choose $N^+$, $b_{k'i'}$ and $s_{i'}$ satisfying
\eqref{eq:periodic_spatial_support_cutoff},
\eqref{eq:periodic_spatial_coupling_entries} and
\eqref{eq:periodic_spatial_schur_loss}. If
\begin{equation}\label{eq:periodic_spatial_finite_positivity}
 A(t)-\operatorname{diag}_{i'\le N}((c+s_{i'})|i'|^2)\ge0
 \qquad(t\in\mathcal I),
\end{equation}
then \eqref{eq:weak_spatial_certificate} holds on $\mathcal I$ with this $c$.
\end{lemma}
We have reduced \eqref{eq:weak_spatial_certificate} on $\mathcal I$ to the
finite symmetric matrix inequality
\eqref{eq:periodic_spatial_finite_positivity}. This finite inequality can
be checked with Rump's algorithm~\cite{rump2006positive}.
The matrix-product and time-enclosure error bounds are described in
Section~\ref{ssec:implementation}. Applying Lemma~\ref{lem:periodic_spatial_certificate} on a finite cover
of $[0,2\pi]$, with the same $c>0$, proves the estimate over the full period.

The diagonal lower bound $d_{k'}$ need not use $C_H$:
Appendix~\ref{app:spatial_energy_columns} gives another choice by weighted
column sums of $\mathsf B(t)$. A smaller Galerkin truncation of
$\bar\Gamma$ and $\bar\psi_j$ can also be used for the spatial
verification while keeping the full profiles in the residual estimates.
\subsection{Bounds from the approximate profiles}
\label{ssec:periodic_finite_bounds}
Once the stabilized coercivity estimate \eqref{eq:weak_spatial_certificate} is established, Proposition~\ref{prop:periodic_inverse}
requires a bound $C_{\bar J}$ satisfying \eqref{eq:weak_spatial_operator_bound} and the operator norms of $\mathcal R,\mathcal S$. These estimates are obtained directly from the fixed approximate solution $\bar \Gamma$, the approximate Floquet profiles $\bar \psi_j$ and the residuals $r_j$. We start with the constant $C_{\bar J}$, obtained as follows.
\begin{lemma}\label{lem:periodic_operator_certificate}
For every time $t$ and every $v\in H^1$,
\begin{equation}\label{eq:periodic_operator_constant}
 \|\bar J(t)v\|_{-1}
 \le C_{\bar J} \|v\|_1, \qquad \text{ where } C_{\bar J} \bydef \nu +\frac12 \sup_{t \in \mathbb{T}} \sum_{p'\in\J'}
                    |\bar\Gamma_{p'}(t)|.
\end{equation}
\end{lemma}
\begin{proof}
Fix $t\in\T$. Using \eqref{eq:periodic_derivative}, we get
$(\bar J(t)+\nu\Delta)v=B(\bar\Gamma(t),v)+B(v,\bar\Gamma(t))$.
Now, using \eqref{eq:weak_fourier_convection} in both terms and collecting the
coefficients of $v_{k'}$, we obtain, for $h'\in\J'$,
\[
 ((\bar J(t)+\nu\Delta)v)_{h'}
 =\sum_{\substack{p'+k'=h'\\p',k'\in\J'}}
 (p_1k_2-p_2k_1)(|p'|^{-2}-|k'|^{-2})\bar\Gamma_{p'}(t)v_{k'}.
\]
By definition, $h'=p'+k'$ has even $h_1+h_2$, and the determinant $p_1k_2-p_2k_1$ vanishes
when $h'=0$. For $h'\ne0$, using $p'=h'-k'$ and $|p'|^2,|k'|^2\ge2$ gives
\[
 \frac{|p_1k_2-p_2k_1|}{|h'||k'|}\bigl||p'|^{-2}-|k'|^{-2}\bigr|
 \le \frac{|h_1k_2-h_2k_1|}{|h'||k'|}\,\frac12\le\frac12.
\]
Thus, dividing by $|h'|$ and taking the
$\ell^2$ norm over $h'\in\J'$, we obtain by Minkowski's inequality
\[
 \|(\bar J(t)+\nu\Delta)v\|_{-1}
 \le\frac12\sum_{p'\in\J'}|\bar\Gamma_{p'}(t)|
 \bigg(\sum_{\substack{k'\in\J'\\p'+k'\in\J'}} |k'|^2|v_{k'}|^2\bigg)^{1/2}
 \le\frac12\sum_{p'\in\J'}|\bar\Gamma_{p'}(t)|\,\|v\|_1.
\]
Finally, adding $\|-\nu\Delta v\|_{-1}=\nu\|v\|_1$ and taking the
supremum over $t\in\T$ gives \eqref{eq:periodic_operator_constant}.
\end{proof}
We now turn to the operator norms of $\mathcal R$ and $\mathcal S$ in
\eqref{eq:periodic_observation_operators}.
Let us define the bounds $d_j$ by
\begin{equation}\label{eq:periodic_green_gains}
 d_0\bydef\bar\Omega^{-1},\qquad
 d_j\bydef|\operatorname{Re}\bar\lambda_j|^{-1}\quad(j\ne0).
\end{equation}
Then, using the spatial duality pairing, we obtain the following estimates.
\begin{lemma}\label{lem:periodic_observation_estimates}
The operators $\mathcal R$ and $\mathcal S$ given in \eqref{eq:periodic_observation_operators} satisfy
\begin{equation}\label{eq:periodic_profile_operator_bounds}
 \begin{aligned}
 \|\mathcal S\|_{\mathcal Y\to L^2}
 &\le\left(\sup_{t\in\T}\sum_jd_j^2\|\bar\psi_j(t)\|_1^2\right)^{1/2}
 +\frac{\|\mathcal M_{\bar\Lambda}\Psi(\partial_t\bar\Gamma)\|_{L^2}}
             {|\ell(\partial_t\bar\Gamma)|}\|\bar\psi_0\|_{L^2H^1},\\
 \|\mathcal R\|_{L^2H^1\to L^2}
 &\le\left(\sup_{t\in\T}\sum_jd_j^2\|r_j(t)\|_{-1}^2\right)^{1/2}
 +\frac{\|\mathcal M_{\bar\Lambda}\Psi(\partial_t\bar\Gamma)\|_{L^2}}
             {|\ell(\partial_t\bar\Gamma)|}\|r_0\|_{\mathcal Y}.
 \end{aligned}
\end{equation}
\end{lemma}
\begin{proof}
By \eqref{eq:periodic_green}, we have
$|[\mathcal M_{\bar\Lambda}(n_3)]_{jj}|\le d_j$ for every $n_3\in\Z$ and
every $j$. In fact, $|n_3|\ge1$ when $j=0$ and $n_3\ne0$, and
$|\mathrm i\bar\Omega n_3-\bar\lambda_j|\ge|\operatorname{Re}\bar\lambda_j|$
when $j\ne0$. By Parseval's identity and spatial duality,
\[
 \|\mathcal M_{\bar\Lambda}\Psi f\|_{L^2}^2
 \le\sum_jd_j^2\|\langle\bar\psi_j,f\rangle\|_{L^2(\T)}^2
 \le\Bigl(\sup_{t\in\T}\sum_jd_j^2\|\bar\psi_j(t)\|_1^2\Bigr)\|f\|_{\mathcal Y}^2.
\]
The corresponding bound for $\mathcal M_{\bar\Lambda}Rw$ follows with
$r_j$ in $H^{-1}$ and $w$ in $L^2H^1$. The rank-one
terms in \eqref{eq:periodic_observation_operators} have functional norms
$\|\bar\psi_0\|_{L^2H^1}$ and $\|r_0\|_{\mathcal Y}$, respectively.
The triangle inequality gives \eqref{eq:periodic_profile_operator_bounds}.
\end{proof}
The bounds in Lemma~\ref{lem:periodic_observation_estimates} can be
computed using rigorous numerics as they involve fixed polynomial
functions. In particular, the Fourier coefficient formulas for these
bounds are given in Appendix~\ref{app:periodic_observation_estimates}.
\subsection{The Newton correction and the nonlinear validation}
\label{ssec:periodic_validation}
Using the above analysis, we are able to produce an explicit inverse
bound $K$. Going back to Theorem~\ref{thm:newton}, we now focus on the
Newton correction, corresponding to the $Y$ bound. Recall that the
periodic residual $G(\bar\Omega,\bar\Gamma)=(0,\bar f)$ is given in
\eqref{eq:periodic_residual}. The $Y$ bound satisfies
$Y\ge\|DG(\bar\Omega,\bar\Gamma)^{-1}(0,\bar f)\|_{\R\times X}$.
Since $\bar f$ is an explicit polynomial, we can use the analysis of
Proposition~\ref{prop:periodic_inverse} to estimate the correction for this
particular residual. Indeed, we can compute $\ell(\bar f)$ and $\mathcal S\bar f$ before taking norms
(see \eqref{eq:periodic_prescribed_residual_coefficients}). This gives
the following bound for the Newton correction.
\begin{lemma}\label{lem:periodic_specific_forcing}
Under the assumptions of Proposition~\ref{prop:periodic_inverse}, suppose
$q_2<c$ in \eqref{eq:periodic_closing}. For the residual $\bar f$ of
\eqref{eq:periodic_residual} and $L^2=L^2(\T;\C^{N_\psi})$, define
\begin{equation}\label{eq:periodic_residual_observations}
 \begin{aligned}
 q_0[\bar f]&\bydef\|\mathcal S\bar f\|_{L^2}^2,\qquad
    q_1[\bar f]\bydef
    \left\|\bar f-\frac{\ell(\bar f)}{\ell(\partial_t\bar\Gamma)}
    \partial_t\bar\Gamma\right\|_{\mathcal Y}
    +2\|\mathcal R\|_{L^2H^1\to L^2}\|\mathcal S\bar f\|_{L^2},\\
 x_f&\bydef\frac{q_1[\bar f]+\sqrt{q_1[\bar f]^2+4(c-q_2)q_0[\bar f]}}{2(c-q_2)}.
 \end{aligned}
\end{equation}
Then
\begin{equation}\label{eq:periodic_specific_Y_comparison}
 \begin{gathered}
 \|DG(\bar\Omega,\bar\Gamma)^{-1}G(\bar\Omega,\bar\Gamma)\|_{\R\times X}\le Y,\\
 Y\bydef{}
    \frac{|\ell(\bar f)|+\|r_0\|_{\mathcal Y}x_f}{|\ell(\partial_t\bar\Gamma)|}
    +\Bigg\{x_f^2+\frac{\xi^2}{\bar\Omega^2}\Bigg[
    \left\|\bar f-\frac{\ell(\bar f)}{\ell(\partial_t\bar\Gamma)}
    \partial_t\bar\Gamma\right\|_{\mathcal Y}
    +\left(C_{\bar J}+\frac{\|r_0\|_{\mathcal Y}\|\partial_t\bar\Gamma\|_{\mathcal Y}}
    {|\ell(\partial_t\bar\Gamma)|}\right)x_f\Bigg]^2\Bigg\}^{1/2}.
 \end{gathered}
\end{equation}
\end{lemma}
\begin{proof}
Let $(\theta,w)=DG(\bar\Omega,\bar\Gamma)^{-1}(0,\bar f)$ and
$x=\|w\|_{L^2H^1}$. For $f=\bar f$, the energy inequality
\eqref{eq:nse_periodic_energy_forcing} reads
$(c-q_2)x^2\le q_1[\bar f]x+q_0[\bar f]$, which gives $x\le x_f$.
Using the formula for $\theta$ in \eqref{eq:periodic_observation_identity}
and substituting it in \eqref{eq:periodic_time_derivative_bound} gives
\eqref{eq:periodic_specific_Y_comparison}.
\end{proof}
Finally, it remains to estimate the $Z_2$ bound of
Theorem~\ref{thm:newton}. Using \eqref{eq:periodic_quadratic},
Lemma~\ref{lem:weak_trace_bilinear} and
$\|\partial_tv\|_{\mathcal Y}\le\xi^{-1}\|v\|_X$, we get
\[
 \big\|\big(DG(\bar\Omega+\theta,\bar\Gamma+w)-DG(\bar\Omega,\bar\Gamma)\big)(\eta,v)\big\|_{\R\times\mathcal Y}
 =\|\eta\partial_tw+\theta\partial_tv+B(v,w)+B(w,v)\|_{\mathcal Y}
 \le\max\{2C_B,\xi^{-1}\}\,r
\]
for $|\theta|+\|w\|_X\le r$ and $|\eta|+\|v\|_X\le1$. Thus we may take
\begin{equation}\label{def: Z2 bound periodic}
 Z_2\bydef K\max\{2C_B,\xi^{-1}\}
\end{equation}
in \eqref{eq:newton_bounds}.
Using the above, we are now in a position to apply Theorem~\ref{thm:newton}.
The computation of the bounds is discussed in Section~\ref{ssec:nse_proof}.
The computer-assisted estimates are implemented in
\texttt{proof/proof\_periodic.jl}.
\begin{proposition}\label{prop:periodic_validation}\label{thm:periodic_validation}
Let $\nu=0.038$, $\xi\bydef9/500$ and
$e_\Gamma\bydef1.213\times10^{-24}$. For the candidate
$(\bar\Omega,\bar\Gamma)$ described in Section~\ref{ssec:nse_proof}
and stored in \texttt{data/periodic\_orbit.jld2},
there exists $(\tilde\Omega,\tilde\Gamma)\in(0,\infty)\times X$ such that
$G(\tilde\Omega,\tilde\Gamma)=0$ and
\begin{equation}\label{eq:periodic_enclosure}
 |\tilde\Omega-\bar\Omega|+\|\tilde\Gamma-\bar\Gamma\|_X<e_\Gamma,
 \qquad \ell(\tilde\Gamma-\bar\Gamma)=0.
\end{equation}
This zero is unique in the closed radius-$e_\Gamma$ ball about
$(\bar\Omega,\bar\Gamma)$.
The function $\gamma(t)\bydef\tilde\Gamma(\tilde\Omega t)$ is a smooth,
nonstationary periodic solution of \eqref{eq:kolmogorov_vorticity}, with
period $T=2\pi/\tilde\Omega$.
Moreover, $DG(\tilde\Omega,\tilde\Gamma)$ is an isomorphism and, with
$Z_2$ as in \eqref{def: Z2 bound periodic},
\begin{equation}\label{eq:periodic_exact_inverse}
 \|DG(\tilde\Omega,\tilde\Gamma)^{-1}(0,f)\|_{\R\times X}
           \le\tilde K\|f\|_{\mathcal Y},\qquad
 \tilde K\bydef\frac{K}{1-Z_2e_\Gamma}.
\end{equation}
\end{proposition}
\begin{proof}
Since every zero satisfies the phase condition, we apply
Theorem~\ref{thm:newton} to $x\mapsto G((\bar\Omega,\bar\Gamma)+x)$ with
\[
 E_1\bydef\R\times\{w\in X:\ell(w)=0\},\qquad E_2\bydef\{0\}\times\mathcal Y.
\]
Proposition~\ref{prop:periodic_inverse} gives the inverse bound $K$ on
these spaces. The validated bounds in Section~\ref{ssec:nse_proof}
verify \eqref{eq:radii_conditions} with $r=e_\Gamma$, $Y$ from
Lemma~\ref{lem:periodic_specific_forcing} and $Z_2$ from
\eqref{def: Z2 bound periodic}. They also give $e_\Gamma<\bar\Omega$, so
$\tilde\Omega>0$.

Moreover, the derivative difference has zero first component, so the
$Z_2$ estimate gives
\[
 \big\|I-DG(\bar\Omega,\bar\Gamma)^{-1}DG(\tilde\Omega,\tilde\Gamma)\big\|_{\R\times X\to\R\times X}
 \le Z_2e_\Gamma<1.
\]
A Neumann series argument then gives the invertibility of
$DG(\tilde\Omega,\tilde\Gamma)$ and the bound \eqref{eq:periodic_exact_inverse}.
In particular, if $\tilde\Gamma$ were stationary, \eqref{eq:periodic_derivative}
would give $DG(\tilde\Omega,\tilde\Gamma)(1,0)=0$, contrary to invertibility.
Now, Lemma~\ref{lem:weak_trace_bilinear} implies that $\tilde\Gamma\in C(\T;H^0)$.
Parabolic regularity gives smoothness for positive times
(see \cite[Chapter~III]{temam1977} and \cite{constantinfoias1988} for
instance), hence for all times by periodicity.
\end{proof}
In the rest of the paper, we will use the true solution $(\tilde \Omega, \tilde \Gamma)$ for our analysis. In particular, estimates will be computed thanks to the approximation $(\bar \Omega, \bar \Gamma)$ with an additional error bound depending on $e_{\Gamma}$. In the next proposition, we already provide some of the estimates which will be required in subsequent analysis.
\begin{proposition}\label{prop:periodic_propagation}
Using the notation of Proposition~\ref{prop:periodic_validation}, denote
by $\tilde J$ the Jacobian at $\tilde\Gamma$ as in \eqref{eq:periodic_derivative}.
Let $c$ satisfy \eqref{eq:weak_spatial_certificate} and recall $C_{\bar J}$ from
\eqref{eq:periodic_operator_constant}. Then
\begin{equation}\label{eq:periodic_trace_enclosure}
 \sup_{t\in\T}\|\tilde\Gamma(t)-\bar\Gamma(t)\|_0
      \le C_te_\Gamma,\qquad
 \|\partial_t(\tilde\Gamma-\bar\Gamma)\|_{\mathcal Y}
      \le\xi^{-1}e_\Gamma.
\end{equation}
Moreover, for every time $t$ and every $v\in H^1$,
\begin{equation}\label{eq:periodic_shifted_constants}
 \begin{gathered}
 \|\tilde J(t)v\|_{-1}\le C_{\tilde J}\|v\|_1,\quad
 C_{\tilde J}\bydef C_{\bar J}+(1+\sqrt2)C_Be_\Gamma,\quad
 \|(\tilde J(t)+\nu\Delta)v\|_{-1}\le (C_{\tilde J}-\nu)\|v\|_1,\\
 \nu\|v\|_1^2+\langle B(v,\tilde\Gamma(t)),v\rangle+|\Psi(t)v|^2
 \ge(c-C_Be_\Gamma)\|v\|_1^2,
 \end{gathered}
\end{equation}
and, for every $V\in X$,
\begin{equation}\label{eq:periodic_later_residual}
 \|(\tilde\Omega-\bar\Omega)\partial_tV+(\tilde J-\bar J)V\|_{\mathcal Y}
 \le e_\Gamma\max\bigl\{\|\partial_t V\|_{\mathcal Y},2C_B\|V\|_X\bigr\}.
\end{equation}
\end{proposition}
\begin{proof}
The pointwise bound and the derivative estimate follow from
Lemma~\ref{lem:weak_trace_bilinear}. Let $h(t)\bydef\tilde\Gamma(t)-\bar\Gamma(t)$, so that
$\|h(t)\|_0\le C_te_\Gamma$ and
$(\tilde J(t)-\bar J(t))v=B(h(t),v)+B(v,h(t))$. Lemma~\ref{lem:weak_low_regular_transport}
gives $\|(\tilde J(t)-\bar J(t))v\|_{-1}\le(1+\sqrt2)C_*\|h(t)\|_0\|v\|_1$.
Combining this with Lemma~\ref{lem:periodic_operator_certificate} gives
the first bound in \eqref{eq:periodic_shifted_constants}, since $C_*C_t=C_B$.
The estimate for $(\bar J(t)+\nu\Delta)v$ in its proof gives the second. Similarly, $\langle B(h(t),v),v\rangle=0$ and
$|\langle B(v,h(t)),v\rangle|\le C_*\|h(t)\|_0\|v\|_1^2$, which proves the
coercivity estimate. Finally,
$(\tilde J-\bar J)V=B(h,V)+B(V,h)$ and the bilinear estimate of
Lemma~\ref{lem:weak_trace_bilinear} give
\[
 \|(\tilde\Omega-\bar\Omega)\partial_tV+(\tilde J-\bar J)V\|_{\mathcal Y}
 \le|\tilde\Omega-\bar\Omega|\|\partial_tV\|_{\mathcal Y}
 +2C_B\|h\|_X\|V\|_X,
\]
which proves \eqref{eq:periodic_later_residual} by \eqref{eq:periodic_enclosure}.
\end{proof}
Using the certification of the periodic profile and the above estimates, we are in a position to pursue a posteriori analysis. Specifically, we demonstrate how the obtained estimates can be used to prove constructively the existence of the unstable Floquet bundle.
\subsection{The unstable Floquet bundle}
\label{ssec:nse_bundle}

\subsubsection{The zero finding problem}
Using the exact periodic data $(\tilde\Omega,\tilde\Gamma)$ established in
Proposition~\ref{prop:periodic_validation}, we recall the Jacobian $\tilde J(t)v
=-\nu\Delta v+B(\tilde\Gamma(t),v)+B(v,\tilde\Gamma(t))$ for $v\in H^1$.
We look for a solution of the variational equation of the form
$e^{\lambda_{-1}t}V(\tilde\Omega t)$ which grows along the orbit when
$\lambda_{-1}>0$. Substituting this expression in the variational
equation shows that its nonzero real periodic profile $V\in X$ must satisfy
\begin{equation}\label{eq:nse_floquet}
 \tilde\Omega\partial_tV+\tilde JV+\lambda_{-1}V=0.
\end{equation}
The equation is homogeneous in $V$. Given the approximate adjoint
eigenpair $(\bar\lambda_{-1},\bar\psi_{-1})$ of Section~\ref{ssec:weak_inverse},
with $\bar\lambda_{-1}>0$ and $\bar\psi_{-1}$ real, and a real trigonometric
polynomial $\bar V$, we require $V$ to have the same nonzero average
pairing with $\bar\psi_{-1}$ as $\bar V$. This fixes the scale of $V$
and excludes the zero profile. We therefore seek a zero of $G_{-1}\colon\R\times X\to\R\times\mathcal Y$,
defined by
\begin{equation}\label{eq:nse_bundle_map}
 G_{-1}(\lambda_{-1},V)\bydef
 \begin{pmatrix}
  \langle\langle\bar\psi_{-1},V-\bar V\rangle\rangle_t\\
  \tilde\Omega\partial_tV+\tilde JV+\lambda_{-1}V
 \end{pmatrix},
 \qquad \langle\langle\bar\psi_{-1},\bar V\rangle\rangle_t\ne0.
\end{equation}
We write
\[
 \ell_{-1}\colon\mathcal Y\to\R,\qquad
 v\mapsto\langle\langle\bar\psi_{-1},v\rangle\rangle_t,
 \qquad \|\ell_{-1}\|_{\mathcal Y\to\R}=\|\bar\psi_{-1}\|_{L^2H^1}.
\]
\subsubsection{The inverse estimate}
As for the periodic orbit, we wish to apply Theorem~\ref{thm:newton} to
establish the existence of a zero of $G_{-1}$ near $(\bar\lambda_{-1},\bar V)$.
The main difficulty still lies in computing the inverse bound $K_V$.
We will reuse the estimates established in Section~\ref{ssec:weak_inverse}.

The analysis of Section~\ref{ssec:weak_inverse} is based on the
approximate data $(\bar\Omega,\bar\Gamma)$, while $DG_{-1}$ depends
on the true solution. To use the bounds at $(\bar\Omega,\bar\Gamma)$,
we introduce $D\bar G_{-1}\colon\R\times X\to\R\times\mathcal Y$ by
\begin{equation}\label{eq:nse_bundle_approximate_operator}
 D\bar G_{-1}(\theta,w)\bydef
 \begin{pmatrix}
 \langle\langle\bar\psi_{-1},w\rangle\rangle_t\\
 (\bar\Omega\partial_t+\bar J+\bar\lambda_{-1})w+\theta\bar V
 \end{pmatrix}.
\end{equation}
By differentiating \eqref{eq:nse_bundle_map}, the two operators have the
same first component and the same term $\theta\bar V$.
Using \eqref{eq:periodic_later_residual} and
$\|\partial_tw\|_{\mathcal Y}\le\xi^{-1}\|w\|_X$, we obtain
\begin{equation}\label{eq:nse_periodic_operator_error}
 \|DG_{-1}(\bar\lambda_{-1},\bar V)-D\bar G_{-1}\|_{\R\times X\to\R\times\mathcal Y}
 =\|(\tilde\Omega-\bar\Omega)\partial_t+(\tilde J-\bar J)\|_{X\to\mathcal Y}
 \le\delta_\Gamma,\qquad
 \delta_\Gamma\bydef e_\Gamma\max\{\xi^{-1},2C_B\}.
\end{equation}
Consequently, we can estimate the inverse of $D\bar G_{-1}$ directly
and obtain $K_V$ using a Neumann series argument.

Now, we use the adjoint profiles $\bar\psi_j$ and their defects $r_j$ from
\eqref{eq:periodic_observations}. For $D\bar G_{-1}(\theta,w)=(0,f)$,
differentiation of the pairings as in \eqref{eq:nse_periodic_observation_equation}
now gives
\begin{equation}\label{eq:nse_bundle_observations}
 (\bar\Omega\partial_t+\bar\lambda_{-1}-\bar\lambda_j)
       \langle\bar\psi_j,w\rangle
   =\langle\bar\psi_j,f-\theta\bar V\rangle+\langle r_j,w\rangle.
\end{equation}
In comparison to $j=0$ in \eqref{eq:nse_periodic_observation_equation}, 
the resonant index in \eqref{eq:nse_bundle_observations} is $j=-1$.
Consequently, we average \eqref{eq:nse_bundle_observations}
for $j=-1$ and determine $\theta$, while the first component of
\eqref{eq:nse_bundle_approximate_operator} fixes the mean of
$\langle\bar\psi_{-1},w\rangle$:
\begin{equation}\label{eq:nse_bundle_scalar}
 \theta=\frac{\ell_{-1}(f)+\langle\langle r_{-1},w\rangle\rangle_t}
                   {\ell_{-1}(\bar V)},\qquad \ell_{-1}(w)=0.
\end{equation}
For $(n_3,j)\ne(0,-1)$, we again determine the Fourier coefficients of
$\Psi w$ by inverting $\bar\Omega\partial_t+\bar\lambda_{-1}-\bar\lambda_j$. With components ordered
as $(0,-1,1,\ldots,N_\psi-2)$, we define the Fourier multiplier
$\mathcal M_{\bar\Lambda-\bar\lambda_{-1}I}\colon L^2(\T;\C^{N_\psi})\to H^1(\T;\C^{N_\psi})$ by
\begin{equation}\label{eq:nse_bundle_green}
 [\mathcal M_{\bar\Lambda-\bar\lambda_{-1}I}z]_{n_3,j}\bydef
 \begin{cases}
 0,&(n_3,j)=(0,-1),\\
 \displaystyle\frac{z_{n_3,j}}{\mathrm i\bar\Omega n_3+\bar\lambda_{-1}-\bar\lambda_j},
                                      &\text{otherwise}.
 \end{cases}
\end{equation}
All nonresonant divisors are nonzero, and the corresponding bounds are then given by
\begin{equation}\label{eq:nse_bundle_gains}
 d_0^{(-1)}\bydef\bar\lambda_{-1}^{-1},\qquad
 d_{-1}^{(-1)}\bydef\bar\Omega^{-1},\qquad
 d_j^{(-1)}\bydef(\bar\lambda_{-1}+|\operatorname{Re}\bar\lambda_j|)^{-1}
 \quad(j\ge1).
\end{equation}
Substituting \eqref{eq:nse_bundle_scalar} in \eqref{eq:nse_bundle_observations}
now gives $\Psi w=\mathcal R_{-1}w+\mathcal S_{-1}f$, where
$\mathcal R_{-1}\colon L^2H^1\to H^1(\T;\C^{N_\psi})$ and
$\mathcal S_{-1}\colon\mathcal Y\to H^1(\T;\C^{N_\psi})$ are given by
\begin{equation}\label{eq:nse_bundle_operators}
 \mathcal R_{-1}w\bydef\mathcal M_{\bar\Lambda-\bar\lambda_{-1}I}\!
    \left(Rw-\frac{\langle\langle r_{-1},w\rangle\rangle_t}{\ell_{-1}(\bar V)}
    \Psi\bar V\right),\qquad
    \mathcal S_{-1}f\bydef\mathcal M_{\bar\Lambda-\bar\lambda_{-1}I}\!
    \left(\Psi f-\frac{\ell_{-1}(f)}{\ell_{-1}(\bar V)}\Psi\bar V\right).
\end{equation}
Each row of the Fourier multiplier satisfies the
$L^2(\T;\C)$ bound $d_j^{(-1)}$ in \eqref{eq:nse_bundle_gains}.
Spatial duality therefore gives, as in Lemma~\ref{lem:periodic_observation_estimates},
\[
 \begin{aligned}
 \|\mathcal S_{-1}\|_{\mathcal Y\to L^2}
 &\le\left(\sup_{t\in\T}\sum_j(d_j^{(-1)})^2\|\bar\psi_j(t)\|_1^2\right)^{1/2}
 +\frac{\|\mathcal M_{\bar\Lambda-\bar\lambda_{-1}I}\Psi\bar V\|_{L^2}}
       {|\ell_{-1}(\bar V)|}\|\bar\psi_{-1}\|_{L^2H^1},\\
 \|\mathcal R_{-1}\|_{L^2H^1\to L^2}
 &\le\left(\sup_{t\in\T}\sum_j(d_j^{(-1)})^2\|r_j(t)\|_{-1}^2\right)^{1/2}
 +\frac{\|\mathcal M_{\bar\Lambda-\bar\lambda_{-1}I}\Psi\bar V\|_{L^2}}
       {|\ell_{-1}(\bar V)|}\|r_{-1}\|_{\mathcal Y}.
 \end{aligned}
\]
Turning now to the coercivity estimate, note that
the shift $\bar\lambda_{-1}I$ in $D\bar G_{-1}$ adds
$\bar\lambda_{-1}\|v\|_0^2$ to \eqref{eq:weak_spatial_certificate}. Thus,
for $t\in\T$ and $v\in H^1$, \eqref{eq:nse_energy_form} gives the bundle
coercivity estimate
\begin{equation}\label{eq:nse_bundle_coercivity}
 \langle(\bar J(t)+\bar\lambda_{-1}I)v,v\rangle+|\Psi(t)v|^2
 \ge c\|v\|_1^2+\bar\lambda_{-1}\|v\|_0^2.
\end{equation}
Since $\bar\lambda_{-1}>0$, we can use the same $c$ as for the periodic
orbit, and no extra coercivity estimate has to be verified.
Finally, using
$\Psi w=\mathcal R_{-1}w+\mathcal S_{-1}f$ and following the proof of Proposition~\ref{prop:periodic_inverse} gives
\begin{equation}\label{eq:nse_bundle_closing}
 \begin{gathered}
 (c-q_2)x^2\le q_1\|f\|_{\mathcal Y}x+q_0\|f\|_{\mathcal Y}^2,
 \qquad x=\|w\|_{L^2H^1},\quad \text{where } q_0\bydef\|\mathcal S_{-1}\|_{\mathcal Y\to L^2}^2,\\
 q_1\bydef\frac{\|\bar\psi_{-1}\|_{L^2H^1}\|\bar V\|_{\mathcal Y}}
                       {|\ell_{-1}(\bar V)|}
       +2\|\mathcal R_{-1}\|_{L^2H^1\to L^2}\|\mathcal S_{-1}\|_{\mathcal Y\to L^2},\quad
 q_2\bydef\|\mathcal R_{-1}\|_{L^2H^1\to L^2}^2
            +\frac{\|r_{-1}\|_{\mathcal Y}\|\bar V\|_{\mathcal Y}}{|\ell_{-1}(\bar V)|}.
 \end{gathered}
\end{equation}
We can sharpen \eqref{eq:periodic_time_derivative_bound} by keeping the diffusion term on the left-hand side. Indeed, we have $\bar \Omega|n_3|\le|\mathrm i\bar \Omega n_3+\nu|n'|^2+ \bar \lambda_{-1}|$ for $n_3 \in \mathbb Z$.
Hence, for $w\in X$,
\begin{equation}\label{eq:periodic_shifted_time_derivative}
 \bar \Omega\|\partial_tw\|_{\mathcal Y}\le\|(\bar \Omega\partial_t-\nu\Delta+\bar \lambda_{-1})w\|_{\mathcal Y}.
\end{equation}
Then, combining the above with the proof of Lemma~\ref{lem:periodic_operator_certificate}
gives
\begin{equation}\label{eq:nse_bundle_time_derivative}
 (\bar\Omega\partial_t-\nu\Delta+\bar\lambda_{-1})w
    =f-\theta\bar V-(\bar J+\nu\Delta)w,\qquad
    \bar\Omega\|\partial_tw\|_{\mathcal Y}
    \le\|f-\theta\bar V\|_{\mathcal Y}+(C_{\bar J}-\nu)x .
\end{equation}
We summarize our findings in the next proposition for convenience. The proof follows the steps of Proposition \ref{prop:periodic_inverse} and the Neumann series argument arising from \eqref{eq:nse_periodic_operator_error}.
\begin{proposition}\label{prop:nse_bundle_inverse}
Suppose $q_2<c$ in \eqref{eq:nse_bundle_closing} and recall $\delta_\Gamma$ from \eqref{eq:nse_periodic_operator_error}. Moreover, define
\begin{equation}\label{eq:nse_bundle_inverse_constants}
 \begin{aligned}
 \bar K_{L^2H^1}&\bydef\frac{q_1+\sqrt{q_1^2+4(c-q_2)q_0}}{2(c-q_2)},\qquad
 \bar K_\lambda\bydef
 \frac{\|\bar\psi_{-1}\|_{L^2H^1}+\|r_{-1}\|_{\mathcal Y}\bar K_{L^2H^1}}
      {|\ell_{-1}(\bar V)|},\\
 \bar K_V&\bydef\bar K_\lambda+
 \left[\bar K_{L^2H^1}^2+\frac{\xi^2}{\bar\Omega^2}
       \bigl(1+(C_{\bar J}-\nu)\bar K_{L^2H^1}
                      +\|\bar V\|_{\mathcal Y}\bar K_\lambda\bigr)^2\right]^{1/2}.
 \end{aligned}
\end{equation}
Then $D\bar G_{-1}$ is an isomorphism with
$\|(D\bar G_{-1})^{-1}(0,f)\|_{\R\times X}\le\bar K_V\|f\|_{\mathcal Y}$.
If $\delta_\Gamma\bar K_V<1$, then $DG_{-1}(\bar\lambda_{-1},\bar V)$ is
also an isomorphism. Furthermore, with
\[
 (K_{L^2H^1},K_\lambda,K_V)\bydef
 \frac{1}{1-\delta_\Gamma\bar K_V}
 (\bar K_{L^2H^1},\bar K_\lambda,\bar K_V),
\]
the solution of $DG_{-1}(\bar\lambda_{-1},\bar V)(\theta,w)=(0,f)$ satisfies
\[
 \|w\|_{L^2H^1}\le K_{L^2H^1}\|f\|_{\mathcal Y},\qquad
 |\theta|\le K_\lambda\|f\|_{\mathcal Y},\qquad
 |\theta|+\|w\|_X\le K_V\|f\|_{\mathcal Y}.
\]
\end{proposition}
\subsubsection{The Newton correction and validation}
Now that we have settled the bound $K$ for Theorem~\ref{thm:newton}, we
use sharper estimates for the computation of the $Y$ bound, as for the
periodic orbit.
In particular, the residual satisfies
\[
 \bar f\bydef\bar\Omega\partial_t\bar V+\bar J\bar V+\bar\lambda_{-1}\bar V,\qquad
    G_{-1}(\bar\lambda_{-1},\bar V)
    =(0,\bar f+(\tilde\Omega-\bar\Omega)\partial_t\bar V+(\tilde J-\bar J)\bar V).
\]
We first estimate the terms arising from the use of the exact profile.
Using \eqref{eq:periodic_later_residual}, we obtain
\[
 \|(\tilde\Omega-\bar\Omega)\partial_t\bar V+(\tilde J-\bar J)\bar V\|_{\mathcal Y}
 \le\varepsilon_{-1}\bydef e_\Gamma
       \max\{\|\partial_t\bar V\|_{\mathcal Y},2C_B\|\bar V\|_X\}.
\]
Note that a more explicit estimate is derived in
\eqref{eq:nse_known_profile_perturbation}.
For the known polynomial $\bar f$, the argument in the proof of
Lemma~\ref{lem:periodic_specific_forcing} keeps
$\|\mathcal S_{-1}\bar f\|_{L^2}$ and the norm of the projected
polynomial in \eqref{eq:nse_bundle_operators}. With $q_2$ from
\eqref{eq:nse_bundle_closing}, this gives
\[
 \begin{aligned}
 q_0[\bar f]&\bydef\|\mathcal S_{-1}\bar f\|_{L^2}^2,\qquad
    q_1[\bar f]\bydef\left\|\bar f-\frac{\ell_{-1}(\bar f)}
    {\ell_{-1}(\bar V)}\bar V\right\|_{\mathcal Y}
    +2\|\mathcal R_{-1}\|_{L^2H^1\to L^2}\|\mathcal S_{-1}\bar f\|_{L^2},\\
 x_V&\bydef\frac{q_1[\bar f]+\sqrt{q_1[\bar f]^2+4(c-q_2)q_0[\bar f]}}{2(c-q_2)}.
 \end{aligned}
\]
For $(\theta,w)=(D\bar G_{-1})^{-1}(0,\bar f)$ we obtain
$\|w\|_{L^2H^1}\le x_V$. Keeping the term
$\|\bar f-\theta\bar V\|_{\mathcal Y}$ in \eqref{eq:nse_bundle_time_derivative}
and using the scalar identity \eqref{eq:nse_bundle_scalar} now gives
$\|(D\bar G_{-1})^{-1}(0,\bar f)\|_{\R\times X}\le\bar Y$, where
\[
 \bar Y\bydef{}\frac{|\ell_{-1}(\bar f)|+\|r_{-1}\|_{\mathcal Y}x_V}
    {|\ell_{-1}(\bar V)|}
    +\Bigg\{x_V^2+\frac{\xi^2}{\bar\Omega^2}\Bigg[
    \left\|\bar f-\frac{\ell_{-1}(\bar f)}{\ell_{-1}(\bar V)}\bar V\right\|_{\mathcal Y}
    +\left(C_{\bar J}-\nu+\frac{\|r_{-1}\|_{\mathcal Y}\|\bar V\|_{\mathcal Y}}
    {|\ell_{-1}(\bar V)|}\right)x_V\Bigg]^2\Bigg\}^{1/2}.
\]
The Neumann series for
the inverse transfer in Proposition~\ref{prop:nse_bundle_inverse}
therefore gives
\begin{equation}\label{eq:nse_bundle_Y}
 \|DG_{-1}(\bar\lambda_{-1},\bar V)^{-1}G_{-1}(\bar\lambda_{-1},\bar V)\|_{\R\times X}
 \le Y\bydef\frac{\bar Y+\bar K_V\varepsilon_{-1}}
                         {1-\delta_\Gamma\bar K_V}.
\end{equation}
Finally, concerning the $Z_2$ bound of Theorem~\ref{thm:newton}, we notice that the only quadratic term in \eqref{eq:nse_bundle_map} comes from
$(\bar\lambda_{-1}+\theta)(\bar V+w)$ and is $(0,\theta w)$. Since
$\|w\|_{\mathcal Y}\le\frac12\|w\|_X$, we have
\[
 \|\theta'w+\theta w'\|_{\mathcal Y}
 \le\tfrac12\bigl(|\theta'|\|w\|_X+|\theta|\|w'\|_X\bigr),
\]
and we may choose $Z_2=K_V/2$, where $K_V$ is given in
Proposition~\ref{prop:nse_bundle_inverse}.
\begin{proposition}\label{prop:nse_bundle_validation}
Let $e_V\bydef3.6\times10^{-19}$. For the candidate
$(\bar\lambda_{-1},\bar V)$ constructed in Section~\ref{ssec:nse_proof},
there exists $(\tilde\lambda_{-1},\tilde V)\in(0,\infty)\times(X\setminus\{0\})$
such that $G_{-1}(\tilde\lambda_{-1},\tilde V)=0$ and
\[
 |\tilde\lambda_{-1}-\bar\lambda_{-1}|
       +\|\tilde V-\bar V\|_X<e_V.
\]
This pair is unique in the closed radius-$e_V$ ball about
$(\bar\lambda_{-1},\bar V)$ and satisfies
$\langle\langle\bar\psi_{-1},\tilde V\rangle\rangle_t=\langle\langle\bar\psi_{-1},\bar V\rangle\rangle_t\ne0$.
The function $e^{\tilde\lambda_{-1}t}\tilde V(\tilde\Omega t)$
solves the variational equation along $\gamma$, and $\tilde V$ is smooth.
Moreover, $DG_{-1}(\tilde\lambda_{-1},\tilde V)$ is an isomorphism and
\begin{equation}\label{eq:nse_bundle_exact_inverse}
 \|DG_{-1}(\tilde\lambda_{-1},\tilde V)^{-1}(0,f)\|_{\R\times X}
 \le\tilde K_V\|f\|_{\mathcal Y},\qquad
 \tilde K_V\bydef\frac{K_V}{1-Z_2e_V}.
\end{equation}
\end{proposition}
\begin{proof}
Apply Theorem~\ref{thm:newton} to
$x\mapsto G_{-1}((\bar\lambda_{-1},\bar V)+x)$ with
\[
 E_1\bydef\R\times\{w\in X:\ell_{-1}(w)=0\},
 \qquad E_2\bydef\{0\}\times\mathcal Y.
\]
The rest of the proof follows as in Proposition~\ref{prop:periodic_validation}.
In particular, the numerical bounds given in Section~\ref{ssec:nse_proof}
verify \eqref{eq:radii_conditions} at $r=e_V$ and give $\bar\lambda_{-1}>e_V$.
The normalization gives $\tilde V\ne0$, and parabolic regularity for the
linear equation \eqref{eq:nse_floquet} gives smoothness by periodicity.
\end{proof}
\subsection{The Floquet spectrum}
\label{ssec:nse_floquet_count}
In order to obtain a robust homoclinic tangle, we prove that the
periodic orbit is hyperbolic modulo time translation. The validated
Floquet eigenpair in Proposition~\ref{prop:nse_bundle_validation}
already gives one unstable direction, in addition to the neutral
direction due to time translation. It remains to show that the
corresponding multipliers are algebraically simple and that every other
multiplier has modulus less than $e^{-\alpha T}$ for some $\alpha>0$,
where $T=2\pi/\tilde\Omega$. In particular, $\alpha$ gives a lower bound
for the exponential decay rate in the stable directions along $\gamma$,
and will therefore be used again in the analysis of the connecting orbit.

Whereas controlling the spectrum of linearized PDE operators is
usually out of reach with traditional methods, computer-assisted proofs
can provide a strategy to tackle this hurdle. Indeed, constructive
existence proofs, as in Proposition~\ref{prop:periodic_validation}, provide
a sharp control of the linearized operator.
For elliptic operators, Plum~\cite{plum1990homotopy,plum1991bounds}
developed a homotopy approach to control the spectrum. Other approaches, as in  \cite{nakao1999eigenvalues,toyonaga2002multiple}, provide direct enclosures of eigenpairs for elliptic operators. We also refer to \cite{watanabe2014exclosures} for a method allowing us to exclude eigenvalues from regions of the complex plane.
For applications to hydrodynamic stability, see also~\cite{lahmannplum2004blasius,cai2025stability}. Finally, a generalization of the Gershgorin circle theorem can be combined with a pseudo-diagonalization to accurately enclose eigenvalues in so-called Gershgorin disks~\cite{payan2026turing,cadiot2025stability,vanderaalstcadiot2026bridge,bredencadiotzurek2026}.

In this section, we demonstrate that the stabilized coercivity method, once applied to the existence problem (cf. Proposition~\ref{prop:periodic_validation}),
can also provide a posteriori control on the spectrum. In particular,
we reuse \eqref{eq:periodic_shifted_constants} along $\gamma$ and estimate
the adjoint defects to count the number of Floquet multipliers of modulus at least
$e^{-\alpha T}$, with their algebraic multiplicities. If we can prove that this amounts to two, we obtain the desired result.
\subsubsection{Floquet theory for parabolic PDEs}
Before providing our approach, we recall some definitions and results for Floquet analysis in PDEs.
For more details, we refer to~\cite{henry1981}
and~\cite{kuchment1993floquet}.
Throughout Section~\ref{ssec:nse_floquet_count}, for $r\in\R$, we use
$H^r$ for the complexification of the space defined in
\eqref{eq:intro_sobolev}. For $s\in\R$ and $v\in H^0$, consider the
variational equation along $\gamma$ in physical time,
\begin{equation}\label{eq:nse_variational}
 \partial_t z(t)+\tilde J(\tilde\Omega t)z(t)=0,\qquad z(s)=v.
\end{equation}
For every $t>s$ this equation has a unique solution in
$C([s,t];H^0)\cap L^2(s,t;H^1)$ with
$\partial_tz\in L^2(s,t;H^{-1})$
(see \cite[Chapter~III]{temam1977}). We define the evolution operator
and the monodromy operator by
\[
 U(t,s)\colon H^0\to H^0,\qquad v\mapsto z(t)\quad(t\ge s),
 \qquad \Pi\bydef U(T,0).
\]
By parabolic smoothing, $U(T,0)$ is bounded from $H^0$ to $H^1$.
The embedding $H^1\hookrightarrow H^0$ being compact, the monodromy operator $\Pi$ is
compact on $H^0$. We call its nonzero eigenvalues the Floquet multipliers.
For a multiplier $\zeta$, the corresponding Floquet exponents are the
solutions of $e^{\lambda T}=\zeta$, which differ by integer multiples of
$\mathrm i\tilde\Omega$.

Differentiating \eqref{eq:kolmogorov_vorticity} along $\gamma$ and using
\eqref{eq:nse_floquet} for the validated bundle (cf.\ Proposition~\ref{prop:nse_bundle_validation})
gives, by evaluation at $t=T$,
\[
 \Pi\dot\gamma(0)=\dot\gamma(0),\qquad
 \Pi\tilde V(0)=e^{\tilde\lambda_{-1}T}\tilde V(0).
\]
To count the multipliers with $|\zeta|\ge e^{-\alpha T}$ for a given
$\alpha>0$, we multiply the solution $z$ of \eqref{eq:nse_variational} by
$e^{\alpha(t-s)}$. This results in a shift and the associated evolution operator satisfies
\begin{equation}\label{eq:nse_count_shifted_equation}
 \begin{gathered}
 U_\alpha(t,s)\colon H^0\to H^0,\qquad v\mapsto e^{\alpha(t-s)}U(t,s)v,\qquad
 \Pi_\alpha\bydef U_\alpha(T,0)=e^{\alpha T}\Pi,\\
 z(t)=U_\alpha(t,s)v,\qquad
 \partial_tz+(\tilde J(\tilde\Omega t)-\alpha I)z=0,\qquad z(s)=v .
 \end{gathered}
\end{equation}
Writing $\sigma(\Pi_\alpha)$ for the spectrum of $\Pi_\alpha$, we define
the sum of its generalized eigenspaces for multipliers of modulus at least one by
\[
 \Sigma_\alpha\bydef\bigoplus_{\substack{\eta\in\sigma(\Pi_\alpha)\\ |\eta|\ge1}}
              \left(\bigcup_{m\ge1}\ker\big((\Pi_\alpha-\eta I)^m\big)\right) .
\]
The compactness of $\Pi_\alpha$ implies that $\Sigma_\alpha$ is finite-dimensional.
It contains the eigenvectors $\dot\gamma(0)$ and $\tilde V(0)$ for
the distinct multipliers $e^{\alpha T}$ and $e^{(\alpha+\tilde\lambda_{-1})T}$.
Since $\Pi_\alpha-e^{\alpha T}\zeta I=e^{\alpha T}(\Pi-\zeta I)$, the
shift preserves the algebraic multiplicity. To prove that the two known
multipliers are simple and that all other multipliers of $\Pi$ satisfy
$|\zeta|<e^{-\alpha T}$, it therefore suffices to show $\dim_\C \Sigma_\alpha\le2$.
\subsubsection{The adjoint profiles and their defects}
Our approach will be based on the Floquet adjoint profiles $\bar\psi_j$, with $j\in\{-1,0,\ldots,N_\psi-2\}$,  from
\eqref{eq:periodic_observations}. Since we consider complex-valued functions, we first verify that our coercivity inequality still applies in this set-up. Moreover, we refine the enclosure of the residuals, now at the true periodic orbit.

For $v=a+\mathrm ib$ with
$a,b\in H^1$ real, the reality of $\tilde J(\tau)$ and the pairing
convention give
\[
 \operatorname{Re}\langle\tilde J(\tau)v,v\rangle
 =\langle\tilde J(\tau)a,a\rangle+\langle\tilde J(\tau)b,b\rangle .
\]
Since the original profiles are real or occur in conjugate pairs,
$|\Psi(\tau)v|^2=|\Psi(\tau)a|^2+|\Psi(\tau)b|^2$ for $\Psi$ in
\eqref{eq:periodic_observations}. Using the energy identity
\eqref{eq:nse_energy_form} along $\tilde\Gamma$ and adding
\eqref{eq:periodic_shifted_constants} for $a$ and $b$, we obtain
\begin{equation}\label{eq:nse_count_coercivity}
 \operatorname{Re}\langle\tilde J(\tau)v,v\rangle+|\Psi(\tau)v|^2
 \ge c_*\|v\|_1^2,\qquad \tau\in\T,\quad v\in H^1, \quad \text{ with } c_*\bydef c-C_Be_\Gamma.
\end{equation}
We now bound the adjoint defects along the exact periodic solution of
Proposition~\ref{prop:periodic_validation}.
For each $j$, we define $\tilde r_j$ and compute its difference from $r_j$ in \eqref{eq:periodic_observations},
\begin{equation}\label{eq:nse_exact_defects}
 \tilde r_j\bydef\tilde\Omega\partial_\tau\bar\psi_j
                  -\tilde J^*\bar\psi_j-\bar\lambda_j\bar\psi_j,\qquad
 \tilde r_j-r_j=(\tilde\Omega-\bar\Omega)\partial_\tau\bar\psi_j
                          -(\tilde J-\bar J)^*\bar\psi_j.
\end{equation}
By the proof of Proposition~\ref{prop:periodic_propagation},
$\| (\tilde J(\tau)-\bar J(\tau))^*\|_{H^1\to H^{-1}}
\le(1+\sqrt2)C_B\|\tilde\Gamma-\bar\Gamma\|_X$. Together with
\eqref{eq:periodic_enclosure}, we introduce upper bounds $\rho_j >0$ satisfying
\begin{equation}\label{eq:nse_defect_sup}
 \sup_{\tau\in\T}\|\tilde r_j(\tau)\|_{-1}
 \le \sup_{\tau\in\T}\|r_j(\tau)\|_{-1}
 +e_\Gamma\max\bigl\{\sup_{\tau\in\T}\|\partial_\tau\bar\psi_j(\tau)\|_{-1},
          (1+\sqrt2)C_B\sup_{\tau\in\T}\|\bar\psi_j(\tau)\|_1\bigr\}
 \le\rho_j .
\end{equation}
In practice, we compute the polynomial $r_j$ using \eqref{eq:periodic_linearization_fourier}
and bound its supremum in \eqref{eq:nse_defect_sup} by
\eqref{eq:nse_adjoint_uniform_bound}. This leads to a sharp bound $\rho_j$ for the residual $\tilde{r}_j$.
\subsubsection{The energy estimate and the Floquet count}
We are now in a position to present our approach. In order to compute an upper bound for $\dim_\C \Sigma_\alpha$, we seek a form $\mathcal E$, $T$-periodic in the first variable and Hermitian quadratic in the second, satisfying the following conditions
\begin{align}
 \mathcal E(0,\Pi_\alpha v)&<\mathcal E(0,v)
   &&\text{for }v\in H^0\setminus\{0\},\label{eq:nse_count_decrease}\\
 \mathcal E(0,v)&\ge\|v\|_0^2
   &&\text{whenever }\langle\bar\psi_0(0),v\rangle=\langle\bar\psi_{-1}(0),v\rangle=0.
   \label{eq:nse_count_kernel_positivity}
\end{align}
To see why these two conditions give the desired bound, consider an
eigenvector $v\in \Sigma_\alpha$ of $\Pi_\alpha$ with eigenvalue $\eta$, with $|\eta| \geq 1$ by definition of $\Sigma_\alpha$. Then the quadratic form satisfies
$\mathcal E(0,\Pi_\alpha v)=|\eta|^2\mathcal E(0,v)$. Using that $|\eta|\ge1$, \eqref{eq:nse_count_decrease}
gives that  $|\eta|>1$ and yields $\mathcal E(0,v)<0$. Furthermore, using
the Stein inertia theorem~\cite[Corollary~24]{gowda2009inertia} with \eqref{eq:nse_count_decrease}, we obtain $\mathcal E(0,v)<0$ for every nonzero element of $\Sigma_\alpha$.

Now, assume that $\dim_\C \Sigma_\alpha\ge3$. Then
there exists a nonzero $v\in \Sigma_\alpha$ for which $\langle\bar\psi_0(0),v\rangle=\langle\bar\psi_{-1}(0),v\rangle=0$. But using  \eqref{eq:nse_count_kernel_positivity}, this implies that $\mathcal{E}(0,v)>0$, contradicting the negativity of $\mathcal E(0,v)$ on $\Sigma_\alpha\setminus\{0\}$.
Consequently, we must have $\dim_\C \Sigma_\alpha\le2$. 

We now demonstrate that the profiles $\bar \psi_j$ allow us to define a quadratic form $\mathcal{E}$ satisfying these conditions. First, choose $\alpha>0$ such that $\alpha<|\operatorname{Re}\bar\lambda_j|$ for all $1\le j\le N_\psi-2$. Then we define $\mathcal{E}$ as follows
\begin{equation}\label{eq:nse_count_energy}
 \mathcal E\colon(\R/(T\Z))\times H^0\to\R,\qquad
 (t,v)\mapsto\|v\|_0^2
 -2\sum_j\frac{|\langle\bar\psi_j(\tilde\Omega t),v\rangle|^2}{\alpha+\operatorname{Re}\bar\lambda_j}.
\end{equation}
Since $\bar\lambda_0=0<\bar\lambda_{-1}$ and $\alpha>0$ satisfies $\alpha<|\operatorname{Re}\bar\lambda_j|$ for all $1\le j\le N_\psi-2$, we readily obtain that
\eqref{eq:nse_count_kernel_positivity} is satisfied. It remains to verify the decrease
in \eqref{eq:nse_count_decrease}. We summarize our results in the next proposition, and complete the proof by justifying the use of \cite{gowda2009inertia}.
\begin{proposition}\label{prop:nse_floquet_count}
Let $c_*>0$ satisfy \eqref{eq:nse_count_coercivity} and choose
$\rho_j\ge\sup_{\tau\in\T}\|\tilde r_j(\tau)\|_{-1}$ for each $j$.
Suppose that
\begin{equation}\label{eq:nse_count_conditions}
 \alpha>0,\qquad \alpha<|\operatorname{Re}\bar\lambda_j|\ \ (1\le j\le N_\psi-2),\qquad
 \kappa\bydef c_*-\frac\alpha2 -\sum_j\frac{\rho_j^2}{(\alpha+\operatorname{Re}\bar\lambda_j)^2}>0 .
\end{equation}
Then
\[
 \{\zeta\in\sigma(\Pi):|\zeta|\ge e^{-\alpha T}\}
 =\{1,e^{\tilde\lambda_{-1}T}\},
\]
and both multipliers are algebraically simple.
Equivalently, the exponents with real part at least $-\alpha$ are exactly $0$
and $\tilde\lambda_{-1}$ modulo $\mathrm i\tilde\Omega\Z$.
In particular, $\gamma$ is hyperbolic in $\mathcal H$ with a
one-dimensional unstable bundle, and there exists $\alpha'>\alpha$ such
that every other multiplier satisfies $|\zeta|<e^{-\alpha'T}$.
\end{proposition}
\begin{proof}
For $v\in H^0$, set $z(t)=U_\alpha(t,0)v$ and
$f_j(t)\bydef\langle\bar\psi_j(\tilde\Omega t),z(t)\rangle$. As in
\eqref{eq:nse_bundle_observations}, the shifted equation
\eqref{eq:nse_count_shifted_equation} and the definition of $\tilde r_j$
in \eqref{eq:nse_exact_defects} give
\[
 f_j'=(\bar\lambda_j+\alpha)f_j+\langle\tilde r_j(\tilde\Omega t),z\rangle .
\]
Differentiating the form $\mathcal{E}$ and using the above, we get
\begin{equation}\label{eq:nse_count_energy_derivative}
 \tfrac12\frac{\dd}{\dd t}\mathcal E(t,z(t))
 =-\operatorname{Re}\langle\tilde J(\tilde\Omega t)z,z\rangle
       +\alpha\|z\|_0^2
       -2\sum_j\left(|f_j|^2+
       \frac{\operatorname{Re}(f_j^*\langle\tilde r_j(\tilde\Omega t),z\rangle)}{\alpha+\operatorname{Re}\bar\lambda_j}\right).
\end{equation}
Then, using  \eqref{eq:nse_count_coercivity}, combined with the bounds $\|\tilde r_j(\tau)\|_{-1}\le\rho_j$ and
$\|z\|_0^2\le\tfrac12\|z\|_1^2$ from \eqref{eq:weak_spatial_sector}, we obtain
\[
 \tfrac12\frac{\dd}{\dd t}\mathcal E(t,z(t))
 \le-\left(c_*-\tfrac\alpha2\right)\|z\|_1^2
 +\sum_j\left(-|f_j|^2+2|f_j|\frac{\rho_j}{|\alpha+\operatorname{Re}\bar\lambda_j|}\|z\|_1\right)
 \le-\kappa\|z\|_1^2,
\]
where the last inequality follows from Young's inequality.
Integrating over $[0,T]$ and using the periodicity of $\mathcal E$ gives, for $z(0)=v\ne0$ and $z(T)=\Pi_\alpha v$, the following
\[
 \mathcal E(0,v)-\mathcal E(0,\Pi_\alpha v)
 \ge 2\kappa\int_0^T\|z(t)\|_1^2\dd t>0 .
\]
The above proves \eqref{eq:nse_count_decrease}. We now use Corollary~24 of~\cite{gowda2009inertia} to conclude the proof.
 
 Since $\Sigma_\alpha$ is finite-dimensional, we fix an
orthonormal basis of $\Sigma_\alpha$ and let $A$ represent $\Pi_\alpha|_{\Sigma_\alpha}$ in this
basis. Let $H$ be the Hermitian matrix defined by
$x^*Hx=\mathcal E(0,v)$ for every $v\in \Sigma_\alpha$ with coordinate vector $x$.
By \eqref{eq:nse_count_decrease}, the Stein transform satisfies
$S_{A^*}(H)=H-A^*HA>0$.\\
 Then, Corollary~24 of~\cite{gowda2009inertia}
excludes eigenvalues of $A^*$ on the unit circle and gives $H\le0$,
since the eigenvalues of $A^*$ are the conjugates of those of
$\Pi_\alpha|_{\Sigma_\alpha}$ and have modulus at least one. As $A$ is invertible,
$A^*HA<H\le0$ gives $H<0$.
Combining this negativity with \eqref{eq:nse_count_kernel_positivity}
gives $\dim_\C \Sigma_\alpha\le2$ as explained above. Thus the two known eigenvectors
span $\Sigma_\alpha$ and their multipliers are algebraically simple.
Since the nonzero eigenvalues of the compact operator $\Pi$ can
accumulate only at zero, all other multipliers have moduli bounded
strictly below $e^{-\alpha T}$, which gives $\alpha'>\alpha$.
\end{proof}
\begin{remark}\label{rem:nse_count_refinement}
The profiles can be refined if the defects are too large in
\eqref{eq:nse_count_conditions}. We present such a refinement for the profile $\bar \psi_0$.
Let $\bar\psi_0^{\mathrm{ref}}$ be a refined real trigonometric polynomial  and take
$d\ge\sup_{\tau\in\T}\|\bar\psi_0^{\mathrm{ref}}(\tau)-\bar\psi_0(\tau)\|_{-1}$.
For $\varepsilon>0$, Young's inequality gives
\begin{equation}\label{eq:nse_count_observation_comparison}
 |\langle\bar\psi_0(\tau),v\rangle|^2
 \le(1+\varepsilon)|\langle\bar\psi_0^{\mathrm{ref}}(\tau),v\rangle|^2
     +(1+\varepsilon^{-1})d^2\|v\|_1^2 .
\end{equation}
Thus we can use $\sqrt{1+\varepsilon}\,\bar\psi_0^{\mathrm{ref}}$ in place of
$\bar\psi_0$ in Proposition~\ref{prop:nse_floquet_count}, with
\begin{equation}\label{eq:nse_count_observation_transfer}
 c_*\le c-C_Be_\Gamma-(1+\varepsilon^{-1})d^2,\qquad
 \rho_0=\sqrt{1+\varepsilon}\,\rho_0^{\mathrm{ref}},
\end{equation}
where $\rho_0^{\mathrm{ref}}$ is the bound \eqref{eq:nse_defect_sup} for
$\bar\psi_0^{\mathrm{ref}}$ before rescaling.
\end{remark}
\begin{remark}\label{rem:nse_count}
If $T=qT_\gamma$, where $T_\gamma$ is the least period of $\gamma$ and $q\in\mathbb N$,
then $\Pi=U(T_\gamma,0)^q$. Thus the multipliers over $T$ are the $q$th powers
of those over $T_\gamma$, and the hyperbolicity, unstable dimension and exponential
decay rate of Proposition~\ref{prop:nse_floquet_count} hold over $T_\gamma$ as well.
The bound $|\zeta|<e^{-\alpha'T}$ on the stable multipliers, with
$\alpha'>\alpha$, allows us to use the exponentially weighted space $X_\alpha$ from
\eqref{eq:intro_weighted_spaces} for the proof of the connecting orbit.
Moreover, it also implies that $e^{k\tilde\lambda_{-1}T}$ is not a multiplier for $k\ge2$, hence avoids resonances for the unstable parameterization in  Section \ref{ssec:nse_parameterization}.
\end{remark}
\section{The local unstable parameterization}
\label{ssec:nse_parameterization}

\subsection{The homological equations}

Combining 
Propositions~\ref{prop:periodic_validation} and~\ref{prop:nse_bundle_validation}, we have constructively proved the existence of
 the periodic orbit $\gamma(t)=\tilde\Gamma(\tilde\Omega t)$ and its
unstable direction $\tilde V(\tilde\Omega t)$. In particular, Proposition~\ref{prop:nse_floquet_count} shows that $\gamma$ is hyperbolic with a one-dimensional unstable bundle.
This allows us to construct a local parameterization of the unstable manifold. This will be used to completely describe the asymptotic behavior for the connection in negative times, hence providing a departure point for forward times.

Specifically, we seek a chart $P(\theta_1,t)$
for which $t\mapsto P(\theta_1e^{\tilde\lambda_{-1}t},t)$ solves the
vorticity equation \eqref{eq:kolmogorov_vorticity} whenever $|\theta_1e^{\tilde\lambda_{-1}t}|<1$. The construction of $P$ follows the well-established parameterization method, and we refer to
\cite{cabre2003parameterization1,haro2016parameterization,castelli2015parameterization} for a presentation of the approach and applications. In particular, $P$ is constructed as a Taylor expansion with periodic coefficients $P_k \in X$ and the following conditions on its first two coefficients
\begin{equation}\label{eq:nse_parameterization}
 P(\theta_1,t)=\sum_{k\ge0}P_k(\tilde\Omega t)(\mu\theta_1)^k,
 \qquad P_0=\tilde\Gamma,\quad P_1=\tilde V,\quad |\theta_1|<1.
\end{equation}
This ensures that $P(0,t) = \gamma(t)$ and that the chart is tangent to the unstable direction $\tilde V$. The parameter $\mu>0$ is free, and it sets the magnitude of
$\partial_{\theta_1}P(0,t)=\mu\tilde V(\tilde\Omega t)$.
Differentiating $P(\theta_1 e^{\tilde\lambda_{-1}t},t)$ along the
trajectory gives the invariance equation satisfied by $P$
\begin{equation}\label{eq:nse_invariance}
 \partial_tP+\tilde\lambda_{-1}\theta_1\partial_{\theta_1}P
                         -\nu\Delta P+B(P,P)=-4\cos(4y).
\end{equation}
Given $k \geq 2$, substituting the ansatz \eqref{eq:nse_parameterization} in the above gives
\begin{equation}\label{eq:nse_homological}
 L_kP_k+\sum_{i=1}^{k-1}B(P_i,P_{k-i})=0,\qquad
 L_k\colon X\to\mathcal Y,\quad
 v\mapsto \tilde\Omega\partial_t v+\tilde Jv+k\tilde\lambda_{-1}v.
\end{equation}
In particular, note that the above equations are independent of $\mu$, and the scale $\mu$ can therefore be chosen a posteriori in order to ensure convergence of \eqref{eq:nse_parameterization}.

 We now prove that $L_k : X \to \mathcal{Y}$ is invertible, leading to an iterative resolution of  
\eqref{eq:nse_homological}.
Suppose that $L_k v=0$. Then $t\mapsto e^{k\tilde\lambda_{-1}t}v(\tilde\Omega t)$
solves the variational equation \eqref{eq:nse_variational}.
By Proposition~\ref{prop:nse_floquet_count}, this forces $v=0$, hence $L_k$ is injective.
Now, since $L_k$ has
Fredholm index zero by the parabolic argument of
Proposition~\ref{prop:periodic_inverse}, it is invertible.
Starting from $\tilde P_0=\tilde\Gamma$ and $\tilde P_1=\tilde V$,
equation \eqref{eq:nse_homological} therefore determines $\tilde P_k$
uniquely from $\tilde P_1,\ldots,\tilde P_{k-1}$. Given numerical approximations
$\bar P_k$, our objective is to rigorously bound the defect $\|\tilde P_k-\bar P_k\|_X$.
\subsection{The inverse of the linear operators \texorpdfstring{$L_k$}{Lk}}
The iterative resolution of \eqref{eq:nse_homological} depends on the inverse of $L_k$. This is the focus of this section.
Note that $L_k$ is defined thanks to the established objects of Propositions~\ref{prop:periodic_validation} and~\ref{prop:nse_bundle_validation}, which are known through their enclosures. To this end, we introduce an approximation
\[
 \bar L_k\colon X\to\mathcal Y,\qquad
 v\mapsto \bar\Omega\partial_t v+\bar Jv+k\tilde\lambda_{-1}v
\]
and bound their difference. Specifically,
\begin{equation}\label{eq:nse_homological_operator_error}
 (L_k-\bar L_k)v=(\tilde\Omega-\bar\Omega)\partial_tv+(\tilde J-\bar J)v,
 \qquad \|L_k-\bar L_k\|_{X\to\mathcal Y}\le\delta_\Gamma,
\end{equation}
by \eqref{eq:nse_periodic_operator_error}. Note that the error is independent of $k$, allowing us to maintain accuracy for larger indices. If we can perform estimations for the inverse of $\bar L_k$, the ones for $L_k$ will be obtained via a Neumann series, assuming that $\delta_\Gamma$ is small enough.

We study $\bar L_k^{-1}$ using the adjoint profiles $\bar\psi_j$
and their residuals $r_j$ from \eqref{eq:periodic_observations}.
Given $f \in \mathcal{Y}$ and $w \in X$ satisfying $\bar L_kw=f$, the product rule used in \eqref{eq:nse_bundle_observations} gives
\[
 (\bar\Omega\partial_t+k\tilde\lambda_{-1}-\bar\lambda_j)
       \langle\bar\psi_j,w\rangle
 =\langle r_j,w\rangle+\langle\bar\psi_j,f\rangle,\qquad
 j\in\{0,-1,1,\ldots,N_\psi-2\}.
\]
Assume that the enclosure error $e_V$ is small enough that $\bar\lambda_{-1}>2e_V$. Then, for all $k\geq2$ and $n_3\in\mathbb{Z}$,
\[
 |\mathrm i\bar\Omega n_3+k\tilde\lambda_{-1}-\bar\lambda_j|
 \geq 2\tilde\lambda_{-1}-\bar\lambda_{-1}>0.
\]
Thus $\bar\Omega\partial_t+k\tilde\lambda_{-1}-\bar\lambda_j$ is
invertible from $H^1(\T;\C)$ to $L^2(\T;\C)$. 
Using the notation of \eqref{eq:nse_bundle_green} and
\eqref{eq:nse_bundle_operators}, we define
\begin{equation}\label{eq:nse_shifted_operators}
 \begin{gathered}
 \begin{alignedat}{2}
 \mathcal M_{\bar\Lambda-k\tilde\lambda_{-1}I}
 &\colon L^2(\T;\C^{N_\psi})\to H^1(\T;\C^{N_\psi}),\quad
 &z&\mapsto\left(\frac{z_{n_3,j}}
    {\mathrm i\bar\Omega n_3+k\tilde\lambda_{-1}-\bar\lambda_j}\right)_{n_3,j},\\
 \mathcal R_k&\colon L^2H^1\to H^1(\T;\C^{N_\psi}),\quad
 &w&\mapsto \mathcal M_{\bar\Lambda-k\tilde\lambda_{-1}I}Rw,\\
 \mathcal S_k&\colon\mathcal Y\to H^1(\T;\C^{N_\psi}),\quad
 &f&\mapsto \mathcal M_{\bar\Lambda-k\tilde\lambda_{-1}I}\Psi f,
 \end{alignedat}\\
 d_0(k)\bydef\frac1{k\tilde\lambda_{-1}},\qquad
 d_{-1}(k)\bydef\frac1{k\tilde\lambda_{-1}-\bar\lambda_{-1}},\qquad
 d_j(k)\bydef\frac1{k\tilde\lambda_{-1}+|\operatorname{Re}\bar\lambda_j|}
 \quad(j\ge1).
 \end{gathered}
\end{equation}
In particular, we can isolate $\Psi w$ exactly as what was achieved in the previous sections and obtain $\Psi w=\mathcal R_kw+\mathcal S_kf$.
For each $n_3$ and $j$, the Fourier multiplier satisfies
$|\mathrm i\bar\Omega n_3+k\tilde\lambda_{-1}-\bar\lambda_j|^{-1}\le d_j(k)$.
In particular, Parseval's identity and the spatial duality estimates of
Lemma~\ref{lem:periodic_observation_estimates} yield
\begin{equation}\label{eq:nse_shifted_observation_bounds}
 \|\mathcal R_k\|_{L^2H^1\to L^2}^2
 \le\sup_{t\in\T}\sum_j d_j(k)^2\|r_j(t)\|_{-1}^2,\qquad
 \|\mathcal S_k\|_{\mathcal Y\to L^2}^2
 \le\sup_{t\in\T}\sum_j d_j(k)^2\|\bar\psi_j(t)\|_1^2,
\end{equation}
where $L^2$ denotes $L^2(\T;\C^{N_\psi})$. The positive real part of
each divisor increases with $k$, while its imaginary part is independent
of $k$. By Parseval's identity,
$\|\mathcal R_k\|_{L^2H^1\to L^2}$ and
$\|\mathcal S_k\|_{\mathcal Y\to L^2}$ are nonincreasing in $k$.

We now turn toward the coercivity inequality. 
As in \eqref{eq:nse_bundle_coercivity}, the linearized operator is shifted by $k \tilde \lambda_{-1}$, contributing
$k\tilde\lambda_{-1}\|v\|_0^2$ to the energy. Thus
\eqref{eq:weak_spatial_certificate} gives
\[
 \langle(\bar J(t)+k\tilde\lambda_{-1}I)v,v\rangle+|\Psi(t)v|^2
 \ge c\|v\|_1^2+k\tilde\lambda_{-1}\|v\|_0^2,\qquad t\in\T,\quad v\in H^1.
\]
Now that we recover $\Psi w=\mathcal R_kw+\mathcal S_kf$ with the above coercivity estimate, we are in a position to estimate the inverse of $\bar L_k$.
Recalling that $f \in \mathcal Y$, $w \in X$ satisfy $\bar L_kw=f$, let $x=\|w\|_{L^2H^1}$. Then, integrating in time and
using \eqref{eq : zero average derivative} gives
\begin{equation}\label{eq:nse_parameterization_energy_pairing}
 cx^2
 \le\langle\langle f,w\rangle\rangle_t
        -k\tilde\lambda_{-1}\|w\|_{L^2H^0}^2+\|\Psi w\|_{L^2}^2
 \le\|f\|_{\mathcal Y}x+
       \bigl(\|\mathcal R_k\|_{L^2H^1\to L^2}x+
             \|\mathcal S_k\|_{\mathcal Y\to L^2}\|f\|_{\mathcal Y}\bigr)^2.
\end{equation}
We present the obtained results in the next proposition, especially the quantified upper bounds for $\bar L_k^{-1}$.
\begin{proposition}\label{prop:nse_parameterization_inverse}
Suppose $2\tilde\lambda_{-1}>\bar\lambda_{-1}$. For $k\ge2$, set
\begin{equation}\label{eq:nse_parameterization_closing}
 q_0(k)\bydef\|\mathcal S_k\|_{\mathcal Y\to L^2}^2,\qquad
 q_1(k)\bydef1+2\|\mathcal R_k\|_{L^2H^1\to L^2}
                              \|\mathcal S_k\|_{\mathcal Y\to L^2},\qquad
 q_2(k)\bydef\|\mathcal R_k\|_{L^2H^1\to L^2}^2.
\end{equation}
If $q_2(2)<c$, where $c$ satisfies \eqref{eq:weak_spatial_certificate}, then
$\bar L_k:X\to\mathcal Y$ is an isomorphism for every $k\ge2$, with
\begin{equation}\label{eq:nse_parameterization_approximate_inverse}
 \begin{aligned}
 \|\bar L_k^{-1}\|_{\mathcal Y\to L^2H^1}
 &\le\bar K_{L^2H^1}(k)\bydef
 \frac{q_1(k)+\sqrt{q_1(k)^2+4(c-q_2(k))q_0(k)}}{2(c-q_2(k))},\\
 \|\bar L_k^{-1}\|_{\mathcal Y\to X}
 &\le\bar K_X(k)\bydef
 \left[\bar K_{L^2H^1}(k)^2+\frac{\xi^2}{\bar\Omega^2}
          \bigl(1+(C_{\bar J}-\nu)\bar K_{L^2H^1}(k)\bigr)^2\right]^{1/2}.
 \end{aligned}
\end{equation}
If moreover $\delta_\Gamma\bar K_X(2)<1$, then, for $f\in\mathcal Y$,
\begin{equation}\label{eq:nse_parameterization_block_inverse}
 \begin{aligned}
 \|L_k^{-1}f\|_{L^2H^1}&\le K_{L^2H^1}(k)\|f\|_{\mathcal Y},\qquad
 K_{L^2H^1}(k)\bydef\frac{\bar K_{L^2H^1}(k)}{1-\delta_\Gamma\bar K_X(k)},\\
 \|L_k^{-1}\|_{\mathcal Y\to X}&\le K_X(k)\bydef
 \left[K_{L^2H^1}(k)^2+\frac{\xi^2}{\tilde\Omega^2}
       \bigl(1+(C_{\tilde J}-\nu)K_{L^2H^1}(k)\bigr)^2\right]^{1/2}.
 \end{aligned}
\end{equation}
All four bounds are nonincreasing in $k$.
\end{proposition}
\begin{proof}
For $\bar L_kw=f$, expanding the square in
\eqref{eq:nse_parameterization_energy_pairing} gives
\[
 (c-q_2(k))x^2\le q_1(k)\|f\|_{\mathcal Y}x+q_0(k)\|f\|_{\mathcal Y}^2.
\]
Since $q_2(k)\le q_2(2)<c$, the larger root gives
$x\le\bar K_{L^2H^1}(k)\|f\|_{\mathcal Y}$ with $\bar K_{L^2H^1}(k)$
in \eqref{eq:nse_parameterization_approximate_inverse}.
Using the Fourier comparison in \eqref{eq:periodic_shifted_time_derivative}
with the shift $k\tilde\lambda_{-1}$, we obtain
\[
 \bar\Omega\|\partial_tw\|_{\mathcal Y}
 \le \|f-(\bar J+\nu\Delta)w\|_{\mathcal Y}
 \le \|f\|_{\mathcal Y}+(C_{\bar J}-\nu)\|w\|_{L^2H^1},
\]
where the second inequality uses the transport estimate in the proof
of Lemma~\ref{lem:periodic_operator_certificate}. The graph norm
\eqref{eq:weak_fourier_graph_norm} gives $\bar K_X(k)$. In particular, using the Fredholm alternative, we get that $\bar L_k$ is invertible.

Since $q_0(k)$, $q_1(k)$ and $q_2(k)$ are nonincreasing, the larger root
$\bar K_{L^2H^1}(k)$ and, hence $\bar K_X(k)$, are nonincreasing.
In particular, $\delta_\Gamma\bar K_X(2)<1$ implies
$\delta_\Gamma\bar K_X(k)<1$ for all $k\ge2$. By
\eqref{eq:nse_homological_operator_error}, we have
\[
 L_k^{-1}=\bar L_k^{-1}
   \bigl(I+(L_k-\bar L_k)\bar L_k^{-1}\bigr)^{-1},\qquad
 \|(L_k-\bar L_k)\bar L_k^{-1}\|_{\mathcal Y\to\mathcal Y}
 \le\delta_\Gamma\bar K_X(k).
\]
Bounding the second factor by a Neumann series on $\mathcal Y$ and the
first from $\mathcal Y$ to $L^2H^1$ gives $K_{L^2H^1}(k)$. For
$w=L_k^{-1}f$, the Fourier comparison gives
$\tilde\Omega\|\partial_tw\|_{\mathcal Y}\le\|f\|_{\mathcal Y}
+(C_{\tilde J}-\nu)\|w\|_{L^2H^1}$ by
\eqref{eq:periodic_shifted_constants}. This gives $K_X(k)$, and both
bounds for $L_k^{-1}$ inherit the monotonicity of the bounds for
$\bar L_k^{-1}$.
\end{proof}
\subsection{The exact finite coefficients and the tail problem}
Recall that \eqref{eq:nse_homological} can be solved iteratively, and
we denote its exact solution at order $k$ by $\tilde P_k$. Moreover,
let $\bar P_k$ be a numerical polynomial approximation of $\tilde P_k$. The goal
of this section is to use Proposition~\ref{prop:nse_parameterization_inverse}
to bound $\|\tilde P_k-\bar P_k\|_X$ from the errors at orders $i<k$.

For convenience, we define $h_i\bydef\tilde P_i-\bar P_i$. We take
$\bar P_1=\bar V$, so $\|h_1\|_{L^2H^1}\le\|h_1\|_X<e_V$ by
Proposition~\ref{prop:nse_bundle_validation}. In the bilinear term of
\eqref{eq:nse_homological}, the coefficients with indices $i$ and $k-i$
are paired. Substituting $\tilde P_i=\bar P_i+h_i$ and exchanging $i$
and $k-i$ in one of the mixed terms gives the error
\begin{equation}\label{eq:nse_quadratic_error}
 \mathcal E_k=\sum_{i=1}^{k-1}
 \bigl[B(\bar P_i,h_{k-i})+B(h_{k-i},\bar P_i)+B(h_i,h_{k-i})\bigr]\in\mathcal Y .
\end{equation}
Then, since $\tilde P_k$ satisfies \eqref{eq:nse_homological}, we have
\begin{equation}\label{eq:nse_recursive_residual_split}
 \begin{aligned}
 -L_kh_k=\bar f_k+k(\tilde\lambda_{-1}-\bar\lambda_{-1})\bar P_k
             +(L_k-\bar L_k)\bar P_k+\mathcal E_k,   \quad 
 \bar f_k\bydef(\bar\Omega\partial_t+\bar J+k\bar\lambda_{-1})\bar P_k
               +\sum_{i=1}^{k-1}B(\bar P_i,\bar P_{k-i}).
 \end{aligned}
\end{equation}
In the above, the residual $\bar f_k$ can be computed explicitly as it
is the residual at the approximate data. We have three remaining
error terms to estimate. With
$|\tilde\lambda_{-1}-\bar\lambda_{-1}|\le e_\lambda$ as in
Section~\ref{ssec:nse_proof}, we first obtain
\begin{equation}\label{eq:nse_recursive_exponent_residual}
 \|k(\tilde\lambda_{-1}-\bar\lambda_{-1})\bar P_k\|_{\mathcal Y}
 \le k e_\lambda\|\bar P_k\|_{\mathcal Y}.
\end{equation}
Switching to the term $\mathcal E_k$, we use
\eqref{eq:nse_known_profile_perturbation} for the products with
$\bar P_i$ and \eqref{eq:weak_trace_bilinear} for the products of two
errors, and obtain
\begin{equation}\label{eq:nse_recursive_bilinear_bounds}
 \|B(\bar P_i,h_{k-i})+B(h_{k-i},\bar P_i)\|_{\mathcal Y}
 \le \tfrac12\Bigl(\sum_n|(\bar P_i)_n|\Bigr)\|h_{k-i}\|_{L^2H^1},\quad
 \|B(h_i,h_{k-i})\|_{\mathcal Y}\le C_B\|h_i\|_X\|h_{k-i}\|_X .
\end{equation}
Turning to $\|(L_k-\bar L_k)\bar P_k\|_{\mathcal Y}$, we use the definition
of the Jacobian in \eqref{eq:periodic_derivative} and apply the same
estimates with $V=\bar P_k$ and $h=\tilde\Gamma-\bar\Gamma$ to
$(\tilde J-\bar J)\bar P_k$. In \eqref{eq:nse_homological_operator_error},
we can therefore take the smaller of the two transport bounds. Since
\eqref{eq:periodic_enclosure} bounds the sum of $|\tilde\Omega-\bar\Omega|$
and $\|\tilde\Gamma-\bar\Gamma\|_X$ by $e_\Gamma$, the maximum of their coefficients gives
\begin{equation}\label{eq:nse_recursive_operator_residual}
 \|(L_k-\bar L_k)\bar P_k\|_{\mathcal Y}
 \le e_\Gamma\max\Bigl\{\|\partial_t\bar P_k\|_{\mathcal Y},
             \min\Bigl\{\tfrac12\sum_n|(\bar P_k)_n|,2C_B\|\bar P_k\|_X\Bigr\}\Bigr\}.
\end{equation}
Defining $y_k$ as a bound satisfying
\begin{equation}\label{eq:nse_recursive_coefficient_errors}
 \begin{aligned}
 y_k &\ge \|\bar f_k\|_{\mathcal Y}+k e_\lambda\|\bar P_k\|_{\mathcal Y}
           +e_\Gamma\max\Bigl\{\|\partial_t\bar P_k\|_{\mathcal Y},
             \min\Bigl\{\tfrac12\sum_n|(\bar P_k)_n|,2C_B\|\bar P_k\|_X\Bigr\}\Bigr\}\\
 &\quad+\tfrac12\sum_{i=1}^{k-1}\Bigl(\sum_n|(\bar P_i)_n|\Bigr)\|h_{k-i}\|_{L^2H^1}
       +C_B\sum_{i=1}^{k-1}\|h_i\|_X\|h_{k-i}\|_X,
 \end{aligned}
\end{equation}
we obtain $\|L_kh_k\|_{\mathcal Y}\le y_k$ from
\eqref{eq:nse_recursive_residual_split}. In particular, the inverse
estimates \eqref{eq:nse_parameterization_block_inverse} give
\begin{equation}\label{eq:nse_recursive_coefficient_enclosure}
 \|h_k\|_{L^2H^1}\le K_{L^2H^1}(k)y_k,\qquad
 \|h_k\|_X\le K_X(k)y_k.
\end{equation}
Notice that the right-hand side of \eqref{eq:nse_recursive_coefficient_errors}
only involves the errors $h_i$ with $i<k$.
Thus, starting with $h_1$, we can enclose both norms of $h_k$
successively. In practice, we fix $N_4\ge2$ and use approximate
profiles $\bar P_k$ for $2\le k\le N_4$ to enclose the true
coefficients $\tilde P_k$ through order $N_4$. In order to prove
convergence of \eqref{eq:nse_parameterization} and control the
higher-order terms, we apply Theorem~\ref{thm:newton} to the
remaining equations.

In what follows, we fix $\tilde P_1,\ldots,\tilde P_{N_4}$ and seek
$P'=(P_k)_{k>N_4}$ in the Banach space $\ell_\mu^1(X)$. We also use
$\ell_\mu^1(L^2H^1)$ for the inverse estimate. The norms are
\begin{equation}\label{eq:nse_parameterization_tail_spaces}
 \|P'\|_{\ell_\mu^1(X)}\bydef\sum_{k>N_4}\mu^k\|P_k\|_X,\qquad
 \|P'\|_{\ell_\mu^1(L^2H^1)}\bydef\sum_{k>N_4}\mu^k\|P_k\|_{L^2H^1}.
\end{equation}
We write the remaining equations of \eqref{eq:nse_homological} as
$G_P(P')=0$, where $P=(\tilde P_1,\ldots,\tilde P_{N_4},P')$ and
\begin{equation}\label{eq:nse_parameterization_tail_map}
 G_P\colon\ell_\mu^1(X)\to\ell_\mu^1(X),\qquad
 P'\mapsto\left(P_k+L_k^{-1}\sum_{i=1}^{k-1}B(P_i,P_{k-i})\right)_{k>N_4}.
\end{equation}
Using \eqref{eq:weak_trace_bilinear} and $K_X(k)\le K_X(N_4+1)$ for
$k>N_4$, we obtain that $G_P$ is a continuous polynomial of degree at most two in $P'$. Our goal is then to apply
Theorem~\ref{thm:newton} at $P'=0$. For $w\in\ell_\mu^1(X)$,
differentiating \eqref{eq:nse_parameterization_tail_map} at $0$ gives
\[
 [(DG_P(0)-I)w]_k
 =L_k^{-1}\sum_{\substack{i+j=k\\1\le i\le N_4,\ j>N_4}}
     \bigl[B(\tilde P_i,w_j)+B(w_j,\tilde P_i)\bigr],\qquad k>N_4 .
\]
Since $i\ge1$ and $j>N_4$, the sum vanishes at $k=N_4+1$.
Moreover, $\tilde P_i$ is fixed in each product and its $X$ norm already
controls the pointwise $H^0$ norm. This allows us to estimate $w_j$
using only its $L^2H^1$ norm. In fact, for $v\in X$ and $w\in L^2H^1$,
Lemma~\ref{lem:weak_low_regular_transport} and
\eqref{eq:weak_trace_bilinear} give
\begin{equation}\label{eq:nse_mixed_bilinear}
 \|B(v,w)+B(w,v)\|_{\mathcal Y}
 \le(1+\sqrt2)C_*\sup_{t\in\T}\|v(t)\|_0\,\|w\|_{L^2H^1}
 \le(1+\sqrt2)C_B\|v\|_X\|w\|_{L^2H^1}.
\end{equation}
Writing $\tilde P_i=\bar P_i+h_i$, we use
\eqref{eq:nse_known_profile_perturbation} for the terms with
$\bar P_i$ and \eqref{eq:nse_mixed_bilinear} for those with $h_i$.
Using the inverse estimates \eqref{eq:nse_parameterization_block_inverse}
at $N_4+2$ and summing with the weights $\mu^{i+j}=\mu^i\mu^j$, we obtain
\begin{equation}\label{eq:nse_parameterization_tail_defect}
 \begin{gathered}
 Z_1\bydef K_{L^2H^1}(N_4+2)\sum_{i=1}^{N_4}\mu^i
       \left(\tfrac12\sum_n|(\bar P_i)_n|+(1+\sqrt2)C_B\|h_i\|_X\right),\\
 \|DG_P(0)-I\|_{\ell_\mu^1(L^2H^1)\to\ell_\mu^1(L^2H^1)}\le Z_1,\qquad
 \|DG_P(0)-I\|_{\ell_\mu^1(L^2H^1)\to\ell_\mu^1(X)}
 \le \frac{K_X(N_4+2)}{K_{L^2H^1}(N_4+2)}Z_1 .
 \end{gathered}
\end{equation}
We evaluate $Z_1$ using
the enclosures \eqref{eq:nse_recursive_coefficient_enclosure} and the
initial bound for $h_1$.

If $Z_1<1$, a Neumann series gives the inverse of $DG_P(0)$ on
$\ell_\mu^1(L^2H^1)$. For $f\in\ell_\mu^1(X)$, the solution
$w=f-(DG_P(0)-I)w$ belongs to $\ell_\mu^1(X)$, since
$(DG_P(0)-I)w$ belongs to $\ell_\mu^1(X)$. Thus
\begin{equation}\label{eq:nse_parameterization_tail_inverse}
 \begin{gathered}
 \|DG_P(0)^{-1}\|_{\ell_\mu^1(L^2H^1)\to\ell_\mu^1(L^2H^1)}
 \le \frac1{1-Z_1},\qquad
 \|DG_P(0)^{-1}\|_{\ell_\mu^1(X)\to\ell_\mu^1(X)}\le K_P,\\
 K_P\bydef 1+\frac{K_X(N_4+2)}{K_{L^2H^1}(N_4+2)}\frac{Z_1}{1-Z_1}.
 \end{gathered}
\end{equation}
For $f\in\ell_\mu^1(X)$, the same calculation gives
\begin{equation}\label{eq:nse_parameterization_mixed_inverse}
 \|DG_P(0)^{-1}f\|_{\ell_\mu^1(X)}
 \le \|f\|_{\ell_\mu^1(X)}+(K_P-1)\|f\|_{\ell_\mu^1(L^2H^1)}.
\end{equation}
\subsection{The Newton residuals and validation}
\label{sss:nse_parameterization_newton}
We now estimate the bounds $Y$ and $Z_2$ in \eqref{eq:newton_bounds}
for $K=K_P$. The residual at $P'=0$ involves only the exact coefficients
through order $N_4$. In other terms,
\begin{equation}\label{eq:nse_parameterization_zero_tail_residual}
 (G_P(0))_k=L_k^{-1}
       \sum_{\substack{i+j=k\\1\le i,j\le N_4}}B(\tilde P_i,\tilde P_j),
 \qquad k>N_4 .
\end{equation}
In particular, $(G_P(0))_k=0$ for $k>2N_4$. 
For the $Z_2$ bound,  take $u,w\in\ell_\mu^1(X)$ and
extend both by zero for $i\le N_4$. By
\eqref{eq:nse_parameterization_tail_map},
\[
 \bigl([DG_P(u)-DG_P(0)]w\bigr)_k
 =L_k^{-1}\!\!\sum_{\substack{i+j=k\\i,j>N_4}}
             \bigl[B(u_i,w_j)+B(w_j,u_i)\bigr],\qquad k>N_4 .
\]
In the above sum, we have $k\ge2N_4+2$. Thus \eqref{eq:weak_trace_bilinear}
and $K_X(k)\le K_X(2N_4+2)$ give
\[
 \|DG_P(u)-DG_P(0)\|_{\ell_\mu^1(X)\to\ell_\mu^1(X)}
 \le 2C_BK_X(2N_4+2)\|u\|_{\ell_\mu^1(X)} .
\]
Together with \eqref{eq:nse_parameterization_mixed_inverse}, this
gives the following bounds in \eqref{eq:newton_bounds}
\begin{equation}\label{eq:nse_parameterization_newton_bounds}
 \begin{aligned}
 \|DG_P(0)^{-1}G_P(0)\|_{\ell_\mu^1(X)}
 &\le \|G_P(0)\|_{\ell_\mu^1(X)}
       +(K_P-1)\|G_P(0)\|_{\ell_\mu^1(L^2H^1)}\le Y,\\
 Y&\bydef C_B\bigl[K_X(N_4+1)+(K_P-1)K_{L^2H^1}(N_4+1)\bigr]
       \sum_{\substack{1\le i,j\le N_4\\i+j>N_4}}\mu^{i+j}\|\tilde P_i\|_X\|\tilde P_j\|_X,\\
 Z_2&\bydef2K_PC_BK_X(2N_4+2).
 \end{aligned}
\end{equation}
For $Y$, we apply \eqref{eq:weak_trace_bilinear} to each product in \eqref{eq:nse_parameterization_zero_tail_residual}
and use the inverse bounds \eqref{eq:nse_parameterization_block_inverse} at $N_4+1$ since $i+j>N_4$.
We evaluate the sum using $\|\tilde P_i\|_X\le\|\bar P_i\|_X+\|h_i\|_X$.
As we remarked already, the coefficients $\tilde P_k$ do not depend on $\mu$
(cf. \eqref{eq:nse_homological}). Thus we obtain, as $\mu\to0$,
\[
 Z_1=O(\mu),\qquad Y=O(\mu^{N_4+1}),\qquad
 K_P=1+O(\mu),\qquad Z_2=O(1).
\]
We can therefore choose $\mu$ a posteriori to validate the hypotheses of
Theorem~\ref{thm:newton}. Increasing $\mu$ also increases the size of
the chart $P$, so we choose this scale subject to the convergence
conditions. In particular, we obtain the following result.
\begin{proposition}\label{prop:nse_parameterization_validation}
Let $e_P\bydef3.206\times10^{-24}$, $N_4=64$ and $\mu\bydef1/20000$.
There exists a zero $\tilde P'=(\tilde P_k)_{k>N_4}$ of $G_P$ with
\[
 \sum_{k>N_4}\mu^k\|\tilde P_k\|_X\le e_P .
\]
In fact, the series
$\sum_{k\ge0}\tilde P_k(\cdot)(\mu\theta_1)^k$ converges absolutely in $X$,
uniformly for $|\theta_1|\le1$. It defines a local unstable parameterization
$P$ satisfying \eqref{eq:nse_invariance}. The map
$P:(-1,1)\times\R\to H^0$ is continuous, and
$\theta_1\mapsto[t\mapsto P(\theta_1,t/\tilde\Omega)]$ is analytic from
$(-1,1)$ to $X$. Moreover, 
\[
 P(0,t)=\gamma(t),\qquad
 \partial_{\theta_1}P(0,t)=\mu\tilde V(\tilde\Omega t).
\]
For $|\theta_1|<1$, the function $t\mapsto P(\theta_1e^{\tilde\lambda_{-1}t},t)$
solves \eqref{eq:kolmogorov_vorticity} whenever
$|\theta_1e^{\tilde\lambda_{-1}t}|<1$. In particular, it is the complete
backward solution ending at $P(\theta_1,0)$, unique by backward
uniqueness of \eqref{eq:kolmogorov_vorticity}  (cf. \cite{constantinfoias1988}), and
\begin{equation}\label{eq:nse_backward_limit}
 \sup_{t\le0}e^{-\tilde\lambda_{-1}t}\|P(\theta_1e^{\tilde\lambda_{-1}t},t)-\gamma(t)\|_0
 \le C_t\mu|\theta_1|\sum_{k\ge1}\mu^{k-1}\|\tilde P_k\|_X<\infty .
\end{equation}
In particular,  $P$ provides a local parameterization of the unstable manifold $W^u(\gamma)$.
\end{proposition}
\begin{proof}
The numerical bounds in Section~\ref{ssec:nse_proof} give $Z_1<1$ in
\eqref{eq:nse_parameterization_tail_defect} and verify
\eqref{eq:radii_conditions} at $r=e_P$ with the bounds in
\eqref{eq:nse_parameterization_newton_bounds}. Theorem~\ref{thm:newton}
therefore gives the zero $\tilde P'$ with the stated enclosure. By
\eqref{eq:nse_parameterization_tail_map}, its coefficients satisfy
\eqref{eq:nse_homological} and are uniquely determined by this recursion.

Since $\sum_{k\ge0}\mu^k\|\tilde P_k\|_X<\infty$, the series
\eqref{eq:nse_parameterization} converges absolutely and uniformly in
$X$ for $|\theta_1|\le1$ and is analytic in $X$ for $|\theta_1|<1$.
Lemma~\ref{lem:weak_trace_bilinear} gives continuity into $H^0$.
The first two coefficients give the value and tangent at $\theta_1=0$.
By \eqref{eq:weak_trace_bilinear}, the quadratic product converges in
$\mathcal Y$, so the coefficient equations give \eqref{eq:nse_invariance}.

By the parameterization method~\cite{cabre2003parameterization1,figueras2017framework},
\eqref{eq:nse_invariance} gives the solution
$t\mapsto P(\theta_1e^{\tilde\lambda_{-1}(t-t_0)},t)$ for
$|\theta_1e^{\tilde\lambda_{-1}(t-t_0)}|<1$.
By Cauchy uniqueness for the two-dimensional Navier--Stokes equations,
this is the forward solution issued from $P(\theta_1,t_0)$ while the
trajectory remains in the chart. In particular, the results of~\cite{cabre2003parameterization1} show that $P$ is a local parameterization of the unstable manifold $W^u(\gamma)$.
\end{proof}
As explained earlier, the parameterization $P$ allows us to capture the dynamics of the negative times, and offers a starting point for the connecting orbit. In the next section, we will also require estimates of the derivatives of $P$ at initial time. We present them now.

We start by differentiating \eqref{eq:nse_parameterization} and using
the pointwise bound \eqref{eq:weak_trace_bilinear}. For
$0<\varrho<1$ and $|\theta_1|\le\varrho$, this gives
\begin{equation}\label{eq:nse_chart_derivatives}
 \|\partial_{\theta_1}^iP(\theta_1,0)\|_0
 \le C_t\sum_{k\ge i}\frac{k!}{(k-i)!}\varrho^{k-i}\mu^k\|\tilde P_k\|_X
 \qquad(i=0,1,2).
\end{equation}
Now, in order to enclose the derivatives thanks to the ones of the approximate parameterization, we take
$\bar P_0=\bar\Gamma$ and $\bar P_1=\bar V$ and evaluate the numerical
coefficients at time zero
\begin{equation}\label{eq:nse_connection_chart_approximation}
 \bar P(s,0)\bydef\bar\Gamma(0)+\sum_{k=1}^{N_4}\bar P_k(0)(\mu s)^k,
 \qquad \bar P_k=0\quad(k>N_4).
\end{equation}
For $i=0,1,2$, differentiation gives
\[
 \partial_s^i(P-\bar P)(s,0)
 =\sum_{k\ge i}\frac{k!}{(k-i)!}s^{k-i}\mu^k
      (\tilde P_k-\bar P_k)(0).
\]
We use the pointwise estimate \eqref{eq:weak_trace_bilinear} on
each coefficient. The individual enclosures apply for $k\le N_4$,
and Proposition~\ref{prop:nse_parameterization_validation} gives the
weighted error for $k>N_4$. Thus
\begin{equation}\label{eq:nse_chart_coefficient_error}
 \sup_{|s|\le\varrho}\|\partial_s^i(P-\bar P)(s,0)\|_0
    \le C_t\sum_{k=i}^{N_4}\frac{k!}{(k-i)!}\varrho^{k-i}\mu^k
    \|\tilde P_k-\bar P_k\|_X
    +C_te_P\sup_{k>N_4}\frac{k!}{(k-i)!}\varrho^{k-i}.
\end{equation}
The supremum over $k>N_4$ is finite since $\varrho<1$. For $i=0$ the
term $k=0$ uses $\|\tilde\Gamma-\bar\Gamma\|_X\le e_\Gamma$.
\section{The homoclinic connection}
\label{sec:nse_homoclinic_connection}
Using Proposition~\ref{prop:nse_parameterization_validation}, we have obtained a local parameterization of the unstable manifold of the periodic orbit $\gamma$ of Proposition~\ref{prop:periodic_validation}, which is hyperbolic by Proposition~\ref{prop:nse_floquet_count}. In particular, 
$P(\theta_1,0)$ provides a departure point for the connecting orbit:
we look for a parameter $\theta_1$ with $0<|\theta_1|<1$ and a forward solution with initial data $P(\theta_1,0)$ 
of the form $\gamma(t+\theta_2)+w(t)$, where $\theta_2$ is the
asymptotic phase and $w$ vanishes as $t\to\infty$. In particular,
$\gamma(\theta_2)+w(0)=P(\theta_1,0)$ is the initial condition to
be imposed together with the equation satisfied by $w$. Proposition~\ref{prop:nse_connection_validation} gives uniqueness of $(\theta,w)$ in a ball about the candidate $(\bar\theta,\bar w)$.
\subsection{The zero finding problem on the half-line}
\label{ssec:nse_connection}
Let  $\alpha > 0$ be chosen as in Proposition~\ref{prop:nse_floquet_count},
below the stable Floquet gap, and use the spaces in
\eqref{eq:intro_weighted_spaces}, with
\[
 \|w\|_{X_\alpha}^2=\|w\|_{L^2_\alpha H^1}^2+\|w_t\|_{L^2_\alpha H^{-1}}^2.
\]
For a trajectory $\omega$ in the stable manifold of $\gamma$ with asymptotic phase $\theta_2$, we seek $w=\omega-\gamma(\cdot+\theta_2)$ in $X_\alpha$. Now, noticing that
the initial condition is an equation in $H^0$, and that the equation for
$w$ takes values in  $L^2_\alpha H^{-1}$,
we choose 
\begin{equation}\label{eq:nse_connection_spaces}
 E_1\bydef\R^2\times X_\alpha,\qquad E_2\bydef H^0\times L^2_\alpha H^{-1}
\end{equation}
to apply Theorem~\ref{thm:newton}. In particular, as already given in \eqref{eq:intro_connection_map}, we define $F:\bigl((-1,1)\setminus\{0\}\bigr)\times\R\times X_\alpha\to E_2$ by
\begin{equation}\label{eq:nse_connection_map}
 F(\theta,w)\bydef
 \begin{pmatrix}
 w(0)+\gamma(\theta_2)-P(\theta_1,0)\\
 w_t-\nu\Delta w+B(\gamma(t+\theta_2),w)
       +B(w,\gamma(t+\theta_2))+B(w,w)
 \end{pmatrix},
\end{equation}
with the sum norms $\|(\theta,w)\|_{E_1}=|\theta_1|+|\theta_2|+\|w\|_{X_\alpha}$ and
$\|(v_0,f)\|_{E_2}=\|v_0\|_0+\|f\|_{L^2_\alpha H^{-1}}$. We now prove that $F$ is well-defined and smooth as defined above. To simplify notation, we write $\|w\|_{X_\alpha(t,\infty)}$ for
the $X_\alpha$ norm restricted to $(t,\infty)$.

\begin{lemma}\label{lem:nse_connection_trace}
Every $w\in X_\alpha$ has a continuous representative into $H^0$, and for
every $t\ge0$,
\begin{equation}\label{eq:nse_connection_trace}
 e^{2\alpha t}\|w(t)\|_0^2
 =-2\int_t^\infty e^{2\alpha s}
       \bigl(\alpha\|w(s)\|_0^2+\langle w_t(s),w(s)\rangle\bigr)\dd s
 \le\|w\|_{X_\alpha(t,\infty)}^2 .
\end{equation}
In particular, $\sup_{t\ge0}e^{\alpha t}\|w(t)\|_0\le\|w\|_{X_\alpha}$ and
$e^{\alpha t}\|w(t)\|_0\to0$ as $t\to\infty$. Moreover, for $w_1\in L^2_\alpha H^1$ and $w_2\in X_\alpha$,
\begin{equation}\label{eq:nse_connection_bilinear}
 \|B(w_1,w_2)\|_{L^2_\alpha H^{-1}}\le C_*\|w_1\|_{L^2_\alpha H^1}\|w_2\|_{X_\alpha},
\end{equation}
and, for a bounded function $v:[0,\infty)\to H^0$ and $w\in L^2_\alpha H^1$,
\begin{equation}\label{eq:nse_connection_transport}
 \|B(v,w)+B(w,v)\|_{L^2_\alpha H^{-1}}
 \le(1+\sqrt2)C_*\sup_{t\ge0}\|v(t)\|_0\,\|w\|_{L^2_\alpha H^1}.
\end{equation}
\end{lemma}
\begin{proof}
Put $W=e^{\alpha t}w$. Then $W\in L^2((0,\infty);H^1)$ and
$W_t=\alpha W+e^{\alpha t}w_t\in L^2((0,\infty);H^{-1})$. The
Hilbert triple $H^1\subset H^0\subset H^{-1}$ gives continuity into
$H^0$ and $(\|W\|_0^2)'=2\langle W_t,W\rangle\in L^1(0,\infty)$
\cite[Chapter~III, Lemma~1.2]{temam1977}. The limit of $\|W(t)\|_0^2$
at infinity is zero since $W\in L^2((0,\infty);H^0)$.
Integrating this derivative from $t$ to infinity gives the equality
in \eqref{eq:nse_connection_trace}. Dropping the term with
$-\alpha\|w\|_0^2$ and using $2|\langle w_t,w\rangle|\le
\|w_t\|_{-1}^2+\|w\|_1^2$ gives the inequality. Its right-hand side
tends to zero as $t\to\infty$.

For \eqref{eq:nse_connection_bilinear}, we use the bound for
$\|w_2(t)\|_0$ in \eqref{eq:weak_spatial_bilinear} and take the
weighted $L^2$ norm in time. In \eqref{eq:nse_connection_transport},
Lemma~\ref{lem:weak_low_regular_transport} bounds the sum of the
two terms at each $t$ by
$(1+\sqrt2)C_*\|v(t)\|_0\|w(t)\|_1$.
\end{proof}
Recalling that $\gamma$ is infinitely differentiable and that $\theta_1\mapsto P(\theta_1,0)$ is analytic into $H^0$, the above lemma provides the smoothness of $F$. In particular, a zero of $F$
 with $0<|\theta_1|<1$ gives the homoclinic connection
\eqref{eq:intro_reconstruction}. The backward and forward limits
follow from \eqref{eq:nse_backward_limit} and
\eqref{eq:nse_connection_trace}, respectively. We now describe the different elements required to apply Theorem \ref{thm:newton}.
\subsubsection{Representation of the candidate}
In this section, we focus on the construction of an approximate solution $(\bar\theta,\bar w) \in (-1,1) \times \R \times X_\alpha$. We represent the excursion on a finite interval
$[0,t_*]$ by polynomials on a partition $0=t_0<t_1<\cdots<t_L=t_*$:
\begin{equation}\label{eq:nse_connection_time_representation}
 \bar w(t)=\sum_{n_3=0}^{N_3}\bar w_{i,n_3}T_{n_3}\bigl(x_i(t)\bigr),
 \qquad x_i(t)\bydef\frac{2t-t_i-t_{i-1}}{t_i-t_{i-1}},\qquad 1\le i\le L,
\end{equation}
where $T_{n_3}$ is the Chebyshev polynomial of degree $n_3$ and each
$\bar w_{i,n_3}$ is a spatial trigonometric polynomial satisfying
\eqref{eq:weak_spatial_sector}. This provides a spectral approximation of the connection, leading to a high-accuracy representation. For large times $t\ge t_*$,
we represent $\bar w$ there by exponential terms with periodic profiles
\begin{equation}\label{eq:nse_connection_tail_representation}
 \bar w(t)=\sum_{k=1}^{N_\infty}
 \operatorname{Re}\Bigl[e^{\bar\lambda_{\rm s}^{(k)}(t-t_*)}
 \bar w_k^\infty\bigl(\tilde\Omega(t+\bar\theta_2)\bigr)\Bigr],
 \qquad \operatorname{Re}\bar\lambda_{\rm s}^{(k)}<-\alpha.
\end{equation}
Here the $\bar w_k^\infty$ are fixed complex space-time trigonometric
polynomials in the complexification of \eqref{eq:weak_spatial_sector}.
The decay rates  $\bar\lambda_{\rm s}^{(k)}$ are approximations of stable Floquet exponents or linear combinations of them. For instance, for a real leading exponent $\bar\lambda_{\rm s}$
one may take $\bar\lambda_{\rm s}^{(k)}=k\bar\lambda_{\rm s}$.

For $\bar w$ to belong to $X_\alpha$, we must ensure continuity at each join $t_i$. In order to do so, we fix spatial trigonometric polynomials $\bar p_{t_i} \in \mathcal{H}$ for each $1 \leq i \leq L$. Such polynomials act as boundary conditions.
Since
$T_n(\pm1)=(\pm1)^n$, we obtain the following continuity conditions
\begin{equation}\label{eq:nse_connection_piece_endpoints}
 \sum_{n_3=0}^{N_3}\bar w_{i,n_3}
    =\sum_{n_3=0}^{N_3}(-1)^{n_3}\bar w_{i+1,n_3} = \bar p_{t_i},
    \quad 1\le i<L,\qquad
    \sum_{n_3=0}^{N_3}\bar w_{L,n_3}
    =\sum_{k=1}^{N_\infty}\operatorname{Re}\bar w_k^\infty
    \bigl(\tilde\Omega(t_*+\bar\theta_2)\bigr) = \bar p_{t_L}.
\end{equation}
In practice, the above conditions are rigorously obtained using the trace operator approach presented in \cite{cadiot2024spectral,cadiot2025localized}, validated thanks to interval arithmetic. 
Combining \eqref{eq:nse_connection_tail_representation}  and  \eqref{eq:nse_connection_piece_endpoints}, we obtain  $\bar w\in X_\alpha$, as desired (cf. \cite{adams2003sobolev}).
\subsubsection{Time derivatives of the exact orbit}
The zero-finding map $F$ is defined thanks to a shift by $\theta_2$ of the true periodic orbit. In particular, taking the derivative of $F$ with respect to $\theta_2$ is equivalent to taking derivatives of $\gamma$. For that matter, we provide estimates of its first and second derivatives in time.

In order to use the
transport estimate \eqref{eq:nse_connection_transport} and bound the
initial terms, we need to control the $H^0$ norms of $\dot \gamma$ and $\ddot\gamma$. The enclosure
\eqref{eq:periodic_enclosure} bounds
$\partial_t(\tilde\Gamma-\bar\Gamma)$ in $\mathcal Y$. To obtain a
pointwise $H^0$ bound we estimate this derivative in $X$ by
differentiating the periodic equation and using
\eqref{eq:periodic_exact_inverse}. We write
\begin{equation}\label{eq:nse_exact_operators}
 \tilde L\colon X\to\mathcal Y,\quad w\mapsto\tilde\Omega\partial_tw+\tilde Jw,
 \qquad
 \bar L\colon X\to\mathcal Y,\quad w\mapsto\bar\Omega\partial_tw+\bar Jw .
\end{equation}

\begin{lemma}\label{lem:nse_orbit_derivatives}
Let $(\tilde\Omega,\tilde\Gamma)$ be given by Proposition~\ref{prop:periodic_validation},
let $\bar f$ be the residual \eqref{eq:periodic_residual} and set
$h\bydef\tilde\Gamma-\bar\Gamma$. With $e_\Gamma^{(1)}$ and
$e_\Gamma^{(2)}$ defined by \eqref{eq:nse_orbit_derivative_constants}
and \eqref{eq:nse_orbit_derivative_bounds} in
Appendix~\ref{app:nse_orbit_derivatives}, one has
$\partial_th,\partial_t^2h\in X$ with $\|\partial_th\|_X\le e_\Gamma^{(1)}$
and $\|\partial_t^2h\|_X\le e_\Gamma^{(2)}$.
In particular, the physical time derivatives of the orbit satisfy, for all
$t\in\R$,
\begin{equation}\label{eq:nse_orbit_derivative_sup}
 \|\dot\gamma(t)\|_0\le\dot\gamma_\infty\bydef\tilde\Omega
    \Bigl(\sup_{s\in\T}\|\partial_t\bar\Gamma(s)\|_0+C_te_\Gamma^{(1)}\Bigr),\qquad
    \|\ddot\gamma(t)\|_0\le\ddot\gamma_\infty\bydef\tilde\Omega^2
    \Bigl(\sup_{s\in\T}\|\partial_t^2\bar\Gamma(s)\|_0+C_te_\Gamma^{(2)}\Bigr).
\end{equation}
\end{lemma}
\begin{proof}
Differentiating the periodic equations gives
$\tilde L\partial_t\tilde\Gamma=0$ and
$\bar L\partial_t\bar\Gamma=\partial_t\bar f$. Hence
\[
 \tilde L\partial_th
 =-\partial_t\bar f-(\tilde L-\bar L)\partial_t\bar\Gamma
 \bydef f^{(1)}.
\]
The inverse estimate \eqref{eq:periodic_exact_inverse} applies on
$\ker\ell$. To impose this phase condition, set
$a=\ell(\partial_th)/\ell(\partial_t\bar\Gamma)$. Then
\[
 \ell(\partial_th-a\partial_t\bar\Gamma)=0,\qquad
 \tilde L(\partial_th-a\partial_t\bar\Gamma)=(1+a)f^{(1)}.
\]
Moreover, $\ell(\partial_th)=-\langle\langle\partial_t\bar\psi_0,h\rangle\rangle_t$
by integration by parts. The phase-corrected equation gives the first $X$ estimate, and the
second differentiation uses the same phase condition. Appendix~\ref{app:nse_orbit_derivatives}
bounds the resulting right-hand sides. As
$\dot\gamma(t)=\tilde\Omega\partial_t\tilde\Gamma(\tilde\Omega t)$ and
$\ddot\gamma(t)=\tilde\Omega^2\partial_t^2\tilde\Gamma(\tilde\Omega t)$,
the pointwise bound in \eqref{eq:weak_trace_bilinear} gives
\eqref{eq:nse_orbit_derivative_sup}.
\end{proof}
\subsection{The linearized connection problem}
\label{ssec:nse_connection_linearization}
In this section, we present the equivalent of $\Psi w = \mathcal R w + \mathcal S f$, but now on $X_\alpha$. In other terms, we define adjoint profiles, denoted $\eta_j : (0,\infty) \to H^1$, for which coercivity might fail along $\eta_j$, but can be recovered on the complement. Multiple layers of difficulty arise in this case. First, we need to work on the unbounded domain $(0,\infty) \times \mathbb{T}^2$, hence provide asymptotics for $\eta_j$ at infinity. These will be imposed by the adjoint Floquet profiles $\bar \psi_j$. Moreover, we need to handle the initial data at $t=0$, adding another term in the coercivity estimates. Finally, the main difficulty lies in the fact that $\gamma$ has a one-dimensional unstable bundle. In particular, in order to ensure that we solve the linearized problem in $X_\alpha$, we need to project in the complement of the center and unstable directions. This is achieved thanks to Lyapunov--Perron identities,  uniquely fixing the parameter $\theta$. We present how to tackle each of the aforementioned difficulties, providing the required resolution along $\Psi w$.

Along the candidate, the forward vorticity and its spatial Jacobian are
\begin{equation}\label{eq:nse_connection_jacobian}
 \bar z(t)\bydef\gamma(t+\bar\theta_2)+\bar w(t),\quad
 J_{\bar z}(t)\colon H^1\to H^{-1},\quad
 v\mapsto-\nu\Delta v+B(\bar z(t),v)+B(v,\bar z(t)).
\end{equation}
For prescribed $(v_0,f)\in E_2$, the equation
$DF(\bar\theta,\bar w)(\theta,w)=(v_0,f)$ therefore reads
\begin{equation}\label{eq:nse_connection_derivative}
 \begin{aligned}
 w(0)-\partial_{\theta_1}P(\bar\theta_1,0)\theta_1
                   +\dot\gamma(\bar\theta_2)\theta_2&=v_0,\\
 w_t+J_{\bar z}w+b\theta_2&=f,\qquad
 b\bydef B(\dot\gamma(\cdot+\bar\theta_2),\bar w)
                         +B(\bar w,\dot\gamma(\cdot+\bar\theta_2)).
 \end{aligned}
\end{equation}
Our objective is to derive an explicit bound $\|(\theta,w)\|_{E_1}\le K_F\|(v_0,f)\|_{E_2}$ for
\eqref{eq:nse_connection_derivative}. For that matter, we still want to set up a stabilized coercivity inequality, allowing us to control the transport term $\langle B(v,\bar z(t)),v\rangle$. $\Psi$ is still given as 
\begin{equation}\label{eq:nse_connection_psi}
 \Psi(t)\colon H^0\to\C^{N_\psi},\quad v\mapsto(\langle\eta_j(t),v\rangle)_j .
\end{equation}
We verify the stabilized coercivity inequality
\eqref{eq:nse_connection_completed_energy_weighted} in
Section~\ref{ssec:nse_connection_inverse}.
As in the previous sections, we start by isolating $\Psi w$. 
To enclose the coefficients in \eqref{eq:nse_connection_derivative},
we evaluate the approximation $\bar \Gamma$ at the same frequency $\tilde\Omega$
and set
\[
 \bar z_{\rm c}(t)\bydef\bar\Gamma(\tilde\Omega(t+\bar\theta_2))+\bar w(t),\qquad
 \bar v(t)\bydef\tilde\Omega\,\partial_t\bar\Gamma(\tilde\Omega(t+\bar\theta_2)),\qquad
 \bar b\bydef B(\bar v,\bar w)+B(\bar w,\bar v).
\]
Here $J_{\bar z_{\rm c}}$ is the Jacobian in
\eqref{eq:nse_connection_jacobian} with $\bar z_{\rm c}$ in place of $\bar z$.
By \eqref{eq:periodic_trace_enclosure},
\begin{equation}\label{eq:nse_orbit_split}
 \|\bar z(t)-\bar z_{\rm c}(t)\|_0
 =\|\gamma(t+\bar\theta_2)-\bar\Gamma(\tilde\Omega(t+\bar\theta_2))\|_0
 \le C_te_\Gamma,\qquad t\ge0.
\end{equation}
Using \eqref{eq:nse_connection_transport} and the bounds of
Lemma~\ref{lem:nse_orbit_derivatives}, we obtain
\[
 \begin{gathered}
 \|(J_{\bar z}-J_{\bar z_{\rm c}})w\|_{L^2_\alpha H^{-1}}
    \le(1+\sqrt2)C_Be_\Gamma\|w\|_{L^2_\alpha H^1},\qquad
 \sup_{t\ge0}\|\dot\gamma(t+\bar\theta_2)-\bar v(t)\|_0
    \le\tilde\Omega C_te_\Gamma^{(1)},\\
 \|b-\bar b\|_{L^2_\alpha H^{-1}}
    \le(1+\sqrt2)C_*\tilde\Omega C_te_\Gamma^{(1)}
                       \|\bar w\|_{L^2_\alpha H^1},\qquad
 \|b\|_{L^2_\alpha H^{-1}}
    \le(1+\sqrt2)C_*\dot\gamma_\infty\|\bar w\|_{L^2_\alpha H^1}.
 \end{gathered}
\]
Moreover, the error
$\|\partial_{\theta_1}(P-\bar P)(\bar\theta_1,0)\|_0$
is bounded by \eqref{eq:nse_chart_coefficient_error} with $i=1$ and
$\varrho=|\bar\theta_1|$. In particular, we can now work on the approximate objects and propagate the above error estimates when need be.
\subsubsection{Approximate adjoint functions on the half-line}
Similarly as for the periodic case, our approach relies on a stabilized coercivity method. In particular, we construct profiles, denoted $\eta_j$ here, along which coercivity might fail.
We choose the $\eta_j$ to approximately satisfy
$\partial_t\eta_j=J_{\bar z}^*\eta_j+\bar\lambda_j\eta_j$.
This leads to scalar equations for $\langle\eta_j,w\rangle$ and to the
form $\Psi w=\mathcal S(v_0,f)+\mathcal Rw$.

We specify further the choice of the profiles $\eta_j$. By construction,
$\|\bar z(t)-\gamma(t+\bar\theta_2)\|_0=\|\bar w(t)\|_0\to0$ as $t\to\infty$.
In other terms, for large times, the Jacobian along the approximate connecting orbit $J_{\bar z}(t)$ tends to the periodic Jacobian $\tilde J(\tilde\Omega(t+\bar\theta_2))$.
A natural choice for constructing $\eta_j$ for large times $t\ge t_*$
is to use the adjoint Floquet profiles $\bar\psi_j$, with rates
$\bar\lambda_j$ as in \eqref{eq:periodic_observations}:
\begin{equation}\label{eq:nse_connection_eta_tail}
 \eta_j(t)\bydef\bar\psi_j(\tilde\Omega(t+\bar\theta_2)),\qquad t\ge t_*.
\end{equation}
In order to define $\eta_j$ continuously on $(0,\infty)$,  we extend $\eta_j$ in backward times using the adjoint equation $\partial_t\eta_j=J_{\bar z_{\rm c}}^*\eta_j+\bar\lambda_j\eta_j$ along $\bar z_{\rm c}$.
We use the value in \eqref{eq:nse_connection_eta_tail} at $t_*$ as terminal data. With $\tau=t_*-t$ this gives the initial value problem
\begin{equation}\label{eq:nse_connection_eta_reversed}
 \begin{aligned}
 \partial_\tau v(\tau)&=-\bigl[J_{\bar z_{\rm c}}(t_*-\tau)^*+\bar\lambda_j\bigr]v(\tau)
 =\nu\Delta v(\tau)-\bigl[B(\bar z_{\rm c}(t_*-\tau),\cdot)+B(\cdot,\bar z_{\rm c}(t_*-\tau))\bigr]^*v(\tau)-\bar\lambda_jv(\tau),\\
 v(0)&=\eta_j(t_*),
 \end{aligned}
\end{equation}
for $0\le\tau\le t_*$. In particular, the diffusion term is $\nu\Delta$
in the variable $\tau$, so this equation is forward parabolic in $\tau$.
Note that $\eta_j$ does not have to exactly solve the adjoint equation, and we allow for a residual on $(0,\infty)$. We use continuous profiles with the prescribed terminal values, bounded in $H^1$ with bounded time derivatives in $H^{-1}$ on the open time intervals. In practice, we use piecewise Chebyshev polynomials as described in Section~\ref{ssec:implementation}.
\subsubsection{Associated residuals}
We now compute the residual $r_j$ of $\eta_j$  thanks to the approximation $J_{\bar z_{\rm c}}$,
and use \eqref{eq:nse_orbit_split} to obtain a rigorous enclosure.
Indeed, $r_j$ is defined as 
\begin{equation}\label{eq:nse_connection_adjoint_residual}
 r_j\bydef\partial_t\eta_j-J_{\bar z}^*\eta_j-\bar\lambda_j\eta_j
 \quad\text{for almost every }t>0.
\end{equation}
Introducing $r_j^{\rm c}$ as the approximate residual, which can be computed explicitly, we get
\begin{equation}\label{eq:nse_connection_residual_split}
 r_j(t)=r_j^{\rm c}(t)-(J_{\bar z}(t)-J_{\bar z_{\rm c}}(t))^*\eta_j(t),
 \qquad
 r_j^{\rm c}\bydef\partial_t\eta_j-J_{\bar z_{\rm c}}^*\eta_j-\bar\lambda_j\eta_j .
\end{equation}
To bound $r_j^{\rm c}$ on $(0,t_*)$, we approximate
$\bar\Gamma(\tilde\Omega(t+\bar\theta_2))$ by a Chebyshev polynomial on
each interval $[t_{i-1},t_i]$ of \eqref{eq:nse_connection_time_representation}.
The Fourier--Chebyshev conversion and its error bound are given in
Appendix~\ref{app:nse_fourier_chebyshev}. Then
\eqref{eq:nse_orbit_split} and Lemma~\ref{lem:weak_low_regular_transport}
give
\begin{equation}\label{eq:nse_connection_residual_bound}
 \|r_j(t)\|_{-1}\le\|r_j^{\rm c}(t)\|_{-1}+(1+\sqrt2)C_Be_\Gamma\|\eta_j(t)\|_1
 \quad\text{for almost every }t>0.
\end{equation}
For $t>t_*$, we use the periodic profile in \eqref{eq:nse_connection_eta_tail}
and its defect in \eqref{eq:nse_exact_defects}. The difference between
$J_{\bar z}$ and the periodic Jacobian comes from $\bar w$. Thus
\eqref{eq:nse_connection_adjoint_residual} gives
\begin{equation}\label{eq:nse_connection_tail_defects}
 r_j(t)=\tilde r_j\bigl(\tilde\Omega(t+\bar\theta_2)\bigr)
 -\bigl[B(\bar w(t),\cdot)+B(\cdot,\bar w(t))\bigr]^*\eta_j(t),\qquad t>t_*.
\end{equation}
Using $\rho_j$ from \eqref{eq:nse_defect_sup} and
Lemma~\ref{lem:weak_low_regular_transport}, we obtain
\[
 \|r_j(t)\|_{-1}\le\rho_j+(1+\sqrt2)C_*\|\bar w(t)\|_0\|\eta_j(t)\|_1,\qquad t>t_*.
\]
The second term tends to zero as $t\to\infty$ by
\eqref{eq:nse_connection_tail_representation}, and will be small for $t_*$ large enough.

Now that the adjoint profiles $\eta_j$ and their residual $r_j$ have been derived, 
we can introduce them in
\eqref{eq:nse_connection_derivative}. Similarly as what was achieved in
\eqref{eq:nse_periodic_observation_equation}, the product rule cancels
$\langle J_{\bar z}^*\eta_j,w\rangle$ against
$\langle\eta_j,J_{\bar z}w\rangle$ and gives
\begin{equation}\label{eq:nse_connection_scalar_observation}
 (\partial_t-\bar\lambda_j)\langle\eta_j,w\rangle
 =\langle r_j,w\rangle+\langle\eta_j,f-b\theta_2\rangle .
\end{equation}
When posed on the time periodic functions, we were able to invert  $\partial_t-\bar\lambda_j$ thanks to its Fourier multiplier. On the half line, we need to use Lyapunov--Perron identities instead.
\subsubsection{The Lyapunov--Perron identities}
 For $j=0,-1$, \eqref{eq:nse_connection_trace} and boundedness of $\eta_j$ give $e^{-\bar\lambda_jt}\langle\eta_j(t),w(t)\rangle\to0$ as $t\to\infty$.  Integrating from $t$ to infinity gives the operator
$\mathcal M_j\colon L^2_\alpha(\C)\to L^2_\alpha(\C)$ defined by
\begin{equation}\label{eq:nse_connection_green_nonstable}
 (\mathcal M_jz)(t)\bydef-\int_t^\infty e^{\bar\lambda_j(t-s)}z(s)\dd s,\qquad
 \|\mathcal M_j\|_{L^2_\alpha(\C)\to L^2_\alpha(\C)}
 \le\frac1{\alpha+\bar\lambda_j},\qquad j=0,-1.
\end{equation}
 For $j\ge1$, $\operatorname{Re}\bar\lambda_j<-\alpha$ and $e^{\bar\lambda_jt}$ already belongs to $L^2_\alpha(\C)$ by definition of $\alpha$. The value $\langle\eta_j(0),w(0)\rangle$ therefore determines its coefficient. Integrating from zero gives the following formula and bounds for
$\mathcal M_j\colon L^2_\alpha(\C)\to L^2_\alpha(\C)$
\begin{equation}\label{eq:nse_connection_green_stable}
 \begin{aligned}
 (\mathcal M_jz)(t)&\bydef\int_0^te^{\bar\lambda_j(t-s)}z(s)\dd s,\qquad j\ge1,\\
 \|\mathcal M_j\|_{L^2_\alpha(\C)\to L^2_\alpha(\C)}
 &\le\frac1{|\operatorname{Re}\bar\lambda_j|-\alpha},\qquad
 \|e^{\bar\lambda_j\cdot}\|_{L^2_\alpha(\C)}=\bigl(2(|\operatorname{Re}\bar\lambda_j|-\alpha)\bigr)^{-1/2}.
 \end{aligned}
\end{equation}
The above operators are sometimes referred to as Lyapunov--Perron operators~\cite{henry1981,vandenberg2023stable}. In what follows, we show that they allow us to completely isolate $\langle\eta_j,w\rangle$, for all $j \geq -1$; leading to the so-called Lyapunov--Perron identities.
\begin{lemma}\label{lem:nse_connection_pairings}
Every solution of \eqref{eq:nse_connection_derivative} in $E_1$ satisfies
\begin{equation}\label{eq:nse_connection_lyapunov_perron}
 \begin{aligned}
 \langle\eta_j,w\rangle&=\mathcal M_j\bigl(\langle r_j,w\rangle+\langle\eta_j,f\rangle
                                      -\langle\eta_j,b\rangle\theta_2\bigr),
 &&j=0,-1,\\
 \langle\eta_j,w\rangle&=e^{\bar\lambda_jt}\langle\eta_j(0),w(0)\rangle
 +\mathcal M_j\bigl(\langle r_j,w\rangle+\langle\eta_j,f\rangle
                                      -\langle\eta_j,b\rangle\theta_2\bigr),
 &&j\ge1.
 \end{aligned}
\end{equation}
\end{lemma}
\begin{proof}
The product rule in the Hilbert triple $H^1\subset H^0\subset H^{-1}$
gives a locally absolutely continuous representative of
$\langle\eta_j,w\rangle$~\cite[Theorem~II.5.12]{boyerfabrie2013}. Indeed,
on bounded intervals both factors belong to $L^2 H^1$ with weak derivatives
in $L^2 H^{-1}$, so we can polarize the identity used in
Lemma~\ref{lem:nse_connection_trace}.
Since $f\in L^2_\alpha H^{-1}$ and $b$ in
\eqref{eq:nse_connection_derivative} also belongs to $L^2_\alpha H^{-1}$,
spatial duality gives
\begin{equation}\label{eq:nse_connection_scalar_forcing_bound}
 \|\langle r_j,w\rangle+\langle\eta_j,f-b\theta_2\rangle\|_{L^2_\alpha(\C)}
 \le\|r_j\|_{L^\infty H^{-1}}\|w\|_{L^2_\alpha H^1}
 +\|\eta_j\|_{L^\infty H^1}\|f-b\theta_2\|_{L^2_\alpha H^{-1}}.
\end{equation}
We multiply \eqref{eq:nse_connection_scalar_observation} by
$e^{-\bar\lambda_j s}$ and integrate from $T$ to $t$ to obtain
\[
 \langle\eta_j(t),w(t)\rangle
 =e^{\bar\lambda_j(t-T)}\langle\eta_j(T),w(T)\rangle
 +\int_T^t e^{\bar\lambda_j(t-s)}
 \bigl[\langle r_j,w\rangle+\langle\eta_j,f-b\theta_2\rangle\bigr](s)\dd s .
\]
For $j=0,-1$, we let $T\to\infty$. The term
$e^{-\bar\lambda_j T}\langle\eta_j(T),w(T)\rangle$ tends to zero by
\eqref{eq:nse_connection_trace} and the boundedness of $\eta_j$ in $H^0$.
Since $e^{-(\alpha+\bar\lambda_j)\cdot}\in L^2(0,\infty)$,
Cauchy--Schwarz and \eqref{eq:nse_connection_scalar_forcing_bound}
give absolute convergence of the integral. Reversing the integration limits gives the first
identity in \eqref{eq:nse_connection_lyapunov_perron} by
\eqref{eq:nse_connection_green_nonstable}.
For $j\ge1$, we take $T=0$ and use \eqref{eq:nse_connection_green_stable}
to obtain the second identity.
\end{proof}
\subsubsection{The parameter and initial value equations}
In the periodic problem, averaging the neutral pairing gave the scalar
equation for the frequency correction in \eqref{eq:periodic_observation_identity}.
Here the neutral and unstable pairings are determined by integration from
infinity. At $t=0$, their values in \eqref{eq:nse_connection_lyapunov_perron}
must agree with the pairings of
$w(0)=v_0+\partial_{\theta_1}P(\bar\theta_1,0)\theta_1
-\dot\gamma(\bar\theta_2)\theta_2$ from \eqref{eq:nse_connection_derivative}.
For that matter, we define
\begin{equation}\label{eq:nse_connection_parameter_matrix}
 \mathsf M_{j1}\bydef-\langle\eta_j(0),\partial_{\theta_1}P(\bar\theta_1,0)\rangle,\qquad
 \mathsf M_{j2}\bydef\langle\eta_j(0),\dot\gamma(\bar\theta_2)\rangle
    +\int_0^\infty e^{-\bar\lambda_jt}\langle\eta_j(t),b(t)\rangle\dd t , \qquad j = -1, 0.
\end{equation}
 Using Lemma \ref{lem:nse_connection_pairings} and the initial condition $w(0)=v_0+\partial_{\theta_1}P(\bar\theta_1,0)\theta_1
-\dot\gamma(\bar\theta_2)\theta_2$, we obtain that $\theta$ must satisfy
\[
 (\mathsf M\theta)_j=\langle\eta_j(0),v_0\rangle+
 \int_0^\infty e^{-\bar\lambda_jt}
  \bigl(\langle\eta_j(t),f(t)\rangle+\langle r_j(t),w(t)\rangle\bigr)\dd t,
 \qquad j=-1,0.
\]
In particular, $\theta$ is uniquely determined for a given $w$ if $\mathsf M$ is invertible. We suppose for now that $\mathsf M$ is invertible, and show how to recover $w \in X_\alpha$.
 The term containing $r_j$
still depends on $w$, so we write $\theta=\Theta(v_0,f)+\mathsf Rw$,
where $\Theta:E_2\to\R^2$ and $\mathsf R:L^2_\alpha H^1\to\R^2$ are given by
\begin{equation}\label{eq:nse_connection_parameter_data}
 \begin{aligned}
 \Theta(v_0,f)&\bydef\mathsf M^{-1}\left(
       \langle\eta_j(0),v_0\rangle+
       \int_0^\infty e^{-\bar\lambda_jt}\langle\eta_j(t),f(t)\rangle\dd t
       \right)_{j=0,-1},\\
 \mathsf Rw&\bydef\mathsf M^{-1}\left(
       \int_0^\infty e^{-\bar\lambda_jt}\langle r_j(t),w(t)\rangle\dd t
       \right)_{j=0,-1}.
 \end{aligned}
\end{equation}
Substituting $\theta$ in the initial condition allows us to determine $w(0)$ with respect to $v_0$ and $f$, with an error term given by $\mathsf R$. Write $\mathsf R_iw\bydef(\mathsf Rw)_i$ for
$i=1,2$, and set
\begin{equation}\label{eq:nse_connection_boundary_data}
 \begin{alignedat}{2}
 \mathcal V&\colon E_2\to H^0,\quad &(v_0,f)&\mapsto v_0+
 \partial_{\theta_1}P(\bar\theta_1,0)(\Theta(v_0,f))_1
                     -\dot\gamma(\bar\theta_2)(\Theta(v_0,f))_2,\\
 \mathcal V_{\mathsf R}&\colon L^2_\alpha H^1\to H^0,\quad &w&\mapsto
 \partial_{\theta_1}P(\bar\theta_1,0)\mathsf R_1w
                   -\dot\gamma(\bar\theta_2)\mathsf R_2w .
 \end{alignedat}
\end{equation}
In \eqref{eq:nse_connection_lyapunov_perron} we now replace
$\theta_2$ by $(\Theta(v_0,f))_2+\mathsf R_2w$ in every row and
$w(0)$ by $\mathcal V(v_0,f)+\mathcal V_{\mathsf R}w$ when $j\ge1$. In particular, this allows us to recover the usual form $\Psi w = \mathcal S(v_0, f) + \mathcal R w$, where
$\mathcal R\colon L^2_\alpha H^1\to L^2_\alpha(\C^{N_\psi})$ and
$\mathcal S\colon E_2\to L^2_\alpha(\C^{N_\psi})$ are given by
\begin{equation}\label{eq:nse_connection_corrected_operators}
 \begin{aligned}
 (\mathcal Rw)_j&\bydef \mathcal M_j
       \bigl(\langle r_j,w\rangle-\langle\eta_j,b\rangle\mathsf R_2w\bigr)
 +\boldsymbol 1_{\{j\ge1\}}\,e^{\bar\lambda_jt}\langle\eta_j(0),\mathcal V_{\mathsf R}w\rangle,\\
 (\mathcal S(v_0,f))_j&\bydef \mathcal M_j\langle\eta_j,f-b\,(\Theta(v_0,f))_2\rangle
 +\boldsymbol 1_{\{j\ge1\}}\,e^{\bar\lambda_jt}\langle\eta_j(0),\mathcal V(v_0,f)\rangle .
 \end{aligned}
\end{equation}
We summarize these findings in the following result.
\begin{lemma}\label{lem:nse_connection_compatibility}
Every solution of \eqref{eq:nse_connection_derivative} satisfies
\begin{gather}
 \theta=\Theta(v_0,f)+\mathsf Rw,\qquad
 w(0)=\mathcal V(v_0,f)+\mathcal V_{\mathsf R}w,\qquad
 \Psi w=\mathcal S(v_0,f)+\mathcal Rw, \label{eq:nse_return_observations}\\
 w_t+J_{\bar z}w=f-b\,(\Theta(v_0,f))_2-b\,\mathsf R_2w . \label{eq:nse_connection_observations}
\end{gather}
\end{lemma}
\begin{proof}
The equations for $\mathsf M\theta$ give the first identity by
\eqref{eq:nse_connection_parameter_data}. The initial condition then
gives the second identity by \eqref{eq:nse_connection_boundary_data}.
The third follows from the two cases of
\eqref{eq:nse_connection_lyapunov_perron} and
\eqref{eq:nse_connection_corrected_operators}.
Substituting the parameter formula in the evolution equation gives
\eqref{eq:nse_connection_observations}.
\end{proof}
Using the above analysis, we demonstrated that the invertibility of the $2\times2$ matrix $\mathsf{M}$ allows us to recover the equation for $\Psi w$, similarly as for the previous sections.
In addition, integration on the half-line retains the initial value
in \eqref{eq:nse_return_observations}, and
\eqref{eq:nse_connection_observations} contains the term $b\mathsf R_2w$.
It remains to verify the stabilized coercivity inequality and
estimate the operators of Lemma~\ref{lem:nse_connection_compatibility} to bound
$\|w\|_{L^2_\alpha H^1}$. 
\subsection{Stabilized coercivity and the linear inverse}
\label{ssec:nse_connection_inverse}

In the previous section, we established the resolution for $w$ along the adjoint profiles $\Psi w=\mathcal S(v_0,f)+\mathcal Rw$. In the periodic case in Section~\ref{ssec:weak_inverse}, we completed the inverse estimates thanks to the coercivity inequality \eqref{eq:weak_spatial_certificate}. For the connecting orbit, we improve the inverse estimates thanks to a stronger coercivity inequality. Indeed, in practice,  the profiles $\eta_j(t)$ can become nearly parallel
during their backward integration from Floquet data. However,  we can take linear combinations of them
and adjust their scaling after solving for $\Psi w$. Indeed, for any bounded,
piecewise continuous $\mathsf Q\colon[0,\infty)\to\C^{N_\psi\times N_\psi}$, we have
\begin{equation}\label{eq:nse_connection_weighted_observations}
 \mathsf Q\Psi w=\mathsf Q\mathcal S(v_0,f)+\mathsf Q\mathcal Rw,\qquad
 (\mathsf Q(t)\Psi(t)v)_j=\langle\zeta_j(t),v\rangle,\quad
 \zeta_j(t)\bydef\sum_i\mathsf Q_{ji}(t)\eta_i(t).
\end{equation}
Specifically, we now seek $\mathsf Q$ and $c_{\rm conn}>0$ such that, for $t\ge0$ and real $v\in H^1$,
\begin{equation}\label{eq:nse_connection_completed_energy_weighted}
 \langle J_{\bar z}(t)v,v\rangle+|\mathsf Q(t)\Psi(t)v|^2
 =\nu\|v\|_1^2+\langle B(v,\bar z(t)),v\rangle+\sum_j|\langle\zeta_j(t),v\rangle|^2
 \ge c_{\rm conn}\|v\|_1^2 .
\end{equation}
Our goal is therefore to find a suitable $\mathsf Q$ allowing us to obtain a sharp constant $c_{\rm conn}$, while retaining the fixed dimension $N_{\psi}$. On the other hand, modifying $\mathsf{Q}$ in  \eqref{eq:nse_connection_completed_energy_weighted} can also
increase $\|\mathsf Q \mathcal S\|$ and   $\|\mathsf Q\mathcal R\|$ in \eqref{eq:nse_connection_weighted_observations}, hence deteriorating the inverse estimates. In what follows we present a strategy for the construction of $\mathsf{Q}$, aiming at better results than $\mathsf Q = I_{\C^{N_\psi}}$.
\subsubsection{Choice of the weights}
\label{sss:nse_connection_observation_weights}
\label{sss:nse_connection_observation_projection}
\paragraph{Large times}
Recall from \eqref{eq:nse_connection_eta_tail} that
$\eta_j(t)=\bar\psi_j(\tilde\Omega(t+\bar\theta_2))$ for $t\ge t_*$.
For these periodic profiles, \eqref{eq:periodic_shifted_constants} gives the coercivity
bound $(c-C_Be_\Gamma)\|v\|_1^2$ along $\gamma$.
Since $\|\bar z(t)-\gamma(t+\bar\theta_2)\|_0=\|\bar w(t)\|_0\to0$,
we expect these pairings to suffice as the connection returns to the periodic orbit.
We choose $0<t_Q\le t_*$ and set
\begin{equation}\label{eq:nse_connection_Q_identity}
 \mathsf Q(t)=I_{\C^{N_\psi}},\qquad t>t_Q .
\end{equation}
Using \eqref{eq:periodic_shifted_constants} and the transport estimate in \eqref{eq:weak_spatial_bilinear},
we readily obtain the following coercivity estimate for $t>t_*$.
\begin{equation}\label{eq:nse_connection_tail_coercivity_weighted}
 \langle J_{\bar z}(t)v,v\rangle+|\mathsf Q(t)\Psi(t)v|^2
 \ge(c-C_Be_\Gamma-C_*\|\bar w(t)\|_0)\|v\|_1^2,\qquad t>t_* .
\end{equation}
Since $\bar w$ is exponentially decaying, if $t_*$ is large enough, the above provides a good coercivity constant $c_{\rm conn}$ for $t>t_*$.
We now focus on the finite excursion $[0,t_*]$, on which $\mathsf Q$ allows us to improve the coercivity inequality.
\paragraph{The finite excursion.}
Consider a partition of $[0,t_Q]$ into intervals $\mathcal I_p$.
In order to illustrate our construction of $\mathsf Q$, suppose that $\eta_j$ and $\eta_k$ with $j\ne k$ are nearly parallel on
$\mathcal I_p$, in the sense that for some small $\varepsilon>0$,
\[
 \inf_{\beta\in\C}\|\eta_j(t)-\beta\eta_k(t)\|_{-1}\le\varepsilon\|\eta_j(t)\|_{-1},
 \qquad t\in\mathcal I_p .
\]
Fix $s_p\in\mathcal I_p$ with $\eta_k(s_p)\ne0$. The minimizer at $s_p$ is
$\beta=\langle\eta_j(s_p),\eta_k(s_p)\rangle_{H^{-1}}/\|\eta_k(s_p)\|_{-1}^2$,
where $\langle\cdot,\cdot\rangle_{H^{-1}}$ is the $H^{-1}$ inner product, linear in its first argument.
At $s_p$, we can rescale the orthogonal component $\eta_j(s_p)-\beta\eta_k(s_p)$ by a factor $g\ge1$.
To extend this choice on $\mathcal I_p$ with rate $\bar\lambda_j$, we use the following identity from
\eqref{eq:nse_connection_adjoint_residual},
\begin{equation}\label{eq:nse_connection_observation_rate_shift}
 (\partial_t-J_{\bar z}^*-\bar\lambda_k)
 \bigl[e^{(\bar\lambda_k-\bar\lambda_i)(t-t_*)}\eta_i(t)\bigr]
 =e^{(\bar\lambda_k-\bar\lambda_i)(t-t_*)}r_i(t).
\end{equation}
In particular, multiplying $\eta_k$ by $e^{(\bar\lambda_j-\bar\lambda_k)(t-s_p)}$ gives it a rate $\bar\lambda_j$
and preserves its value at $s_p$. We can therefore take
\[
 \zeta_j(t)=g\bigl(\eta_j(t)-\beta\,e^{(\bar\lambda_j-\bar\lambda_k)(t-s_p)}\eta_k(t)\bigr).
\]
In this example we keep $\zeta_k=\eta_k$ and take $\zeta_i=\eta_i$ for $i\ne j,k$ on $\mathcal I_p$.
To see the effect in \eqref{eq:nse_connection_completed_energy_weighted}, take a real $v\in H^1$ with $\langle\eta_k(s_p),v\rangle=0$. Then
\[
 \begin{aligned}
 |\langle\eta_j(s_p),v\rangle|
 &=|\langle\eta_j(s_p)-\beta\eta_k(s_p),v\rangle|
 \le\varepsilon\|\eta_j(s_p)\|_{-1}\|v\|_1,\\
 |\mathsf Q(s_p)\Psi(s_p)v|^2-|\Psi(s_p)v|^2
 &=(g^2-1)|\langle\eta_j(s_p),v\rangle|^2 .
 \end{aligned}
\]
The part of $\eta_j(s_p)$ parallel to $\eta_k(s_p)$ gives a multiple of a pairing we already have. Subtracting it allows us to amplify only the orthogonal component.
More generally, for fixed $k$, \eqref{eq:nse_connection_observation_rate_shift} lets us combine a given profile
$\eta_i$ at a common rate $\bar\lambda_k$. This motivates the following form for $\mathsf Q$
\begin{equation}\label{eq:nse_connection_Q_excursion}
 \mathsf Q_{ji}(t)=\sum_{k=-1}^{N_\psi-2}\widehat{\mathsf Q}_{jik}(t)
 e^{(\bar\lambda_k-\bar\lambda_i)(t-t_*)},\qquad t\in\mathcal I_p,\quad -1\le i,j\le N_\psi-2 .
\end{equation}
We take the $\widehat{\mathsf Q}_{jik}(t)$ to be polynomials on each interval.
By \eqref{eq:nse_connection_weighted_observations}, the preceding choice for $\zeta_j$
corresponds to the constant coefficients
\[
 \widehat{\mathsf Q}_{jjj}=g,\qquad
 \widehat{\mathsf Q}_{jkj}=-g\beta\,e^{-(\bar\lambda_j-\bar\lambda_k)(s_p-t_*)},
\]
with all other coefficients in row $j$ set to zero. In general, we might compute the singular values and vectors associated to the profiles $\eta_j$ at a given $s_p$, and follow similar ideas to construct the entries of $\mathsf Q$.

Once the matrix $\mathsf Q$ is fixed on $[0,t_Q]$, we verify the coercivity inequality along the excursion
using the same strategy as the one developed in Section~\ref{ssec:periodic_certificates}.
On intervals where we use the matrix test \eqref{eq:periodic_spatial_finite_positivity}, we take
$\bar z_{\rm c}$, $\zeta_j$ and $c_{\rm f}$ in place of $\bar\Gamma$, $\bar\psi_j$ and $c$
in Lemma~\ref{lem:periodic_spatial_certificate}, with $C_Be_\Gamma<c_{\rm f}<\nu$.
\paragraph{Comparison with the periodic orbit.}
At $t_*$, the profiles $\eta_j$ coincide with the periodic profiles by \eqref{eq:nse_connection_eta_tail}.
For $t<t_*$, they are obtained by the backward integration \eqref{eq:nse_connection_eta_reversed}.
We seek $t_Q$ such that these profiles still give the lower bound
$c_{\rm f}-C_Be_\Gamma$ with $\mathsf Q=I$ on $(t_Q,t_*]$.
We therefore compare the pairings with $\eta_j(t)$ to those with
$\bar\psi_j(\tilde\Omega(t+\bar\theta_2))$. Our objective is to retain the same coercivity constant with limited additional computations.

Fix $\varepsilon>0$, an interval $\mathcal I\subset(t_Q,t_*]$ and $v \in H^1$. For the periodic pairing
$a=\langle\bar\psi_j(\tilde\Omega(t+\bar\theta_2)),v\rangle$ and $b=\langle\eta_j(t),v\rangle$,
we want to use Young's inequality in the form $|a|^2\le |b|^2+\varepsilon^{-1}|\sqrt{1+\varepsilon}\,a-b|^2$
to keep the term $|\Psi(t)v|^2$ unscaled. Summing over $j$ and using spatial duality gives,
for real $v\in H^1$,
\begin{equation}\label{eq:nse_connection_return_profile_loss}
 \begin{aligned}
 \sum_j|\langle\bar\psi_j(\tilde\Omega(t+\bar\theta_2)),v\rangle|^2
 &\le |\Psi(t)v|^2+\varepsilon^{-1}\delta(t)^2\|v\|_1^2,\\
 \delta(t)^2&\bydef\sum_{j=-1}^{N_\psi-2}
 \|\eta_j(t)-\sqrt{1+\varepsilon}\,\bar\psi_j(\tilde\Omega(t+\bar\theta_2))\|_{-1}^2 .
 \end{aligned}
\end{equation}
Furthermore, using \eqref{eq:weak_spatial_bilinear} combined with \eqref{eq:nse_connection_return_profile_loss}, we deduce from the
periodic estimate \eqref{eq:periodic_shifted_constants} that
\begin{equation}\label{eq:nse_connection_return_coercivity}
 \langle J_{\bar z}(t)v,v\rangle+|\Psi(t)v|^2
 \ge\big(c-C_Be_\Gamma-C_*\|\bar w(t)\|_0-\varepsilon^{-1}\delta(t)^2\big)\|v\|_1^2 .
\end{equation}
To retain the lower bound $c_{\rm f}-C_Be_\Gamma$ with $\mathsf Q=I$, it thus suffices to
choose $t_Q$ so that every interval $\mathcal I$ of a partition of $(t_Q,t_*]$ satisfies
\begin{equation}\label{eq:nse_connection_return_threshold}
 \sup_{t\in\mathcal I}\big(C_*\|\bar w(t)\|_0+\varepsilon^{-1}\delta(t)^2\big)\le c-c_{\rm f}.
\end{equation}
The above reasoning can also help choose $\mathsf Q$ for times smaller but close to $t_Q$. Indeed,
letting $\mathcal I_p=[a,b]\subset[0,t_Q]$, we might want to choose $\mathsf Q$ in such a way that $\zeta_j(t)$ approximates
$\sqrt{1+\varepsilon}\,\bar\psi_j(\tilde\Omega(t+\bar\theta_2))$ in $H^{-1}$ throughout $\mathcal I_p$. Then, using the above Young's inequality, we can retain the same coercivity constant $c_{\rm f}-C_Be_\Gamma$ on $\mathcal I_p$.
Specifically, fixing $s_p=(a+b)/2$, 
we fit polynomials of degree at most $D$ to reduce
\[
 \big\|\zeta_j^{(\ell)}(s_p)-\sqrt{1+\varepsilon}\,\tilde\Omega^\ell
       \bar\psi_j^{(\ell)}(\tilde\Omega(s_p+\bar\theta_2))\big\|_{-1},\qquad 0\le\ell\le D .
\]
With the resulting $\mathsf Q$, we verify
\eqref{eq:nse_connection_return_threshold} on all of $\mathcal I_p$, with a reduced amount of additional computations. 
\paragraph{Coercivity verification}
On the remaining intervals of $[0,t_*]$, we follow the analysis derived in Section \ref{ssec:periodic_certificates} in order to obtain a lower bound 
$c_{\rm f}$ along the computational connection $\bar z_{\rm c}$, leading to $c_{\rm f}-C_Be_\Gamma$ along $\bar z$
by \eqref{eq:nse_orbit_split} and \eqref{eq:weak_spatial_bilinear}. We thus obtain
\begin{equation}\label{eq:nse_connection_finite_coercivity_weighted}
 \langle J_{\bar z}(t)v,v\rangle+|\mathsf Q(t)\Psi(t)v|^2
 \ge(c_{\rm f}-C_Be_\Gamma)\|v\|_1^2,\qquad 0\le t\le t_* .
\end{equation}
Together with \eqref{eq:nse_connection_tail_coercivity_weighted} for $t>t_*$, this proves
\eqref{eq:nse_connection_completed_energy_weighted} with
\begin{equation}\label{eq:nse_connection_global_coercivity}
 c_\infty\bydef c-C_Be_\Gamma-C_*\sup_{t\ge t_*}\|\bar w(t)\|_0,\qquad
 c_{\rm conn}\bydef\min\{c_{\rm f}-C_Be_\Gamma,c_\infty\},
\end{equation}
provided that $c_\infty>0$. We bound the supremum using \eqref{eq:nse_connection_tail_representation}.
\begin{remark}\label{rem:nse_connection_weight_selection}
If a subfamily of the $\bar\psi_j$ already gives \eqref{eq:weak_spatial_certificate}
with constant $c$, we can restrict both sums in \eqref{eq:nse_connection_return_profile_loss}
to the same indices. Indeed, the corresponding terms $|\langle\zeta_j(t),v\rangle|^2$ in
\eqref{eq:nse_connection_completed_energy_weighted} sum to at most $|\mathsf Q(t)\Psi(t)v|^2$.
\end{remark}
\subsubsection{Bounds from the approximate adjoint data}
\label{sss:nse_connection_adjoint_bounds}
In the previous section, we explained how to verify the coercivity inequality \eqref{eq:nse_connection_completed_energy_weighted} with a suitable choice of $\mathsf Q$. We now estimate the operators in Lemma~\ref{lem:nse_connection_compatibility} to bound $\|w\|_{L^2_\alpha H^1}$.
Similarly as what was achieved in the periodic case, we still need to provide explicit estimates for the operators in \eqref{eq:nse_connection_parameter_data},
as they enter all three identities in \eqref{eq:nse_return_observations}. Since all operators are defined explicitly, we provide computable formulas. 

We start with the operator $\Theta$, given in \eqref{eq:nse_connection_parameter_data}, and mapping $E_2$ to $\R^2$.
 In the forcing integral, we pair $e^{\alpha t}f(t)$
with $e^{-(\alpha+\bar\lambda_j)t}\eta_j(t)$ in $H^{-1}$--$H^1$
duality. Taking the Euclidean norm of the two rows and the sum norm
of the resulting parameter vector gives
\begin{equation}\label{eq:nse_connection_parameter_norms}
 \begin{aligned}
 K_\Theta&\bydef\|\mathsf M^{-1}\|_{\ell^2\to\ell^1}
 \max\left\{\left(\sum_{j\in\{0,-1\}}\|\eta_j(0)\|_0^2\right)^{1/2},
 \left(\sum_{j\in\{0,-1\}}\int_0^\infty
          e^{-2(\alpha+\bar\lambda_j)t}\|\eta_j(t)\|_1^2\dd t\right)^{1/2}\right\},\\
 |\Theta(v_0,f)|&\le K_\Theta\bigl(\|v_0\|_0+\|f\|_{L^2_\alpha H^{-1}}\bigr).
 \end{aligned}
\end{equation}
We now switch to the operator $\mathsf R$ in \eqref{eq:nse_connection_parameter_data}. Following the estimation of $\Theta$,
we use the same weighted inequalities with $r_j$. We obtain
\begin{equation}\label{eq:nse_connection_parameter_residual_norm}
 \|\mathsf R\|_{L^2_\alpha H^1\to\R^2}
 \le\|\mathsf M^{-1}\|_{\ell^2\to\ell^1}
 \left(\sum_{j\in\{0,-1\}}\int_0^\infty e^{-2(\alpha+\bar\lambda_j)t}
                         \|r_j(t)\|_{-1}^2\dd t\right)^{1/2}.
\end{equation}
Recalling that $\alpha+\bar\lambda_j>0$ for $j=0,-1$, the integral is
finite with $r_j$ bounded in $H^{-1}$. In particular the periodic term
in \eqref{eq:nse_connection_tail_defects} is allowed to persist at
infinity.

Continuing, 
 we now treat the initial value $w(0)$ for the stable terms of
\eqref{eq:nse_connection_corrected_operators}. Its dependence on $w$
is given through the operator $\mathcal V_{\mathsf R}$ in
\eqref{eq:nse_return_observations}, so we can bound this part using
the $L^2_\alpha H^1$ norm of $w$. Define
\begin{equation}\label{eq:nse_connection_boundary_bound}
 K_{\mathcal V}\bydef1+K_\Theta\max\left\{ \|\partial_{\theta_1}P(\bar\theta_1,0)\|_0, \|\dot\gamma(\bar\theta_2)\|_0\right\}.
\end{equation}
From \eqref{eq:nse_connection_boundary_data} and the sum norm of the
parameters we obtain $\|\mathcal V\|_{E_2\to H^0}\le K_{\mathcal V}$ and
\[
 \|\mathcal V_{\mathsf R}\|_{L^2_\alpha H^1\to H^0}
 \le\max\{\|\partial_{\theta_1}P(\bar\theta_1,0)\|_0,\|\dot\gamma(\bar\theta_2)\|_0\}
                      \|\mathsf R\|_{L^2_\alpha H^1\to\R^2}.
\]
In particular, the last term of $w(0)=\mathcal V(v_0,f)+\mathcal V_{\mathsf R}w$
gives
\begin{equation}\label{eq:nse_connection_initial_trace}
 \|w(0)\|_0\le\|\mathcal V(v_0,f)\|_0
 +\|\mathcal V_{\mathsf R}\|_{L^2_\alpha H^1\to H^0}\|w\|_{L^2_\alpha H^1}.
\end{equation}
We are now in a position to bound the main operators $\mathsf Q\mathcal S$
and $\mathsf Q\mathcal R$ in \eqref{eq:nse_connection_weighted_observations}. First, we note that the scalar kernel bounds
\eqref{eq:nse_connection_green_nonstable} and
\eqref{eq:nse_connection_green_stable} readily apply to the terms involving
$f$, $r_j$ and $b$ in \eqref{eq:nse_connection_corrected_operators}.
Moreover, for $j\ge1$, \eqref{eq:nse_connection_green_stable} gives the
following bound on the stable homogeneous term for
$v=\mathcal V_{\mathsf R}w$ or $v=\mathcal V(v_0,f)$
\[
 \bigl\|e^{\bar\lambda_j\cdot}\langle\eta_j(0),v\rangle\bigr\|_{L^2_\alpha(\C)}
 =\frac{|\langle\eta_j(0),v\rangle|}{\sqrt{2|\alpha+\operatorname{Re}\bar\lambda_j|}}
 \le\frac{\|\eta_j(0)\|_0\|v\|_0}{\sqrt{2|\alpha+\operatorname{Re}\bar\lambda_j|}}.
\]
Taking the Euclidean norm of the resulting row bounds and multiplying
by $\|\mathsf Q\|_{L^\infty}$, the essential supremum of the $\ell^2$
matrix norm, yields
\begin{equation}\label{eq:nse_connection_operator_bounds}
 \begin{aligned}
 \|\mathsf Q\mathcal R\|_{L^2_\alpha H^1\to L^2_\alpha(\C^{N_\psi})}
 &\le\|\mathsf Q\|_{L^\infty}\Biggl[\sum_j\biggl(
       \frac{\|r_j\|_{L^\infty H^{-1}}
           +\|\langle\eta_j,b\rangle\|_{L^2_\alpha}
                     \|\mathsf R_2\|_{L^2_\alpha H^1\to\R}}{|\alpha+\operatorname{Re}\bar\lambda_j|}\\
 &\hspace{6em}+\boldsymbol1_{\{j\ge1\}}(2|\alpha+\operatorname{Re}\bar\lambda_j|)^{-1/2}
      \|\eta_j(0)\|_0\|\mathcal V_{\mathsf R}\|_{L^2_\alpha H^1\to H^0}
 \biggr)^2\Biggr]^{1/2},\\
 \|\mathsf Q\mathcal S\|_{E_2\to L^2_\alpha(\C^{N_\psi})}
 &\le\|\mathsf Q\|_{L^\infty}\Biggl[\sum_j\biggl(
 \frac{\|\eta_j\|_{L^\infty H^1}\bigl(1+\|b\|_{L^2_\alpha H^{-1}}K_\Theta\bigr)}{|\alpha+\operatorname{Re}\bar\lambda_j|}\\
 &\hspace{6em}+\boldsymbol1_{\{j\ge1\}}(2|\alpha+\operatorname{Re}\bar\lambda_j|)^{-1/2}\|\eta_j(0)\|_0K_{\mathcal V}
 \biggr)^2\Biggr]^{1/2},\\
 \|b\,\mathsf R_2\|_{L^2_\alpha H^1\to L^2_\alpha H^{-1}}
 &=\|b\|_{L^2_\alpha H^{-1}}\|\mathsf R_2\|_{L^2_\alpha H^1\to\R},
 \end{aligned}
\end{equation}
Note that the products with $b$ use only the second components of $\Theta$ and $\mathsf R$. In practice, we might want to provide a separate estimate for these second components, yielding sharper estimates. Such an option is presented in Appendix~\ref{app:nse_parameter_components}.
\subsubsection{The weighted energy estimate}
Using the previous analysis, we are now in a position to estimate 
the norm $\|w\|_{L^2_\alpha H^1}$, where $w$ satisfies
\eqref{eq:nse_connection_derivative}.
For the periodic orbit, the time derivative on $\mathbb T$ vanished on integration over a
period. On the half-line, \eqref{eq:nse_connection_trace} gives
$e^{2\alpha t}\|w(t)\|_0^2\to0$ as $t\to\infty$ and leaves the
endpoint at $t=0$. Hence
\begin{equation}\label{eq:nse_connection_weighted_integration}
 \int_0^\infty e^{2\alpha t}\langle w_t,w\rangle\dd t
 =-\tfrac12\|w(0)\|_0^2-\alpha\|w\|_{L^2_\alpha H^0}^2
 \ge-\tfrac12\|w(0)\|_0^2-\tfrac\alpha2\|w\|_{L^2_\alpha H^1}^2.
\end{equation}
The last inequality uses $\|w(t)\|_0^2\le\tfrac12\|w(t)\|_1^2$.
In the spatial pairing, $\langle B(\bar z,w),w\rangle=0$, so
$\langle J_{\bar z}w,w\rangle=\nu\|w\|_1^2+\langle B(w,\bar z),w\rangle$.
Thus, pairing the evolution equation in
\eqref{eq:nse_connection_derivative} with $w$ and using
\eqref{eq:nse_connection_completed_energy_weighted}, we obtain
\begin{equation}\label{eq:nse_connection_initial_energy}
 (c_{\rm conn}-\alpha/2)\|w\|_{L^2_\alpha H^1}^2
 \le\|\mathsf Q\Psi w\|_{L^2_\alpha(\C^{N_\psi})}^2
 +\int_0^\infty e^{2\alpha t}\langle f-b\theta_2,w\rangle\dd t
 +\tfrac12\|w(0)\|_0^2.
\end{equation}
Substituting \eqref{eq:nse_connection_weighted_observations} and
\eqref{eq:nse_return_observations} in this inequality
gives a quadratic inequality for $\|w\|_{L^2_\alpha H^1}$. In its
constant and linear coefficients we keep the terms involving
$(v_0,f)$, including the combined forcing
$f-b\,(\Theta(v_0,f))_2$. We will use these coefficients for the
Newton correction at $(v_0,f)=F(\bar\theta,\bar w)$.

\begin{lemma}\label{lem:nse_connection_tail_energy}
Suppose \eqref{eq:nse_connection_completed_energy_weighted} holds. For
$(v_0,f)$ in \eqref{eq:nse_connection_derivative}, set
\[
 \begin{aligned}
 q_0[v_0,f]&\bydef\|\mathsf Q\mathcal S(v_0,f)\|_{L^2_\alpha(\C^{N_\psi})}^2
                                      +\tfrac12\|\mathcal V(v_0,f)\|_0^2,\\
 q_1[v_0,f]&\bydef\|f-b\,(\Theta(v_0,f))_2\|_{L^2_\alpha H^{-1}}
 +2\|\mathsf Q\mathcal R\|_{L^2_\alpha H^1\to L^2_\alpha(\C^{N_\psi})}
                         \|\mathsf Q\mathcal S(v_0,f)\|_{L^2_\alpha(\C^{N_\psi})}\\
 &\quad+\|\mathcal V_{\mathsf R}\|_{L^2_\alpha H^1\to H^0}\|\mathcal V(v_0,f)\|_0,\\
 q_2&\bydef\|\mathsf Q\mathcal R\|_{L^2_\alpha H^1\to L^2_\alpha(\C^{N_\psi})}^2
 +\|b\mathsf R_2\|_{L^2_\alpha H^1\to L^2_\alpha H^{-1}}
 +\tfrac12\|\mathcal V_{\mathsf R}\|_{L^2_\alpha H^1\to H^0}^2.
 \end{aligned}
\]
The operators $\mathcal R,\mathcal S$ include the stable initial terms
in \eqref{eq:nse_connection_corrected_operators}.
Every solution of \eqref{eq:nse_connection_derivative} in $E_1$ satisfies,
with $x=\|w\|_{L^2_\alpha H^1}$,
\begin{equation}\label{eq:nse_connection_tail_energy}
 \Bigl(c_{\rm conn}-\frac\alpha2-q_2\Bigr)x^2\le q_1[v_0,f]\,x+q_0[v_0,f].
\end{equation}
\end{lemma}
\begin{proof}
Put $x=\|w\|_{L^2_\alpha H^1}$ and substitute
\eqref{eq:nse_connection_weighted_observations} and
\eqref{eq:nse_return_observations} in \eqref{eq:nse_connection_initial_energy}.
Using \eqref{eq:nse_connection_initial_trace} and spatial duality in
the forcing integral gives
\[
 \begin{aligned}
 (c_{\rm conn}-\alpha/2)x^2
 &\le\left(\|\mathsf Q\mathcal R\|_{L^2_\alpha H^1\to L^2_\alpha(\C^{N_\psi})}\,x
            +\|\mathsf Q\mathcal S(v_0,f)\|_{L^2_\alpha(\C^{N_\psi})}\right)^2\\
 &+\|f-b\,(\Theta(v_0,f))_2\|_{L^2_\alpha H^{-1}}x
     +\|b\mathsf R_2\|_{L^2_\alpha H^1\to L^2_\alpha H^{-1}}x^2
     +\tfrac12\bigl(\|\mathcal V(v_0,f)\|_0
           +\|\mathcal V_{\mathsf R}\|_{L^2_\alpha H^1\to H^0}x\bigr)^2 .
 \end{aligned}
\]
Expanding the squares and collecting powers of $x$ gives
\eqref{eq:nse_connection_tail_energy}.
\end{proof}
\subsubsection{The full linear inverse}
Finally, using Lemma \ref{lem:nse_connection_tail_energy}, we can now provide the full inverse estimates.
To bound the inverse on all of $E_2$, we now bound the coefficients
of \eqref{eq:nse_connection_tail_energy} by the norm of $(v_0,f)$.
The larger root yields a bound in $L^2_\alpha H^1$ for $w$. Then, the parameter
equations, assuming the invertibility of $\mathsf{M}$, give an estimate for $|\theta|$, and the evolution equation gives
$\|w_t\|_{L^2_\alpha H^{-1}}$ once $J_{\bar z}$ is bounded (similarly as for the periodic orbit case). In particular, the estimation of $J_{\bar z}$ follows readily from the proof
of Lemma~\ref{lem:periodic_operator_certificate}. Combining it with \eqref{eq:nse_orbit_split}, we get
\begin{equation}\label{eq:nse_connection_jacobian_bound}
 \|J_{\bar z}(t)v\|_{-1}\le C_{J_{\bar z}}\|v\|_1,\qquad
 C_{J_{\bar z}}\bydef\nu+\frac12\sup_{t\ge0}\sum_{p'\in\J'}|(\bar z_{\rm c})_{p'}(t)|
 +(1+\sqrt2)C_Be_\Gamma ,
\end{equation}
where $\bar z_{\rm c}(t)$ is a spatial polynomial. In practice, the temporal
supremum is enclosed on the Chebyshev intervals and on the exponential tail
using \eqref{eq:nse_connection_tail_representation}. We conclude our analysis by presenting the derived results in the following proposition.
\begin{proposition}\label{prop:nse_connection_inverse}
Suppose Proposition~\ref{prop:nse_floquet_count} applies to $\alpha$,
$\mathsf M$ of \eqref{eq:nse_connection_parameter_matrix} is invertible, and
\eqref{eq:nse_connection_completed_energy_weighted} holds. Set
\[
 \begin{aligned}
 q_0&\bydef\|\mathsf Q\mathcal S\|_{E_2\to L^2_\alpha(\C^{N_\psi})}^2
                                      +\tfrac12K_{\mathcal V}^2,\\
 q_1&\bydef1+\|b\|_{L^2_\alpha H^{-1}}K_\Theta
       +2\|\mathsf Q\mathcal R\|_{L^2_\alpha H^1\to L^2_\alpha(\C^{N_\psi})}
          \|\mathsf Q\mathcal S\|_{E_2\to L^2_\alpha(\C^{N_\psi})}
       +\|\mathcal V_{\mathsf R}\|_{L^2_\alpha H^1\to H^0}K_{\mathcal V}.
 \end{aligned}
\]
If $q_2<c_{\rm conn}-\alpha/2$, with $q_2$ from Lemma~\ref{lem:nse_connection_tail_energy}, define
\[
 \begin{aligned}
 K_{L^2_\alpha H^1}&\bydef
 \frac{q_1+\sqrt{q_1^2+4(c_{\rm conn}-\alpha/2-q_2)q_0}}
      {2(c_{\rm conn}-\alpha/2-q_2)},\\
 K_F&\bydef{}K_\Theta+\|\mathsf R\|_{L^2_\alpha H^1\to\R^2}K_{L^2_\alpha H^1}\\
 &+\Bigl[K_{L^2_\alpha H^1}^2+
 \Bigl(1+\|b\|_{L^2_\alpha H^{-1}}K_\Theta
 +(C_{J_{\bar z}}+\|b\mathsf R_2\|_{L^2_\alpha H^1\to L^2_\alpha H^{-1}})
 K_{L^2_\alpha H^1}\Bigr)^2\Bigr]^{1/2},
 \end{aligned}
\]
where $C_{J_{\bar z}}$ is given by
\eqref{eq:nse_connection_jacobian_bound}. Then
$DF(\bar\theta,\bar w):E_1\to E_2$ is an isomorphism and
\begin{equation}\label{eq:nse_connection_inverse_bound}
 \|DF(\bar\theta,\bar w)^{-1}\|_{E_2\to E_1}
 \le K_F.
\end{equation}
\end{proposition}
\begin{proof}
For a solution in $X_\alpha$, the definitions give
$q_0[v_0,f]\le q_0\|(v_0,f)\|_{E_2}^2$ and
$q_1[v_0,f]\le q_1\|(v_0,f)\|_{E_2}$. Since $c_{\rm conn}-\alpha/2-q_2>0$,
the larger root of the quadratic inequality \eqref{eq:nse_connection_tail_energy} gives
$\|w\|_{L^2_\alpha H^1}\le K_{L^2_\alpha H^1}\|(v_0,f)\|_{E_2}$.
The parameter identity $\theta=\Theta(v_0,f)+\mathsf Rw$ in
\eqref{eq:nse_return_observations}, obtained by inverting $\mathsf M$, bounds
$|\theta|$ by
$(K_\Theta+\|\mathsf R\|_{L^2_\alpha H^1\to\R^2}K_{L^2_\alpha H^1})\|(v_0,f)\|_{E_2}$.
Finally, \eqref{eq:nse_connection_observations} recovers the weak derivative:
\[
 \|w_t\|_{L^2_\alpha H^{-1}}
 \le\|f-b\,(\Theta(v_0,f))_2\|_{L^2_\alpha H^{-1}}
 +(C_{J_{\bar z}}+\|b\mathsf R_2\|_{L^2_\alpha H^1\to L^2_\alpha H^{-1}})
                                      \|w\|_{L^2_\alpha H^1}.
\]
The sum norm on $E_1$ gives the bound $K_F$. In particular, for
$v_0=0$ and $f=0$ the bounds give $w=0$ and $\theta=0$, proving
injectivity.

For surjectivity, let $\phi_0(t)=\dot\gamma(t+\bar\theta_2)$ and
$\phi_{-1}(t)=\tilde V(\tilde\Omega(t+\bar\theta_2))$ be the neutral and
unstable Floquet profiles. With $\mathsf M$ from
\eqref{eq:nse_connection_parameter_matrix}, we define the following linear operator
$\mathcal L_0:E_1\to E_2$ by
\[
 \mathcal L_0(\theta,w)\bydef
 \Bigl(w(0)+\sum_{j=0,-1}(\mathsf M\theta)_j\phi_j(0),
       \ w_t+\tilde J(\tilde\Omega(\cdot+\bar\theta_2))w\Bigr).
\]
Our goal is to write $DF(\bar \theta, \bar w) = \mathcal L_0 + \mathcal K$, with $\mathcal L_0 : E_1 \to E_2$ invertible and with $\mathcal K$ relatively compact with respect to $\mathcal L_0$. Using the Fredholm alternative, this will prove surjectivity.
For each $\theta$, $\mathcal L_0(\theta,w)=(v_0,f)$ is a linear
parabolic Cauchy problem with a unique solution on every bounded interval
\cite[Chapter~III, Section~1]{temam1977}. Our goal is to prove that $w \in X_\alpha$ for a uniquely chosen $\theta$.

By Proposition~\ref{prop:nse_floquet_count},
the two Floquet exponents $0$ and $\tilde \lambda_{-1}$ are simple. Let us denote by
$\tilde \psi_j$, $j=-1,0$, the associated $T$-periodic eigenfunctions of the adjoint Floquet problem
\[
 \partial_t\tilde\psi_j
 =\tilde J(\tilde\Omega(t+\bar\theta_2))^*\tilde\psi_j
   +\tilde\lambda_j\tilde\psi_j,\qquad \tilde\lambda_0=0,\qquad j=0,-1.
\]
These profiles are bounded in $H^1$ by parabolic smoothing, can be normalized to satisfy
$\langle\tilde\psi_j(t),\phi_i(t)\rangle=\delta_{ji}$, and vanish in pairing
with the stable subspace \cite[Theorem~7.2.3]{henry1981}. In particular, we have a decomposition
$w = w_u + w_s$ where $w_u =\sum_{j=0,-1}\langle\tilde\psi_j,w\rangle\phi_j$
is the component of $w$ on the neutral and unstable subspaces and $w_s = w-w_u$
is the stable one.

We first prove that $w_u \in X_\alpha$. 
Using that $\tilde\psi_j$ and $\phi_j$ are exact profiles, the adjoint residual
for $\mathcal L_0$ vanishes, and the scalar equation
\eqref{eq:nse_connection_scalar_observation} becomes
\begin{equation}\label{eq:nse_connection_reference_scalar}
 (\partial_t-\tilde\lambda_j)\langle\tilde\psi_j,w\rangle
 =\langle\tilde\psi_j,f\rangle,\qquad j=0,-1.
\end{equation}
Then, using the Lyapunov--Perron formula \eqref{eq:nse_connection_green_nonstable}
and the initial condition in $\mathcal L_0$, $w_u \in X_\alpha$ if and only if
\begin{equation}\label{eq:nse_connection_reference_matching}
 \begin{aligned}
 \langle\tilde\psi_j(t),w(t)\rangle
 &=-\int_t^\infty e^{\tilde\lambda_j(t-s)}
                         \langle\tilde\psi_j(s),f(s)\rangle\dd s,\\
 (\mathsf M\theta)_j
 &=\langle\tilde\psi_j(0),v_0\rangle+
           \int_0^\infty e^{-\tilde\lambda_js}
                          \langle\tilde\psi_j(s),f(s)\rangle\dd s,
 \qquad j=0,-1 .
 \end{aligned}
\end{equation}
The second identity determines $\theta$ uniquely since $\mathsf M$
is invertible. With this choice, scalar Cauchy uniqueness gives the first identity for the
Cauchy solution. The Green bound in \eqref{eq:nse_connection_green_nonstable},
with $\tilde\lambda_j$ in place of $\bar\lambda_j$, gives
\[
 \|\langle\tilde\psi_j,w\rangle\|_{L^2_\alpha(\C)}
 \le\frac{\|\langle\tilde\psi_j,f\rangle\|_{L^2_\alpha(\C)}}{\alpha+\tilde\lambda_j}
 \le\frac{\|\tilde\psi_j\|_{L^\infty H^1}\|f\|_{L^2_\alpha H^{-1}}}{\alpha+\tilde\lambda_j},
 \qquad j=0,-1 .
\]
By \eqref{eq:nse_connection_reference_scalar}, the time derivative of each
pairing also belongs to $L^2_\alpha(\C)$. Since the $\phi_j$ are smooth and
periodic, it follows that $w_u\in X_\alpha$.

It remains to obtain $w\in X_\alpha$ for this choice of $\theta$.
The generator $\alpha I-\tilde J(\tilde\Omega(t+\bar\theta_2))$ for $e^{\alpha t}w$ has domain $H^1$ on $H^{-1}$.
By Lemma~\ref{lem:weak_low_regular_transport}, its transport term is smooth and periodic in $\mathcal L(H^0,H^{-1})$. Since $\|v\|_0^2\le\|v\|_{-1}\|v\|_1$, this term has arbitrarily small relative bound with respect to $\nu\Delta$. Thus \cite[Lemma~4.1]{digiorgio2005optimal} gives the sectoriality and time regularity required for the half-line estimate, with trace space $(H^{-1},H^1)_{1/2,2}=H^0$.

By Proposition~\ref{prop:nse_floquet_count} the shifted period map has spectral radius less than one on the stable subspace. This also holds on $H^{-1}$ since the period map smooths into $H^0$. Its powers give exponential decay on the stable subspace, uniformly between returns by periodicity. In the two remaining directions the backward evolution decays at rates $\alpha+\tilde\lambda_j$, $j=0,-1$. This gives the exponential dichotomy required in \cite[Theorem~2.4]{digiorgio2005optimal}. The compatibility conditions on $w(0)$ are precisely \eqref{eq:nse_connection_reference_matching} at $t=0$. With $p=2$, (2.21)--(2.23) of that theorem give $e^{\alpha\cdot}w\in L^2(0,\infty;H^1)\cap H^1(0,\infty;H^{-1})$, hence $w\in X_\alpha$.
 Conversely, any solution in $X_\alpha$ must satisfy
the two scalar conditions in \eqref{eq:nse_connection_reference_matching},
which fix $\theta$ and hence $w$ by Cauchy uniqueness, so
$\mathcal L_0 : E_1 \to E_2$ is an isomorphism.

We now prove that $\mathcal K$ is relatively compact with $\mathcal L_0$.
By \eqref{eq:nse_connection_derivative}, $\mathcal K=DF(\bar\theta,\bar w)-\mathcal L_0$ is given by
\[
 \mathcal K(\theta,w)=
 \Bigl(-\partial_{\theta_1}P(\bar\theta_1,0)\theta_1
       +\dot\gamma(\bar\theta_2)\theta_2-\sum_{j=0,-1}(\mathsf M\theta)_j\phi_j(0),
       \ B(\bar w,w)+B(w,\bar w)+b\theta_2\Bigr).
\]
First, note that the map $(\theta,w)\mapsto\mathcal K(\theta,0)$ has finite rank. Then, on a finite interval $[0,a]$, the transport map $w\mapsto B(\bar w,w)+B(w,\bar w)$
is relatively compact by Lemma~\ref{lem:weak_low_regular_transport}, local boundedness
of $\bar w$ in $H^1$ and the Aubin--Lions embedding into $L^2(0,a;H^0)$~\cite[Corollary~4, p.~85]{simoncompact}.
On $(a,\infty)$, its operator norm is bounded by
$(1+\sqrt2)C_*\sup_{t\ge a}\|\bar w(t)\|_0$ by
\eqref{eq:nse_connection_transport}. This tends to zero by
\eqref{eq:nse_connection_trace}. Thus $DF(\bar\theta,\bar w)$ is a
compact perturbation of $\mathcal L_0$, and injectivity gives
surjectivity by the Fredholm alternative.
\end{proof}

\subsection{Existence and transversality}
\label{ssec:nse_connection_validation}

\subsubsection{The candidate residual}
Now that the inverse estimates have been established, we focus on the bound of the Newton
correction $DF(\bar\theta,\bar w)^{-1}F(\bar\theta,\bar w)$, corresponding to the bound $Y$ in Theorem \ref{thm:newton}.
Similarly as for the above existence problems, we retain the estimates of \eqref{eq:nse_connection_parameter_data} for accuracy. We therefore retain both components
$(\bar v_0,\bar f)=F(\bar\theta,\bar w)$ of the residual in the inverse
calculation, where
\begin{equation}\label{eq:nse_connection_newton_datum}
 \bar v_0=\bar w(0)+\gamma(\bar\theta_2)-P(\bar\theta_1,0),\qquad \bar f(t)=\partial_t\bar w(t) +\tilde J\bigl(\tilde\Omega(t+\bar\theta_2)\bigr)\bar w(t) +B(\bar w(t),\bar w(t)),\qquad\text{a.e. }t>0.
\end{equation}
Introducing the approximate periodic orbit $\bar \Gamma$, we define the approximate part of the residual $\bar f_{\rm c}$ as 
$\bar f_{\rm c}\bydef\partial_t\bar w+
\bar J(\tilde\Omega(\cdot+\bar\theta_2))\bar w+B(\bar w,\bar w)$.
Using \eqref{eq:nse_orbit_split} and \eqref{eq:nse_connection_transport}, we readily get
\begin{equation}\label{eq:nse_connection_residual_error}
 \|\bar f-\bar f_{\rm c}\|_{L^2_\alpha H^{-1}}
 \le(1+\sqrt2)C_Be_\Gamma\|\bar w\|_{L^2_\alpha H^1}.
\end{equation}
To compute $\bar f_{\rm c}$ on each $[t_{i-1},t_i]$, we use the Chebyshev
pieces of $\bar w$ in \eqref{eq:nse_connection_time_representation} and
convert $\bar\Gamma(\tilde\Omega(t+\bar\theta_2))$ to the same basis.
The Fourier--Chebyshev conversion, with its remainder bound, is given in
Appendix~\ref{app:nse_fourier_chebyshev}, equation~\eqref{eq:nse_connection_fourier_chebyshev_error}. By
\eqref{eq:nse_connection_tail_representation}, the terms of $\bar f_{\rm c}$ on the exponential tail
are decaying exponentials times trigonometric polynomials. We bound their
$L^2_\alpha H^{-1}$ norms by \eqref{eq:nse_connection_residual_period_sum}.

For the initial component we set
$\bar v_{0,{\rm c}}\bydef\bar w(0)+\bar\Gamma(\tilde\Omega\bar\theta_2)-\bar P(\bar\theta_1,0)$.
The orbit error enters at $\tilde\Omega\bar\theta_2$ and also in
$\tilde P_0=\tilde\Gamma$ at time zero. Using
\eqref{eq:periodic_trace_enclosure} and \eqref{eq:weak_trace_bilinear}
therefore gives
\begin{equation}\label{eq:nse_connection_matching_residual_error}
 \begin{aligned}
 \|\bar v_0-\bar v_{0,{\rm c}}\|_0
 &\le2C_te_\Gamma+C_t\sum_{k\ge1}(\mu|\bar\theta_1|)^k\|\tilde P_k-\bar P_k\|_X\\
 &\le2C_te_\Gamma+C_t\sum_{k=1}^{N_4}(\mu|\bar\theta_1|)^k\|\tilde P_k-\bar P_k\|_X
       +C_te_P|\bar\theta_1|^{N_4+1}.
 \end{aligned}
\end{equation}
To bound the sum, we use Proposition~\ref{prop:nse_bundle_validation}
for $k=1$, \eqref{eq:nse_recursive_coefficient_enclosure} for $2\le k\le N_4$ and the tail estimate of
Proposition~\ref{prop:nse_parameterization_validation} for $k>N_4$, as
in \eqref{eq:nse_chart_coefficient_error} with $i=0$ and
$\varrho=|\bar\theta_1|$. The above provides a computational enclosure of the residual $F(\bar \theta, \bar w)$. We now present the computation of the bound $Y$.
\subsubsection{The Newton correction}
For the residual $(\bar v_0,\bar f)=F(\bar\theta,\bar w)$ of \eqref{eq:nse_connection_newton_datum}, the initial pairing and the forcing integral in \eqref{eq:nse_connection_parameter_data} may cancel. We therefore add them before applying $\mathsf M^{-1}$ and estimating $|\Theta(\bar v_0,\bar f)|$.

\begin{lemma}\label{lem:nse_connection_newton_correction}
Suppose the hypotheses of Proposition~\ref{prop:nse_connection_inverse} hold, in particular $q_2<c_{\rm conn}-\alpha/2$, and let $(\theta,w)=DF(\bar\theta,\bar w)^{-1}(\bar v_0,\bar f)$.
With $q_0[\bar v_0,\bar f],q_1[\bar v_0,\bar f]$ and $q_2$ from Lemma~\ref{lem:nse_connection_tail_energy}, we have
\begin{equation}\label{eq:nse_connection_weighted_root}
 \|w\|_{L^2_\alpha H^1}\le x_F\bydef
 \frac{q_1[\bar v_0,\bar f]+\sqrt{q_1[\bar v_0,\bar f]^2+4(c_{\rm conn}-\alpha/2-q_2)q_0[\bar v_0,\bar f]}}{2(c_{\rm conn}-\alpha/2-q_2)} .
\end{equation}
With $C_{J_{\bar z}}$ from \eqref{eq:nse_connection_jacobian_bound}, the following bound gives a choice of $Y$ in \eqref{eq:newton_bounds}.
\begin{equation}\label{eq:nse_connection_Y_bound}
 \begin{aligned}
 \|(\theta,w)\|_{E_1}\le Y\bydef{}&
 |\Theta(\bar v_0,\bar f)|+\|\mathsf R\|_{L^2_\alpha H^1\to\R^2}x_F\\
 &+\Bigl[x_F^2+\bigl(\|\bar f-b(\Theta(\bar v_0,\bar f))_2\|_{L^2_\alpha H^{-1}}
 +(C_{J_{\bar z}}+\|b\mathsf R_2\|_{L^2_\alpha H^1\to L^2_\alpha H^{-1}})x_F\bigr)^2\Bigr]^{1/2}.
 \end{aligned}
\end{equation}
\end{lemma}
\begin{proof}
Since $c_{\rm conn}-\alpha/2-q_2>0$, taking the larger root in \eqref{eq:nse_connection_tail_energy} gives \eqref{eq:nse_connection_weighted_root}.
The remaining part of the $X_\alpha$ norm and the parameters are controlled by
\eqref{eq:nse_connection_observations} and \eqref{eq:nse_return_observations}, respectively. Indeed,
\[
 w_t=\bar f-b(\Theta(\bar v_0,\bar f))_2-(J_{\bar z}+b\mathsf R_2)w,\qquad
 \theta=\Theta(\bar v_0,\bar f)+\mathsf Rw .
\]
Taking the $L^2_\alpha H^{-1}$ norm of $w_t$ and using $\|(\theta,w)\|_{E_1}=|\theta|+\|w\|_{X_\alpha}$ gives the result.
\end{proof}

In Section~\ref{ssec:nse_proof} we use the same estimate separately for the computed polynomial residual, the initial error in \eqref{eq:nse_connection_matching_residual_error} and the finite-interval forcing error bounded by \eqref{eq:nse_connection_residual_error} and \eqref{eq:nse_connection_fourier_chebyshev_error}.
For the exponential tail and the correction on the last polynomial interval required by \eqref{eq:nse_connection_piece_endpoints}, we use $K_F$ from Proposition~\ref{prop:nse_connection_inverse}.
By linearity of $DF(\bar\theta,\bar w)^{-1}$, the sum of these four bounds gives $Y$.

\subsubsection{The nonlinear estimate and validation}
Finally, we derive the nonlinear estimates, corresponding to the bound $Z_2$ in \eqref{eq:newton_bounds}.
 Differentiating
\eqref{eq:nse_connection_map} at $(\check\theta,\check w)$ 
gives, up to interchange of the arguments, the following nonzero blocks
of $D^2F$ for $u,v\in X_\alpha$,
\begin{equation}\label{eq:nse_connection_second_derivative_terms}
 \begin{gathered}
 D_w^2F[u,v]=\bigl(0,B(u,v)+B(v,u)\bigr),\qquad
    D_{\theta_2}D_wF\,u=\bigl(0,B(\dot\gamma(\cdot+\check\theta_2),u)
    +B(u,\dot\gamma(\cdot+\check\theta_2))\bigr),\\
 D_{\theta_2}^2F=\bigl(\ddot\gamma(\check\theta_2),
    B(\ddot\gamma(\cdot+\check\theta_2),\check w)
    +B(\check w,\ddot\gamma(\cdot+\check\theta_2))\bigr),\qquad
    D_{\theta_1}^2F=\bigl(-\partial_{\theta_1}^2P(\check\theta_1,0),0\bigr).
 \end{gathered}
\end{equation}
A $Z_2$ bound can then be computed thanks to Lemma \ref{lem:nse_connection_trace}, from which we re-use the same constants.
\begin{lemma}\label{lem:nse_connection_nonlinear}
Let $r>0$ satisfy $|\bar\theta_1|+r<1$. On the radius-$r$ ball about
$(\bar\theta,\bar w)$, one has
\begin{equation}\label{eq:nse_connection_second_derivative}
 \begin{aligned}
 \|D^2F\|_{E_1^2\to E_2}&\le C_F(r),\qquad
 C_F(r)\bydef\max\bigl\{2C_*,\quad (1+\sqrt2)C_*\dot\gamma_\infty,\\
 &\qquad\ddot\gamma_\infty\bigl(1+(1+\sqrt2)C_*(\|\bar w\|_{L^2_\alpha H^1}+r)\bigr),\quad
 \sup_{|s-\bar\theta_1|\le r}
                     \|\partial_{\theta_1}^2P(s,0)\|_0\bigr\},
 \end{aligned}
\end{equation}
where $\dot\gamma_\infty,\ddot\gamma_\infty$ are given by
\eqref{eq:nse_orbit_derivative_sup} and the last term is bounded by
\eqref{eq:nse_chart_derivatives} with $\varrho=|\bar\theta_1|+r$.
In particular, with $K_F$ from \eqref{eq:nse_connection_inverse_bound},
$Z_2(r)=K_FC_F(r)$ satisfies the derivative bound in \eqref{eq:newton_bounds}.
\end{lemma}
\begin{proof}
For the first block of \eqref{eq:nse_connection_second_derivative_terms},
\eqref{eq:nse_connection_bilinear} gives
\[
 \|B(w,w')+B(w',w)\|_{L^2_\alpha H^{-1}}
 \le2C_*\|w\|_{X_\alpha}\|w'\|_{X_\alpha}.
\]
The mixed time-shift term is bounded by
\eqref{eq:nse_connection_transport} with $v=\dot\gamma$.
For the second time-shift derivative at $(\check\theta,\check w)$,
the boundary and differential components together satisfy
\[
 \|\ddot\gamma(\check\theta_2)\|_0+
 \|B(\ddot\gamma(\cdot+\check\theta_2),\check w)
      +B(\check w,\ddot\gamma(\cdot+\check\theta_2))\|_{L^2_\alpha H^{-1}}
 \le\ddot\gamma_\infty
       \bigl(1+(1+\sqrt2)C_*(\|\bar w\|_{L^2_\alpha H^1}+r)\bigr).
\]
Here \eqref{eq:nse_connection_transport} and
Lemma~\ref{lem:nse_orbit_derivatives} hold uniformly over the time shift.
The last block is bounded by \eqref{eq:nse_chart_derivatives}.
For two directions in $E_1$, the sum of the products of their component
norms is bounded by the product of their $E_1$ norms. Thus the maximum
of the four block bounds gives \eqref{eq:nse_connection_second_derivative}. The derivative bound in
\eqref{eq:newton_bounds} follows by the mean value inequality.
\end{proof}

Using $Y$ from \eqref{eq:nse_connection_Y_bound}, we check
\eqref{eq:radii_conditions} together with the restrictions on $r$ that
keep the departure parameter in $(-1,1)\setminus\{0\}$,
\begin{equation}\label{eq:nse_connection_validation_conditions}
 Y+\tfrac12K_FC_F(r)r^2<r,\qquad K_FC_F(r)r<1,\qquad
 r<|\bar\theta_1|,\qquad |\bar\theta_1|+r<1.
\end{equation}
\begin{proposition}\label{prop:nse_connection_validation}
Let $\nu=0.038$, $\alpha=3/2000$ and $r\bydef6.851\times10^{-14}$.
For the candidate $(\bar\theta,\bar w)$ described in Section~\ref{ssec:nse_proof},
there exists a unique $(\tilde\theta,\tilde w)\in E_1$ such that
\[
 F(\tilde\theta,\tilde w)=0,\qquad \|(\tilde\theta,\tilde w)-(\bar\theta,\bar w)\|_{E_1}<r.
\]
The reconstructed solution $\omega$ in \eqref{eq:intro_reconstruction} is
a complete classical solution of \eqref{eq:kolmogorov_vorticity},
homoclinic to $\gamma$, and satisfies
\[
 \|\omega(t)-\gamma(t)\|_0=O(e^{\tilde\lambda_{-1}t})\quad(t\to-\infty),
 \qquad
 e^{\alpha t}\|\omega(t)-\gamma(t+\tilde\theta_2)\|_0\longrightarrow0
                    \quad(t\to+\infty).
\]
Moreover, $DF(\tilde\theta,\tilde w) : E_1 \to E_2$ is an isomorphism.
\end{proposition}
\begin{proof}
The numerical bounds in Section~\ref{ssec:nse_proof} verify the hypotheses of
Proposition~\ref{prop:nse_connection_inverse} and the inequalities in
\eqref{eq:nse_connection_validation_conditions} at this radius. Theorem~\ref{thm:newton} therefore gives the zero and the invertibility of
$DF(\tilde\theta,\tilde w)$. Since $0<|\tilde\theta_1|<1$, the
chart gives the solution for $t\le0$ by
Proposition~\ref{prop:nse_parameterization_validation}. The first
component of \eqref{eq:nse_connection_map} matches its value at zero
to that of the forward solution $\gamma(t+\tilde\theta_2)+\tilde w(t)$.
The latter is in $L^2_{\rm loc}([0,\infty);H^1)$ with weak derivative
in $L^2_{\rm loc}([0,\infty);H^{-1})$. By Cauchy uniqueness, the
joined trajectory agrees with the solution starting at any earlier time.
Parabolic smoothing from such a time makes $\omega$ classical on $\R$.
The limits in \eqref{eq:nse_backward_limit} and \eqref{eq:nse_connection_trace}
give the stated convergence and boundedness in $H^0$.
\end{proof}
\subsubsection{Transversality of the connection and proof of Theorem~\ref{thm:main}}
\label{sss:nse_connection_transversality}
Finally, we demonstrate that the invertibility of $DF(\tilde\theta,\tilde w)$ (cf. Proposition~\ref{prop:nse_connection_validation}) implies that the stable and unstable manifolds of $\gamma$ intersect transversely along the solution $\omega$. This allows us to conclude that $\omega$ is a transverse homoclinic orbit, which is the last statement of Theorem~\ref{thm:main}. We finish the proof of Theorem~\ref{thm:main} by combining Propositions~\ref{prop:nse_parameterization_validation} and \ref{prop:nse_connection_validation} with Corollary~\ref{cor:nse_transversality}.
\begin{corollary}\label{cor:nse_transversality}
The stable and unstable manifolds of $\gamma$ intersect transversely along
the solution $\omega$ of Proposition~\ref{prop:nse_connection_validation}. In particular,
$T_{\omega(0)}W^u(\gamma)+T_{\omega(0)}W^s(\gamma)=\mathcal H$.
Equivalently, the evaluations at time zero of the two manifolds on a section $\Sigma$
transverse to the flow at $\omega(0)$ intersect transversely in $\Sigma$.
\end{corollary}
\begin{proof}
Let $S(t)$ denote the semiflow of \eqref{eq:kolmogorov_vorticity}. Given $h\in\mathcal H$, $\delta > 0$ and $r \in (-\delta, \delta)$, we perturb the initial matching condition in \eqref{eq:nse_connection_map} by $rh$. By Proposition~\ref{prop:nse_connection_validation} and the inverse function theorem, there is a $C^1$ curve $r\mapsto(\theta(r),w_r)$ through $(\tilde\theta,\tilde w)$ at $r=0$ such that $F(\theta(r),w_r)=(rh,0)$. The two components of \eqref{eq:nse_connection_map} and Cauchy uniqueness give
\begin{equation}\label{eq:nse_transverse_matching}
 x(r)\bydef P(\theta_1(r),0)+rh=\gamma(\theta_2(r))+w_r(0),\qquad
 S(t)x(r)=\gamma(t+\theta_2(r))+w_r(t),\quad t\ge0 .
\end{equation}
By \eqref{eq:nse_connection_trace}, $\|w_r(t)\|_0\le e^{-\alpha t}\|w_r\|_{X_\alpha}$, where $\|w_r\|_{X_\alpha}$ is bounded for $r$ near zero. Hence, for all sufficiently large $a$, the trajectories $S(t)x(r)$ remain in a fixed neighborhood of $\gamma(\R)$ for $t\ge a$ and converge to the periodic orbit. Thus $S(a)x(r)\in W^s_{\rm loc}(\gamma)$.

By Proposition~\ref{prop:nse_floquet_count}, $\gamma$ has one unstable Floquet direction, so $W^s_{\rm loc}(\gamma)$ has codimension one~\cite[Chapters~6 and~8]{henry1981}. For $s<a$, backward uniqueness for the adjoint variational equation along $\omega$ gives dense range for $DS(a-s)(\omega(s))$ in $\mathcal H$~\cite[Section~7.3]{henry1981}. The implicit function theorem applied to $S(a-s)^{-1}W^s_{\rm loc}(\gamma)$ therefore gives a hypersurface through $\omega(s)$ with tangent
\begin{equation}\label{eq:nse_stable_pullback}
 T_{\omega(s)}W^s(\gamma)=\{v\in\mathcal H:DS(a-s)(\omega(s))v\in T_{\omega(a)}W^s_{\rm loc}(\gamma)\}.
\end{equation}
Taking $s=0$ gives $x'(0)\in T_{\omega(0)}W^s(\gamma)$. Since $P(\cdot,0)$ lies in $W^u(\gamma)$ by Proposition~\ref{prop:nse_parameterization_validation}, differentiating \eqref{eq:nse_transverse_matching} gives
\[
 h=x'(0)-\theta_1'(0)\,\partial_{\theta_1}P(\tilde\theta_1,0)
 \in T_{\omega(0)}W^s(\gamma)+T_{\omega(0)}W^u(\gamma).
\]
As $h\in\mathcal H$ was arbitrary, this proves transversality at $\omega(0)$.

For $s<t$, take the same $a>t$ in \eqref{eq:nse_stable_pullback} at $s$ and $t$. By the chain rule,
\[
 v\in T_{\omega(s)}W^s(\gamma)\quad\Longleftrightarrow\quad
 DS(t-s)(\omega(s))v\in T_{\omega(t)}W^s(\gamma).
\]
Since $S(t-s)$ restricts to a local diffeomorphism on $W^u(\gamma)$, its derivative maps the unstable tangents onto one another. Thus an unstable direction transverse to the stable hypersurface at time zero gives one at every point of $\omega$. Finally, both tangent spaces at $\omega(0)$ contain $\dot\omega(0)$, so projecting their sum onto $T_{\omega(0)}\Sigma$ along $\dot\omega(0)$ gives transversality on $\Sigma$.
\end{proof}

\begin{proof}[Proof of Theorem~\ref{thm:main}]
For $n_{\mathrm f}=4$ and $\nu=0.038$, Proposition~\ref{prop:periodic_validation}
gives the smooth nonstationary periodic solution $\gamma(t)=\tilde\Gamma(\tilde\Omega t)$.
Proposition~\ref{prop:nse_bundle_validation} gives its unstable Floquet exponent
$\tilde\lambda_{-1}>0$. At $\alpha=3/2000$, the bounds of Section~\ref{ssec:nse_proof}
verify \eqref{eq:nse_count_conditions}, so Proposition~\ref{prop:nse_floquet_count}
gives hyperbolicity in $\mathcal H$ with a one-dimensional unstable bundle.

Using the unstable chart $P$ of Proposition~\ref{prop:nse_parameterization_validation},
Proposition~\ref{prop:nse_connection_validation} gives the bounded complete
classical solution $\omega$ in \eqref{eq:intro_reconstruction}, with values in $\mathcal H$.
Its backward and forward convergence estimates give the claimed bounds with
$\lambda_{-1}=\tilde\lambda_{-1}$ and $\theta_2=\tilde\theta_2$.
If $p>0$ were a period of $\omega$, then \eqref{eq:nse_backward_limit} would give
$\gamma(t+p)-\gamma(t)\to0$ as $t\to-\infty$. This difference is $T$-periodic, hence vanishes identically.
In turn, $\omega-\gamma$ would be $p$-periodic with limit zero at $-\infty$, giving $\omega=\gamma$.
However, since $\tilde\theta_1\ne0$, evaluating \eqref{eq:nse_parameterization} at $t=-nT$ gives
\[
 \lim_{n\to\infty} e^{nT\tilde\lambda_{-1}}\bigl(\omega(-nT)-\gamma(0)\bigr)
 =\mu\tilde\theta_1\tilde V(0)\ne0 .
\]
Finally, Corollary~\ref{cor:nse_transversality} gives the transverse intersection along $\omega$.
\end{proof}
\section{Computer-assisted proof of the homoclinic connection}
\label{sec:implementation_results}
In this section, we describe some details of the computer-assisted proof of Theorem~\ref{thm:main}. In particular, we describe the numerical bounds used to validate the periodic orbit, its unstable Floquet pair, the coefficients of the unstable chart and the connecting orbit. We then describe how we compute the observations for the connection and verify the spatial inequalities on time intervals. The rigorous computations are achieved using Julia~\cite{bezanson2017julia} and rely on the interval arithmetic libraries \texttt{IntervalArithmetic}~\cite{intervalarithmeticjl}, \texttt{RadiiPolynomial}~\cite{radiipolynomialjl} and \texttt{Arblib}~\cite{arblibjl}. The requisite codes are available on the GitHub repository \cite{proof_cadiot}. 
\subsection{Numerical bounds for Theorem~\ref{thm:main}}
\label{ssec:nse_proof}\label{ssec:nse_results}
\paragraph{The periodic orbit.}
For the orbit in Figure~\ref{fig:nse_periodic_vorticity} at $\nu=0.038$, we take $\xi=9/500$ in the definition of $X$ in \eqref{eq:weak_graph_spaces}. To establish \eqref{eq:weak_spatial_certificate}, we use a trigonometric polynomial of spatial order $96$ and temporal order $160$, with $15$ adjoint profiles of spatial order $32$ and temporal order $64$. By Remark~\ref{rem:periodic_half_period}, it suffices to check the spatial inequality on $[0,\pi]$, which we cover with $1610$ intervals. On each interval, Lemma~\ref{lem:periodic_spatial_certificate} reduces the bound $c=0.004$ to the finite matrix inequality \eqref{eq:periodic_spatial_finite_positivity}, to which we apply Rump's test~\cite{rump2006positive}. For the residual \eqref{eq:periodic_residual}, $\bar\Gamma$ has spatial order $128$ and temporal order $220$. The two polynomials differ by less than $9.644\times10^{-19}$ in $X$, so we bound the change in $c$ as in \eqref{eq:periodic_shifted_constants} and the change in the adjoint residuals by subtracting \eqref{eq:periodic_observations} at the two candidates, as in \eqref{eq:nse_exact_defects}. We obtain $c=4\times10^{-3}-2\times10^{-17}$ and $K\le2.647\times10^5$ in Proposition~\ref{prop:periodic_inverse}.

We include every mode of $B(\bar\Gamma,\bar\Gamma)$ in \eqref{eq:periodic_residual}. Lemma~\ref{lem:periodic_specific_forcing} uses this polynomial residual to bound the Newton correction, and \eqref{def: Z2 bound periodic} gives the derivative bound,
\[
 \|\bar f\|_{\mathcal Y}<2.101\times10^{-27},\qquad Y\le1.074\times10^{-24},\qquad Z_2\le1.471\times10^7 .
\]
The radius $e_\Gamma=1.213\times10^{-24}<\bar\Omega$ satisfies \eqref{eq:radii_conditions}. Proposition~\ref{prop:periodic_validation} therefore gives the nonstationary orbit $\gamma(t)=\tilde\Gamma(\tilde\Omega t)$, with period $T=2\pi/\tilde\Omega$. For subsequent estimates, the numerical correction of \eqref{eq:nse_corrected_enclosure} bounds $|\tilde\Omega-\bar\Omega|+\|\tilde\Gamma-\bar\Gamma\|_X$ by $5.944\times10^{-26}$.

\paragraph{The unstable direction.}
For the candidate $(\bar\lambda_{-1},\bar V)$ of Proposition~\ref{prop:nse_bundle_validation}, $\bar V$ has spatial order $112$ and temporal order $190$. Direct evaluation gives $\|\bar\Omega\partial_t\bar V+\bar J\bar V+\bar\lambda_{-1}\bar V\|_{\mathcal Y}<6.301\times10^{-24}$. With the orbit enclosure \eqref{eq:nse_corrected_enclosure}, Proposition~\ref{prop:nse_bundle_inverse} and \eqref{eq:nse_bundle_Y} give
\[
 K_V<1.982\times10^5,\qquad Y<1.805\times10^{-20},\qquad Z_2=K_V/2 .
\]
The inequalities \eqref{eq:radii_conditions} hold at $e_V=3.6\times10^{-19}$ and also at $1.985\times10^{-20}$. Since $\bar\lambda_{-1}>0.16394$, Proposition~\ref{prop:nse_bundle_validation} gives the unstable pair. For the chart coefficients we use $\|\tilde V-\bar V\|_X\le1.804\times10^{-20}$ and $|\tilde\lambda_{-1}-\bar\lambda_{-1}|\le e_\lambda=1.308\times10^{-23}$ as in \eqref{eq:nse_recursive_exponent_residual}.

To count the remaining directions, we use a neutral adjoint of spatial order $48$ and temporal order $96$. Its $L^\infty H^{-1}$ distance from $\bar\psi_0$ is at most $1.121\times10^{-4}$. With $\varepsilon=1/10$, \eqref{eq:nse_count_observation_transfer} gives $c_*=0.00399986$ after rescaling this profile by $\sqrt{11/10}$. We bound the polynomial defects at $512$ equally spaced phases by
\eqref{eq:nse_adjoint_uniform_bound} and include the orbit error in \eqref{eq:nse_defect_sup}.
For $\alpha=3/2000$ this gives
\[
 \sum_j\frac{\rho_j^2}{(\alpha+\operatorname{Re}\bar\lambda_j)^2}<2.5407\times10^{-3},
 \qquad \kappa>7.09\times10^{-4},\qquad
 \alpha+\operatorname{Re}\bar\lambda_j<0\quad(j\ge1).
\]
Thus \eqref{eq:nse_count_conditions} holds and Proposition~\ref{prop:nse_floquet_count} gives a one-dimensional unstable bundle, a simple neutral direction and a stable Floquet gap greater than $\alpha$. We use this same $\alpha$ in $X_\alpha$ for the connection.

\paragraph{The unstable chart.}
We take $\mu=1/20000$ in \eqref{eq:nse_parameterization}. We compute $\bar P_2,\ldots,\bar P_{13}$ and take $\bar P_k=0$ for $k>13$. Since $2\tilde\lambda_{-1}>\bar\lambda_{-1}$, we can use Proposition~\ref{prop:nse_parameterization_inverse} to bound $L_k^{-1}$ from $\bar L_k^{-1}$. For $k=2$ we obtain
\[
 q_2(2)<5.135\times10^{-4}<c,\qquad \delta_\Gamma\bar K_X(2)<1.094\times10^{-17}.
\]
Thus the Neumann series in that proposition gives \eqref{eq:nse_parameterization_block_inverse} for every $k\ge2$. We then enclose $\tilde P_k$ through $N_4=64$ using \eqref{eq:nse_recursive_coefficient_enclosure}. At each order the error from $\bar\lambda_{-1}$ is bounded by \eqref{eq:nse_recursive_exponent_residual}. For $k>64$, \eqref{eq:nse_parameterization_tail_defect}, \eqref{eq:nse_parameterization_tail_inverse} and \eqref{eq:nse_parameterization_newton_bounds} give
\[
 Z_1<0.327,\quad K_P<1.735,\quad Y\le4.249\times10^{-28},\quad Z_2\le1.612\times10^5 .
\]
These bounds give $Z_1<1$ and verify \eqref{eq:radii_conditions} at $e_P=3.206\times10^{-24}$, proving Proposition~\ref{prop:nse_parameterization_validation}. This radius bounds $\sum_{k>64}\mu^k\|\tilde P_k\|_X$. To bound the initial residual $\bar v_0$ in \eqref{eq:nse_connection_newton_datum}, we also need the errors in $P(\bar\theta_1,0)$ for $0\le k\le64$. Using the smaller enclosures for $(\tilde\Omega,\tilde\Gamma)$ and $(\tilde\lambda_{-1},\tilde V)$ above and a corrected $\bar P_2$ in \eqref{eq:nse_recursive_coefficient_enclosure}, we obtain a tail bound of $8.498\times10^{-28}$. Adding the errors for $0\le k\le64$ gives
\[
 \sup_{|s|\le1}\Big\|\sum_{k\ge0}(\mu s)^k(\tilde P_k-\bar P_k)\Big\|_X<9.048\times10^{-16},\qquad
 \sup_{|s|\le1/2}\Big\|\sum_{k\ge0}(\mu s)^k(\tilde P_k-\bar P_k)\Big\|_X<3.556\times10^{-20}.
\]

\paragraph{The connecting orbit.}
For the candidate in Figure~\ref{fig:nse_homoclinic_excursion}, the departure parameter and the return phase lie in the intervals
\[
 \bar\theta_1\in[-0.112208,-0.112207],\qquad
 \bar\theta_2\in[-58.9819,-58.9818].
\]
In particular $|\bar\theta_1|<1/2$, so the preceding chart enclosure applies. In \eqref{eq:nse_connection_matching_residual_error} we keep the factors $(\mu|\bar\theta_1|)^k$ at the actual departure parameter to bound the initial residual error. For $\bar w$, we use the Chebyshev polynomials of \eqref{eq:nse_connection_time_representation} on $[t_{i-1},t_i]$ for $1\le i\le250$. The right endpoint of the last such interval, $t_{250}\simeq249.797$, replaces $t_*$ in the exponential representation \eqref{eq:nse_connection_tail_representation} and the continuity condition \eqref{eq:nse_connection_piece_endpoints}. We take $t_Q\simeq261.797$ for the weight in \eqref{eq:nse_connection_Q_identity} and $t_*\simeq272.797$ for the profiles in \eqref{eq:nse_connection_eta_tail}. Thus $\mathsf Q=I$ already on $(t_Q,t_*]$, where the $\eta_j$ still come from the backward integration. Section~\ref{ssec:implementation} gives the coercivity bound \eqref{eq:nse_connection_middle_cutoff_check} on all three intervals.

We first compute the coercivity and adjoint defect bounds along $z=\gamma(\cdot+\theta_2)+w$
for a preliminary piecewise polynomial candidate $(\theta,w)$. On each time interval $I$,
\eqref{eq:nse_orbit_derivative_sup} gives
\[
 \sup_{t\in I}\|\bar z(t)-z(t)\|_0\le d\bydef\sup_{t\in I}\|\bar w(t)-w(t)\|_0+\dot\gamma_\infty|\bar\theta_2-\theta_2|.
\]
In bounding $\bar w-w$, we include the correction on $[t_{249},t_{250}]$
that imposes continuity at $t_{250}$, and use the exponential representation of $\bar w$ thereafter.
Keeping the $\eta_j$ fixed, Lemma~\ref{lem:weak_low_regular_transport} gives a loss of at most
$C_*d$ in \eqref{eq:nse_connection_completed_energy_weighted} and, for the adjoint defects in \eqref{eq:nse_connection_residual_split},
\[
 \|(J_{\bar z}(t)-J_z(t))^*\eta_j(t)\|_{-1}
 \le(1+\sqrt2)C_*d\|\eta_j(t)\|_1,\qquad t\in I.
\]
We likewise bound the change in $b$ of \eqref{eq:nse_connection_derivative} using
$\dot\gamma_\infty,\ddot\gamma_\infty$ of \eqref{eq:nse_orbit_derivative_sup}, and evaluate the
boundary terms of \eqref{eq:nse_connection_parameter_matrix} at $\bar\theta$.
For $(\bar\theta,\bar w)$, interval arithmetic verifies $\det\mathsf M\ne0$ for this matrix. With $c_{\rm conn}$ from \eqref{eq:nse_connection_global_coercivity} and $q_2$ from Lemma~\ref{lem:nse_connection_tail_energy}, we obtain
\[
 c_{\rm conn}-\alpha/2>0.001749999,\qquad q_2<1.15878\times10^{-4},\qquad
 c_{\rm conn}-\alpha/2-q_2>0.00163412 .
\]
Thus Proposition~\ref{prop:nse_connection_inverse} gives $K_F$. To compute $Y$, we use Lemma~\ref{lem:nse_connection_newton_correction} for $(\bar v_0,\bar f)$ in \eqref{eq:nse_connection_newton_datum}. In each row of $\Theta(\bar v_0,\bar f)$ in \eqref{eq:nse_connection_parameter_data}, we add the initial pairing and the forcing integral before applying $\mathsf M^{-1}$. We evaluate the polynomial part of $\bar f_{\rm c}$ on $[0,t_{250}]$ using \texttt{Arblib.jl}~\cite{arblibjl}. The errors in $\bar v_0$ and $\bar f$ are bounded by \eqref{eq:nse_connection_matching_residual_error}, \eqref{eq:nse_connection_residual_error} and the conversion estimate of Appendix~\ref{app:nse_fourier_chebyshev}. For the exponential tail and the endpoint correction in \eqref{eq:nse_connection_piece_endpoints}, we use $K_F$ as in Section~\ref{ssec:nse_connection_validation}.

With $Z_2(r)=K_FC_F(r)$ from Lemma~\ref{lem:nse_connection_nonlinear} on the ball of radius $10^{-3}$, we obtain
\[
 K_F\le3.17729\times10^9,\qquad Y\le2.65961\times10^{-14},\qquad Z_2(r)\le5.55217\times10^{12}.
\]
 At $r=6.851\times10^{-14}$, the two Newton inequalities in \eqref{eq:nse_connection_validation_conditions} read
\[
 Y+\tfrac12Z_2(r)r^2-r\le-2.88840\times10^{-14}<0,\qquad Z_2(r)r\le0.380380<1.
\]
Since $r<|\bar\theta_1|$ and $|\bar\theta_1|+r<1$, all four inequalities in \eqref{eq:nse_connection_validation_conditions} hold. This completes the proof of Proposition~\ref{prop:nse_connection_validation}.

\paragraph{Computational cost.}
We ran the entire proof  on a MacBook Pro with a 10-core Apple M4 processor.
For the periodic orbit, verifying \eqref{eq:weak_spatial_certificate} on $[0,\pi]$  took about $88$ minutes.
Evaluating the residuals for the periodic orbit and its unstable Floquet pair took $25$ and $38$ minutes, respectively.
For the unstable chart, the residual computations at orders $2$, $3$ and $4$ in \eqref{eq:nse_recursive_residual_split} took about $78$ minutes in total.
Finally, the certification of the connecting orbit requires about $60$ hours of computation, including  $18$ hours for the Newton estimates once the inverse bound $K_F$ is available.
The 32~GB of RAM on this machine sufficed for the entire validation.
\subsection{Numerical construction of the coercivity profiles }
\label{ssec:implementation}
We now describe how we choose the profiles $\eta_j$ and the weight $\mathsf Q$ in
\eqref{eq:nse_connection_completed_energy_weighted}. We start from the periodic
profiles at $t_*$ and integrate the adjoint equation backwards. During the
excursion we choose $\mathsf Q$ so that the finite spatial matrix is positive.
On the return, closeness to the periodic profiles allows us to use
\eqref{eq:periodic_shifted_constants}, first with fitted weights and then with $\mathsf Q=I$.
\paragraph{Terminal profiles.}
For the terminal data in \eqref{eq:nse_connection_eta_tail}, we keep the rates
$\bar\lambda_j$ of \eqref{eq:periodic_observations} for $-1\le j\le13$, with
$\bar\lambda_{-1}>0$ and $\bar\lambda_0=0$. Two further approximate periodic adjoint
Floquet pairs give the profiles with rates $\operatorname{Re}\bar\lambda_j<-\alpha$, $j=14,15$.
For $-1\le j\le13$, let $d_j$ be the $L^\infty H^{-1}$ distance between the $j$th
terminal polynomial and the $j$th profile of \eqref{eq:weak_spatial_certificate},
before normalization and at the same phase. We multiply the terminal polynomials
by $\sqrt2$. Applying \eqref{eq:nse_count_observation_comparison} with $\varepsilon=1$
to each pairing, the lower bound along $\gamma$ is then
$c-C_Be_\Gamma-2\sum_{j=-1}^{13}d_j^2$, where $2\sum_{j=-1}^{13}d_j^2<2.803\times10^{-6}$.
Writing $\Delta\theta_2$ for the phase used to compute the terminal data minus $\bar\theta_2$, the translation multiplies the temporal Fourier coefficient of index $n_3$ by $e^{\mathrm i n_3\tilde\Omega\Delta\theta_2}$. By Lemma~\ref{lem:weak_low_regular_transport} and \eqref{eq:nse_orbit_derivative_sup}, the loss in the periodic coercivity constant is at most
\[
 C_*\sup_{s\in\T}\|\tilde\Gamma(s+\tilde\Omega\Delta\theta_2)-\tilde\Gamma(s)\|_0
 \le C_*\dot\gamma_\infty|\Delta\theta_2|<5.72\times10^{-11}.
\]
We include the factor $\sqrt2$ and this translation in $\bar\psi_j$, so that
$\eta_j(t)=\bar\psi_j(\tilde\Omega(t+\bar\theta_2))$ for $t\ge t_*$.
Keeping the terms $-1\le j\le13$ as in Remark~\ref{rem:nse_connection_weight_selection},
we obtain, for $s\in\T$ and real $v\in H^1$,
\begin{equation}\label{eq:nse_connection_periodic_phase_transfer}
 \nu\|v\|_1^2+\langle B(v,\tilde\Gamma(s)),v\rangle
 +\sum_{j=-1}^{13}|\langle\bar\psi_j(s),v\rangle|^2\ge0.00399719\|v\|_1^2 .
\end{equation}

For each $-1\le j\le15$, we evaluate \eqref{eq:nse_exact_defects} at the rate
$\bar\lambda_j$ for the normalized terminal polynomial before translation.
We enclose its polynomial defect by \eqref{eq:nse_adjoint_uniform_bound} and include the
orbit error by \eqref{eq:nse_defect_sup}. For the periodic term of
\eqref{eq:nse_connection_tail_defects}, the change of Jacobian under translation adds at most
$(1+\sqrt2)C_*\dot\gamma_\infty|\Delta\theta_2|\,\|\bar\psi_j\|_{L^\infty H^1}$
to the bound $\rho_j$, by Lemma~\ref{lem:weak_low_regular_transport}.
On $[0,t_*]$ we integrate \eqref{eq:nse_connection_eta_reversed} with terminal values from \eqref{eq:nse_connection_eta_tail}. To separate profiles which become nearly parallel during the integration, we use the combinations with a common rate given by \eqref{eq:nse_connection_observation_rate_shift}. We represent these combinations by continuous piecewise Chebyshev polynomials of degree $32$ and spatial Fourier order $64$. On each interval, \eqref{eq:nse_connection_residual_split} and \eqref{eq:nse_connection_residual_bound} enclose $r_j$ of \eqref{eq:nse_connection_adjoint_residual}, with the additional change of Jacobian bounded in Section~\ref{ssec:nse_proof}.

For a given $w$, the rows $j=0,-1$ determine $\theta=\Theta(v_0,f)+\mathsf Rw$ by \eqref{eq:nse_connection_parameter_data}. To recover $\Psi w$, we use the Lyapunov--Perron identities of Lemma~\ref{lem:nse_connection_pairings}. For $j=0,-1$ the integral in \eqref{eq:nse_connection_green_nonstable} runs from $t$ to infinity. For $j\ge1$ we integrate from $0$ to $t$ by \eqref{eq:nse_connection_green_stable} and retain $e^{\bar\lambda_jt}\langle\eta_j(0),w(0)\rangle$. This gives $\Psi w=\mathcal S(v_0,f)+\mathcal Rw$ with the operators of \eqref{eq:nse_connection_corrected_operators}. It remains to choose $\mathsf Q$ in \eqref{eq:nse_connection_weighted_observations}.

\paragraph{Choice of $\mathsf Q$ on the excursion.}
Up to $t\simeq152.797$, we take the coefficients $\widehat{\mathsf Q}_{jik}$ of \eqref{eq:nse_connection_Q_excursion} constant on each $\mathcal I_p$. As in Section~\ref{sss:nse_connection_observation_weights}, when two profiles are nearly parallel, we want to amplify the component of one profile orthogonal to the other in $H^{-1}$. To choose the coefficients for all profiles at once, we evaluate their combinations at $s_p\in\mathcal I_p$ as in \eqref{eq:nse_connection_observation_rate_shift} and weight the Fourier coefficients at $k'\in\J'_+$, $k'\le(24,24)$, by $\sqrt2/|k'|$. The right singular vectors of this matrix give the combinations to rescale, with the largest gain for the smallest singular values.

With $\zeta_j$ from \eqref{eq:nse_connection_weighted_observations}, Lemma~\ref{lem:periodic_spatial_certificate} reduces the coercivity test to the finite matrix inequality \eqref{eq:periodic_spatial_finite_positivity}. We enclose the transport term along $\bar z$ using \eqref{eq:nse_orbit_split} and \eqref{eq:weak_spatial_bilinear}. We bound the Fourier--Chebyshev conversion error as in Appendix~\ref{app:nse_fourier_chebyshev} and the projection error as in Section~\ref{ssec:periodic_certificates}, with $\zeta_j$ in place of $\bar\psi_j$. We precondition the finite matrix using the Cholesky factor at $s_p$ and enclose its affine Taylor polynomial over the cell, bounding the remainder and the matrix-product errors~\cite[Appendix~A]{vandenberg2025snaking}. After subtracting the error bound from the diagonal of the affine matrix, Rump's test~\cite{rump2006positive} at both endpoints gives positivity on the cell by convexity.

\paragraph{Comparison with the periodic orbit.}
From $t\simeq152.797$ to $t_Q$, we fit $\zeta_j$ of \eqref{eq:nse_connection_weighted_observations} to $\sqrt{1+\varepsilon}\,\bar\psi_j(\tilde\Omega(\cdot+\bar\theta_2))$ for $-1\le j\le13$ and $\varepsilon=1/10$. On $\mathcal I_p=[a,b]$, we take $D=4$ in Section~\ref{sss:nse_connection_observation_weights}. We fit the derivatives of orders $0$ through $4$ at $s_p=(a+b)/2$ by least squares in $H^{-1}$ on the modes $k'\le(48,48)$ and set $\zeta_{14}=\zeta_{15}=0$. We then enclose $\delta(t)^2$ in \eqref{eq:nse_connection_return_profile_loss} on the whole interval, using $\zeta_j$ in place of $\eta_j$ and summing over $-1\le j\le13$ as in Remark~\ref{rem:nse_connection_weight_selection}.

For $t_Q<t\le t_*$, $\mathsf Q=I$ by \eqref{eq:nse_connection_Q_identity}, so we compare the backward-integrated $\eta_j$ themselves with the periodic profiles. For $t>t_*$, \eqref{eq:nse_connection_eta_tail} gives equality with the periodic profiles, and the loss in the coercivity inequality is at most $C_*\|\bar w(t)\|_0\|v\|_1^2$ by \eqref{eq:nse_connection_tail_coercivity_weighted}. Combining the finite matrix test, the comparison \eqref{eq:nse_connection_return_coercivity} and the periodic bound \eqref{eq:nse_connection_periodic_phase_transfer}, we obtain, for real $v\in H^1$,
\begin{equation}\label{eq:nse_connection_middle_cutoff_check}
 \langle J_{\bar z}(t)v,v\rangle+|\mathsf Q(t)\Psi(t)v|^2
 \ge \|v\|_1^2
 \begin{cases}
  0.0024999998, & 0\le t\le t_Q,\\
  0.00350460, & t_Q<t\le t_*,\\
  0.00399719-C_*\|\bar w(t)\|_0, & t>t_* .
 \end{cases}
\end{equation}
For $t>t_Q$, the $15$ pairings $-1\le j\le13$ suffice for this inequality. We keep all $17$ pairings in the estimates of $\mathsf Q\mathcal R$ and $\mathsf Q\mathcal S$ used in Proposition~\ref{prop:nse_connection_inverse}.

\section{From the transverse connection to chaotic dynamics}
\label{sec:symbolic}

Near the transverse connection of Theorem~\ref{thm:main}, a solution can stay close to $\gamma$ for several periods or make an excursion along $\omega$. The homoclinic theorem of Hale and Lin~\cite{halelin1986} gives solutions for every two-sided sequence of these choices. We apply the $C^1$ formulation of Steinlein and Walther~\cite{steinlein1990} to the first-return map on a section through $\gamma(0)$, then follow the solutions between returns to deduce Corollary~\ref{cor:chaos}.

We work in $E\bydef\mathcal H\cap H^2(\T^2)$ with the $H^2$ norm. Choose a small disk $\Sigma\subset E$ through $\gamma(0)$ with $L^2$ normal $\dot\gamma(0)$. The vector field is transverse on $\overline\Sigma$ for $\Sigma$ sufficiently small, and we choose its radius so that neither $\gamma$ nor $\omega$ meets $\partial\Sigma$. For $v\in\Sigma$ returning to $\Sigma$, set
\begin{equation}\label{eq:nse_symbolic_first_return}
 \tau(v)\bydef\min\{t>0:S(t)v\in\Sigma\},\qquad \Phi(v)\bydef S(\tau(v))v .
\end{equation}
By parabolic smoothing over a fixed positive time, the convergence of $\omega$ to $\gamma$ in Theorem~\ref{thm:main} holds in $E$~\cite[Sections~3.3--3.5]{henry1981}. Thus the successive crossings $v_k$ of $\omega$ satisfy $\Phi(v_k)=v_{k+1}$ and $v_k\to\gamma(0)$ as $k\to\pm\infty$. Since the crossings are transverse and avoid $\partial\Sigma$, $\tau$ and $\Phi$ are $C^1$ near $\{\gamma(0)\}\cup\{v_k:k\in\Z\}$ by the implicit function theorem~\cite[Section~8.4]{henry1981}. By compactness we may choose this neighborhood so that $\Phi$ and $D\Phi$ are bounded.

The derivative $D\Phi(\gamma(0))$ is induced by the monodromy $U(T_\gamma,0)$ on $E/\R\dot\gamma(0)$, where $T_\gamma=\tau(\gamma(0))$ is the least period. The generalized eigenvectors of $U(T_\gamma,0)$ for nonzero multipliers belong to $E$ by smoothing. Passing to the quotient removes the simple neutral multiplier, so Proposition~\ref{prop:nse_floquet_count} and Remark~\ref{rem:nse_count} give a hyperbolic fixed point $\gamma(0)$ of $\Phi$ with one unstable direction.

Denote the local unstable and stable manifolds of $\gamma(0)$ on $\Sigma$ by $W^{\rm u}$ and $W^{\rm s}$. For $i,j$ sufficiently large, $v_{-i}\in W^{\rm u}$ and $v_j\in W^{\rm s}$. Along $\omega$, the unstable tangents belong to $E$ by smoothing, and the stable tangent in $E$ is $E\cap T_{\omega(t)}W^s(\gamma)$ by \eqref{eq:nse_stable_pullback}. Since $S(t)$ restricts to a local diffeomorphism on $W^u(\gamma)$, the return map carries each unstable tangent line onto the next. Corollary~\ref{cor:nse_transversality} therefore gives the transversality required in~\cite[Section~4]{steinlein1990}, namely
\[
 D\Phi^{i+j}(v_{-i})T_{v_{-i}}W^{\rm u}\oplus T_{v_j}W^{\rm s}=T_{v_j}\Sigma .
\]
By~\cite[Theorem~5.1 and Corollary~5.1]{steinlein1990}, there exist $m\ge1$ and a compact family of complete return trajectories $(u_k)_{k\in\Z}$ on which $(u_k)_k\mapsto(u_{k+m})_k$ is conjugate to the full two-sided shift (see also~\cite[Theorem~5.2 and Corollary~6.1]{halelin1986}). By backward uniqueness for \eqref{eq:kolmogorov_vorticity}~\cite{bardostartar1973,constantinfoias1988}, $\Phi$ is injective. Thus $(u_k)_k\mapsto u_0$ is a homeomorphism from this compact family onto its image $\Lambda\subset\Sigma$. The resulting homeomorphism $h:\{0,1\}^{\Z}\to\Lambda$ satisfies
\begin{equation}\label{eq:horseshoe_coding}
 \Phi^m\circ h=h\circ\sigma,\qquad \sigma\bigl((a_j)_{j\in\Z}\bigr)\bydef(a_{j+1})_{j\in\Z}.
\end{equation}
Intuitively, $h$ maps a sequence of $0$s and $1$s to a point of $\Lambda$ whose trajectory stays close to $\gamma$ for a $0$ and makes an excursion along $\omega$ for a $1$. For instance, the homoclinic connection $\omega$ might be encoded by the sequence $(\ldots,0,0,1,0,0,\ldots)$.
\begin{proof}[Proof of Corollary~\ref{cor:chaos}]
Following the solutions between returns of $\Phi^m$, we obtain the compact invariant family
\begin{equation}\label{eq:nse_symbolic_family}
 \tau_m(v)\bydef\sum_{k=0}^{m-1}\tau(\Phi^kv),\qquad
 \mathcal K\bydef\{S(t)v:v\in\Lambda,\ 0\le t\le\tau_m(v)\}.
\end{equation}
Indeed, $\tau_m$ is continuous and positive on $\Lambda$, and every solution in $\mathcal K$ is complete and bounded, so $\mathcal K\subset\mathcal A$. The $H^2$ and $L^2$ topologies agree on $\mathcal K$ by compactness. Given $S(t)v$ with $0\le t<\tau_m(v)$, backward uniqueness determines its past, and $v$ is one of its last $m$ crossings. Thus the map $[v,t]\mapsto S(t)v$ from the suspension with return time $\tau_m$ onto $\mathcal K$ is at most $m$-to-one.

Each solution therefore accounts for at most $m$ orbits of $\Phi^m|_\Lambda$. Periodic codes give periodic solutions, and conversely a periodic solution has only finitely many crossings per period. Thus the orbit counts in \textup{(i)} follow from those of the full shift~\cite{katokhasselblatt1995}, and its density properties carry over to $\mathcal K$ by continuity between returns. For \textup{(ii)}, take two periodic trajectories in $\mathcal K$, possibly equal. Joining the past of one periodic code to the future of the other by finite words gives infinitely many distinct shift orbits. By continuity of $h$ and boundedness of $\tau_m$, the corresponding solutions approach the chosen periodic trajectories as $t\to-\infty$ and $t\to+\infty$, respectively.

By \textup{(i)}, $\mathcal K$ has a dense forward trajectory, dense periodic states and two disjoint periodic orbits. Dai's sensitivity theorem for semiflows~\cite[Section~2]{dai2015chaotic} gives \textup{(iii)}. For \textup{(iv)}, let $\mu$ be the image under $h$ of the uniform Bernoulli measure. Its suspension projects to an ergodic measure of full support on $\mathcal K$. The finite-to-one projection preserves entropy~\cite[(1.2)]{ledrappierwalters1977}, so Abramov's formula~\cite{abramov1959} and the variational principle give
\begin{equation}\label{eq:main_flow_entropy}
 h_{\mathrm{top}}(S(1)|_{\mathcal A})\ge h_{\mathrm{top}}(S(1)|_{\mathcal K})
 \ge\frac{\log 2}{\int_\Lambda\tau_m\,\dd\mu}\ge\frac{\log 2}{\max_{v\in\Lambda}\tau_m(v)}>0 .
\end{equation}
Finally, the perturbations of the forcing and viscosity in Remark~\ref{rem:chaos} give $C^1$-small perturbations of $\Phi$ by smooth dependence, after rescaling time for viscosity~\cite[Section~3.4]{henry1981}. The transverse homoclinic trajectory persists~\cite[Chapter~6]{laniwayda1995}, so the same argument gives \textup{(v)}.
\end{proof}

\section{Chaotic dynamics in higher dimensions}
\label{ssec:higher_dimensions}

Extending a two-dimensional velocity by zero in the remaining components
gives a solution on $\T^d$ for any $d\ge3$. To obtain a tangle in the
larger phase space, we must control perturbations depending on the new
variables. We impose a short period $2\pi/N$ in each of them. Viscosity
then damps each nonconstant mode in these variables at a rate at least
$\nu N^2$. For $N$ large enough the lifted orbit retains its single
unstable direction. We can subsequently vary the forcing to obtain
solutions depending on every variable.

This argument uses the solution map only near finite segments of the
lifted periodic orbit and connection. For $d=3$, global results for
near-planar flows are available \cite{ponce1994,iftimie1999,bardos2013}.
On a thin periodic domain we will use \cite{raugelsell1993} to place the
resulting family in a global attractor.

\subsection{The equations, the symmetry class and the main result}
\label{sssec:hd_setting}

Write $(x,y,z)\in\T^d$, where $z=(z_1,\ldots,z_{d-2})$. With the
forcing $f_\varepsilon$ of \eqref{eq:hd_forcing}, the velocity equation is
\begin{equation}\label{eq:hd_nse}
 \partial_tu+(u\cdot\nabla)u+\nabla p=\nu\Delta u+f_\varepsilon,
 \qquad\nabla\cdot u=0.
\end{equation}

Since $\Delta_{\rm h}\phi=-4\phi$, the horizontal divergence of $g_N$
cancels the sum of its vertical derivatives. The first two components of
$g_N$ are $-2\sin(2x)\sum_j\cos(Nz_j)$ and $-2\sin(2y)\sum_j\cos(Nz_j)$.
Thus $f_\varepsilon$ is divergence-free and, for $\varepsilon\ne0$,
depends on each variable.

As in Section~\ref{ssec:weak_spaces}, we choose symmetries preserved by
both the equation and its forcing. We require, for $1\le j\le d-2$,

\begin{enumerate}[label=\textup{(S\arabic*)},leftmargin=3.2em,itemsep=.1em,topsep=.3em]
\item $(u_1,u_2)$ is odd and $u_{2+j}$ is even under
 $(x,y)\mapsto(-x,-y)$.
\item $u$ is invariant under $(x,y)\mapsto(x+\pi,y+\pi)$.
\item $u$ is $2\pi/N$-periodic in $z_j$.
\item $u_{2+j}$ is odd in $z_j$, and all the other components of $u$ are
 even in $z_j$.
\end{enumerate}

These are the actions on vector fields of a horizontal rotation, two
translations and a reflection. Equation~\eqref{eq:hd_nse} is equivariant
under these isometries and $f_\varepsilon$ is fixed by them. Conditions
\textup{(S1)} and \textup{(S2)} recover the two-dimensional symmetry space
of Theorem~\ref{thm:main}. The other two conditions separate the lifted
fields from the modes damped by the short period.

Fix an integer $r\ge2$ with $r>d/2$, taking $r=2$ for $d=3$. Denote by
$\mathcal U^k$ the divergence-free fields in $H^k(\T^d;\R^d)$ satisfying
\textup{(S1)--(S4)}, with the $H^k$ norm. Their mean vanishes by
\textup{(S1)} and \textup{(S4)}. Decompose $\mathcal U\bydef\mathcal U^{r+1}$
using the average over $z\in\T^{d-2}$,
\[
 \mathcal U=\mathcal U_0\oplus\mathcal U_\perp,\qquad
 \mathcal U_0\bydef\{u\in\mathcal U:u=\langle u\rangle_z\},\quad
 \mathcal U_\perp\bydef\{u\in\mathcal U:\langle u\rangle_z=0\}.
\]
For $u\in\mathcal U_0$, oddness in $z_j$ gives $u_{2+j}=0$ for every $j$.
The remaining velocity has zero mean and its vorticity satisfies
\eqref{eq:weak_spatial_sector}. Thus the velocity formula
\eqref{eq:kolmogorov_vorticity} gives the isomorphism
\begin{equation}\label{eq:hd_lift}
 \iota\colon E\to\mathcal U_0,\quad v\mapsto(u[v],0,\dots,0),\qquad
 \mathcal U_0=\iota(E),\quad E\bydef\mathcal H\cap H^r(\T^2).
\end{equation}

The smoothing argument of Section~\ref{sec:symbolic} applies in
$E$ for every such $r$. For $w\in\mathcal U_\perp$, condition \textup{(S3)}
restricts its vertical frequencies to $N\Z^{d-2}\setminus\{0\}$. Hence
Parseval's identity gives
\begin{equation}\label{eq:hd_poincare}
 \|\nabla w\|_{L^2(\T^d)}\ge N\|w\|_{L^2(\T^d)},\qquad
 w\in\mathcal U_\perp .
\end{equation}

The lifted solutions $u_\gamma(t)\bydef\iota(\gamma(t))$ and
$u_\omega(t)\bydef\iota(\omega(t))$ solve \eqref{eq:hd_nse} at
$\varepsilon=0$. Along the periodic orbit the stretching term is
controlled by
\begin{equation}\label{eq:hd_M}
 M_\gamma\bydef\sup_{t\in\R}\|\nabla u[\gamma(t)]\|_{L^\infty(\T^2)},
\end{equation}
using the Euclidean operator norm of the velocity gradient. Smoothness
and periodicity give $M_\gamma<\infty$.

\begin{corollary}[Chaotic Navier--Stokes solutions on $\T^d$]
\label{cor:hd_chaos}
Let $d\ge3$, $\nu=\nu_\star$, and let $N\ge1$ be an integer such that
$\nu N^2>M_\gamma$. There exists $\varepsilon_N\in(0,1]$ such that, for every
$0<|\varepsilon|<\varepsilon_N$, the Navier--Stokes equations
\eqref{eq:hd_nse} on $\T^d$ admit a compact invariant family
$\mathcal K_\varepsilon\subset\mathcal U$ of velocity fields with the
following properties.
\begin{enumerate}[label=\textup{(\alph*)},leftmargin=*,itemsep=.1em,topsep=.2em]
\item Every field in $\mathcal K_\varepsilon$ is the value at $t=0$ of a
 classical solution of \eqref{eq:hd_nse}, defined for all $t\in\R$ with
 values in $\mathcal K_\varepsilon$. On every time interval of positive
 length, this solution depends on all the variables $x,y,z_1,\dots,z_{d-2}$.
\item Statements \textup{(i)}--\textup{(iv)} of Corollary~\ref{cor:chaos}
 hold for the evolution on $\mathcal K_\varepsilon$, with the velocity in
 $L^2(\T^d)$ in place of the vorticity in $L^2(\T^2)$, and without the
 assertion on the global attractor.
\end{enumerate}
\end{corollary}

\subsection{The solution map near the lifted solutions}
\label{sssec:hd_semiflow}

We will follow solutions close to $u_\gamma$ and $u_\omega$ through a
finite sequence of returns. For this we need existence up to each return
and differentiability with respect to the initial value and the forcing.
Applying the Leray projection $\mathbb P$ gives
\begin{equation}\label{eq:hd_abstract}
 \partial_tu+Au=F_\varepsilon(u),\qquad
 A\colon\mathcal U^{r+2}\to\mathcal U^r,\quad u\mapsto-\nu\Delta u,\qquad
 F_\varepsilon\colon\mathcal U\to\mathcal U^r,\quad
 u\mapsto-\mathbb P\bigl[(u\cdot\nabla)u\bigr]+f_\varepsilon .
\end{equation}

\begin{lemma}\label{lem:hd_semiflow}
For $(u_0,\varepsilon)\in\mathcal U\times\R$, equation~\eqref{eq:hd_abstract}
has a unique solution $S_\varepsilon(t)u_0$, continuous into $\mathcal U$
on its maximal interval $[0,t_{\max}(u_0,\varepsilon))$. The set $\mathcal D\bydef\{(t,u_0,\varepsilon):0\le t<t_{\max}(u_0,\varepsilon)\}$
is relatively open in $[0,\infty)\times\mathcal U\times\R$. The solution
map is continuous on $\mathcal D$ and jointly $C^1$ for $t>0$.
For $h\in\mathcal U$, its derivative $v(t)=DS_\varepsilon(t)(u_0)h$
satisfies $\partial_tv+Av=DF_\varepsilon(S_\varepsilon(t)u_0)v$, $v(0)=h$.
Moreover, $S_0(t)\iota(v)=\iota(S(t)v)$ for all $t\ge0$ and $v\in E$.
\end{lemma}
\begin{proof}
On the zero-mean space $\mathcal U^r$, $A$ is positive self-adjoint with
compact resolvent and $D(A^{1/2})=\mathcal U$. Since $r>d/2$, the Sobolev
algebra estimate \cite{adams2003sobolev} gives
\[
 \|\mathbb P[(u\cdot\nabla)w]\|_{H^r}\le C_r\|u\|_{H^r}\|w\|_{H^{r+1}},
 \qquad u,w\in\mathcal U .
\]
Thus $F_\varepsilon$ is a continuous polynomial from
$\mathcal U\times\R$ to $\mathcal U^r$, with the symmetries
\textup{(S1)--(S4)} by equivariance. Theorems~3.3.3--3.3.4,
3.4.1 and 3.4.4 and Corollary~3.4.6 of \cite{henry1981}, with fractional
exponent $1/2$, give the maximal solution, openness of $\mathcal D$ and
the stated differentiability. At $\varepsilon=0$, $\iota(S(t)v)$
solves \eqref{eq:hd_abstract} for all $t\ge0$, so uniqueness gives the
last identity.
\end{proof}

\subsection{Damping of the new directions}
\label{sssec:hd_damping}

For $u_0\in\mathcal U_0$, set $U(t)=S_0(t)u_0$. The variation
$v(t)=DS_0(t)(u_0)h$ satisfies
\begin{equation}\label{eq:hd_variational}
 \partial_tv+Av=-\mathbb P\bigl[(U\cdot\nabla)v+(v\cdot\nabla)U\bigr],
 \qquad v(0)=h .
\end{equation}

The coefficients are independent of $z$ and $U$ has only horizontal
components. Thus
\begin{equation}\label{eq:hd_commute}
 \langle(U\cdot\nabla)v\rangle_z=(U\cdot\nabla)\langle v\rangle_z
 \qquad\text{and}\qquad
 \langle(v\cdot\nabla)U\rangle_z=(\langle v\rangle_z\cdot\nabla)U .
\end{equation}

Since $A$ and $\mathbb P$ commute with $\langle\cdot\rangle_z$, the two
blocks of the variational equation evolve independently. On the block
$\mathcal U_\perp$, \eqref{eq:hd_poincare} allows the diffusion to absorb
the stretching by $\nabla U$.

\begin{lemma}\label{lem:hd_damping}
Let $u_0\in\mathcal U_0$ and $t\ge0$. Then $DS_0(t)(u_0)$ maps
$\mathcal U_0$ into $\mathcal U_0$ and $\mathcal U_\perp$ into
$\mathcal U_\perp$. Moreover, along the lifted periodic orbit,
\begin{equation}\label{eq:hd_damping}
 \|DS_0(t)(u_\gamma(0))h\|_{L^2(\T^d)}\le
 e^{-(\nu N^2-M_\gamma)t}\|h\|_{L^2(\T^d)},
 \qquad h\in\mathcal U_\perp .
\end{equation}
\end{lemma}

\begin{proof}
By \eqref{eq:hd_commute} and uniqueness for \eqref{eq:hd_variational},
$\langle DS_0(t)(u_0)h\rangle_z=DS_0(t)(u_0)\langle h\rangle_z$. This
proves the two invariances. For $h\in\mathcal U_\perp$, test
\eqref{eq:hd_variational} against $v$. Since $\nabla\cdot U=0$,
the transport term has integral $\tfrac12\int_{\T^d}U\cdot\nabla|v|^2=0$.
Using \eqref{eq:hd_poincare} gives
\[
 \tfrac12\frac{\dd}{\dd t}\|v\|_{L^2}^2
 =-\nu\|\nabla v\|_{L^2}^2-\int_{\T^d}((v\cdot\nabla)U)\cdot v
 \le-(\nu N^2-\|\nabla U\|_{L^\infty})\|v\|_{L^2}^2 .
\]
For $U=u_\gamma$, integration with \eqref{eq:hd_M} yields
\eqref{eq:hd_damping}.
\end{proof}

\subsection{The lifted tangle}
\label{sssec:hd_lift}

To compare the two return maps, we choose a section in $\mathcal U$
whose crossing time on a lifted solution is the two-dimensional crossing
time. Set
\[
 \ell(v)\bydef\langle v,\partial_t\gamma(0)\rangle_{L^2(\T^2)},\qquad
 \Sigma\bydef\{v\in E:\ell(v-\gamma(0))=0,\ \|v-\gamma(0)\|_{H^r}<\rho\}.
\]
Since $\ell(\partial_t\gamma(0))>0$, this section is transverse for
$\rho$ small. Take $\Phi,\tau$ as in \eqref{eq:nse_symbolic_first_return}
for this section, and write $v_k=\omega(t_k)$ for its successive crossings.
The crossings near $\gamma(0)$ are isolated, so we may choose $\rho$ such
that neither trajectory meets the boundary of $\Sigma$.

By Section~\ref{sec:symbolic}, $\gamma(0)$ is a hyperbolic fixed point of $\Phi$
with one unstable direction. Denote its local unstable and stable manifolds by
$W^{\rm u},W^{\rm s}$ and their tangent spaces at $\gamma(0)$ by $E^{\rm u},E^{\rm s}$.
For all sufficiently large $i,j$, we have $v_{-i}\in W^{\rm u}$, $v_j\in W^{\rm s}$,
and transversality on the section gives~\cite[Section~4]{steinlein1990}
\begin{equation}\label{eq:hd_transversality}
 D\Phi^{i+j}(v_{-i})T_{v_{-i}}W^{\rm u}\oplus T_{v_j}W^{\rm s}
 =T\Sigma=\ker\ell .
\end{equation}

On $\mathcal U$ we impose the same section condition on the average in
$z$. Set
\[
 \ell_d(u)\bydef\ell(\iota^{-1}\langle u\rangle_z),\qquad
 \Sigma_d\bydef\{\iota(v)+w:v\in\Sigma,\ w\in\mathcal U_\perp,\ \|w\|_{H^{r+1}}<1\}.
\]
In particular $T\Sigma_d=\iota(T\Sigma)\oplus\mathcal U_\perp=\ker\ell_d$.
Let $K=\{\gamma(0)\}\cup\{v_k:k\in\Z\}$ and $K_0=\iota(K)$. For
$(u,\varepsilon)$ near $K_0\times\{0\}$ in $\Sigma_d\times\R$,
the equation for the return time is
\begin{equation}\label{eq:hd_return}
 \ell_d\bigl(S_\varepsilon(t)u-u_\gamma(0)\bigr)=0 .
\end{equation}

For $u=\iota(v)$, $v\in K$, and $\varepsilon=0$, its left-hand side is
$\ell(S(t)v-\gamma(0))$ by Lemma~\ref{lem:hd_semiflow}. The root at
$t=\tau(v)$ is simple. The implicit function theorem gives a nearby
$C^1$ return time $\tau_\varepsilon(u)$ \cite[Section~8.4]{henry1981}.

To see that this is the first return, the reference trajectory avoids
$\overline\Sigma_d$ on every compact subinterval of $(0,\tau(v))$.
The same holds for nearby solutions by continuity. Near the two endpoints
we use
\[
 \frac{\dd}{\dd t}\ell_d(S_\varepsilon(t)u-u_\gamma(0))
 =\ell_d\big(-AS_\varepsilon(t)u+F_\varepsilon(S_\varepsilon(t)u)\big).
\]
Indeed $\ell_d$ extends to $\mathcal U^{r-1}$ since the horizontal curl of
$\langle u\rangle_z$ lies in $H^{r-2}(\T^2)\subset L^2$. The right-hand
side is continuous up to $t=0$ and nonzero at each reference crossing.
This excludes earlier crossings near the endpoints. Compactness of $K_0$
therefore gives a neighborhood on which $\tau_\varepsilon$ and the
first-return map $\Phi_\varepsilon(u)=S_\varepsilon(\tau_\varepsilon(u))u$
are jointly $C^1$. In particular,
\begin{equation}\label{eq:hd_conjugacy}
 \Phi_0\circ\iota=\iota\circ\Phi\qquad\text{and}\qquad
 \tau_0\circ\iota=\tau .
\end{equation}

\begin{proposition}\label{prop:hd_lift}
Suppose that $\nu N^2>M_\gamma$. Then $u_\gamma(0)$ is a hyperbolic fixed
point of $\Phi_0$, with the one-dimensional unstable space
$\iota(E^{\rm u})$ and the stable space
$\iota(E^{\rm s})\oplus\mathcal U_\perp$. Moreover,
$(\iota(v_k))_{k\in\Z}$ is a transverse homoclinic trajectory of
$\Phi_0$.
\end{proposition}

\begin{proof}
Fix $u=\iota(v)$ in the domain of $\Phi_0$. Differentiating the return
map gives, for $h\in T\Sigma_d$,
\begin{equation}\label{eq:hd_derivative}
 D\Phi_0(u)h=DS_0(\tau(v))(u)h
 +\bigl(D\tau_0(u)h\bigr)\,\partial_tS_0(\tau(v))u .
\end{equation}

For $h\in\mathcal U_\perp$, the first term belongs to $\ker\ell_d$
by Lemma~\ref{lem:hd_damping}. Since $D\Phi_0(u)h\in\ker\ell_d$ and
$\ell_d(\partial_t S_0(\tau(v))u)\ne0$, we obtain $D\tau_0(u)h=0$.
On $\iota(T\Sigma)$, use \eqref{eq:hd_conjugacy}. Thus
\begin{equation}\label{eq:hd_blocks}
 D\Phi_0(\iota(v))=\begin{pmatrix}
 \iota\,D\Phi(v)\,\iota^{-1}&0\\
 0&DS_0(\tau(v))(\iota(v))|_{\mathcal U_\perp}
 \end{pmatrix}.
\end{equation}

At $v=\gamma(0)$, the second block is
$R=DS_0(T_\gamma)(u_\gamma(0))|_{\mathcal U_\perp}$, with $T_\gamma=\tau(\gamma(0))$.
This positive-time
operator is compact on $\mathcal U_\perp$
\cite[Lemma~7.2.2]{henry1981}. For a nonzero eigenvalue $\zeta$ and
a corresponding eigenvector $h$ in its complexification,
\eqref{eq:hd_damping} applied to the real and imaginary parts gives
\[
 |\zeta|\,\|h\|_{L^2}=\|Rh\|_{L^2}
 \le e^{-(\nu N^2-M_\gamma)T_\gamma}\|h\|_{L^2}.
\]
Thus the entire second block is stable. The first block carries exactly
the splitting $\iota(E^{\rm u})\oplus\iota(E^{\rm s})$.

Let $W^{\rm u}_0,W^{\rm s}_0$ be the local unstable and stable manifolds of
$u_\gamma(0)$ for $\Phi_0$. By \eqref{eq:hd_conjugacy}, the lift of a backward
trajectory in $W^{\rm u}$ lies in $W^{\rm u}_0$, and the lift of a forward
trajectory in $W^{\rm s}$ lies in $W^{\rm s}_0$~\cite[Theorem~3.1]{halelin1986}.
The two unstable curves are graphs over the same line $\iota(E^{\rm u})$.
In coordinates centered at $u_\gamma(0)$, $W^{\rm s}_0$ is a graph over
$\iota(E^{\rm s})\oplus\mathcal U_\perp$ with values in $\iota(E^{\rm u})$.
On $\iota(E^{\rm s})$ this graph agrees with $\iota(W^{\rm s})$, so
\[
 W^{\rm u}_0=\iota(W^{\rm u}),\qquad
 T_{\iota(v)}W^{\rm s}_0\cap\iota(T\Sigma)=\iota(T_vW^{\rm s})
 \quad(v\in W^{\rm s})
\]
locally. Differentiating \eqref{eq:hd_conjugacy} along $W^{\rm u}$ gives
\[
 D\Phi_0^{i+j}(\iota(v_{-i}))T_{\iota(v_{-i})}W^{\rm u}_0
 =\iota\bigl(D\Phi^{i+j}(v_{-i})T_{v_{-i}}W^{\rm u}\bigr).
\]
By \eqref{eq:hd_transversality}, this line is transverse to
$T_{\iota(v_j)}W^{\rm s}_0$, which has codimension one in $T\Sigma_d$.
This proves transversality of the lifted trajectory.
\end{proof}

\subsection{Persistence of the tangle}
\label{sssec:hd_persistence}

We next vary the forcing in \eqref{eq:hd_nse}. To continue the homoclinic
trajectory, we seek a point on the perturbed unstable curve whose forward
image lies in the perturbed stable manifold. Since the latter has codimension
one, this amounts to solving one scalar equation.

\begin{proposition}\label{prop:hd_persistence}
Suppose that $\nu N^2>M_\gamma$. There exists $\varepsilon_N\in(0,1]$ such
that, for every $|\varepsilon|<\varepsilon_N$, the map $\Phi_\varepsilon$
has a hyperbolic fixed point $q_\varepsilon$ with a one-dimensional
unstable space, and a transverse homoclinic trajectory
$(x^\varepsilon_k)_{k\in\Z}$. Moreover, given a neighborhood of $K_0$ in
$\Sigma_d$, the point $q_\varepsilon$ and this trajectory can be chosen in
this neighborhood, for $|\varepsilon|$ small enough.
\end{proposition}

\begin{proof}
By Proposition~\ref{prop:hd_lift}, $1\notin\sigma(D\Phi_0(u_\gamma(0)))$.
The implicit function theorem applied to $\Phi_\varepsilon(q)-q=0$ gives a
$C^1$ curve of fixed points $\varepsilon\mapsto q_\varepsilon$ with $q_0=u_\gamma(0)$. Since
$D\Phi_\varepsilon(q_\varepsilon)\to D\Phi_0(q_0)$ in operator norm, the
unit circle still separates the spectrum and the unstable spectral
projection has rank one~\cite[Chapter~IV, Theorem~3.16]{kato1995}.

Denote the local unstable curve and stable hypersurface of $q_\varepsilon$
by $W^{\rm u}_\varepsilon,W^{\rm s}_\varepsilon$. Their local graphs depend
$C^1$ on the graph coordinate and $\varepsilon$ by the construction in
\cite[Theorem~3.1 and Lemma~3.2]{halelin1986}. Indeed, after translating
$q_\varepsilon$ to zero, the map $x\mapsto\Phi_\varepsilon(q_\varepsilon+x)-q_\varepsilon$
and its $\varepsilon$ derivative vanish at zero. The forward and backward
sequence equations used there are therefore jointly $C^1$ on sequences
tending to zero, and the same implicit function theorem applies with
$\varepsilon$ as a parameter.

Choose a regular parametrization $s\mapsto c_\varepsilon(s)$ of
$W^{\rm u}_\varepsilon$ and a real defining function $\chi_\varepsilon$
for $W^{\rm s}_\varepsilon$, both jointly $C^1$ in their argument and
$\varepsilon$. Thus, locally,
\[
 W^{\rm s}_\varepsilon=\{u\in\Sigma_d:\chi_\varepsilon(u)=0\},\qquad
 T_uW^{\rm s}_\varepsilon=\ker D\chi_\varepsilon(u)\quad(u\in W^{\rm s}_\varepsilon).
\]
Fix $i,j$ large enough that $\iota(v_{-i})\in W^{\rm u}_0$ and
$\iota(v_j)\in W^{\rm s}_0$, and choose $s_0$ with $c_0(s_0)=\iota(v_{-i})$.
The equation for the intersection is
\begin{equation}\label{eq:hd_curve}
 G(s,\varepsilon)\bydef\chi_\varepsilon\bigl(\Phi_\varepsilon^{i+j}(c_\varepsilon(s))\bigr)=0 .
\end{equation}
We have $G(s_0,0)=0$, and transversality in Proposition~\ref{prop:hd_lift} gives
\[
 \partial_sG(s_0,0)=D\chi_0(\iota(v_j))D\Phi_0^{i+j}(\iota(v_{-i}))c'_0(s_0)\ne0 .
\]
Hence \eqref{eq:hd_curve} has a solution $s_\varepsilon$ near $s_0$ with
$\partial_sG(s_\varepsilon,\varepsilon)\ne0$. The point
$c_\varepsilon(s_\varepsilon)\ne q_\varepsilon$ has a backward trajectory in
$W^{\rm u}_\varepsilon$ converging to $q_\varepsilon$, and its $(i+j)$th image
lies in $W^{\rm s}_\varepsilon$. This gives a homoclinic trajectory with a
transverse intersection. Transversality at subsequent returns in
$W^{\rm s}_\varepsilon$ follows from the proof of \cite[Theorem~5.2, p.~245]{halelin1986},
and at earlier returns from the local diffeomorphism on $W^{\rm u}_\varepsilon$
in \cite[Theorem~4.1]{steinlein1990}.

Given a neighborhood of $K_0$, choose the local manifolds in that neighborhood
and then take $i,j$ as above. The two tails lie in these manifolds, and the
finitely many points between them remain in the neighborhood by continuity
at $\varepsilon=0$.
\end{proof}

\begin{proof}[Proof of Corollary~\ref{cor:hd_chaos}]
For $N$ and $0<|\varepsilon|<\varepsilon_N$ as in Proposition~\ref{prop:hd_persistence},
the first-return map $\Phi_\varepsilon$ has a transverse homoclinic trajectory.
To apply Section~\ref{sec:symbolic}, we check backward uniqueness for $S_\varepsilon(t)$.
The difference $w=u_1-u_2$ of two solutions on $[0,t_1]$ satisfies
$\partial_tw+Aw+B(t)w=0$, where
\[
 B(t)w=\mathbb P[(u_1(t)\cdot\nabla)w+(w\cdot\nabla)u_2(t)],\qquad
 \|B(t)w\|_{L^2}\le(\|u_1(t)\|_\infty+\|\nabla u_2(t)\|_\infty)\|w\|_{H^1}.
\]
The coefficient is bounded since $r>d/2$ and $u_i\in C([0,t_1],\mathcal U^{r+1})$.
Thus \cite[Th\'eor\`eme~II.1]{bardostartar1973}, with the spaces
$\mathcal U^1,\mathcal U^0$, gives $w(t_1)=0\Rightarrow w=0$.
By the first-return property, $\Phi_\varepsilon$ is therefore injective.
Since $\Phi_\varepsilon$ is $C^1$, both $\Phi_\varepsilon$ and $D\Phi_\varepsilon$
are bounded on a neighborhood of the compact set $\{q_\varepsilon\}\cup\{x_k^\varepsilon:k\in\Z\}$.
Thus \cite[Theorem~5.1 and Corollary~5.1]{steinlein1990} gives
\eqref{eq:horseshoe_coding} for an iterate $\Phi_\varepsilon^m$ on a compact set
$\Lambda_\varepsilon\subset\Sigma_d$.
Using $S_\varepsilon,\Phi_\varepsilon,\tau_\varepsilon$ and $\Lambda_\varepsilon$
in \eqref{eq:nse_symbolic_family} gives the compact invariant family $\mathcal K_\varepsilon$
of complete trajectories. Its $H^{r+1}$ and $L^2$ topologies agree by compactness.
The proof of Corollary~\ref{cor:chaos} now applies on $\mathcal K_\varepsilon$.
In particular, \cite[Section~2]{dai2015chaotic} gives sensitivity in the velocity
$L^2$ norm, and Abramov's formula for the suspension, together with the finite-to-one
projection onto $\mathcal K_\varepsilon$, gives the lower bound in
\eqref{eq:main_flow_entropy} for $h_{\rm top}(S_\varepsilon(1)|_{\mathcal K_\varepsilon})$,
with $\tau_m$ computed from $\tau_\varepsilon$~\cite{abramov1959,ledrappierwalters1977}.
This proves \textup{(b)}.

For \textup{(a)}, every point of a complete trajectory lies in the
positive-time image of another point. Parabolic smoothing
\cite[Theorem~3.5.2]{henry1981} gives $u\in C^1(\R,\mathcal U^r)$.
By \eqref{eq:hd_abstract}, $Au=F_\varepsilon(u)-\partial_tu$ lies
in $C(\R,\mathcal U^r)$, hence $u\in C(\R,\mathcal U^{r+2})$.
Since $r>d/2$, all terms in \eqref{eq:hd_nse}, including the pressure
gradient obtained from the complementary Leray projection, are continuous.

Suppose that $u$ were independent of a variable $\xi$ on an interval of
positive length. Its time derivative, Laplacian and convection term
would have the same property there. Averaging \eqref{eq:hd_abstract}
in $\xi$ and subtracting, using that this average commutes with
$\mathbb P$, gives $f_\varepsilon-\langle f_\varepsilon\rangle_\xi=0$.
Equation~\eqref{eq:hd_forcing} contradicts this for every
$\xi\in\{x,y,z_1,\ldots,z_{d-2}\}$ when $\varepsilon\ne0$. This proves
\textup{(a)} and applies also to the periodic orbit and its connection.
Taking $N$ so that $\nu_\star N^2>M_\gamma$ proves the assertions on
$\T^d$ in Theorem~\ref{thm:higher_dimensions_intro}.
\end{proof}

\begin{remark}[On the forcing and the integer $N$]\label{rem:hd_forcing}
The same proof applies to $f_\varepsilon=\sin(4y)\widehat e_x+\varepsilon g$
for $g\in\mathcal U^r$ depending on each variable, with the smallness
threshold allowed to depend on $g$. Indeed, symmetry and regularity suffice
for persistence, and the last averaging argument applies for all sufficiently
small nonzero $\varepsilon$. For $y$ the nonzero Fourier coefficient of
$\sin(4y)\widehat e_x$ persists by continuity. For every other variable
dependence follows from $g$. The choice of $N$ is existential since
\eqref{eq:hd_M} supplies a finite $M_\gamma$ without a numerical enclosure.
\end{remark}

\subsection{A global attractor on thin three-dimensional tori}
\label{sssec:hd_thin}

For $d=3$, condition \textup{(S3)} allows us to regard the same
velocities as fields on the thin torus $\T^2\times(\R/\delta_N\Z)$ with
$\delta_N=2\pi/N$. To include $\mathcal K_\varepsilon$ in a global
attractor, it remains to compare the forcing in \eqref{eq:hd_forcing}
with the thickness assumptions of \cite{raugelsell1993}.

\begin{corollary}[A chaotic global attractor on thin tori]
\label{cor:hd_thin}
Let $d=3$ and $\nu=\nu_\star$. There exists $N_1\ge1$ such that, for every
integer $N\ge N_1$ and every $|\varepsilon|\le1$, the Navier--Stokes
equations \eqref{eq:hd_nse} on the thin torus
$\T^2\times(\R/\tfrac{2\pi}{N}\Z)$, with zero mean, have a global
attractor $\mathcal A_\varepsilon$ for the Leray solutions, in the sense
of \cite[Corollary~4.1]{raugelsell1993}. Moreover, if $\nu N^2>M_\gamma$
and $0<|\varepsilon|<\varepsilon_N$, then
$\mathcal K_\varepsilon\subset\mathcal A_\varepsilon$. In particular, the
evolution on $\mathcal A_\varepsilon$ has positive topological entropy
per unit physical time, and $\mathcal A_\varepsilon$ contains solutions
which depend on the three variables.
\end{corollary}

\begin{proof}
After dilating the thin torus to $\T^2\times(0,1)$ as in
\cite[Section~2.1]{raugelsell1993}, the mean forcing and fluctuation
satisfy, for $N\ge1$ and $|\varepsilon|\le1$,
\[
 \|\sin(4y)\widehat e_x\|_{L^2}^2=2\pi^2,\qquad
 \|\varepsilon g_N\|_{L^2}^2
 =\varepsilon^2(8\pi^2+32\pi^2/N^2)\le40\pi^2 .
\]
The forcing is independent of time, so its translates form a singleton.
In the notation of \cite[Section~2.8]{raugelsell1993}, take
$\mathsf p=\mathsf r=-1$, $\eta_2^{-2}=2\pi^2$ and $\eta_4^{-2}=40\pi^2$.
The two bounds above give the required bounds on the mean and the fluctuation
for $\delta_N\le1$. For $\kappa>0$ sufficiently small, Remarks~2--3 of that
section allow the choice
\[
 \eta_1(\delta_N)^{-2}=(\kappa\log(1/\delta_N))^{1/2},\qquad
 \eta_3(\delta_N)^{-2}=\eta_1(\delta_N)^{-1}.
\]
Thus condition (2.55) for Leray solutions holds for $N$ large, since
\[
 \frac{2\pi^2+40\pi^2\delta_N}
 {\min\{\eta_1(\delta_N)^{-2},\,\delta_N^{-1}\eta_3(\delta_N)^{-2}\}}
 \longrightarrow0 .
\]
Theorem~4 and Corollary~4.1 of \cite{raugelsell1993} now give the compact attractor
$\mathcal A_\varepsilon=\omega(\mathcal B_\varepsilon)$, where
$\mathcal B_\varepsilon$ is a bounded positively invariant set of strong
solutions. Every Leray solution enters it in a time bounded in terms
of the initial $L^2$ norm.

This entry time is uniform on $\mathcal K_\varepsilon$. By completeness
and invariance, $\mathcal K_\varepsilon\subset\mathcal B_\varepsilon$,
and for every $t\ge0$,
\[
 \mathcal K_\varepsilon=S_\varepsilon(t)\mathcal K_\varepsilon
 \subset S_\varepsilon(t)\mathcal B_\varepsilon .
\]
Hence $\mathcal K_\varepsilon\subset\omega(\mathcal B_\varepsilon)$ and its
entropy lower bound holds also on $\mathcal A_\varepsilon$. Together with
Corollary~\ref{cor:hd_chaos} this proves Theorem~\ref{thm:higher_dimensions_intro}.
\end{proof}

When $\varepsilon=0$, the forcing is independent of $z$. In this case
\cite[Corollary~4.2]{raugelsell1993} shows that all fields in
$\mathcal A_0$ are independent of $z$.

\section*{Acknowledgments}
MC was supported by CAPPS (\mbox{ANR-23-CE40-0004-01}) and the FMJH
(\mbox{ANR-22-EXES-0013}). The Sections 1-5 and Appendices of this paper and the code for the computer-assisted proof were written by the author and were not generated by AI. However, Anthropic's Claude Opus 5.5, Fable 5.1 and OpenAI's ChatGPT 6.2 Sol, Astra assisted with writing some of the codes, language editing, checking calculations, finding relevant references and the verification of the rigorous numerics.  AI was used under the direction of the author to derive the proofs of Section 6 and 7, as well as the supporting references. The authors reviewed all AI-assisted revisions and take full responsibility for the paper.

\appendix
\section{Computational estimates for the connection}
\label{app:connection_estimates}
In this appendix, we provide the computational details needed to evaluate the bounds of
Sections~\ref{ssec:nse_connection}--\ref{ssec:nse_connection_validation} used in the proof of the homoclinic connection in Section~\ref{ssec:nse_proof}.
We first use the two rows of $\mathsf M^{-1}$ in \eqref{eq:nse_connection_parameter_data} to bound the components of $\Theta(v_0,f)$ and $\mathsf Rw$ separately.
In particular, when estimating $\mathsf Q\mathcal S$, the term $f-b(\Theta(v_0,f))_2$ in \eqref{eq:nse_connection_corrected_operators} requires only the bound on $(\Theta(v_0,f))_2$.
We then bound the integral over $[t_*,\infty)$ in each entry $\mathsf M_{j2}$ of \eqref{eq:nse_connection_parameter_matrix}, $j=0,-1$.
To estimate the residual $\bar f_{\rm c}$ in \eqref{eq:nse_connection_residual_error}, we sum over successive periods on the exponential tail and approximate $\bar\Gamma(\tilde\Omega(t+\bar\theta_2))$ by a Chebyshev polynomial on each finite interval, with an explicit bound on the error.
Finally, we derive the bounds on $\dot\gamma$ and $\ddot\gamma$ in Lemma~\ref{lem:nse_orbit_derivatives}.
\subsection{Bounds for \texorpdfstring{$\Theta$, $\mathsf R$ and $\mathsf Q\mathcal S$}{Theta, R and QS}}
\label{app:nse_factored_observations}\label{app:nse_parameter_components}
For each row of $\mathsf M^{-1}$, we write \eqref{eq:nse_connection_parameter_data} in the following form
\begin{equation}\label{eq:nse_connection_parameter_kernels}
 (\Theta(v_0,f))_i=\langle A_i(0),v_0\rangle+\int_0^\infty\langle A_i(s),f(s)\rangle\dd s,
 \qquad A_i(s)\bydef\sum_{j=0,-1}(\mathsf M^{-1})_{ij}e^{-\bar\lambda_js}\eta_j(s),\quad i=1,2.
\end{equation}
In particular, using the Cauchy--Schwarz inequality, we get
\[
 |(\Theta(v_0,f))_i|\le K_{\Theta,i}\|(v_0,f)\|_{E_2},\qquad
 K_{\Theta,i}\bydef\max\{\|A_i(0)\|_0,\,\|e^{-\alpha\cdot}A_i\|_{L^2((0,\infty);H^1)}\}.
\]
This implies that  $K_\Theta=K_{\Theta,1}+K_{\Theta,2}$ is admissible as an upper bound for the operator norm of $\Theta$.
Once the bounds $K_{\Theta,i}$ are computed, we can bound the operator norm of $\mathcal V$ and the term $f-b(\Theta(v_0,f))_2$ in \eqref{eq:nse_connection_corrected_operators}.
Using \eqref{eq:nse_connection_boundary_data}, we obtain
\[
 \begin{aligned}
 \|\mathcal V\|_{E_2\to H^0}&\le1+\|\partial_{\theta_1}P(\bar\theta_1,0)\|_0K_{\Theta,1}
        +\|\dot\gamma(\bar\theta_2)\|_0K_{\Theta,2},\\
 \|f-b(\Theta(v_0,f))_2\|_{L^2_\alpha H^{-1}}&\le(1+\|b\|_{L^2_\alpha H^{-1}}K_{\Theta,2})\|(v_0,f)\|_{E_2}.
 \end{aligned}
\]
Now moving to $\mathsf R_i$ in \eqref{eq:nse_connection_parameter_data}, the same
calculation, combined with duality pairing, gives
\[
 \|\mathsf R_i\|_{L^2_\alpha H^1\to\R}^2
 =\int_0^\infty e^{-2\alpha t}
 \left\|\sum_{j=0,-1}(\mathsf M^{-1})_{ij}e^{-\bar\lambda_jt}r_j(t)\right\|_{-1}^2\dd t .
\]
The above bound allows us to estimate the
boundary operator in Lemma~\ref{lem:nse_connection_tail_energy}, leading to
\[
 \|\mathcal V_{\mathsf R}\|_{L^2_\alpha H^1\to H^0}
 \le\|\partial_{\theta_1}P(\bar\theta_1,0)\|_0\|\mathsf R_1\|_{L^2_\alpha H^1\to\R}
 +\|\dot\gamma(\bar\theta_2)\|_0\|\mathsf R_2\|_{L^2_\alpha H^1\to\R}.
\]
Finally, we estimate $\mathsf Q\mathcal S$ using \eqref{eq:nse_connection_corrected_operators}. Denote by $\mathcal K(t,s)$ the kernel of $f\mapsto\mathcal S(0,f)$ and by $G_j(t,s)$ the Lyapunov--Perron kernel of $\mathcal M_j$ in
\eqref{eq:nse_connection_green_nonstable}--\eqref{eq:nse_connection_green_stable}.
Substituting \eqref{eq:nse_connection_parameter_kernels} in
\eqref{eq:nse_connection_corrected_operators} gives, for $v\in H^{-1}$,
\[
 \begin{aligned}
 \mathcal K_j(t,s)v={}&G_j(t,s)\langle\eta_j(s),v\rangle
 -(\mathcal M_j\langle\eta_j,b\rangle)(t)\langle A_2(s),v\rangle\\
 &+\boldsymbol1_{\{j\ge1\}}e^{\bar\lambda_jt}
 \bigl\langle\eta_j(0),\,\partial_{\theta_1}P(\bar\theta_1,0)\langle A_1(s),v\rangle
                -\dot\gamma(\bar\theta_2)\langle A_2(s),v\rangle\bigr\rangle .
 \end{aligned}
\]
Multiplying by $\mathsf Q(t)$ gives
\[
 \mathsf Q(t)(\mathcal S(0,f))(t)=\int_0^\infty\mathsf Q(t)\mathcal K(t,s)f(s)\dd s,\qquad
 \mathcal K(t,s)\colon H^{-1}\to\C^{N_\psi}.
\]
Let $k(t,s)$ be a measurable upper bound for
$e^{\alpha(t-s)}\|\mathsf Q(t)\mathcal K(t,s)\|_{H^{-1}\to\C^{N_\psi}}$.
Applying Cauchy--Schwarz to the kernel representation with weight $e^{\alpha s}$, we get
\begin{equation}\label{eq:nse_connection_kernel_bound}
 \|f\mapsto\mathsf Q\mathcal S(0,f)\|_{L^2_\alpha H^{-1}\to L^2_\alpha(\C^{N_\psi})}
 \le\left(\sup_{t\ge0}\int_0^\infty k(t,s)\dd s\,
           \sup_{s\ge0}\int_0^\infty k(t,s)\dd t\right)^{1/2}.
\end{equation}
Taking the maximum with $\|v_0\mapsto\mathsf Q\mathcal S(v_0,0)\|$
bounds the full operator on $E_2$. For a prescribed datum
in Lemma~\ref{lem:nse_connection_newton_correction}, we evaluate
\eqref{eq:nse_connection_parameter_kernels} and the weighted observations
before taking their norms.

\subsection{Tail bounds for \texorpdfstring{$\mathsf M_{j2}$}{M(j,2)} and the Newton correction}
\label{app:nse_connection_tail_integrals}

\paragraph{The second column of $\mathsf M$.}
To verify $\det\mathsf M\ne0$ in Section~\ref{ssec:nse_proof}, we split the integral in
$\mathsf M_{j2}$ of \eqref{eq:nse_connection_parameter_matrix} at $t_*$, where $\eta_j$ becomes the periodic profile in \eqref{eq:nse_connection_eta_tail}.
On $[0,t_*]$, the integrals are computed on a partition using the Fourier--Chebyshev representation of $\eta_j$. For the remaining part on $(t_*,\infty)$, spatial duality and Cauchy--Schwarz give, for $j=0,-1$,
\[
 \left|\int_{t_*}^\infty e^{-\bar\lambda_jt}\langle\eta_j(t),b(t)\rangle\dd t\right|
 \le \frac{e^{-(\alpha+\bar\lambda_j)t_*}}{\sqrt{2(\alpha+\bar\lambda_j)}}
 \sup_{t\ge t_*}\|\eta_j(t)\|_1\,\|b\|_{L^2_\alpha((t_*,\infty);H^{-1})}.
\]
In particular, the above is small since $t_*$ is large. This provides an accurate enclosure for the entries $\mathsf M_{j2}$ and hence for $\det\mathsf M$.
\paragraph{The contribution of the tail to $Y$.}
We now turn to the contribution of the exponential tail to the $Y$ bound in Lemma~\ref{lem:nse_connection_newton_correction}. Recall that the last Chebyshev interval for $\bar w$ in Section~\ref{ssec:nse_proof} ends at $\tau=t_{250}\simeq249.797$.
For $t\ge\tau$ we use the exponential representation \eqref{eq:nse_connection_tail_representation}. By \eqref{eq:nse_connection_inverse_bound}, the contribution of this part to the Newton residual satisfies
\[
 \bigl\|DF(\bar\theta,\bar w)^{-1}(0,\boldsymbol1_{[\tau,\infty)}\bar f)\bigr\|_{E_1}
 \le K_F\|\bar f\|_{L^2_\alpha((\tau,\infty);H^{-1})}.
\]
We first bound $\bar f_{\rm c}=\partial_t\bar w+\bar J(\tilde\Omega(\cdot+\bar\theta_2))\bar w+B(\bar w,\bar w)$ on this interval.
In particular, $\bar f_{\rm c}$ is a linear combination of terms of the form
$u(t)=e^{\lambda(t-\tau)}p\bigl(\tilde\Omega(t+\bar\theta_2)\bigr)$, where
$p(x,y,\varphi)=\sum_{n_3}p_{n_3}(x,y)e^{\mathrm i n_3\varphi}$ is a trigonometric polynomial.
 Letting $a=-(\alpha+\operatorname{Re}\lambda)>0$, we obtain the following estimate
\begin{equation}\label{eq:nse_connection_residual_period_sum}
 \|u\|_{L^2_\alpha((\tau,\infty);H^{-1})}^2
 =\frac{e^{2\alpha\tau}}{1-e^{-2aT}}\int_0^T e^{-2as}
       \|p(\tilde\Omega(\tau+s+\bar\theta_2))\|_{-1}^2\dd s
 \le\frac{T e^{2\alpha\tau}}{1-e^{-2aT}}\|p\|_{L^2H^{-1}}^2 .
\end{equation}
Finally, we add the error coming from the difference $\bar f-\bar f_{\rm c}$ to obtain the complete contribution of $t\ge\tau$ to the $Y$ bound.
\subsection{Fourier--Chebyshev conversion on a finite interval}
\label{app:nse_fourier_chebyshev}
Recall that $\bar z_c = \bar w + \bar\Gamma(\tilde\Omega(t+\bar\theta_2))$,
where $\bar w$ is given by Chebyshev polynomials on time intervals, while $\bar \Gamma$ by Fourier series. In order to compute $\bar f_c$,  we replace
$\bar\Gamma(\tilde\Omega(t+\bar\theta_2))$ by  Chebyshev polynomials in
the same coordinate as $\bar w$ in \eqref{eq:nse_connection_time_representation}.
Write $t=m+hs$ with $h>0$ and $|s|\le1$. For a trigonometric polynomial $u$
with coefficients $u_{(p',n_3)}$ as in \eqref{eq:weak_fourier_series},
the Jacobi--Anger expansion~\cite[Eq.~10.12.3]{dlmf2026} gives the
Chebyshev coefficients of $u(\tilde\Omega(m+hs+\bar\theta_2))$,
\[
 c_{k,p'}=\mathrm i^k\sum_{n_3}u_{(p',n_3)}
 e^{\mathrm i n_3\tilde\Omega(m+\bar\theta_2)}J_k(n_3\tilde\Omega h),\qquad k\ge0,
\]
where $J_k$ is the Bessel function of the first kind. For the polynomial
$(\widehat u_N)_{p'}=\widehat c_{0,p'}+2\sum_{k=1}^N\widehat c_{k,p'}T_k$,
let $|c_{k,p'}-\widehat c_{k,p'}|\le d_{k,p'}$. Choose $N$ so that
$|n_3\tilde\Omega h|/2<N+2$ for each $n_3$ in the support of $u$, and set
$R_N(z)=2(|z|/2)^{N+1}/[(N+1)!\,(1-|z|/(2N+4))]$. Then
\begin{equation}\label{eq:nse_connection_fourier_chebyshev_error}
 \sup_{|s|\le1}\|u(\tilde\Omega(m+hs+\bar\theta_2))-\widehat u_N(s)\|_0
 \le\left[\sum_{p'\in\J'}\left(\sum_{n_3}|u_{(p',n_3)}|R_N(n_3\tilde\Omega h)
             +d_{0,p'}+2\sum_{k=1}^N d_{k,p'}\right)^2\right]^{1/2}.
\end{equation}
Indeed the Poisson integral~\cite[Eq.~10.9.4]{dlmf2026} gives
$|J_k(z)|\le(|z|/2)^k/k!$ for $z\in\R$. Summing for $k>N$ yields
$2\sum_{k>N}|J_k(z)|\le R_N(z)$, and $|T_k(s)|\le1$ gives
\eqref{eq:nse_connection_fourier_chebyshev_error}. For the $r$th physical
time derivative we use $(\mathrm i n_3\tilde\Omega)^r u_{(p',n_3)}$
in place of $u_{(p',n_3)}$, enclosing $\tilde\Omega$ also in the
phase and in the argument of $J_k$.
\subsection{Bounds for time derivatives of the periodic orbit}
\label{app:nse_orbit_derivatives}
In Lemma~\ref{lem:nse_orbit_derivatives} we need bounds on $\|\partial_t h\|_X$ and $\|\partial_t^2h\|_X$, where $h=\tilde\Gamma-\bar\Gamma$.
The orbit $\tilde\Gamma$ is smooth by Proposition~\ref{prop:periodic_validation}, and $\bar\Gamma$ is a trigonometric polynomial.
The forcing in \eqref{eq:periodic_G} is independent of time. With $\tilde L$ and $\bar L$ from \eqref{eq:nse_exact_operators}, differentiating the exact orbit equation and the residual equation \eqref{eq:periodic_residual} and subtracting gives
\begin{equation}\label{eq:nse_orbit_differentiated_equations}
 \begin{aligned}
 f^{(1)}\bydef\tilde L\partial_t h
 &=-\partial_t\bar f-(\tilde L-\bar L)\partial_t\bar\Gamma=-\tilde L\partial_t\bar\Gamma,\\
 f^{(2)}\bydef\tilde L\partial_t^2h
 &=-\partial_t^2\bar f-(\tilde L-\bar L)\partial_t^2\bar\Gamma
 -2\bigl[B(\partial_th,\partial_t\tilde\Gamma)+B(\partial_t\bar\Gamma,\partial_th)\bigr].
 \end{aligned}
\end{equation}
The second equation involves $\partial_t h$, so we first estimate $\|\partial_t h\|_X$ and use this bound in the two bilinear terms.

The phase condition $\ell(h)=0$ does not imply $\ell(\partial_t^m h)=0$.
For $m=1,2$, we choose $b_m$ so that $\ell(\partial_t^m h-b_m\partial_t\bar\Gamma)=0$.
By \eqref{eq:weak_phase}, $\ell(\partial_t\bar\Gamma)\ne0$, and integration by parts over the period gives
\[
 b_m\bydef\frac{\ell(\partial_t^m h)}{\ell(\partial_t\bar\Gamma)}
 =(-1)^m\frac{\langle\langle\partial_t^m\bar\psi_0,h\rangle\rangle_t}{\ell(\partial_t\bar\Gamma)},\qquad
 |b_m|\le a_m\bydef\frac{\|\partial_t^m\bar\psi_0\|_{\mathcal Y}\,e_\Gamma}{|\ell(\partial_t\bar\Gamma)|},
\]
where we used $\|h\|_{L^2H^1}\le\|h\|_X\le e_\Gamma$ from \eqref{eq:periodic_enclosure}.
Since $\tilde L\partial_t\bar\Gamma=-f^{(1)}$ by \eqref{eq:nse_orbit_differentiated_equations}, the derivative \eqref{eq:periodic_derivative} at $(\tilde\Omega,\tilde\Gamma)$ and the inverse bound \eqref{eq:periodic_exact_inverse} give
\begin{equation}\label{eq:nse_orbit_derivative_phase_estimate}
 \begin{aligned}
 DG(\tilde\Omega,\tilde\Gamma)(0,\partial_t^m h-b_m\partial_t\bar\Gamma)
   &=(0,f^{(m)}+b_m f^{(1)}),\\
 \|\partial_t^m h\|_X
   &\le\tilde K\bigl(\|f^{(m)}\|_{\mathcal Y}+a_m\|f^{(1)}\|_{\mathcal Y}\bigr)+a_m\|\partial_t\bar\Gamma\|_X .
 \end{aligned}
\end{equation}
For $m=1$, we use \eqref{eq:periodic_later_residual} with $V=\partial_t\bar\Gamma$ in the first equation of \eqref{eq:nse_orbit_differentiated_equations}. Together with \eqref{eq:nse_orbit_derivative_phase_estimate}, this gives
\begin{equation}\label{eq:nse_orbit_derivative_constants}
 \begin{aligned}
 \|f^{(1)}\|_{\mathcal Y}&\le C_{f,1}\bydef\|\partial_t\bar f\|_{\mathcal Y}
 +e_\Gamma\max\{\|\partial_t^2\bar\Gamma\|_{\mathcal Y},2C_B\|\partial_t\bar\Gamma\|_X\},\\
 \|\partial_t h\|_X&\le e_\Gamma^{(1)}\bydef(1+a_1)\tilde KC_{f,1}+a_1\|\partial_t\bar\Gamma\|_X .
 \end{aligned}
\end{equation}
For $m=2$, we use $\partial_t\tilde\Gamma=\partial_t\bar\Gamma+\partial_t h$ in the second equation of \eqref{eq:nse_orbit_differentiated_equations}.
The bilinear estimate \eqref{eq:weak_trace_bilinear} and the bound on $\|\partial_t h\|_X$ in \eqref{eq:nse_orbit_derivative_constants} give
\begin{equation}\label{eq:nse_orbit_second_derivative_bilinear}
 2\bigl\|B(\partial_t h,\partial_t\tilde\Gamma)+B(\partial_t\bar\Gamma,\partial_t h)\bigr\|_{\mathcal Y}
 \le 2C_Be_\Gamma^{(1)}\bigl(2\|\partial_t\bar\Gamma\|_X+e_\Gamma^{(1)}\bigr).
\end{equation}
Using \eqref{eq:periodic_later_residual} with $V=\partial_t^2\bar\Gamma$ for the remaining operator difference, we obtain from \eqref{eq:nse_orbit_second_derivative_bilinear} and \eqref{eq:nse_orbit_derivative_phase_estimate}
\begin{equation}\label{eq:nse_orbit_derivative_bounds}
 \begin{aligned}
 \|f^{(2)}\|_{\mathcal Y}&\le C_{f,2}\bydef\|\partial_t^2\bar f\|_{\mathcal Y}
 +e_\Gamma\max\{\|\partial_t^3\bar\Gamma\|_{\mathcal Y},2C_B\|\partial_t^2\bar\Gamma\|_X\}
 +2C_Be_\Gamma^{(1)}(2\|\partial_t\bar\Gamma\|_X+e_\Gamma^{(1)}),\\
 \|\partial_t^2h\|_X&\le e_\Gamma^{(2)}\bydef\tilde K(C_{f,2}+a_2C_{f,1})+a_2\|\partial_t\bar\Gamma\|_X .
 \end{aligned}
\end{equation}
Finally, $\gamma^{(m)}(t)=\tilde\Omega^m\partial_t^m\tilde\Gamma(\tilde\Omega t)$ for $m=1,2$.
Applying the pointwise estimate \eqref{eq:weak_trace_bilinear} to $\partial_t^m h$ gives the bounds on $\dot\gamma$ and $\ddot\gamma$ in \eqref{eq:nse_orbit_derivative_sup}.
\section{Fourier estimates for the periodic orbit and its unstable manifold}
\label{app:nse_periodic_computations}

The trigonometric polynomials $\bar\Gamma$ and $\bar\psi_j$ enter both the validation of the periodic orbit
and the count of its Floquet multipliers in Section~\ref{sec:periodic_manifold}.
We first construct the diagonal bounds $d_{k'}>c$ for $k'>N$ in \eqref{eq:periodic_spatial_tail_diagonal} from the columns of $\mathsf B(t)$ in \eqref{eq:periodic_energy_entries}.
For the validation we use the coefficients of the profiles and their defects $r_j$ to bound
$\mathcal R$ and $\mathcal S$ in \eqref{eq:periodic_profile_operator_bounds}, and to compute $\mathcal S\bar f$ for the residual of the orbit.
Once the orbit is validated, a numerical Newton correction gives a smaller enclosure in \eqref{eq:periodic_enclosure}.
For the Floquet count we need a bound on the adjoint defects along the exact orbit, uniform over the whole period.
We derive this bound from the polynomials $r_j$ and the orbit enclosure as in \eqref{eq:nse_defect_sup}.
Finally, for the unstable chart of Section~\ref{ssec:nse_parameterization}, we bound the residuals $\bar f_k$ in \eqref{eq:nse_recursive_coefficient_errors} for $2\le k\le N_4$.

\subsection{Construction of the diagonal bounds \texorpdfstring{$d_{k'}$}{d(k')}}
\label{app:spatial_energy_columns}

In Section~\ref{ssec:periodic_certificates}, we reduced the coercivity estimate
\eqref{eq:weak_spatial_certificate} to the positivity of a finite matrix.
Given $0<c<\nu$ and a time interval $\mathcal I$, Lemma~\ref{lem:periodic_spatial_certificate}
requires a diagonal lower bound $d_{k'}>c$ for the block $D(t)$ of \eqref{eq:periodic_spatial_blocks}.
In \eqref{eq:periodic_spatial_tail_diagonal} we took $d_{k'}=\nu-C_H/|k'|^4$ for $k'>N$.
Here we obtain $d_{k'}$ directly from the Fourier coefficients of $\bar\Gamma$.
For $N<k'\le N^+$, we estimate $d_{k'}$ individually since $d_{k'}-c$ appears in the denominator of \eqref{eq:periodic_spatial_schur_loss}.
For $k'>N^+$, the entries $C_{k'i'}(t)$ vanish for all $i'\le N$ by \eqref{eq:periodic_spatial_support_cutoff},
so a uniform lower bound $d_{k'}>c$ suffices.
\paragraph{A bound for the columns of $\mathsf B(t)$.}
Recall that $D(t)=\nu\operatorname{diag}(|k'|^2)+\pi^{>N}\mathsf B(t)\pi^{>N}$.
By symmetry of $\mathsf B(t)$, applying $2|ab|\le |a|^2+|b|^2$ with
$a=|h'|(v_{>N})_{h'}$ and $b=|k'|(v_{>N})_{k'}$ gives
\[
 |\langle\mathsf B(t)v_{>N},v_{>N}\rangle|
 \le\sum_{k'>N}|k'|^2|(v_{>N})_{k'}|^2
       \sum_{h'>N}\frac{|\mathsf B_{h'k'}(t)|}{|h'||k'|}.
\]
Thus \eqref{eq:periodic_spatial_tail_diagonal} holds with
\begin{equation}\label{eq:periodic_spatial_near_envelopes}
 d_{k'}=\nu-\rho_{k'},\qquad
 \rho_{k'}\ge\sup_{t\in\mathcal I}\sum_{\substack{h'\in\J'_+\\h'>N}}
 \frac{|\mathsf B_{h'k'}(t)|}{|h'||k'|}\qquad(k'>N).
\end{equation}
It remains to bound the sum in \eqref{eq:periodic_spatial_near_envelopes}.
For this, we use the Fourier representation of the quadratic form defining $M(t)$ in \eqref{eq:periodic_spatial_matrix}.
\begin{lemma}\label{lem:spatial_energy_column}
Let $\bar\Gamma$ be the spatial trigonometric polynomial of Section~\ref{ssec:periodic_certificates}
and let $\mathsf B(t)$ be given by \eqref{eq:periodic_energy_entries}. For real $v\in H^1$ and $t\in\mathcal I$,
\begin{equation}\label{eq:periodic_energy_coordinates}
 \langle B(v,\bar\Gamma(t)),v\rangle
 =2\sum_{h',k'\in\J'_+}\mathsf B_{h'k'}(t)v_{h'}v_{k'},\qquad
 \langle\bar\psi_j(t),v\rangle=2\sum_{k'\in\J'_+}\bar\psi_{j,k'}(t)v_{k'}^* .
\end{equation}
Moreover, for each $k'\in\J'_+$,
\begin{equation}\label{eq:periodic_spatial_column_tail}
 \sup_{t\in\mathcal I}\sum_{h'\in\J'_+}\frac{|\mathsf B_{h'k'}(t)|}{|h'||k'|}
 \le \frac{1}{2|k'|^2}\sum_{\substack{p'\in\operatorname{supp}\bar\Gamma\\p'\ne k'}}
      \frac{|p'|^2\sup_{t\in\mathcal I}|\bar\Gamma_{p'}(t)|}{|k'-p'|^2}.
\end{equation}
\end{lemma}
\begin{proof}
We first obtain the entries of $\mathsf B(t)$ in the cosine basis of Section~\ref{ssec:periodic_certificates}.
For real $v\in H^1$, \eqref{eq:weak_fourier_convection} gives
\[
 \langle B(v,\bar\Gamma(t)),v\rangle
 =\sum_{h',k'\in\J'}\frac{h_1k_2-h_2k_1}{|h'|^2}\,
                    \bar\Gamma_{k'-h'}(t)v_{h'}v_{k'}^* .
\]
Since $v_{-k'}=v_{k'}=v_{k'}^*$ and $\bar\Gamma_{-p'}(t)=\bar\Gamma_{p'}(t)$,
averaging with the sum in which $h'$ and $k'$ are interchanged gives the multiplier
$(h_1k_2-h_2k_1)(|h'|^{-2}-|k'|^{-2})/2$.
It changes sign when one index is negated. Grouping opposite indices therefore gives
the difference $\bar\Gamma_{k'-h'}(t)-\bar\Gamma_{k'+h'}(t)$ in \eqref{eq:periodic_energy_entries}
and the factor $2$ in \eqref{eq:periodic_energy_coordinates}. The same grouping in
$\langle\bar\psi_j(t),v\rangle$ gives the second identity since $\bar\psi_{j,-k'}(t)=\bar\psi_{j,k'}(t)$.

To bound the multiplier, let $a=|h'|$, $b=|k'|$ and let $\phi$ be the angle between $h'$ and $k'$.
By Cauchy--Schwarz, $2ab\cos\phi+|a^2-b^2|\,|\sin\phi|\le\sqrt{(2ab)^2+(a^2-b^2)^2}=a^2+b^2$.
Equivalently,
\begin{equation}\label{eq:periodic_det_inequality}
 |h_1k_2-h_2k_1|\,\bigl||h'|^2-|k'|^2\bigr|\le |h'-k'|^2|h'||k'|.
\end{equation}
Applying \eqref{eq:periodic_det_inequality} with $h'$ and $-h'$ in \eqref{eq:periodic_energy_entries} gives
\[
 \frac{|\mathsf B_{h'k'}(t)|}{|h'||k'|}
 \le \frac{|k'-h'|^2|\bar\Gamma_{k'-h'}(t)|+|k'+h'|^2|\bar\Gamma_{k'+h'}(t)|}
          {2|k'|^2|h'|^2}.
\]
Set $p'=k'-h'$ in the first term and $p'=k'+h'$ in the second. As $h'$ ranges over $\J'_+$,
each $p'\in\operatorname{supp}\bar\Gamma\setminus\{k'\}$ occurs once, with $|h'|=|k'-p'|$. This gives \eqref{eq:periodic_spatial_column_tail}.
\end{proof}
\paragraph{Choice of $d_{k'}$ for $k'>N$.}
For $N<k'\le N^+$ we take $\rho_{k'}$ equal to the right-hand side of \eqref{eq:periodic_spatial_column_tail}.
The sum is finite and includes the contributions from $h'>N^+$ whenever $k'-h'$ or $k'+h'$ belongs to $\operatorname{supp}\bar\Gamma$.

For $k'>N^+$, let $N_\Gamma=\max_{p'\in\operatorname{supp}\bar\Gamma}|p'|$ 
and $\kappa_{N^+}=\min_{k'\in\J'_+,\,k'>N^+}|k'|$.
If $\kappa_{N^+}>N_\Gamma$, then $|k'-p'|\ge\kappa_{N^+}-N_\Gamma$ for $p'\in\operatorname{supp}\bar\Gamma$.
Using $C_H$ from \eqref{eq:periodic_spatial_support} in \eqref{eq:periodic_spatial_column_tail}, we can therefore take
\begin{equation}\label{eq:periodic_spatial_far_envelope}
 \rho_{k'}=\rho_\infty\bydef\frac{C_H}{\kappa_{N^+}^2(\kappa_{N^+}-N_\Gamma)^2}
 \qquad(k'>N^+).
\end{equation}
For $0<c<\nu$, the condition $\rho_\infty<\nu-c$ holds as soon as
\begin{equation}\label{eq:periodic_spatial_stopping_cutoff}
 \kappa_{N^+}>\frac{N_\Gamma+\sqrt{N_\Gamma^2+4\sqrt{C_H/(\nu-c)}}}{2}.
\end{equation}
Once $N^+$ satisfies \eqref{eq:periodic_spatial_support_cutoff} and \eqref{eq:periodic_spatial_stopping_cutoff}, we need only check $\rho_{k'}<\nu-c$ for $N<k'\le N^+$.
Then $d_{k'}=\nu-\rho_{k'}$ satisfies the hypothesis of Lemma~\ref{lem:periodic_spatial_certificate} on $D(t)$.

\subsection{The periodic observations and their residuals}
\label{app:periodic_observation_estimates}

Recall from \eqref{eq:periodic_observation_operators} that $\mathcal S$ acts on the forcing through its pairings with $\bar\psi_j$,
and $\mathcal R$ acts on $w$ through its pairings with $r_j$. In each operator the phase condition gives a second term involving $\partial_t\bar\Gamma$.
We estimate these two terms separately, as in \eqref{eq:periodic_profile_operator_bounds}.

\paragraph{Pairings with $\bar\psi_j$ and $r_j$.}
To compute $r_j$, we collect the coefficient of $v_{k'-p'}$ in
\eqref{eq:periodic_derivative}. Interchanging the input and output indices
and using $\bar\Gamma_{-p'}(t)^*=\bar\Gamma_{p'}(t)$ gives the adjoint formula
\begin{equation}\label{eq:periodic_linearization_fourier}
 \begin{aligned}
 (\bar Jv)_{k'}={}&\nu|k'|^2v_{k'}+
 \sum_{p'\in\J'}(p_1k_2-p_2k_1)
       (|p'|^{-2}-|k'-p'|^{-2})
                         \bar\Gamma_{p'}v_{k'-p'},\\
 (\bar J^*\psi)_{k'}={}&\nu|k'|^2\psi_{k'}-
 \sum_{p'\in\J'}(p_1k_2-p_2k_1)
       (|p'|^{-2}-|k'|^{-2})
                         \bar\Gamma_{p'}\psi_{k'-p'}.
 \end{aligned}
\end{equation}
Both sums are evaluated at fixed $t$, with $k'\in\J'$ and $k'-p'\in\J'$.
The products in $\bar J^*\bar\psi_j$ can contribute outside the support of
$\bar\psi_j$. After including these coefficients in $r_j$, we estimate the
profile and defect norms. For a trigonometric polynomial $p$ and $s\in\{-1,1\}$,
the triangle inequality at each spatial index gives
\begin{equation}\label{eq:periodic_coefficient_sup}
 \sup_{t\in\T}\|p(t)\|_s^2
 \le\sum_{k'\in\J'}|k'|^{2s}
             \left(\sum_{n_3\in\Z}|p_{(k',n_3)}|\right)^2.
\end{equation}
We use \eqref{eq:periodic_coefficient_sup} with
$(p,s)=(\bar\psi_j,1)$ in the first bound of
\eqref{eq:periodic_profile_operator_bounds} and with $(p,s)=(r_j,-1)$
in the second. Keeping the decay of the Green multiplier in $n_3$
also gives a bound in terms of the $L^2H^s$ norm, which can be sharper
for profiles concentrated on a small part of the period.

\begin{lemma}\label{lem:periodic_L2_observation}\label{rem:periodic_L2_observation}
Let $s\in\{-1,1\}$ and let $p$ be a space-time trigonometric polynomial.
With $d_j$ from \eqref{eq:periodic_green_gains}, $m_j(n_3)\bydef[\mathcal M_{\bar\Lambda}(n_3)]_{jj}$
and $v\in L^2H^{-s}$,
\begin{equation}\label{eq:periodic_joint_gains}
 \begin{gathered}
 \left(\sum_{n_3\in\Z}|m_j(n_3)(\langle p,v\rangle)_{n_3}|^2\right)^{1/2}
 \le\min\{d_j\|p\|_{L^\infty H^s},\,h_j\|p\|_{L^2H^s}\}\|v\|_{L^2H^{-s}},\\
 h_0^2=\frac{\pi^2}{3\bar\Omega^2},\quad
 h_j^2=\frac{\pi}{\bar\Omega|\operatorname{Re}\bar\lambda_j|}
       \coth\!\left(\frac{\pi|\operatorname{Re}\bar\lambda_j|}{\bar\Omega}\right)
 \quad(j\ne0).
 \end{gathered}
\end{equation}
\end{lemma}
\begin{proof}
Set $g(t)=\langle p(t),v(t)\rangle$. By spatial duality and Cauchy--Schwarz,
\[
 \|g\|_{L^2(\T)}\le\|p\|_{L^\infty H^s}\|v\|_{L^2H^{-s}},\qquad
 \sup_{n\in\Z}|g_n|\le\langle |g|\rangle_t\le\|p\|_{L^2H^s}\|v\|_{L^2H^{-s}}.
\]
Since $|m_j(n)|\le d_j$ by \eqref{eq:periodic_green} and \eqref{eq:periodic_green_gains}, Parseval's identity gives
\[
 \sum_{n\in\Z}|m_j(n)g_n|^2
 \le\min\left\{d_j^2\|g\|_{L^2(\T)}^2,\,
             \sup_{n\in\Z}|g_n|^2\sum_{n\in\Z}|m_j(n)|^2\right\}.
\]
It remains to bound the last sum. For $j=0$, we have
$\sum_{n\in\Z}|m_0(n)|^2=2\bar\Omega^{-2}\sum_{n\ge1}n^{-2}=h_0^2$.
For $j\ne0$, write $\bar\lambda_j=a_j+\mathrm i b_j$ with $a_j,b_j\in\R$ and $a_j\ne0$.
The partial fraction expansion of $\pi\cot(\pi z)$ gives
\[
 \sum_{n\in\Z}|m_j(n)|^2=\sum_{n\in\Z}\frac1{a_j^2+(\bar\Omega n-b_j)^2}
 =\frac{\pi}{\bar\Omega|a_j|}
   \frac{\sinh(2\pi|a_j|/\bar\Omega)}
        {\cosh(2\pi|a_j|/\bar\Omega)-\cos(2\pi b_j/\bar\Omega)}
 \le h_j^2,
\]
where the inequality follows from $\cos(2\pi b_j/\bar\Omega)\le1$.
\end{proof}

Summing the squared row bounds in \eqref{eq:periodic_joint_gains}
gives bounds for $\|\mathcal M_{\bar\Lambda}\Psi\|_{\mathcal Y\to L^2}^2$
and $\|\mathcal M_{\bar\Lambda}R\|_{L^2H^1\to L^2}^2$ with the same choices
of $(p,s)$. We can take the minimum with the square of the corresponding
first term of \eqref{eq:periodic_profile_operator_bounds}. For a conjugate
pair stored as real profiles $p_1^{\rm R},p_2^{\rm R}$,
we have $p_\pm=(p_1^{\rm R}\pm\mathrm i p_2^{\rm R})/\sqrt2$ and both rows
have the same $d_j$ and $h_j$. Summing the squared norms of the pair before
choosing the smaller estimate therefore gives the contribution
\[
 \min\left\{d_j^2\sum_{i=1}^2\|p_i^{\rm R}\|_{L^\infty H^s}^2,\,
            h_j^2\sum_{i=1}^2\|p_i^{\rm R}\|_{L^2H^s}^2\right\}
\]
to the squared operator bound. For the shifted multipliers in
\eqref{eq:nse_bundle_green} and \eqref{eq:nse_shifted_operators}, the same
calculation uses $\bar\lambda_j-\bar\lambda_{-1}$ and
$\bar\lambda_j-k\tilde\lambda_{-1}$, respectively, in place of $\bar\lambda_j$.
The zero divisor in \eqref{eq:nse_bundle_green} occurs at $(n_3,j)=(0,-1)$
and its row uses the formula for $h_0$ above.

\paragraph{The phase corrections.}
The second terms of \eqref{eq:periodic_profile_operator_bounds} use the
same phase denominator and the same vector
$\mathcal M_{\bar\Lambda}\Psi(\partial_t\bar\Gamma)$. Parseval's identity gives
\begin{equation}\label{eq:periodic_scalar_certificates}
 \ell(\partial_t\bar\Gamma) =\sum_{k',n_3}\bar\psi_{0,(k',n_3)}\bigl(\mathrm in_3\bar\Gamma_{(k',n_3)}\bigr)^*,\qquad \|\mathcal M_{\bar\Lambda}\Psi(\partial_t\bar\Gamma)\|_{L^2}^2 =\sum_{n_3}|\mathcal M_{\bar\Lambda}(n_3)[\Psi(\partial_t\bar\Gamma)]_{n_3}|^2.
\end{equation}

\paragraph{Computation of $\mathcal S\bar f$.}
For the candidate residual $\bar f$ of \eqref{eq:periodic_residual},
we compute $\ell(\bar f)$ by the first formula in
\eqref{eq:periodic_scalar_certificates} with $\bar f$ in place of
$\partial_t\bar\Gamma$. We subtract the phase component of $\bar f$
before taking the norm in Lemma~\ref{lem:periodic_specific_forcing}.
The coefficients of $\mathcal S\bar f$ are
\begin{equation}\label{eq:periodic_prescribed_residual_coefficients}
 [\mathcal S\bar f]_{n_3}=\mathcal M_{\bar\Lambda}(n_3)
 \left(\sum_{k',m_3}\bar\psi_{j,(k',m_3)}
  \left[\bar f-\frac{\ell(\bar f)}{\ell(\partial_t\bar\Gamma)}
                  \partial_t\bar\Gamma\right]_{(k',m_3-n_3)}^*\right)_j.
\end{equation}
Let $f_{\rm r}$ denote the part of $\bar f$ outside the Fourier truncation
used in \eqref{eq:periodic_prescribed_residual_coefficients}. We choose
the truncation to contain the support of $\bar\psi_0$, so $\ell(f_{\rm r})=0$.
Moreover, suppose that the profiles have temporal order $M_\psi$ and that
the truncation retains $|n_3|\le M$ at every spatial index of the profiles,
with $M\ge M_\psi$. Then, for $|n_3|\le M-M_\psi$,
\[
 [\Psi f_{\rm r}]_{n_3,j}
 =\sum_{k',m_3}\bar\psi_{j,(k',m_3)}(f_{\rm r})_{(k',m_3-n_3)}^*=0 .
\]
Indeed, $|m_3-n_3|\le M$ whenever the profile coefficient is nonzero.
Thus $\mathcal S f_{\rm r}=\mathcal M_{\bar\Lambda}\Psi f_{\rm r}$.
Restricting the multiplier bound in the proof of Lemma~\ref{lem:periodic_observation_estimates} to $|n_3|>M-M_\psi$ gives
\[
 \|\mathcal S f_{\rm r}\|_{L^2}^2
 \le\left(\sup_{t\in\T}\sum_j\|\bar\psi_j(t)\|_1^2
          \sup_{|n_3|>M-M_\psi}|m_j(n_3)|^2\right)\|f_{\rm r}\|_{\mathcal Y}^2 .
\]

\subsection{A smaller enclosure for the same orbit}

Once Proposition~\ref{prop:periodic_validation} gives the enclosure
\eqref{eq:periodic_enclosure}, we can decrease the error carried into the
bundle equation while keeping $(\bar\Omega,\bar\Gamma)$ fixed. Write
$\bar x=(\bar\Omega,\bar\Gamma)$ and
$e=(\tilde\Omega-\bar\Omega,\tilde\Gamma-\bar\Gamma)$. We use a numerical
approximation $(d_\Omega,v)\in\R\times X$ to the Newton correction
$-DG(\bar x)^{-1}G(\bar x)$ to estimate $e$.
We impose the phase condition by setting
$d_\Gamma=v-\ell(v)\partial_t\bar\Gamma/\ell(\partial_t\bar\Gamma)$.
With $d=(d_\Omega,d_\Gamma)\in\R\times\ker\ell$, Taylor's formula for
$G(\bar x+e)=0$, with $Z_2$ from \eqref{def: Z2 bound periodic} and
$\|e\|_{\R\times X}\le e_\Gamma$, gives
\begin{equation}\label{eq:nse_corrected_enclosure}
 \|e\|_{\R\times X}\le\|d\|_{\R\times X}
 +\bigl\|DG(\bar x)^{-1}[G(\bar x)+DG(\bar x)d]\bigr\|_{\R\times X}
 +\tfrac12Z_2e_\Gamma^2.
\end{equation}
Since $\ell(d_\Gamma)=0$, the residual in \eqref{eq:nse_corrected_enclosure}
is $(0,f)$, where
$f=\bar f+\bar\Omega\partial_td_\Gamma+\bar Jd_\Gamma
+d_\Omega\partial_t\bar\Gamma$.
We include the product modes outside the support of $d_\Gamma$ and use
Lemma~\ref{lem:periodic_specific_forcing} with this $f$ and the projection
$f-\ell(f)\partial_t\bar\Gamma/\ell(\partial_t\bar\Gamma)$.

To bound $h=\tilde\Gamma-\bar\Gamma$ uniformly in $H^0$, we can use separate
bounds on $\|h\|_{L^2H^1}$ and $\|\partial_t h\|_{\mathcal Y}$. Applying
\eqref{eq:weak_trace_constants}--\eqref{eq:weak_trace_bilinear} with any
weight $s>0$ gives
\[
 \|h\|_{L^\infty H^0}^2\le\frac{\pi}{s}\coth(2\pi/s)
 \bigl(\|h\|_{L^2H^1}^2+s^2\|\partial_t h\|_{\mathcal Y}^2\bigr).
\]
In the computation, we apply this inequality to $h-d_\Gamma$, using its
separate bounds in $L^2H^1$ and for the time derivative in $\mathcal Y$.
We then add $\|d_\Gamma\|_{L^\infty H^0}$ to enclose $h$.

\subsection{Uniform adjoint defects for the Floquet count}
\label{ssec:nse_uniform_adjoint_defects}

To verify \eqref{eq:nse_count_conditions}, we need bounds $\rho_j$ on the
defects $\tilde r_j$ along the exact orbit. In \eqref{eq:nse_defect_sup},
we first bound the supremum of $\|r_j(t)\|_{-1}$ for the polynomial defect
in \eqref{eq:periodic_observations}. Values on a grid can give a smaller
bound than \eqref{eq:periodic_coefficient_sup}. For equally spaced
$t_m\in\T$ with spacing $2h$, Taylor's formula about the nearest $t_m$ gives
\begin{equation}\label{eq:nse_adjoint_uniform_bound}
 \sup_{t\in\T}\|r_j(t)\|_{-1}
 \le\max_m\bigl(\|r_j(t_m)\|_{-1}+h\|\partial_t r_j(t_m)\|_{-1}\bigr)
       +\frac{h^2}{2}\sup_{t\in\T}\|\partial_t^2r_j(t)\|_{-1}.
\end{equation}
For the last supremum, we apply \eqref{eq:periodic_coefficient_sup} with
$s=-1$ to the coefficients $-n_3^2r_{j,(k',n_3)}$. The computation uses
$512$ points for \eqref{eq:nse_adjoint_uniform_bound}, including for the
polynomial defect of the neutral profile in Remark~\ref{rem:nse_count_refinement}.
If we truncate and round $\bar\Gamma$ for the grid evaluation, we bound
the change in the defect by duality from the transport estimate in the proof
of Lemma~\ref{lem:periodic_operator_certificate}. We add this bound and
the error in rounding $\bar\Omega$ times
$\|\partial_t\bar\psi_j\|_{L^\infty H^{-1}}$ to the supremum bound obtained
on the grid. The remaining change from
$(\bar\Omega,\bar\Gamma)$ to $(\tilde\Omega,\tilde\Gamma)$ enters through
\eqref{eq:nse_defect_sup}, which gives $\rho_j$.

For a conjugate pair, we bound the two real components
$r_1^{\rm R},r_2^{\rm R}$ of its defect separately. Let
$\sup_{t\in\T}\|r_i^{\rm R}(t)\|_{-1}\le\sigma_i$ for $i=1,2$.
Since $r_\pm=(r_1^{\rm R}\pm\mathrm i r_2^{\rm R})/\sqrt2$, we obtain
\[
 \|r_\pm(t)\|_{-1}^2=\tfrac12\bigl(\|r_1^{\rm R}(t)\|_{-1}^2+\|r_2^{\rm R}(t)\|_{-1}^2\bigr)
 \le\tfrac12(\sigma_1^2+\sigma_2^2).
\]
Thus, for each of these two profiles, \eqref{eq:nse_defect_sup} holds with
\[
 \rho_\pm=\sqrt{(\sigma_1^2+\sigma_2^2)/2}
 +e_\Gamma\max\bigl\{\|\partial_t\bar\psi_\pm\|_{L^\infty H^{-1}},
             (1+\sqrt2)C_B\|\bar\psi_\pm\|_{L^\infty H^1}\bigr\}.
\]
The pair contributes $(\rho_+^2+\rho_-^2)/(\alpha+\operatorname{Re}\bar\lambda_+)^2$
to \eqref{eq:nse_count_conditions} since $\bar\lambda_-=\bar\lambda_+^*$.

\subsection{Fourier residuals for the finite coefficients of the unstable chart}
\label{app:nse_recursive_coefficients}

We bound the residuals $\bar f_k$ used in \eqref{eq:nse_recursive_coefficient_errors} to enclose $\tilde P_k$ for $2\le k\le N_4$.

For a trigonometric polynomial $V\in X$, the transport estimate in the proof of
Lemma~\ref{lem:periodic_operator_certificate} with $V(t)$ in place of $\bar\Gamma(t)$ gives, on taking the $L^2$ norm in time,
\begin{equation}\label{eq:nse_known_profile_perturbation}
 \|B(h,V)+B(V,h)\|_{\mathcal Y}
 \le\tfrac12\sup_{t\in\T}\Bigl(\sum_{p'\in\J'}|V_{p'}(t)|\Bigr)\|h\|_{L^2H^1}
 \le\tfrac12\Bigl(\sum_{n\in\J'\times\Z}|V_n|\Bigr)\|h\|_{L^2H^1},\qquad h\in L^2H^1.
\end{equation}
In particular, taking $h=\tilde\Gamma-\bar\Gamma$, we may replace
$2C_B\|V\|_X$ in \eqref{eq:periodic_later_residual} by
$\min\{2C_B\|V\|_X,\tfrac12\sum_n|V_n|\}$.

\paragraph{The finite residuals.}
To bound $y_k$ in \eqref{eq:nse_recursive_coefficient_errors}, we need
$\|\bar f_k\|_{\mathcal Y}$ with the weights $|n'|^{-2}$ of
\eqref{eq:weak_fourier_graph_norm}. By \eqref{eq:nse_recursive_residual_split},
the coefficient at $n=(n',n_3)$ is
\[
 (\bar f_k)_n=(\mathrm i\bar\Omega n_3+\nu|n'|^2+k\bar\lambda_{-1})(\bar P_k)_n
 +[B(\bar\Gamma,\bar P_k)+B(\bar P_k,\bar\Gamma)]_n
 +\sum_{i=1}^{k-1}[B(\bar P_i,\bar P_{k-i})]_n .
\]
For $k=2,3,4$, we sum the diagonal and product terms coefficientwise
before taking the norm, so their cancellation is included. At $k=2$
we include all input coefficients in the products. At $k=3,4$ we use
$|n_1|,|n_2|\le80$ and $|n_3|\le120$ for the input polynomials.
We include the discarded part of the diagonal term and bound the change
in the products by \eqref{eq:nse_known_profile_perturbation} and
\eqref{eq:weak_trace_bilinear}, expanding the products as in
\eqref{eq:nse_quadratic_error}. At higher orders we bound the products
directly by Lemma~\ref{lem:periodic_operator_certificate} and
\eqref{eq:weak_trace_bilinear}, giving
\[
 \|\bar f_k-(\bar\Omega\partial_t-\nu\Delta+k\bar\lambda_{-1})\bar P_k\|_{\mathcal Y}
 \le(C_{\bar J}-\nu)\|\bar P_k\|_{L^2H^1}
       +C_B\sum_{i=1}^{k-1}\|\bar P_i\|_X\|\bar P_{k-i}\|_X .
\]

\begingroup
\small
\setlength{\bibsep}{.45\bibsep}
\interlinepenalty=10000

\bibliographystyle{unsrt}
\bibliography{\paperdir references}
\endgroup
\end{document}